\documentclass[11pt,a4paper,reqno]{amsart}
\usepackage[T1]{fontenc}
\usepackage{lmodern}
\usepackage[margin=27mm,headheight=14pt,headsep=16pt,footskip=18pt]{geometry}
\usepackage{amssymb,mathtools,mathrsfs}
\DeclareFontFamily{U}{rsfs}{\skewchar\font127}
\DeclareFontShape{U}{rsfs}{m}{n}{<-6.5>rsfs5<6.5-8.5>rsfs7<8.5->rsfs10}{}
\usepackage{microtype,enumitem,placeins,tikz}
\usetikzlibrary{arrows.meta,fit}
\usepackage[unicode,hidelinks,bookmarksnumbered=true]{hyperref}
\usepackage{bookmark}
\hypersetup{pdftitle={A Bernoulli geodesic flow on a positively curved two-sphere},
 pdfauthor={Hongyu Chen and Bohan Yang},
 pdfsubject={Riemannian geometry and ergodic theory},
 pdfkeywords={Geodesic flow, positive curvature, ergodicity, Bernoulli property, convex surfaces}}

\setlist{leftmargin=2.25em,topsep=4pt,itemsep=3pt,parsep=0pt}
\numberwithin{equation}{section}
\allowdisplaybreaks[1]

\newtheorem{goal}{Theorem}
\newtheorem{theorem}{Theorem}[section]
\newtheorem{lemma}[theorem]{Lemma}
\newtheorem{proposition}[theorem]{Proposition}

\newcommand{\R}{\mathbb R}
\newcommand{\Z}{\mathbb Z}
\newcommand{\T}{\mathbb T}
\newcommand{\dd}{\mathrm d}
\newcommand{\Id}{\mathrm{id}}
\newcommand{\ii}{\mathrm i}
\newcommand{\Pmap}{\mathcal P}
\newcommand{\Tmap}{\mathcal T}
\newcommand{\Bmap}{\mathcal B}
\newcommand{\Dset}{\mathcal D}
\newcommand{\Rmap}{\mathcal R}
\newcommand{\AAcol}{\mathsf A}
\newcommand{\BBcol}{\mathsf B}
\newcommand{\HH}{\mathscr H}
\DeclareMathOperator{\supp}{supp}
\DeclareMathOperator{\sgn}{sgn}
\DeclareMathOperator{\dist}{dist}
\DeclareMathOperator{\tr}{tr}
\DeclareMathOperator{\arcosh}{arcosh}
\DeclareMathOperator{\arsinh}{arsinh}
\DeclareMathOperator{\sech}{sech}

\title[A Bernoulli geodesic flow on a positively curved two-sphere]{A Bernoulli geodesic flow\\on a positively curved two-sphere}

\author[H. Chen]{Hongyu Chen}
\address{School of Mathematics, Sichuan University, Chengdu 610064, China}
\email{hongyu.chern@gmail.com}

\author[B. Yang]{Bohan Yang}
\address{Shanghai Institute for Mathematics and Interdisciplinary Sciences (SIMIS), Shanghai 200433, China}
\address{Research Institute of Intelligent Complex Systems, Fudan University, Shanghai 200433, China}
\email{bhyang@simis.cn}


\begin{document}

\begin{abstract}
We construct a smooth Riemannian metric of strictly positive Gaussian
curvature on $S^2$ whose geodesic flow is Bernoulli with respect to
Liouville measure. We glue two positively curved disks along their
common geodesic boundary and deform them at different scales so that
the curvature stays positive and the first return map is hyperbolic
and ergodic.
\end{abstract}

\maketitle
\tableofcontents

\section{Introduction}

Can a smooth closed convex surface in $\R^3$ have an ergodic
geodesic flow? Donnay \cite[p.~532]{DonI} asked this question in
1988. More generally, since a closed surface in $\R^3$ cannot have
curvature everywhere nonpositive, Yau \cite[p.~237]{Yau} asked whether
the geodesic flow of a closed embedded surface in $\R^3$ must be
non-ergodic, and asked about its entropy; nonconvex Bernoulli examples
had already been constructed by Burns--Donnay \cite{BD}.

Knieper--Weiss \cite[p.~230]{KW} asked whether a smooth metric
of strictly positive Gaussian curvature on $S^2$ can have an ergodic
geodesic flow or a geodesic flow of positive Liouville entropy; see also
Knieper--Weiss \cite[p.~128]{KW02}, and Wilkinson \cite[Section~1.2.3]{Wil}
for the entropy question. Without fixing the dimension,
Burns--Matveev \cite[Question~8.1.1]{BM} asked whether there exists a
closed Riemannian manifold of strictly positive sectional curvature with
ergodic geodesic flow. We give a Bernoulli example on $S^2$.

For a smooth Riemannian metric $g$ on $S^2$, let
$\pi\colon T^1_gS^2\to S^2$ be the projection of the unit tangent bundle.
The Hilbert form at $(x,v)\in T^1_gS^2$ is given by
$\alpha_g(\xi)=g_x(v,\dd\pi(\xi))$; its Reeb flow is the unit-speed
geodesic flow $\varphi_g^t$, and we denote by $\mu_g$ the Liouville
probability measure obtained by normalizing $|\alpha_g\wedge\dd\alpha_g|$.

\begin{goal}\label{thm:main}
There exists a $C^\infty$ Riemannian metric $g$ on $S^2$ with
$K_g(x)>0$ for every $x\in S^2$ such that the geodesic flow
$\{\varphi_g^t\}_{t\in\R}$ is Bernoulli with respect to $\mu_g$.
\end{goal}

Since $(T^1_gS^2,\mu_g)$ is nonatomic, the geodesic flow in
Theorem~\ref{thm:main} is ergodic. Our construction gives nonzero
transverse Lyapunov exponents $\pm\lambda_g$ ($\lambda_g>0$) on
$\ker\alpha_g$ almost everywhere, so
\[
 h_{\rm top}(\varphi_g^1)\ge h_{\mu_g}(\varphi_g^1)=\lambda_g>0,
\]
answering the questions of Knieper--Weiss \cite{KW,KW02} and
Burns--Matveev \cite{BM}; the positive Liouville entropy question was
first answered by Liu--Liu--Ures--Zhang \cite{LLUZ} near the round
metric on $S^2$.

By the solution of the Weyl isometric embedding problem due to Nirenberg
\cite{Nir} and Pogorelov \cite{Pog}, $(S^2,g)$ admits a $C^\infty$
isometric embedding in $\R^3$ as a closed surface of everywhere positive
Gaussian curvature, which bounds a strictly convex body. Its differential
identifies the Hilbert forms and hence conjugates the geodesic flows while
preserving Liouville measure, answering the question of Donnay \cite{DonI}
and showing in the setting of Yau \cite{Yau} that Bernoulli dynamics occur
even when the Gaussian curvature is everywhere strictly positive.

\subsection{Background and related results}

On closed negatively curved surfaces, Hopf \cite{Hopf} proved
ergodicity for Liouville measure, and Ornstein--Weiss \cite{OW} proved
the Bernoulli property. By Anosov \cite{Ano}, the geodesic flow in
negative curvature is uniformly hyperbolic, with continuous stable and
unstable bundle splittings.

On a positively curved two-sphere, the quotient by the flow direction
admits no continuous invariant line field: normal Jacobi data $(j,j')$
along oriented geodesics trivialize this quotient, and since
$T^1_gS^2\cong\R P^3$ has finite fundamental group, the angle of
such a line field would lift to a bounded function contradicting
\[
 \frac{\dd}{\dd t}\arg(j+\ii j')
   =-\frac{K_g(\gamma(t))j^2+(j')^2}{j^2+(j')^2}
   \le -\min\bigl\{1,\min_{S^2} K_g\bigr\}<0.
\]
Any hyperbolicity must therefore come from returns to a proper open set.

Donnay \cite{DonI,DonII} started from a hyperbolic surface with three
cusps and replaced the ends by rotationally symmetric focusing caps: a
diverging family of geodesics entering a cap focuses inside it and exits
diverging again. Using invariant cones as in Wojtkowski \cite{Woj},
Donnay obtained nonzero transverse Lyapunov exponents almost everywhere
and proved ergodicity. Burns--Gerber \cite{BG} constructed real analytic
Bernoulli examples on $S^2$, again with negative curvature outside the
caps. Using focusing caps in $\R^3$, Burns--Donnay \cite{BD} embedded
closed surfaces of arbitrary genus, including two-spheres, with Bernoulli
geodesic flow, and Donnay--Pugh \cite{DP} obtained ergodic geodesic flows
by attaching small focusing caps to any closed embedded surface in $\R^3$,
though both constructions carry regions of negative curvature so the
surfaces are not convex. Avoiding negative curvature, Burns--Gedeon--Ruan \cite{BGR}
constructed Bernoulli geodesic flows on arbitrary products of spheres; on
$S^2$, their metric comes from a branched double covering by a torus and
is flat ($K_g=0$) outside four disks.

In strictly positive curvature, Knieper--Weiss \cite[pp.~230--231]{KW}
perturbed a triaxial ellipsoid to produce a transverse homoclinic
horseshoe while keeping $K_g>0$, so the geodesic flow has positive
topological entropy. As they noted, KAM invariant tori persist in these
examples and prevent ergodicity. Knieper--Weiss \cite{KW02} later proved
that positive topological entropy holds on a $C^\infty$ open and dense
set of positively curved metrics on $S^2$. For non-reversible Finsler
metrics on $S^2$ of positive flag curvature near the round metric, Katok
\cite{Kat73} constructed ergodic geodesic flows with only two closed
geodesics and zero topological entropy; by contrast, Schr\"oder
\cite{Sch} proved that on a positively curved Riemannian two-sphere the
existence of a dense orbit in the unit tangent bundle implies positive
topological entropy.

Near the round metric on $S^2$, Liu--Liu--Ures--Zhang
\cite[Theorem~1.1, Theorem~4.2 and Section~5]{LLUZ} constructed
conformal metrics of positive curvature with positive Liouville entropy
by combining Nash--Moser realization of local return maps with the disk
theorem of Berger--Turaev \cite{BT}.

\subsection{Outline of the construction}

We glue two rotationally symmetric positively curved
disks, called the positive and negative disks, along their common
geodesic boundary. Unit vectors on the boundary pointing into the
positive disk form the interior of a Birkhoff \cite{Bir} annulus; in
positive curvature, Hryniewicz--Salom\~ao--Wysocki \cite[Theorem~1.4]{HSW}
proved that this annulus is a global surface of section. In physical
coordinates $(u,p)\in(\R/4\Z)\times[-1,1]$, with angular coordinate
$\sigma=\frac{\pi}{2}u$, tangential velocity $p$, and time-reversal
involution $F(u,p)=(u+2,-p)$, we concentrate the main horizontal shear
in a narrow band $|v|<d$ around $p=0$, where $v=\frac{p}{q}$,
$q=e^{-0.08k}$, $\rho=k^{-0.96}$, and $d=\frac{1}{2}-\rho$ for a large
integer $k$. We factor the reversible area-preserving model return map as
\[
   \Pmap=\Bmap\Tmap=\Pmap_{\rm f}D,\qquad
   \Tmap=\Tmap_h D,\qquad
   \Pmap_{\rm f}=\Bmap\Tmap_h,
\]
where $\Tmap_h$ is an odd horizontal shear and $D=\Tmap_h^{-1}\Tmap$ equals
the identity near $|v|=d$ and for $|v|\ge 0.554$, carrying only a small
matching correction on $d<|v|<0.554$.

In Section~\ref{sec:criterion}, Proposition~\ref{prop:criterion} derives
a global ergodicity test on $\Pmap$ from the local criterion of
Katok--Burns \cite[Theorem~4.1(ii)]{KB}. Suppose there exist a nonempty
connected open strong set $\Dset\subset\{|v|<d\}$ whose orbit saturation
has full area, together with unit-determinant frames $C_i,C_o$ such that
\[
   C_o(Dx)\dd D_x C_i(x)^{-1}>0\quad(x\in\Dset),\qquad
   \epsilon(x,n)\,C_i(\Pmap^n x)\dd(\Pmap^n D^{-1})_{Dx}\,C_o(Dx)^{-1}\ge 0
\]
entrywise at every first return $n\ge 1$ to $\Dset$, for some sign
$\epsilon(x,n)\in\{\pm 1\}$ depending on the return. Then $\Pmap$ is
ergodic for area and hyperbolic almost everywhere. Since return times to
the full-measure annular section are bounded and bounded away from zero,
Lemma~\ref{lem:suspension} transfers ergodicity and nonzero transverse
exponents $\pm\lambda_g$ to $\varphi_g^t$.

A perturbation of order one in $(u,v)$ can have $p$-derivatives of size
$q^{-m}$, which would violate $K_g>0$ if superposed on a large shear. To
keep $K_g>0$, we realize the two factors on opposite disks through the
conjugacy
\[
   \widetilde{\Bmap}\widehat{\Pmap}_c=k_2\Pmap k_2^{-1},\qquad
   \Tmap=\Tmap_o D_\sharp,\qquad
   \Bmap=D_{\rm top}\Bmap_0(F D_{\rm top}^{-1}F),\qquad
   \widetilde{\Bmap}=k_2\Bmap F k_2^{-1}F,
\]
where $\widehat{\Pmap}_c$ is the return map after deforming only the
positive disk, $k_2$ is a $C^m$-small boundary coordinate change,
$\Tmap_o$ is an unsharpened positive-disk map, $D_\sharp$ is a localized
collar sharpening, and $\Bmap_0$ is a base return factor modified on a
low-energy phase window by $D_{\rm top}$. The factor $\widetilde{\Bmap}$
contains no derivative of $\Tmap$; meanwhile $\Bmap$ shifts $p$ by
$qg(u)$ near $p=0$ (depending only on $u$) and varies on coarser scales
elsewhere, so $\|\widetilde{\Bmap}-\Id\|_{C^m}$ remains small in physical
coordinates.

On the negative disk and a thin positive collar (Section~\ref{sec:disks}),
we must realize $\widetilde{\Bmap}$ across the entire open annulus up to
tangency while keeping the conformal perturbation supported away from the
deformed interior of the positive disk. Here transverse geodesics develop
conjugate points before or at exit. In Lemma~\ref{lem:transport}, we
separate the simple zeros of the characteristic Jacobi field, reduce a
localized observation operator to a Fredholm equation by non-stationary
phase integration by parts, and remove its finite-dimensional kernel
using powers of fiberwise holomorphic solutions to obtain a
support-preserving tame right inverse for the transport equation.
Tame Nash--Moser surjectivity (Proposition~\ref{prop:conformal}) and a
reversible Hamiltonian isotopy then allow Proposition~\ref{prop:smallmap}
to realize $\widetilde{\Bmap}\widehat{\Pmap}_c$ with $K_g>0$ whenever
$\widetilde{\Bmap}$ is reversible, flat at $p=\pm 1$, and satisfies
$\|\widetilde{\Bmap}-\Id\|_{C^m}<\eta$.

On the positive disk (Sections~\ref{sec:bottom}--\ref{sec:sharpening}),
we construct $\Tmap=\Tmap_o D_\sharp$ with $K_g>0$. Away from $p=0$,
Proposition~\ref{prop:discretetime} uses Gevrey iteration to match the
composition of the two-step logarithmic shear near $|v|=\frac{1}{2}$ and
an odd radial correction $R_f$ to an autonomous Hamiltonian flow up to
$O(q^{M_0})$. Inverting exterior and logarithmic Hardy-weighted ray
transforms on an auxiliary conical-end plane (Section~\ref{sec:rays},
Proposition~\ref{prop:coneinverse}), Proposition~\ref{prop:positivedisk}
deforms a baseline radial metric winding $M$ extra turns across $|v|<d$
to realize $\Tmap_o$ up to $k_2$. Proposition~\ref{prop:sharp} then
sharpens the shear cutoff across $d-\delta<|v|<d$ within radius $O(q)$
of the center of the positive disk, keeping $K_g>0$ and $k_2$ unchanged
with relative derivative bounds uniform as $\delta\downarrow 0$. On the
strong set
\[
   \Dset=\bigl\{x:\ |v(x)|<d-\delta,\ |v(Dx)|<d-\delta\bigr\},
\]
the horizontal shear is $(8+o(1))M$, whereas grazing weak points ($|v|<d$
outside $\Dset$) lie in $0<d-|v|\le 2\delta$ and have differentials close
as $\delta\downarrow 0$ to nonnegative horizontal shears
$\left(\begin{smallmatrix}1&h_1\\0&1\end{smallmatrix}\right)$ with
$0\le h_1\le 10M$.

In Sections~\ref{sec:columns} and~\ref{sec:phase} we construct $\Bmap$.
We divide $\R/2\Z$ into two columns and rearrange the high-momentum
energy levels (Lemma~\ref{lem:twoclocks}) to achieve both a common
half-integer circuit period at low energy and a prescribed upper-arc
passage time $qT_B$, fixing an area root $c(\varepsilon)$. Near the
grazing boundaries $p=\pm 1$, generic smooth perturbations retain
Lazutkin--KAM invariant tori, and the common low-energy period freezes
the unperturbed discrete sampling phase. When the grazing boundary
circle of the phase-energy cylinder $(\xi,I)$ is collapsed to the origin
of a disk, Lemma~\ref{lem:flatQ} provides a half-turn symmetric
Hamiltonian $Q$ with no elliptic critical points and a single infinitely
flat four-separatrix saddle at the origin (level $a_*$), satisfying
$|T_Q'(a)|\ge c>0$ and $T_Q(a)\to\infty$ as $a\to a_*$. Flatness at the
origin keeps $\Bmap$ flat to infinite order at $p=\pm 1$, while the
period variation drives low-energy orbits outside $\{Q=a_*\}$ into
$\Dset$. Proposition~\ref{prop:finalB} assembles $\Bmap$ and describes
$\Pmap=\Bmap\Tmap$ across three regimes:
\[
   \Bmap(u,p)=(u,p+qg(u))\quad(\text{near }p=0),\qquad
   \Pmap=D_{\rm top}Z^{-1}R_1\Phi_{\HH}^{t_0}Z\quad(p\ge 0.554q),
\]
where $\HH$ is a model Hamiltonian, $Z$ is a coordinate change,
$R_1(u,p)=(u+1,p)$, $t_0=\frac{q}{2}$, and $D_{\rm top}=\Id$ outside the
phase window; the upper-arc steps telescope to time $qT_B$, and each
complete passage through the low-energy phase window advances $(\xi,I)$
by $\Phi_Q^\varepsilon$.

In Sections~\ref{sec:inner}--\ref{sec:outer} we verify uniform return
signs in the tilted shear frames of Lemma~\ref{lem:strongpositive},
\[
   C_i=H_{A_*}V_{l_i},\qquad C_o=H_{-A_*}V_{l_o},\qquad
   H_t=\begin{pmatrix}1&t\\0&1\end{pmatrix},\quad
   V_b=\begin{pmatrix}1&0\\b&1\end{pmatrix}.
\]
For $8M>2A_*+4$ we have $C_o(Dx)\dd D_x C_i(x)^{-1}>0$ on $\Dset$, and
any unit-determinant matrix $N$ with $\|N\|\le C|N_{21}|$ has four
entries of one strict sign once flanked by $H_{A_*}$; at low energies,
$T_Q'(a)$ near $a_*$ yields this lower-left dominance on every finite
passage and confines bi-infinite low-energy orbits outside $\Dset$ to
the zero-area lifts and iterates of $\{Q=a_*\}$ (Lemma~\ref{lem:lowcover}).
Every periodic vertical kick also has turning points where its derivative
vanishes. In the column coordinate $s\in[-0.5,0.5]$, we join the
small-angle pair momentum gain $\ell(s)=s$ to the opposite-sign
translations near $|s|=0.5$ so that $\ell(s)$ exceeds the full band
width $2d$ before turning back: for the second-column profile $g_B$, the
turning point $g_B'=0$ then lies where $|g_B|>2d$ and cannot return to
$\Dset$ in one step, creating instead two adjacent folds where
multi-step excursions can switch columns repeatedly and
satisfy a second-order difference equation (Section~\ref{sec:parabolic}).
On every negative-minimum segment the symmetric tridiagonal variational
matrix has negative index one (Lemma~\ref{lem:foldindex}), bounding the
endpoint response factor below $\frac{1}{3}$. We then tune one parameter
$\mu_f$ to make a four-phase periodic orbit at the fold parabolic with a
strictly positive periodic linearized kernel (Proposition~\ref{prop:fold}),
eliminating elliptic islands there; Section~\ref{sec:events} transfers
this lower-left dominance to nearby itineraries, while
Section~\ref{sec:outer} establishes uniform return signs on the
remaining outer angular branches, where all free segments are finite.

Section~\ref{sec:conclusion} completes the proof of
Theorem~\ref{thm:main}. We fix the parameters in five
stages: first the universal cutoff and fold profiles; next the frame
tilt $A_*$ and the positive-disk winding $M$ with $8M>2A_*+4$; then the
regularity orders $m,M_0$ and threshold $\eta$; next the scale integer
$k$ together with $R_f,k_2,Q$ and the fold root $\mu_f$ (whose periodic
orbit lies outside the supports of $D_{\rm top}$ and $D_\sharp$ and does
not affect the area-root equation); and finally the phase amplitude
$\varepsilon$, its area root $c(\varepsilon)$, and the collar width
$\delta>0$, chosen last and independently of orbit length. Every orbit
in the open annulus avoiding $\Dset$ in both time directions lies on the
lifts and iterates of $\{Q=a_*\}$ or on the double-fold periodic orbit
and its symmetric copy, a set of area zero, so
Proposition~\ref{prop:criterion} yields ergodicity and almost-everywhere
hyperbolicity of $\Pmap$. Propositions~\ref{prop:smallmap},
\ref{prop:positivedisk} and~\ref{prop:sharp} realize $k_2\Pmap k_2^{-1}$
on $(S^2,g)$ with $K_g>0$ across an annular section missing only two
oriented closed orbits; Lemma~\ref{lem:suspension} transfers ergodicity and
nonzero transverse exponents on $\ker\alpha_g$ to $\varphi_g^t$, and
Katok--Burns \cite[Theorem~3.6]{KB} gives the Bernoulli property.

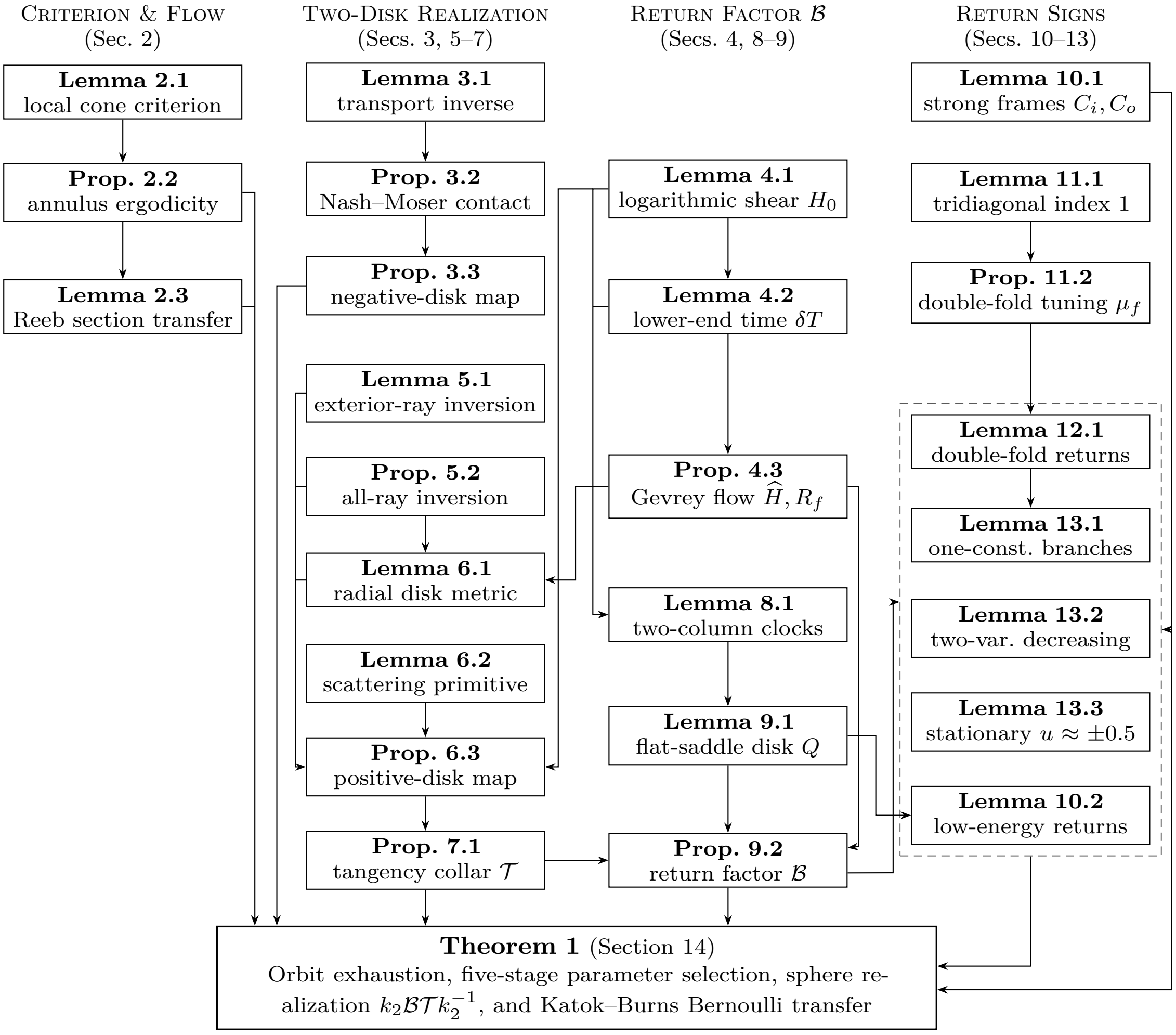
\begin{figure}[!ht]
\centering
\begin{tikzpicture}[
  x=1cm, y=0.88cm,
  box/.style={draw=black, line width=0.4pt, fill=white,
              text width=2.86cm, inner sep=2.4pt,
              align=center, font=\scriptsize},
  thmbox/.style={draw=black, line width=0.6pt, fill=white,
                 text width=8.9cm, inner sep=3.6pt,
                 align=center, font=\footnotesize},
  lineonly/.style={line width=0.4pt, draw=black},
  arr/.style={-{Stealth[length=3.8pt,width=2.8pt]}, line width=0.4pt, draw=black}
]
\node[font=\scriptsize\scshape, align=center] at (0,0.92)
  {Criterion \& Flow\\[-1pt]{\normalfont\scriptsize(Sec.~\ref{sec:criterion})}};
\node[font=\scriptsize\scshape, align=center] at (3.85,0.92)
  {Two-Disk Realization\\[-1pt]{\normalfont\scriptsize(Secs.~\ref{sec:disks}, \ref{sec:rays}--\ref{sec:sharpening})}};
\node[font=\scriptsize\scshape, align=center] at (7.70,0.92)
  {Return Factor $\Bmap$\\[-1pt]{\normalfont\scriptsize(Secs.~\ref{sec:bottom}, \ref{sec:columns}--\ref{sec:phase})}};
\node[font=\scriptsize\scshape, align=center] at (11.55,0.92)
  {Return Signs\\[-1pt]{\normalfont\scriptsize(Secs.~\ref{sec:inner}--\ref{sec:outer})}};

\node[box] (n21) at (0,0) {\textbf{Lemma~\ref{lem:local}}\\[-1pt]local cone criterion};
\node[box] (n22) at (0,-1.45) {\textbf{Prop.~\ref{prop:criterion}}\\[-1pt]annulus ergodicity};
\node[box] (n23) at (0,-3.10) {\textbf{Lemma~\ref{lem:suspension}}\\[-1pt]Reeb section transfer};

\node[box] (n31) at (3.85,0) {\textbf{Lemma~\ref{lem:transport}}\\[-1pt]transport inverse};
\node[box] (n32) at (3.85,-1.40) {\textbf{Prop.~\ref{prop:conformal}}\\[-1pt]Nash--Moser contact};
\node[box] (n33) at (3.85,-2.80) {\textbf{Prop.~\ref{prop:smallmap}}\\[-1pt]negative-disk map};

\node[box] (n51) at (3.85,-4.35) {\textbf{Lemma~\ref{lem:ring}}\\[-1pt]exterior-ray inversion};
\node[box] (n52) at (3.85,-5.70) {\textbf{Prop.~\ref{prop:coneinverse}}\\[-1pt]all-ray inversion};
\node[box] (n61) at (3.85,-7.05) {\textbf{Lemma~\ref{lem:radial}}\\[-1pt]radial disk metric};
\node[box] (n63) at (3.85,-8.40) {\textbf{Lemma~\ref{lem:scattervariation}}\\[-1pt]scattering primitive};
\node[box] (n62) at (3.85,-9.75) {\textbf{Prop.~\ref{prop:positivedisk}}\\[-1pt]positive-disk map};
\node[box] (n71) at (3.85,-11.10) {\textbf{Prop.~\ref{prop:sharp}}\\[-1pt]tangency collar $\Tmap$};

\node[box] (n41) at (7.70,-1.40) {\textbf{Lemma~\ref{lem:logorbit}}\\[-1pt]logarithmic shear $H_0$};
\node[box] (n42) at (7.70,-3.10) {\textbf{Lemma~\ref{lem:lowtime}}\\[-1pt]lower-end time $\delta T$};
\node[box] (n91) at (7.70,-5.70) {\textbf{Prop.~\ref{prop:discretetime}}\\[-1pt]Gevrey flow $\widehat H,R_f$};
\node[box] (n81) at (7.70,-7.55) {\textbf{Lemma~\ref{lem:twoclocks}}\\[-1pt]two-column clocks};
\node[box] (n111) at (7.70,-9.30) {\textbf{Lemma~\ref{lem:flatQ}}\\[-1pt]flat-saddle disk $Q$};
\node[box] (n112) at (7.70,-11.10) {\textbf{Prop.~\ref{prop:finalB}}\\[-1pt]return factor $\Bmap$};

\node[box] (n121) at (11.55,0) {\textbf{Lemma~\ref{lem:strongpositive}}\\[-1pt]strong frames $C_i,C_o$};
\node[box] (n132) at (11.55,-1.45) {\textbf{Lemma~\ref{lem:foldindex}}\\[-1pt]tridiagonal index $1$};
\node[box] (n131) at (11.55,-2.90) {\textbf{Prop.~\ref{prop:fold}}\\[-1pt]double-fold tuning $\mu_f$};

\node[box] (n141) at (11.55,-5.05) {\textbf{Lemma~\ref{lem:doublecover}}\\[-1pt]double-fold returns};
\node[box] (n151) at (11.55,-6.40) {\textbf{Lemma~\ref{lem:constbranch}}\\[-1pt]one-const.\ branches};
\node[box] (n152) at (11.55,-7.75) {\textbf{Lemma~\ref{lem:varbranch}}\\[-1pt]two-var.\ decreasing};
\node[box] (n153) at (11.55,-9.10) {\textbf{Lemma~\ref{lem:otherzero}}\\[-1pt]stationary $u\approx\pm 0.5$};
\node[box] (n122) at (11.55,-10.45) {\textbf{Lemma~\ref{lem:lowcover}}\\[-1pt]low-energy returns};

\node[draw=black!65, densely dashed, line width=0.35pt, inner sep=4.0pt,
      fit=(n141) (n151) (n152) (n153) (n122)] (regbox) {};

\node[thmbox] (nthm) at (5.775,-12.80)
  {\textbf{Theorem~\ref{thm:main}} {\scriptsize(Section~\ref{sec:conclusion})}\\[-1pt]
   {\scriptsize Orbit exhaustion, five-stage parameter selection, sphere realization $k_2\Bmap\Tmap k_2^{-1}$, and Katok--Burns Bernoulli transfer}};

\draw[arr] (n21) -- (n22);
\draw[arr] (n22) -- (n23);
\draw[arr] (n22.east) -- (1.68,-1.45) -- (1.68,0 |- nthm.north);
\draw[lineonly] (n23.east) -- (1.68,-3.10);

\draw[arr] (n31) -- (n32);
\draw[arr] (n32) -- (n33);
\draw[arr] (n33.west) -- (1.96,-2.80) -- (1.96,0 |- nthm.north);

\draw[arr] (n52) -- (n61);
\draw[arr] (n63) -- (n62);
\draw[arr] (n51.west) -- (2.20,-4.35) |- (n62.west);
\draw[lineonly] (n52.west) -- (2.20,-5.70);
\draw[lineonly] (n61.west) -- (2.20,-7.05);
\draw[arr] (n62) -- (n71);
\draw[arr] (n71) -- (n71 |- nthm.north);

\draw[arr] (n41) -- (n42);
\draw[arr] (n42) -- (n91);
\draw[arr] (n81) -- (n111);
\draw[arr] (n111) -- (n112);
\draw[arr] (n41.west) -- (5.98,-1.40) |- (n81.west);
\draw[lineonly] (n42.west) -- (5.98,-3.10);
\draw[arr] (5.98,-1.40) -- (5.54,-1.40) |- (n62.east);
\draw[arr] (n91.west) -- (5.76,-5.70) |- (n61.east);
\draw[arr] (n91.east) -- (9.36,-5.70) -- (9.36,-10.90) -- ([yshift=1.6mm]n112.east);
\draw[arr] (n111.east) -- (9.58,-9.30) |- (n122.west);
\draw[arr] (n71.east) -- (n112.west);
\draw[arr] (n112) -- (n112 |- nthm.north);

\draw[arr] (n132) -- (n131);
\draw[arr] (n131) -- (n141);
\draw[arr] (n141) -- (n151);
\draw[arr] ([yshift=-1.6mm]n112.east) -- (9.80,-11.28) |- ([yshift=0.35cm]regbox.west);
\draw[arr] (n121.east) -- (13.34,0) |- (regbox.east);
\draw[arr] (13.34,-7.75) |- ([yshift=-1.5mm]nthm.east);
\draw[arr] (regbox.south) |- ([yshift=1.5mm]nthm.east);
\end{tikzpicture}
\caption{Logical structure of the proof.}\label{fig:dependencies}
\end{figure}

Throughout the paper, on coordinates $(q_1,q_2)$ with area form
$\omega=\dd q_1\wedge\dd q_2$, Hamiltonian vector fields $X_H$ are
defined by
\[
   \iota_{X_H}\omega=\dd H,\qquad
   \dot q_1=\partial_{q_2}H,\qquad
   \dot q_2=-\partial_{q_1}H,
\]
with time-$t$ flow $\Phi_H^t$ and $\Phi_H=\Phi_H^1$. Figure~\ref{fig:dependencies}
summarizes the logical dependencies among the results of
Sections~\ref{sec:criterion}--\ref{sec:conclusion}.

\FloatBarrier

\section{An ergodicity criterion on the annulus}\label{sec:criterion}

Let $\T_c=\R/(c\Z)$ for $c>0$. On the closed annulus
$\T_{2\pi}\times[-1,1]$ we use coordinates $(\sigma,p)$ and the area
measure $|\dd p\,\dd\sigma|$. Let $\Bmap,\Tmap$ be smooth
diffeomorphisms preserving $\dd p\wedge\dd\sigma$. We assume
\begin{equation}\label{eq:PBT}
 \Pmap=\Bmap\Tmap,\qquad
 F(\sigma,p)=(\sigma+\pi,-p),\qquad
 F\Bmap F=\Bmap^{-1},\qquad F\Tmap F=\Tmap^{-1}.
\end{equation}
Maps are composed from right to left. Thus $\mathcal I=F\Tmap$ is an
involution and $\mathcal I\Pmap\mathcal I=\Pmap^{-1}$.
We suppose that on each boundary circle $\Pmap$ agrees to infinite
order with a rotation, possibly different at the two ends.

Since $\Pmap$ and $\Pmap^{-1}$ agree to infinite order with rotations at
$p=\pm 1$, collapsing each boundary circle in polar coordinates
$(\sqrt{2(1\mp p)},\sigma)$ extends $|\dd p\,\dd\sigma|$ and $\Pmap$ to a
smooth positive area form and area-preserving diffeomorphism of the
resulting closed surface.

\subsection{A local criterion and strong frames}

\begin{lemma}\label{lem:local}
Let $U$ be a nonempty connected open set in the compactified
surface. Fix a continuous frame on $\bar U$ in which the area
form is a constant multiple of coordinate area. Suppose that
for every $n\ge1$ and $x,\Pmap^n x\in U$ the matrix of
$\dd\Pmap_x^n$ in this frame is, up to sign, a matrix
$M$ with strictly positive entries satisfying
\[
              \min_{i,j} M_{ij}\ge\eta\max_{i,j} M_{ij}
\]
for some $\eta>0$ independent of $x$ and $n$.
Then the indicator of every measurable set invariant modulo zero
under $\Pmap$ is almost everywhere constant on $U$.
Almost every point of $U$ has two Lyapunov exponents of opposite
signs.
\end{lemma}

\begin{proof}
Write $M=\left(\begin{smallmatrix}a&b\\ c&d\end{smallmatrix}\right)$
and put $Q_0(v)=v_1v_2$ in the given frame. Since $ad-bc=1$,
the matrices of $Q_0(Mv)-Q_0(v)$ and $Q_0(v)-Q_0(M^{-1}v)$ are
\[
       \begin{pmatrix}ac&bc\\bc&bd\end{pmatrix},\qquad
       \begin{pmatrix}cd&-bc\\-bc&ab\end{pmatrix}.
\]
Both have determinant $bc$ and trace at most $\frac{2bc}{\eta}$.
Their least eigenvalues are therefore at least $\frac{\eta}{2}$.
The overall sign of the differential does not affect either form.

Set $Q(v)=\sgn(Q_0(v))\sqrt{|Q_0(v)|}$. On the unit circle
$|Q_0(v)|\le\frac{1}{2}$. The signed square root is strictly
increasing, so its increments over intervals of length
$\frac{\eta}{2}$ with one endpoint in $[-\frac{1}{2},\frac{1}{2}]$
have a positive minimum. By homogeneity there is a constant $c>0$
such that
\[
       Q(Mv)-Q(v)\ge c|v|,\qquad
       Q(v)-Q(M^{-1}v)\ge c|v|.
\]
The frame and its inverse are bounded on $\bar U$, so we can use
a fixed Riemannian norm on the right after decreasing $c$.

The lines $v_1=\pm v_2$ give continuous complementary positive and
negative subspaces for $Q$. Monotonicity holds for every return,
and almost every point of $U$ returns in both time directions.
Thus $Q$, which has the two-sided cone form of Katok--Burns
\cite[(2.4)]{KB} with $Q(\lambda v)=|\lambda|Q(v)$, is an eventually
uniform infinitesimal Lyapunov function on $U$ in the sense of
Katok--Burns \cite[Definition~4.1]{KB}.
The compactified map is smooth and preserves a smooth positive
area form. By Katok--Burns \cite[Theorem~4.1(ii)]{KB}, each connected
component
of $\bigcup_{j\in\Z}\Pmap^j U$ lies modulo zero in a single ergodic
component. Since $U$ is connected, this proves the first assertion.

Each return to $U$ multiplies $Q_0$ on $\{Q_0>0\}$ by at least
$1+\eta$, since $2Q_0(v)\le |v|^2$. Because almost every point of $U$
returns to $U$ with positive frequency and $\Pmap$ preserves area,
almost every point of $U$ has two nonzero Lyapunov exponents of opposite
signs.
\end{proof}

Let $\Tmap_h$ be a smooth horizontal shear whose angle is odd
in $p$. Write $\Tmap=\Tmap_h D$, so that $D$ is an area-preserving
diffeomorphism of the annulus. Then $R_h=F\Tmap_h$ is an involution
and $\mathcal I=R_hD$. Use coordinates $(w,v)$ in which area is
a constant multiple of coordinate area and $R_h(w,v)=(w+2,-v)$,
with angular period four. Let $\Dset$ be an open subset of the
open annulus. We call $\Dset$ the strong set, its points strong points,
an orbit visit to $\Dset$ a strong visit, and the application of $D$ at
$x\in\Dset$ a strong step with strong input $x$ and strong output $Dx$.
We use frames $C_i(x),C_o(Dx)$ before and after this step.
Each matrix acts on the left on the column $(\dd w,\dd v)^\top$
to give the components in the corresponding frame.

\begin{proposition}\label{prop:criterion}
Let $\Dset$ be nonempty and connected.
Suppose $\bigcup_{j\in\Z}\Pmap^j\Dset$ has full area and both
frames are continuous with determinant one.
Assume that for each $x\in\Dset$ all entries of
\[
                A(x)=C_o(Dx)\dd D_x C_i(x)^{-1}
\]
are strictly positive. Whenever $n\ge1$ is the first positive
return time of $x$ to $\Dset$, we call the intervening composition
$\Pmap^n D^{-1}$ from $Dx$ to $\Pmap^n x$ the free segment between
consecutive strong visits, and assume that the matrix
\begin{equation}\label{eq:freecriterion}
 C_i(\Pmap^n x)\dd(\Pmap^n D^{-1})_{Dx}\,C_o(Dx)^{-1}
\end{equation}
has nonnegative entries after multiplication by a common sign.
Then $\Pmap$ is ergodic for area and hyperbolic almost everywhere.
\end{proposition}

\begin{proof}
In the input frames, the differential at the first return is the product
of \eqref{eq:freecriterion} with $A(x)$ on the right; because both factors
have unit determinant, it maps the closed cone $Q_0\ge0$ (apart from zero)
strictly inside the cone at the return point, and it remains to obtain a
uniform bound on relatively compact connected subsets.

Fix a nonempty connected open set $U$ with $\bar U\subset\Dset$.
On $\bar U$ the entries of $A(x)$ lie in some interval $[a_0,b_0]$
with $a_0>0$. Take $0<\epsilon<\frac{a_0}{b_0}$ and put
\[
       S=\frac{1}{\sqrt{1-\epsilon^2}}
            \begin{pmatrix}1&\epsilon\\\epsilon&1\end{pmatrix}.
\]
All entries of $S$ and $A(x)S^{-1}$ then lie in a common interval
$[l,L]$ with $l>0$.

Use the frame $SC_i$ on $U$. For $n\ge1$ and $x,\Pmap^n x\in U$,
cut the segment at every intervening visit to $\Dset$, including
those outside $U$. Multiplying the first return matrices gives
\[
   SC_i(\Pmap^n x)\dd\Pmap_x^n C_i(x)^{-1}S^{-1}
                          =\pm S N A(x)S^{-1},
\]
where $N$ is the product of all the factors remaining after removal
of the first strong step and the overall signs. It has nonnegative
entries and determinant one. Each entry of $S N A(x)S^{-1}$ lies
between $l^2\sum_{i,j}N_{ij}$ and $L^2\sum_{i,j}N_{ij}$.
Hence Lemma~\ref{lem:local} applies with $\eta=\frac{l^2}{L^2}$.

Covering the connected open set $\Dset$ by countably many such subsets
$U$ and using full area of $\bigcup_{j\in\Z}\Pmap^j\Dset$ yields
ergodicity and almost-everywhere hyperbolicity of $\Pmap$.
\end{proof}

\subsection{Return time and transverse differential}

\begin{lemma}\label{lem:suspension}
Suppose that the geodesic flow admits an open annular section whose
flow saturation has full measure. Suppose that its flux, given by $|\dd\alpha_g|$ on the section, is a constant
multiple of the area above, its first return map is $\Pmap$, and its
return time is bounded above and bounded away from zero.
Under the hypotheses of Proposition~\ref{prop:criterion}, the geodesic
flow is ergodic for $\mu_g$ and its two transverse Lyapunov exponents
are nonzero almost everywhere.
\end{lemma}

\begin{proof}
Representing the flow on the full-measure saturation of the section as a
suspension over $\Pmap$ with bounded positive roof $r_1(x)$ and
invariant volume proportional to $|\dd\alpha_g|\,\dd t$, ergodicity of
$\varphi_g^t$ for $\mu_g$ follows directly from ergodicity of $\Pmap$
in Proposition~\ref{prop:criterion}.

On the quotient by the flow direction, the differential of the
geodesic flow is represented by a normal Jacobi field and its
covariant derivative. The projection of the tangent plane of the
section onto this quotient is an isomorphism. It and its inverse
are uniformly bounded on each compact subset of the open section.

The extra term obtained by differentiating the return time is in
the flow direction. More precisely, let $r_n(x)$ be the time of
the $n$th return and $\Pi_x$ the projection just described.
Along any subsequence with $x,\Pmap^n x$ in the same compact set $K$,
\[
     \Pi_{\Pmap^n x}\dd\Pmap_x^n
        =\overline{\dd\varphi_g^{r_n(x)}}\,\Pi_x,\qquad
     \|\dd\Pmap_x^n\|\le C_K\|\overline{\dd\varphi_g^{r_n(x)}}\| .
\]
The bar denotes the differential on the quotient, taken with time
fixed at the displayed value. A compact exhaustion and Poincar\'e
recurrence give such a subsequence almost everywhere. The regular set
for the flow is obtained from Oseledets' theorem for the time-one map
and the bounded differential over the remaining fractional time.
It is invariant under the entire flow. Its complement on the
section has zero flux, since otherwise the suspension over that
complement would have positive volume.
The positive exponent of $\Pmap$ and the upper bound
on $\frac{r_n(x)}{n}$ give a strictly positive constant largest transverse
exponent $\lambda_g>0$ almost everywhere for the flow, and invariance of
the Wronskian makes the second one $-\lambda_g<0$.
\end{proof}

\section{Gluing the disks and localizing the deformation}\label{sec:disks}

We glue two disks along their common geodesic boundary to obtain
a sphere. We use the signs $+$ and $-$ to distinguish the two sides of the
common boundary. Both disks will have strictly positive curvature.
Let $r\in[0,1]$ be the radius of a parallel and $s\in\T_{2\pi}$
the longitude. Initially both metrics are rotationally symmetric.
We shall change the interior of the positive disk. We reserve the
negative disk and a thin collar on the positive side for realizing
the factor $\Bmap$ in \eqref{eq:PBT}.

\subsection{An Abel formula for the angle of rotation}

Let $\tau$ be a smooth odd function on $[-1,1]$, constant near each
endpoint, with $a=1+\frac{\tau(1)}{2\pi}>1$. Write $u_0=1-r^2$.
Fix a nonnegative smooth function $\lambda_0$ such that
\[
 \supp\lambda_0\Subset(\frac{1}{256},\frac{1}{4}),\qquad
       \int\lambda_0=1,\qquad \lambda_0(t)\le\frac{1}{4}t^{-\frac{3}{2}}.
\]
This is possible since the integral of the upper bound on the given
interval exceeds one. Define
\begin{align*}
 F_0(u_0)&=\int_0^{u_0}\lambda_0(t)\,\dd t,\qquad
 \rho_0(y)=\frac{1}{\pi}\int_0^y\frac{\lambda_0(t)}{\sqrt{y-t}}\,\dd t,\\
 Q_\tau(u_0)&=\frac{1}{2\pi}\int_0^{u_0}
                   \frac{\tau'(\sqrt{1-t})}{\sqrt{u_0-t}}\,\dd t .
\end{align*}
On the two disks take
\begin{equation}\label{eq:disks}
 \begin{aligned}
     g_\pm&=A_\pm(r)^2\,\dd r^2+r^2\,\dd s^2,\\
     A_-&=a u_0^{-\frac{1}{2}}-(a-1)F_0(u_0),\\
     A_+&=a u_0^{-\frac{1}{2}}+(a-1)F_0(u_0)-Q_\tau(u_0).
 \end{aligned}
\end{equation}
Since $\tau'$ is smooth, even, and supported away from $\pm 1$,
$t\mapsto\tau'(\sqrt{1-t})$ is smooth up to $t=1$ and
$Q_\tau(1)=\frac{\tau(1)}{\pi}=2(a-1)$; hence $A_\pm(r)$ are smooth even
functions of $r$ at the poles with $A_\pm(0)=1$.
Along the common boundary, which we call the seam, both metrics are
exactly
\begin{equation}\label{eq:collar}
        (\dd d)^2+\cos^2\left(\frac{d}{a}\right)\dd s^2 ,
\end{equation}
where $d$ is signed distance increasing toward the positive disk.
The width of this collar is bounded away from zero if $a$ ranges
over a compact subinterval of $(1,\infty)$ and the support of $\tau'$
stays a fixed positive distance from the endpoints.

The curvature of a radial metric of this form is
\[
             K=\frac{A'(r)}{r A(r)^3}
                   =-\frac{2\partial_{u_0}A}{A^3}.
\]
On the negative disk
$\partial_{u_0}A_-\le-\frac{a}{2}u_0^{-\frac{3}{2}}$.
On the positive disk the derivative with respect to $u_0$ of the
first two terms of $A_+$ is at most
$-\frac{a+1}{4}u_0^{-\frac{3}{2}}$.
For the rest of this section we assume that $\tau$ is chosen so
that $\partial_{u_0}A_+<0$ for $0<u_0\le1$. Then both coefficients
increase strictly with $r$ from their value one at the pole.
We verify the assumption for our choice of $\tau$ in
Section~\ref{sec:scattering}.

The unit vectors based on the seam and pointing into either disk
form its incoming annulus. Write $p$ for the component along the
unit tangent to the seam. The Hilbert form restricts to $p\,\dd s$.
We identify the outgoing annulus of each disk with the incoming
annulus of the other. Reversal of velocity acts between the two
by $J_0(s,p)=(s,-p)$. Let $L_\pm$ be the maps from entry to first
exit. For $p>0$ angular momentum is conserved and the turning
radius is $p$. Adding the two branches of the geodesic equations
gives the angle of rotation and the travel time through a disk,
\[
      \Gamma(p)=2p\int_p^1\frac{A(r)}{r\sqrt{r^2-p^2}}\,\dd r,\qquad
      T(p)=2\int_p^1\frac{A(r)r}{\sqrt{r^2-p^2}}\,\dd r .
\]

For the coefficient $u_0^{-\frac{1}{2}}$, both integrals give $\pi$.
For $A(r)=\int_0^{u_0}\frac{\rho(t)}{\sqrt{u_0-t}}\,\dd t$,
interchanging the order of integration gives the standard Abel formulas
\[
       \Gamma(p)=\pi\int_0^{1-p^2}\frac{\rho(t)}{\sqrt{1-t}}\,\dd t,
       \qquad T(p)=\pi\int_0^{1-p^2}\rho(t)\,\dd t ,
\]
and Abel inversion gives
$F_0(u_0)=\int_0^{u_0}\frac{\rho_0(t)}{\sqrt{u_0-t}}\,\dd t$.
Substitution into \eqref{eq:disks}
yields
\begin{equation}\label{eq:negativelens}
 \begin{aligned}
  &\Gamma_\pm(0)=\pi,\qquad
     \Gamma_-'(p)=2\pi(a-1)\rho_0(1-p^2)\ge0,\\
  &\Gamma_+(p)+\Gamma_-(p)=2\pi+\tau(p),\\
  &T_-(p)=a\pi-\pi(a-1)\int_0^{1-p^2}\rho_0(t)\,\dd t\ge\pi.
 \end{aligned}
\end{equation}
In the last inequality we used $\int_0^1\rho_0(t)\,\dd t\le F_0(1)=1$.
The angle extends smoothly by $\Gamma(-p)=2\pi-\Gamma(p)$, and the
time extends evenly. These extensions agree with the meridians
through the poles.

We may now change the metric in the interior of the positive disk
in any smooth way that preserves strict positivity of curvature
and \eqref{eq:collar}. Every geodesic entering transversally still
leaves transversally. Otherwise consider the positive limit set of
a ray confined to the closed disk. If its projection has positive
distance from the seam, take a shortest segment realizing this
distance. Since the limit set is invariant in both time directions,
the segment meets both the seam and the limiting geodesic through
its other endpoint orthogonally. Varying the segment along a parallel
unit normal field with endpoints sliding on these two geodesics,
Synge's second variation formula gives $-\int K<0$ for the second
variation of length, contradicting minimality.

If the distance is zero, every vector of the limit set based on
the seam must be tangent to it, since a transverse orbit crosses
to the other side. By continuous dependence over finite time, the
ray then has a segment longer than $a\pi$ entirely in the collar.
There $y=\sin(\frac{d}{a})$ satisfies $\ddot y=-\frac{1}{a^2}y$
and cannot stay positive for that long. A geodesic tangent to the
seam at any instant lies in the seam by uniqueness. The same argument
rules out an orbit entirely confined to the interior. For entry
directions sufficiently close to tangency the whole crossing takes
place in the collar and lasts exactly $a\pi$. The remaining incoming
states form a compact set. Transversality at the first exit gives a
smooth travel time bounded above and bounded away from zero.

Both maps preserve area. For the Reeb flow $\phi_t$ of a contact form
$\alpha$, a variable time $T$ gives
$(x\mapsto\phi_{T(x)}x)^*\alpha=\alpha+\dd T$. Taking the exterior
derivative proves the assertion on the two annuli.
On the incoming annulus of the positive disk take the area-preserving
coordinates
\begin{equation}\label{eq:sigma}
      C(s,p)=(\sigma,p),\qquad
             \sigma=s-\frac{\Gamma_-(p)-\pi}{2}.
\end{equation}
By \eqref{eq:negativelens}, $C L_- J_0 C^{-1}=F$.
Put $\Pmap_c=C L_- L_+ C^{-1}$. Then
\begin{equation}\label{eq:physicalinvolution}
       I_c=F \Pmap_c=C J_0 L_+ C^{-1}
\end{equation}
is the antisymplectic involution obtained by reversing the exit
velocity of the positive disk and regarding it as an incoming
velocity. In the unmodified radial case,
$\Pmap_c(\sigma,p)=(\sigma+\tau(p),p)$.
The identity \eqref{eq:physicalinvolution} continues to hold after
the modification.

\subsection{A transport equation on one disk}

To realize a small deformation on the whole annulus, we use the
negative disk together with a fixed collar on the positive side.
We need estimates for all angular momenta, including directions
arbitrarily close to tangency. Temporarily take the positive disk
to be a mirror image of the negative one. This gives a smooth
extension to a closed surface. For $a$ close to a reference value
$a_{\rm ref}>1$, identify the base surfaces by $r$ near the poles
and $d$ near the seam, with a smooth radial interpolation. Denote
the doubled metric by $g_a$. Identify the unit tangent bundles by
the orientation-preserving linear isometry given by the positive
inverse square root of $g_{a_{\rm ref}}^{-1}g_a$. In the collar this
identification matches the unit normal and unit tangential axes.

Write $N$ for the common unit tangent bundle, $\mathcal R_v$ for velocity
reversal, $V_0$ for the vertical rotation field and $\alpha_a$ for
the Hilbert form. Fix $b>0$ so small that $d=b$ lies strictly inside
the common collar on the positive side. Let $\mathcal O_b$ consist
of the closed negative disk and the region $0<d<b$. Put
$\Omega_b=\pi^{-1}\mathcal O_b$. We suppress pullback notation for
a smooth function $u$ on the base. Denote the Reeb field of
$e^u\alpha_a$ by $X$ and its flow by $\phi_t$. Under the identification
that multiplies velocities by $e^{-u}$, $X$ is the geodesic field of
$e^{2u}g_a$.

For the whole positively curved sphere, Bohr--Lefeuvre--Paternain
\cite[Theorem~1.3 and Section~5]{BLP} proved a related stability
estimate. For a function even in the velocity, they control its
$H^s$ norm by the $H^s$ norm of its derivative along the geodesic
field and the $H^{s+1}$ norm of its fiber average. Here we must also
confine the solution of the transport equation to a prescribed closed
region. We use vertical Fourier modes and the Jacobi equation to
choose time intervals on which we can construct a right inverse and
control its variations with the metric.

\begin{lemma}\label{lem:transport}
For $(a,u)$ in a fixed finite-order neighborhood of $(a_{\rm ref},0)$,
let $f$ be smooth, even in the velocity and supported in $\bar\Omega_b$.
There exist a smooth function $B$ odd in the velocity and a smooth
function $h$ on the base satisfying
\begin{equation}\label{eq:transport}
 XB+h=f,\qquad \supp B\subset\bar\Omega_b,\qquad \supp h\subset\overline{\mathcal O}_b .
\end{equation}
The solutions can be chosen linear in $f$ and smooth tame in $(a,u,f)$.
\end{lemma}

We use tameness in the sense of Hamilton \cite[Part~II]{Ham} with the
grading by $C^j$ norms, allowing the derivative loss at each fixed order
of parameter differentiation to depend on that order. By Hamilton \cite[Part~II, Section~2.3]{Ham}, products,
compositions and pullbacks on a compact manifold are smooth tame. Likewise, for the flow
$\dot\Phi_t=X_t\circ\Phi_t$, $\Phi_0=\Id$, over a fixed bounded time
interval, a local $C^1$ bound on $X$ controls $\|\Phi_t\|_{C^1}$, after
which the composition estimate and Gr\"onwall's inequality in finitely many
charts bound $\|\Phi_t\|_{C^s}$ linearly in $\sup_r\|X_r\|_{C^s}$;
adjoining $t,a_1,\ldots,a_l$ as stationary coordinates and applying the
same bound on $[0,1]$ to $t(X_{\lambda t}+\sum a_i Y_{i,\lambda t})$ gives
smooth tameness of $\Phi_t$ and of pullback transposes (via the inverse
Jacobian).

\begin{proof}
We first construct a right inverse for data supported in a slightly
smaller region, and then push the outer layer of the support inward
along the flow.

To choose the averaging time intervals, consider in the reference geometry
$(a_{\rm ref},0)$ a geodesic entering the negative disk
transversally at the seam. Along it take the scalar Jacobi solution
with $j(0)=0,\ j'(0)=1$. Use the orthonormal frame given by the
outward radial direction and the positive longitudinal direction.
Differentiation with respect to $p$ gives a normal variation
$-\frac{1}{\sqrt{1-p^2}}$ of the incoming velocity and a normal
variation $\Gamma_-'(p)\sqrt{1-p^2}$ of the exit position. The
variation of the exit time contributes only a vector tangent to the
geodesic. It follows that
\[
                j(T_-(p))=-(1-p^2)\Gamma_-'(p)\le0 .
\]
The solution has a first positive zero $t_0\in(0,T_-(p)]$, with
$j'(t_0)<0$. Every independent solution $j_1$ satisfies
$j_1(t_0)j'(t_0)=j_1(0)$ by the Wronskian identity, so it vanishes
between these two times.

Transport a nonzero covector satisfying $\xi(X)=0$ by the inverse
transpose of the differential of the flow. Then $\xi(V_0)$ is a
nontrivial scalar Jacobi solution. In fact, if $H_1=[V_0,X]$, then
$[X,H_1]=K V_0$, and along the transport we have
$\xi(V_0)'=-\xi(H_1)$ and $\xi(H_1)'=K\xi(V_0)$. Thus $\xi(V_0)$
has a simple zero during the closed time interval of the crossing.
The same conclusion on the two oriented closed orbits tangent to
the seam follows from $K=\frac{1}{a_{\rm ref}^2}$. Starting inside
the negative disk, we combine the two time directions to obtain a
full crossing. In the positive collar, first go to the seam in the
time direction of nonincreasing $d$. Indeed, \eqref{eq:collar} gives
$\ddot d\le0$, with strict inequality at $\dot d=0$, $d>0$.

Consequently, for any $0<b_1<b_2<b$ and each characteristic
covector direction over $\bar\Omega_{b_1}$, we can choose two short
intervals of signed time. The transported vertical frequency is
strictly negative on one and strictly positive on the other.
The entire paths from the initial point to those intervals lie in
$\Omega_{b_2}$. In particular, if the simple zero occurs at the seam
during a transverse crossing, we can extend the geodesic a little
into the positive collar and take an interval on each side of the
zero. Here we use the fixed positive width of the collar. For vectors
tangent to the seam both intervals lie on the same closed orbit.
Near each noncharacteristic direction take a patch on which
$|\xi(X)|>c|\xi|$. A finite cover of the compact cosphere bundle
over $\bar\Omega_{b_1}$ and continuous dependence of the flow over
finite time give intervals, patches and strict lower bounds valid
throughout one neighborhood of $(a,u)=(a_{\rm ref},0)$ defined by
finitely many derivatives.

We next derive an identity with a smooth remainder kernel.
Let $P_0$ denote averaging over the unit circle and $S_0$ projection
onto the nonnegative vertical Fourier modes. For each smooth $w$
even in the velocity we have
\begin{equation}\label{eq:atloop}
 X S_0 w=S_0 X w+\eta_- P_0 w,\qquad
                       \eta_-=\frac{X+\ii[V_0,X]}{2}.
\end{equation}
In an orthonormal angular frame, the operators
$\frac{X\mp\ii[V_0,X]}{2}$ raise and lower the vertical mode by one,
respectively. Since $w$ has only even modes, the only term crossing
the cutoff comes from lowering the zero mode.

Writing $U_t w=w\circ\phi_t$ and $A_t=\int_0^t U_r\,\dd r$, we apply
the identity $w=U_t w-A_t Xw$ to $S_0w$ on the time interval of negative
vertical frequency constructed above and average in $t$ against a smooth
compactly supported weight of unit integral; applying the same procedure
to $(1-S_0)w$ on the interval of positive vertical frequency and adding
the two expressions yields a combined microlocal identity.
By \eqref{eq:atloop}, apart from the two averages involving $U_t$,
the right-hand side only involves $Xw$ and $P_0w$. On a
noncharacteristic patch, average the identity for $w$ itself
over a short interval about zero.

More precisely, fix $0<b_0<b_1$ and choose a cutoff $\chi_0$ on
the base with $\{\chi_0=1\}=\overline{\mathcal O}_{b_0}$ whose lift
is supported in $\Omega_{b_1}$. Decompose the lift of
$\chi_0$ into a sum of functions $\tau_l$ supported in small coordinate
patches. In each chart $\kappa$ extend $\tau_l w$ by zero to the
three-torus and take Fourier coefficients indexed by $n\in\Z^3$.
After shrinking the patches, we choose a finite smooth partition of the
unit frequency sphere so that the signed time intervals selected above
apply uniformly on each small frequency cone over the entire patch.
Apply the averaged identity at each nonzero frequency and invert
the Fourier series. Before summing over patches, multiply by a
cutoff supported in the chart and equal to one near $\supp\tau_l$.
The left-hand sides then sum to $\chi_0 w$, with the zero frequency
included in the smooth remainder. The fixed Fourier multipliers
and their transposes lose at most four derivatives in $C^j$ by
absolute summation, since $\sum_{n\in\Z^3}(1+|n|)^{-4}<\infty$.
For $S_0$ the analogous argument on each circle fiber costs only two.

We show that the remainder from $U_t$ has a smooth kernel in both
variables. On the interval of negative frequency, denote fiber
rotation by $\mathcal R_\theta$ and write the $m$th term of $S_0w$
as $\int_0^{2\pi}e^{\ii m\theta}w(\mathcal R_{-\theta}z)\frac{\dd\theta}{2\pi}$.
In the $n$th Fourier coefficient of $\tau_l U_t S_0 w$, change
variables by the flow and the rotation. The input is then $w(y)$
and the phase is
\begin{equation}\label{eq:phasekernel}
         -n\cdot\kappa(\phi_{-t}\mathcal R_\theta y)+m\theta,
                       \qquad m\ge0 .
\end{equation}
The amplitude contains $\tau_l(\phi_{-t}\mathcal R_\theta y)$, the
volume factor and the time weight. The derivative of the phase in
$\theta$ is at least $c(|n|+m)$ because the vertical component of
$n$ transported to $\mathcal R_\theta y$ is strictly negative.
On the interval of positive frequency we use $m<0$ and obtain the
opposite sign with the same lower bound in absolute value.
On noncharacteristic patches there is no rotation term. We integrate
by parts in $t$, using $|\partial_t(n\cdot\kappa(\phi_{-t}y))|\ge c|n|$.

Differentiate the kernel to total spatial order $s$ and take a fixed
number $l'$ of parameter variations, including the output exponential
from Fourier inversion in the differentiation. In a term of explicit
frequency degree $r\le s+l'$, sum the excess over one of the orders
of the differentiated flow maps in its coefficient. This sum is at
most $s+l'-r+C_{l'}$. Each frequency factor from the phase uses one
differentiation, and the volume factor starts with first derivatives.
Divide \eqref{eq:phasekernel} by the total frequency and integrate
by parts $r+6$ times using the derivative of the normalized phase.
Each integration raises the sum of excess orders by at most one and
gains one inverse power of the frequency. For the reciprocal we use
the fixed lower bound on a slightly larger neighborhood of the
support of the amplitude. The remaining frequency factor is bounded
by a constant times $(1+|n|+|m|)^{-6}$, which is summable.

Treat the flow, the inverse flow and their parameter variations
first as independent smooth inputs. For instance, if $F_1$ denotes
a flow or its inverse, interpolation on a set bounded in low norms
gives
\[
 \|\dd^j F_1\|_\infty\le C_{s,l'}
     (1+\|F_1\|_{C^{s+C'_{l'}}})^{\frac{j-1}{s+C'_{l'}-1}}
                       \qquad(1\le j\le s+C'_{l'}).
\]
Choose $C'_{l'}$ so that the total excess order is at most
$s+C'_{l'}-1$. The exponents then sum to at most one. Each product
requires only one high norm to the first power. This proves the
tame estimate. The same bound with one more parameter derivative
justifies differentiation. The count is unchanged for the time
integrations on noncharacteristic patches and for the transposed
kernels.

Choose $b_2<b_3<b$ and a base cutoff $\chi_b$ whose lift is supported
in $\Omega_b$ and equals one near $\bar\Omega_{b_3}$. It equals one
along all the paths used above and over every base point sampled
there. Taking real parts and projecting onto the appropriate parity
under reversal gives
\begin{equation}\label{eq:localobs}
      w_0=\chi_0 w=E(\chi_b Xw)+G(\chi_b P_0 w)+\mathcal K w.
\end{equation}
The operators $E,G,\mathcal K$ and their transposes are smooth tame.
In addition, $\mathcal K$ has the smooth kernel just obtained. Where
the derivative of $P_0w$ occurs we can use $\eta_-(\chi_b P_0w)$,
since vertical Fourier projections only use the fiber over the same
point. We regard $P_0w$ both as a function on the base and as its
lift, distinguishing the two spaces when taking adjoints.

For clarity, put $\lambda=(a,u)$ and denote the directions of
variation by $\dot\lambda_1,\ldots,\dot\lambda_l$. Write
$\|\cdot\|_s$ for the $C^s$ norm on the relevant compact manifold,
using absolute value for real components. For $T=E,G,\mathcal K$
and their transposes, on a fixed neighborhood in low norms and for
fixed $l$, there are $b_l,r_l$ such that for $s\ge b_l$,
\begin{align*}
 \|(\partial_\lambda^l T)[\dot\lambda_1,\ldots,\dot\lambda_l] f\|_s
 &\le C_{s,l}\left(\|f\|_{s+r_l}
                +(1+\|\lambda\|_{s+r_l})\|f\|_{b_l}\right)
                              \prod_i\|\dot\lambda_i\|_{b_l}\\
 &\quad+C_{s,l}\|f\|_{b_l}\sum_i\|\dot\lambda_i\|_{s+r_l}
                                    \prod_{j\ne i}\|\dot\lambda_j\|_{b_l}.
\end{align*}
For $\mathcal K$, all norms of $f$ on the right can be replaced
by $\|f\|_{L^2}$. Indeed, the kernel estimates hold for the total
order in both variables. The operators $E,G$ use only fixed
multipliers, one differentiation, smooth cutoffs, finite-time
pullbacks and integrals. Replace the parameter by
$\lambda+\sum_{i=1}^l t_i\dot\lambda_i$. First take the directions
and $f$ in the unit ball of the low norm and restrict $t$ to a small
closed cube so that the parameter stays in the required neighborhood.
Adjoin the components of $t$ as stationary coordinates of the flow,
apply the estimates at total order $s+l$, and take the mixed
derivative at $t=0$. Multilinearity gives the stated bound.

To remove the finite-dimensional kernel, put $\Omega'=\Omega_{b_3}$. All the paths used in \eqref{eq:localobs}
and the whole circle fibers above their base points lie in
$\Omega'$. From each point of $\bar\Omega'$ we can reach the interior
of $\{\chi_0=1\}$ in a fixed signed time, locally in the starting
point. In the reference metric first follow the direction of
nonincreasing $d$ in the collar. Use a finite cover and a partition
of unity, with time fixed on each patch and the path contained in
the interior of $\{\chi_b=1\}$. First cover a neighborhood of
$\bar\Omega_{b_2}$ by patches for which the entire paths lie strictly
inside $\Omega'$. Take the remaining patches disjoint from
$\bar\Omega_{b_2}$. The choices hold on a common parameter neighborhood.
The identity $w=U_t w-A_t Xw$ gives
\begin{equation}\label{eq:localtransport}
               w=L w_0+M_0(\chi_b Xw)\quad\text{on }\Omega' .
\end{equation}

We may cut off $L,M_0$ outside a slightly larger region and
symmetrize under velocity reversal. The operator $L$ is a finite sum
of pullbacks at fixed signed times multiplied by smooth cutoffs,
and $M_0$ integrates along the same paths. The input support of
$\mathcal K$ lies in $\Omega_{b_2}$. Hence
\begin{equation}\label{eq:localfredholm}
          (1-\mathcal K L)w_0=E_1(\chi_b Xw)+G(\chi_b P_0 w).
\end{equation}
Here $E_1=E+\mathcal K M_0$. Applying the transpose of $L$ in the
second variable of the kernel of $\mathcal K$ gives the kernel of
$\mathcal K L$. It is smooth and depends smoothly and tamely on
the parameters. Thus $1-\mathcal K L$ is Fredholm of index zero on
the space of $L^2$ functions even in the velocity.

At the reference parameter, let $w$ be smooth and even on $\Omega'$
with $Xw=P_0w=0$. Complexify the real-linear operators by applying
them separately to real and imaginary parts. By \eqref{eq:atloop},
$Z=S_0w$ is flow invariant and has only strictly positive modes.
Thus $X(Z^j)=P_0(Z^j)=0$ for every positive integer $j$.
We can apply \eqref{eq:localfredholm} with $Z^j$ in place of $w$
using only paths in $\Omega'$, since \eqref{eq:localtransport} on
the input support of $\mathcal K$ uses only the smaller patches.
More explicitly, multiply $Z^j$ by a base cutoff with lift compactly
supported in $\Omega'$ and equal to one near all paths used in
\eqref{eq:localobs} and in \eqref{eq:localtransport} on that input
support. The product has zero fiber average and the transport
derivative of the cutoff vanishes along both families of paths.
Consequently all the $\chi_0 Z^j$ belong to the same finite-dimensional
complexified kernel. A nonzero polynomial $p_*$ therefore satisfies
$p_*(Z)=0$ on the connected inner region where $\chi_0=1$.
The function $Z$ is constant there. Since its fiber average
vanishes, $Z=0$ there. Applying the same argument to $\overline w$ eliminates
the negative modes. Transport along the inward paths in the reference
metric gives $w=0$ on $\Omega'$.

Let $\mathcal Z=\ker(1-\mathcal K L)$. Its elements are smooth.
Consider on $\mathcal Z$ the three expressions
\[
             z-\chi_0 Lz,\qquad X Lz\big|_{\Omega'},\qquad
                            P_0 Lz\big|_{\Omega'} .
\]
The preceding argument applied to $w=Lz$ shows that these three
maps are jointly injective. Pair them with fixed smooth test
functions, compactly supported in the regions of restriction.
We can select $\dim\mathcal Z$ real linear functionals $\ell_j$
that give a dual basis on $\mathcal Z$. For $z=w_0$, by
\eqref{eq:localtransport}, the three expressions are the respective
restrictions of $\chi_0M_0(\chi_b Xw)$,
$\chi_b Xw-XM_0(\chi_b Xw)$ and $\chi_b P_0w-P_0 M_0(\chi_b Xw)$.
Thus each functional on $w_0$ is a pairing of the two data in
\eqref{eq:localfredholm} with smooth test functions.

Choose smooth representatives $v_j$ of a basis of the cokernel
at the reference parameter. Add $\sum_j v_j\ell_j(w_0)$ to the
left of \eqref{eq:localfredholm} and the corresponding data terms
to the right. Write the resulting equation as
\[
          (1+\mathcal K')w_0=E_2(\chi_b Xw)+G_2(\chi_b P_0w).
\]
The operator on the left is invertible. To see injectivity,
project its homogeneous equation onto the cokernel of the original
operator. All $\ell_j$ vanish on the proposed solution, which now
belongs to $\mathcal Z$ and hence is zero. The index is still zero.
As the parameter varies we keep the same tests and $v_j$, evaluating
the other operators at the current parameter. Continuity of the
smooth kernels in low norms gives a uniform $L^2$ inverse bound on
a fixed finite-order neighborhood.

If $(1+\mathcal K')z=y$, the identity $z=y-\mathcal K'z$,
the kernel estimate and the uniform $L^2$ inverse bound give, for some
fixed $r_0$ and all sufficiently large $s$,
\[
   \|z\|_s\le C_s\bigl(\|y\|_s+(1+\|\lambda\|_{s+r_0})\|y\|_{L^2}\bigr).
\]
Hence the inverse family $(1+\mathcal K')^{-1}$ is continuous and tame on smooth functions. Since $(a,u,z)\mapsto(1+\mathcal K')z$ is a
smooth tame family of linear maps, the theorem of Hamilton \cite[Part~II, Theorem~3.1.1]{Ham} on
inverses of linear families implies that
$(1+\mathcal K')^{-1}$ is smooth tame; the same holds for its adjoint
(where varying the metric volume density only multiplies by a smooth
positive density ratio).

Take transposes with respect to contact volume divided by $2\pi$
and the corresponding base area. Then $X^*=-X$ and $P_0^*$ lifts
functions from the base. For $f$ even in the velocity set
\[
        z=((1+\mathcal K')^*)^{-1}f,\qquad
       B=-\chi_b E_2^*z,\qquad h=\chi_b G_2^*z .
\]
The transposed identity gives $XB+h=\chi_0 f$, with both outputs
supported in the required open regions.

Finally, to preserve the prescribed support $\bar\Omega_b$, we push the
data inward into the region $\{\chi_0=1\}=\overline{\mathcal O}_{b_0}$
before inverting. Write $x=b-d$ and temporarily let $w$ denote the
component of the unit velocity along
the normal pointing into the positive disk. Then $Xd=e^{-u}w$,
where $w$ is independent of the parameters under our identification
of the bundles. Near $d=b$, if $|w|\le w_0$ with $w_0$ sufficiently
small, \eqref{eq:collar} gives $X^2d\le-c<0$ throughout a uniform
short time interval $[-T,T]$. For $|w|\ge w_0$ the inward speed in
one time direction has a fixed positive lower bound. Here we first
fix $w_0$, then take $T$ and the parameter neighborhood small.

Choose $c_0>0$ with $\frac{2c_0^2}{c}<1$. Let $\zeta$ be smooth,
$0\le\zeta\le1$, $\zeta(t)+\zeta(-t)=1$, and $\zeta(t)=0$ for
$t\ge c_0$. Take a smooth cutoff $\omega(x)$ equal to one for
$x\le\delta$ and zero for $x\ge2\delta$. For $0<x<2\delta$ put
\[
          f_\pm=\omega(x)\zeta\left(\pm\frac{w}{\sqrt x}\right)f,
\]
and extend by zero. Derivatives of order $j$ of the multiplier
are bounded by $C_j x^{-j}$. Since $f$ is flat at $x=0$, the
derivative of $f$ of order $n-j$ multiplying such a term is bounded
by $C_n x^j\|f\|_{C^n}$. Taylor expansion to arbitrarily high order
gives smoothness across the boundary, and multiplication preserves
each $C^n$ bound.

For near-tangent initial vectors in the support of $f_+$ and
$0\le t\le T$ we have
\[
        d(\phi_t z)\le b-x+2c_0\sqrt{x}\, t-\frac{c}{2}t^2\le b .
\]
Take $\delta$ so small that $d\le b-\delta$ at time $T$. The other
initial vectors in this support can only point inward, so the lower
bound on the inward speed gives the same conclusion. By reversal,
the support of $f_-$ has the corresponding property in negative time.
The functions
\begin{align*}
    f_0&=f-f_+-f_-+U_{-T}f_++U_T f_-,\\
    B_0&=\int_{-T}^0 U_t f_+\,\dd t-\int_0^T U_t f_-\,\dd t
\end{align*}
satisfy $f=f_0+XB_0$, with $f_0$ even and $B_0$ odd. Because the pullback $U_{-T}$ transports supports forward in time,
$B_0$ is supported in $\bar\Omega_b$ and $f_0$ in $\bar\Omega_{b-\delta}$.
Fixing $\delta$ and $T$ first and then choosing the intermediate thresholds
with $b-\delta<b_0<b_1<b_2<b_3<b$ ensures that $\chi_0 f_0=f_0$;
applying the interior right inverse just constructed to $f_0$ and adding
$B_0$ to its odd component proves \eqref{eq:transport}.
\end{proof}

\subsection{The nonlinear equation with the same support}

\begin{proposition}\label{prop:conformal}
Fix $a_{\rm ref}>1$. For $a$ in a neighborhood of $a_{\rm ref}$,
let $f$ be a smooth function even in the velocity, supported in
$\bar\Omega_b$ and sufficiently small in a fixed finite-order norm.
There exist a smooth function $u$ on the base and a contact
diffeomorphism $\Psi$ commuting with velocity reversal such that
\[
     \Psi^*(e^u\alpha_a)=e^f\alpha_a,\qquad
          \supp u\subset\overline{\mathcal O}_b,\qquad
                        \Psi=\Id\quad\text{on }N\setminus\Omega_b .
\]
One may prescribe in advance an arbitrarily small bound on $u$ in
any fixed finite-order norm.
\end{proposition}

\begin{proof}
By the half-space extension theorem of Seeley \cite{See} applied in a smooth
boundary collar and cut off inside it, restriction to the closure of the
complementary region
admits a continuous linear extension operator $E$ satisfying
$\|E\varphi\|_{C^n}\le C_n\|\varphi\|_{C^n}$ for every $n\ge0$. Subtracting restriction
followed by $E$ from the identity yields a degree-zero tame projection onto
the subspace of smooth functions supported in the given closed region,
which therefore forms a tame direct summand by Hamilton \cite[Part~II]{Ham}; parity
projections and the addition of a time circle preserve this property.

Use a smooth contact Hamiltonian $B_t$ relative to $\alpha_a$ to
generate $\Psi_t$, with $\Psi_0=\Id$ and $\Psi_1=\Psi$. Require
$B_t$ to be odd in the velocity, supported in $\bar\Omega_b$ and
one-periodic in $t$. Then $\Psi_t$ commutes with reversal, preserves
$\Omega_b$ and is the identity on the complement. Let $u$ vary
among smooth functions on the base supported in
$\overline{\mathcal O}_b$. Consider the smooth tame map
\[
          (a,u,B)\longmapsto
           \left(a,\log\frac{\Psi^*(e^u\alpha_a)}{\alpha_a}\right).
\]
Its second component vanishes on the complement and is even in
the velocity. Given a target for the differential, first take the
prescribed variation of $a$. Subtract its contribution from the
second target and pull the remainder back by $\Psi^{-1}$ to get
$f_1$. Use Lemma~\ref{lem:transport} to solve $X\widehat B+h=f_1$.
Take $\delta u=h$. Let $W$ be the contact field with Hamiltonian
$\widehat B$ relative to $e^u\alpha_a$. Our convention for a contact
form $\alpha$ and a Hamiltonian $b_0$ is
\[
    \alpha(W)=b_0,\qquad
          \iota_W\dd\alpha=(X_\alpha b_0)\alpha-\dd b_0 ,
\]
where $X_\alpha$ is the Reeb field. Hence
$\mathcal L_W(e^u\alpha_a)=(X\widehat B)e^u\alpha_a$.

Choose a smooth time weight $\psi$ supported in $(0,1)$ with
integral one and put
\[
             \delta B_t=\psi(t)\alpha_a\big((\Psi_t\Psi^{-1})_*W\big).
\]
The vector field on the right is contact for the same contact
structure. Pushing it from time $t$ to the endpoint and integrating
gives, by variation of constants,
$\delta\Psi\circ\Psi^{-1}=W$, where $\delta\Psi$ denotes only
the contribution of $\delta B_t$. Thus the remaining variation of
the second component is $(h+X\widehat B)\circ\Psi$, as required.
This gives a smooth tame family of right inverses of the
differential throughout an open neighborhood.

The surjective Nash--Moser theorem of Hamilton
\cite[Part~III, Theorem~1.1.3]{Ham} gives local surjectivity at
$(a_{\rm ref},0,0)$. Before applying the theorem we restrict the
source neighborhood to meet the prescribed bound on $u$. The image
contains the product of a neighborhood of $a_{\rm ref}$ with a ball
in a finite-order norm on the indicated space of smooth even
functions. This proves the proposition.
\end{proof}

With $\Delta=\operatorname{div}\nabla$, the formula
$K_{e^{2u}g_a}=e^{-2u}(K_{g_a}-\Delta_{g_a}u)$ shows that a sufficiently
small $C^2$ bound on $u$ preserves strict positivity of curvature
on $\overline{\mathcal O}_b$. Extend $u$ by zero and $\Psi$ by the
identity on the complement. We can now replace the mirror disk by
any positive disk with the same collar, since the metrics agree
on an open neighborhood of the fixed region where we make the change.

\subsection{Small reversible area-preserving maps}

\begin{proposition}\label{prop:smallmap}
For the negative disk and common positive collar above, there are
an integer $m$ and a number $\eta>0$, uniform for $a$ near
$a_{\rm ref}$, with the following property. Let $\Bmap$ be a smooth
area-preserving diffeomorphism satisfying the reversal condition
in \eqref{eq:PBT}. Suppose it agrees with the identity to infinite
order at both ends and $\|\Bmap-\Id\|_{C^m}<\eta$.
Then $\Bmap\Pmap_c$ is realized as the first return map on an annular section
of the geodesic flow of a smooth positively curved sphere.
Its flow saturation has full measure. The section satisfies the flux
and return time conditions of Lemma~\ref{lem:suspension}.
\end{proposition}

\begin{proof}
On the negative disk use flow coordinates given by the entry label
$(s,p)$ and the elapsed time $t$ since entry, $0<t<T_-(p)$.
The Hilbert form is $\alpha_a=\dd t+p\,\dd s$.
Choose a small time-dependent Hamiltonian $H(t,s,p)$ supported in
a fixed compact subinterval of $\frac{\pi}{8}<t<\frac{\pi}{4}$
and flat at $p=\pm1$. On this interval change the contact form to
\[
                     \alpha'=(1-H)\dd t+p\,\dd s.
\]
The field $\partial_t+H_p\partial_s-H_s\partial_p$ lies in the
kernel of $\dd\alpha'$, and $\alpha'$ takes the value $1-H+pH_p>0$
on it. With $t$ as parameter, the transverse motion is precisely the
Hamiltonian motion. Let $\Phi$ be its map across the interval.
On the image of this region under velocity reversal, add the negative
of the pullback of the change by reversal, so that
$\mathcal R_v^*\alpha'=-\alpha'$. The two regions are disjoint since
$T_-\ge\pi$. After the first change of the incoming label, the
reversed incoming label at the last interval is $J_0 L_-\Phi$.
Running the reversed interval backwards gives the actual exit map
of the negative disk,
\[
                  L_-'=J_0\Phi^{-1}J_0 L_-\Phi .
\]
The motion in between is the original geodesic flow. On the two
short intervals the Reeb time is obtained by integrating the positive
factor above in the corresponding time coordinate.

This description accounts for every interior state. Use forward
entry labels on the first interval and reversed entry labels on the
second. Both time coordinates have speeds bounded away from zero
in absolute value, and the transverse motion preserves the open
annulus. For each fixed label, the part in between lies on the
original ray between two transverse slices, since $T_-(p)\ge\pi$.
The contact form agrees with the original one near all endpoints of
the two fixed intervals. Thus every interior state reaches the seam
in both time directions. By \eqref{eq:sigma} and
\eqref{eq:physicalinvolution},
\[
     C L_-' L_+ C^{-1}=F P^{-1} F P\,\Pmap_c,\qquad
                      P=C L_- \Phi L_-^{-1} C^{-1}.
\]

We now choose $\Phi$. Lift $\Bmap$ close to the identity in the
angular coordinate and define the midpoint displacement by
$Y(\frac{x+\Bmap x}{2})=\Bmap x-x$. The midpoint map is a
diffeomorphism since the displacement extends by zero outside the
closed strip and has small Lipschitz constant. Equality of the
Jacobian determinants on the two sides gives
$\det(1+\frac{1}{2}\dd Y)=\det(1-\frac{1}{2}\dd Y)$, that is,
$\operatorname{div}Y=0$. Reversibility gives $Y(Fx)=-\dd F\,Y(x)$.
Thus
\begin{equation}\label{eq:midpoint}
 \Bmap_t=(\Id+\frac{tY}{2})(\Id-\frac{tY}{2})^{-1},
 \qquad I_t=F\Bmap_t,\qquad
                W_t=\frac{1}{2}\dot I_t\circ I_t
\end{equation}
give, respectively, an area-preserving map, an antisymplectic
involution and a divergence-free vector field. Differentiating
$I_t^2=\Id$ gives $(I_t)_*W_t=-W_t$ and
$\dot I_t=W_t\circ I_t-\dd I_t\, W_t$. Hence the flow $M_t$ of
$W_t$ satisfies $I_t=M_t F M_t^{-1}$.

Let $\omega=\dd p\wedge\dd \sigma$. Since $W_t$ has zero divergence
and vanishes at the boundary, the closed form $-\iota_{W_t}\omega$
has the single-valued primitive
\[
   K_t(\sigma,p)=\int_{-1}^p W_t^\sigma(\sigma,p_1)\dd p_1,\qquad
          \dd K_t=W_t^\sigma\dd p-W_t^p\dd\sigma .
\]
As $I_t^*\omega=-\omega$ and $(I_t)_*W_t=-W_t$, the difference
$K_t\circ I_t-K_t$ is constant. Applying the involution twice shows
that the constant is zero. Since $I_t$ exchanges the ends, $K_t$
vanishes at both ends, as do all its derivatives by flatness of
$W_t$. Take $P=M_1^{-1}$. Then $F P^{-1} F P=\Bmap$.
The Hamiltonian of $M_t^{-1}$ is $-K_t\circ M_t$. Pull this
Hamiltonian back by the fixed area-preserving map $C L_-$ and
reparametrize the path smoothly into the chosen short interval.
This gives $H$ with the required map $\Phi$. Take the new time
parameter constant near both endpoints for smooth gluing.
Smallness of $\Bmap-\Id$ in a slightly higher fixed norm gives
smallness of all these quantities in any prescribed finite-order norm.

We verify smoothness near the tangent vectors. Let $z$ denote distance
into the negative disk. In \eqref{eq:collar}, transverse coordinates
near the tangent closed orbits are $y=\sin(\frac{z}{a})$ and
$b_0=\dot z\cos(\frac{z}{a})$, with
\[
       (y,b_0)=\lambda\left(\sin(\frac{t}{a}),\cos(\frac{t}{a})\right),
              \qquad \lambda=\sqrt{1-p^2}.
\]
Subtracting $\int_0^t\frac{p}{1-\lambda^2\sin^2(\frac{r}{a})}\dd r$
from the current longitude gives the initial longitude. Its spatial
derivatives of order $j$ and those of $t$ are bounded by
$C_j\lambda^{-j}$. Hence derivatives of $H\dd t$ of order $j$ are
bounded by $C_j\lambda^{-j-1}$ times the maximum derivative of
$H$ up to order $j$, which flatness bounds by
$C_j\lambda^{2j+4}\|H\|_{C^{2j+2}}$, since the distance of $p$ from
the nearest endpoint is of order $\lambda^2$. Thus on the closures
of the two short regions the change extends smoothly by zero at the
tangent closed orbits. Every finite-order bound is independent of
the interior of the positive disk.

We can put $\alpha'$ in the form required by
Proposition~\ref{prop:conformal} by changing only the momentum in
the first time interval. Set
\[
 U(t,s,p)=\left(t,s,\frac{p}{1-H(t,s,p)}\right),\qquad
 \partial_p U^p=\frac{1-H+pH_p}{(1-H)^2}>0 .
\]
The third coordinate fixes both endpoints. Define $U$ on the
second interval by conjugating this map by $\mathcal R_v$ and take
the identity elsewhere. Extend $H$ by reversal and by zero in
the same way. Since both forms change sign under reversal,
\[
                  U^*\alpha_a=\frac{\alpha'}{1-H}.
\]

Near either tangent orbit $U$ multiplies $(y,b_0)$ by
\[
 \sqrt{\frac{1-(U^p)^2}{1-p^2}}
    =\sqrt{1-\frac{p^2(2H-H^2)}{(1-H)^2(1-p^2)}}
\]
in the first interval. The quotient $\frac{H}{1-p^2}$ is flat at
both endpoints, and its $C^j$ norm is bounded by
$C_j\|H\|_{C^{j+1}}$ by Taylor's formula. Thus the radicand is
close to one. The change of longitude is the difference between the
values of the preceding longitude integral at $U^p$ and $p$.
Near the endpoints it is
$H$ times a smooth function of $t,p,H$. The preceding derivative
bounds, applied also to $\frac{H}{1-p^2}$, show that $U-\Id$
extends flatly across the tangent orbits and is small in $C^j$
when $H$ is small in $C^{2j+3}$. Reversal gives the same conclusion
on the second interval.

Hence $U$ is a smooth diffeomorphism. For $\Xi=U^{-1}$ we have
\[
           \Xi^*\alpha'=e^f\alpha_a,\qquad
                     f=\log(1-H)\circ\Xi .
\]
This function is even in the velocity and supported over the closed
negative disk. The finite-order norm required in
Proposition~\ref{prop:conformal} is fixed in advance, so the bounds
above and differentiation of the inverse give its smallness from
a fixed finite-order bound on $\Bmap-\Id$.

Proposition~\ref{prop:conformal} now gives a positively curved
Riemannian metric whose Hilbert form is strictly contactomorphic
to $\alpha'$. More precisely, after the radial identification of
velocities, $(\Psi\Xi^{-1})^*(e^u\alpha_a)=\alpha'$.
Transport the original incoming annulus of the positive disk and
the two oriented lifts of the seam by $\Psi\Xi^{-1}$. We obtain
the section for the new metric and the only two orbits it misses.
A strict contactomorphism preserves Reeb time and contact volume.
Since $\alpha'$ is unchanged on the original incoming annulus, the
flux is $|\dd p\,\dd\sigma|$. The crossing times of the two disks
and the positive upper and lower bounds for both changes of time
give the required bounds on the actual first return time.
\end{proof}

On the positive disk we will use a small area-preserving change of
coordinates $k_2$ equal to the identity near both ends. If
$k_2^{-1}I_c k_2=F\Tmap$, then
\begin{equation}\label{eq:finalconjugacy}
      k_2\,\Bmap\Tmap\,k_2^{-1}
               =(k_2\Bmap F k_2^{-1}F)\Pmap_c .
\end{equation}
Composing the parenthesized factor with $F$ gives an involution,
so this factor still satisfies the reversal condition. As soon as
$\Bmap$ and $k_2$ are sufficiently close to the identity in the
required finite-order norm in $(\sigma,p)$ coordinates,
Proposition~\ref{prop:smallmap} realizes \eqref{eq:PBT} after the coordinate change $k_2$.
The factor in parentheses in \eqref{eq:finalconjugacy} involves
no derivative of $\Tmap$.

\section{Small angular momentum and passage-time correction}\label{sec:bottom}

\subsection{Coordinates, scales and the logarithmic shear}

Use $\omega_0=\frac{\pi}{2}$ as the unit of angle on the section, so that
$\sigma=\omega_0u$ with $u\in\T_4$. For a large positive integer $k$, set
\begin{equation}\label{eq:scales}
 \alpha=0.04,\qquad q=e^{-2\alpha k},\qquad \rho=k^{-0.96},\qquad
                   d=\frac{1}{2}-\rho,\qquad v=\frac{p}{q}.
\end{equation}
From now on $d$ denotes the half-width of the central shear band $|v|<d$. We count one
application of $\Pmap$ as one step, call the point on the annulus at the input
of each step a sample, and group the steps in pairs.
We call $(u,p)$ the physical coordinates and $(u,v)$ the rescaled coordinates,
viewing the angle $u$ as horizontal and the momentum $v$ (or $p$) as vertical height.
The smallness condition in Proposition~\ref{prop:smallmap} always refers to
physical coordinates. Choose a large even integer $K$ with $Kq\sim k^{0.90}$,
for instance the even integer nearest to $\frac{k^{0.90}}{q}$. The angular
displacement at the upper end will be exactly $\frac{2K}{2K+1}$ units per step.
The number $M$ of additional full turns is a positive integer fixed before
choosing $k$. Thus in \eqref{eq:disks} we take
\[
     a=1+M+\frac{1}{4}\frac{2K}{2K+1},\qquad
                         a_{\rm ref}=1+M+\frac{1}{4},
\]
and define the auxiliary high-momentum parameters
\begin{equation}\label{eq:scales2}
     L=K+\frac{1}{2},\qquad V=\frac{1}{qL},\qquad S_*=k^{-1.40},
           \qquad P_c=0.7,\qquad W_0=1.1 .
\end{equation}
In particular, $V\sim k^{-0.90}$, $\rho^2=o(S_*)$, $S_*=o(\rho)$, $V\rho=o(S_*)$ and $\frac{\rho}{V}\to0$.

All finite decimals below stand for exact rational numbers.
The constants $C,c>0$ may change from line to line. Unless otherwise indicated,
they may depend on the parameters already fixed, the fixed factors in the
widths of the angular intervals and the prescribed order of differentiation.
They are independent of $k$ and of the small parameters chosen later.
We write $C k^C$ for such a polynomial bound and $O(k^{-\infty})$ for
a quantity that is $O_j(k^{-j})$ for each prescribed $j>0$.
In particular, $k\rho=k^{0.04}\to\infty$,
$k^C e^{-c k\rho}=O(k^{-\infty})$ and $k^C e^{C k\rho}=q^{-o(1)}$.

Divide the angular circle into two columns,
\[
       \AAcol:\ u=s\bmod 2,\qquad
       \BBcol:\ u=-1+s\bmod 2,\qquad -\frac{1}{2}\le s\le\frac{1}{2}.
\]
Each column has two copies separated by two units. Identify the endpoints
according to their positions on the circle.
In column $\BBcol$ at positive momentum we use the signed momentum
deficit $z=\frac{1}{2}-v$.
It equals $\rho$ at $v=d$. We shall use reversibility to treat negative momentum.
First we prescribe a two-step model on $|s|\le C_0\rho$, where $C_0$
can be any large constant fixed in advance. We use this entire interval
to define a local nonradial correction. For the model to describe the actual
motion between the columns, the vertical translations must satisfy two further
identities. In each application we define the local functions on slightly
larger angular intervals than needed.

On the $(z,x)$-plane with area form $\dd z\wedge\dd x$, let $\Phi_H^t$
be the time-$t$ map of $\dot z=H_x,\ \dot x=-H_z$ and put $\Phi_H=\Phi_H^1$.
Since $\dd u\wedge\dd p=q\,\dd z\wedge\dd s$, time $q$ for the same
Hamiltonian with respect to physical area corresponds to time one here.
We use these times to construct the section map. Section~\ref{sec:disks}
determines the return time of the geodesic flow.

Define
\begin{equation}\label{eq:logH}
      f_0(z)=\frac{\log(1+e^{4kz})}{2k},\qquad
      H_0(z,x)=\frac{1}{8k^2}
        \arcosh^2\left(\cosh(2kx)+\frac{e^{4kz-2kx}}{2}\right).
\end{equation}

\begin{lemma}\label{lem:logorbit}
The time-one map of $H_0$ is
\[
             x'=x-f_0(z),\qquad z'=z+x'.
\]
On $H_0=E$, with $t=0$ at the maximum of $z$, the orbit is given by
\begin{equation}\label{eq:logorbit}
      z(t)=\frac{1}{2k}\log
         \frac{\sinh(2k\sqrt{2E})}{\cosh(2kt\sqrt{2E})},
        \qquad x(t)=z(t)-z(t-1).
\end{equation}
\end{lemma}

\begin{proof}
Let $b_0=e^{-2kz},\ b_{-1}=e^{-2k(z-x)}$ and choose $\theta>0$ and $\xi\in\R$
such that
\begin{align*}
 \cosh\theta&=\frac{b_{-1}^2+b_0^2+1}{2b_{-1}b_0},\\
 \cosh\xi&=b_0\sinh\theta,\qquad
                \sinh\xi=b_0\cosh\theta-b_{-1}.
\end{align*}
Because the squares of the last two right-hand sides differ by $1$, such a
$\xi$ exists; setting $b(t)=\frac{\cosh(\xi+t\theta)}{\sinh\theta}$,
$z(t)=-\frac{\log b(t)}{2k}$ and $x(t)=z(t)-z(t-1)$, we recover the
prescribed discrete step from the identity $b(t+1)b(t-1)=1+b(t)^2$.
Along this curve $H_0=\frac{\theta^2}{8k^2}$ and
\[
   (H_0)_x=\frac{\theta}{2k}\frac{e^{2kx(t)}-\cosh\theta}{\sinh\theta}
              =-\frac{\theta}{2k}\tanh(\xi+t\theta)=\dot z(t).
\]
Conservation of energy gives the other Hamilton equation away from the
isolated zeros of $\dot z$, and continuity gives it there as well.
Translating the origin of time yields \eqref{eq:logorbit}.
\end{proof}

In particular, $z(t)$ is strictly concave. If $z\ge-0.40\alpha$ at both ends
of a time interval of length one, the inequality holds throughout the interval.

\subsection{Joining the lower end to the linear region}

We use Gevrey cutoffs of order $\nu=1+10^{-6}$. A bound of order $\nu$
means that the derivatives of total order $j$ are bounded by $C^{j+1}(j!)^\nu$ for some $C>0$.
One obtains such fixed cutoffs by multiplication and integration from
$e^{-t^{-\frac{1}{\nu-1}}}$ on $t>0$, extended by zero. A Cauchy estimate
on a complex disk of radius $c_\nu t$, followed by optimization in $t$,
gives this bound.

In fixed dimension the estimates persist, with larger constants,
under products, composition and inversion of one-variable functions whose
derivatives have a uniform positive lower bound. For implicit equations
with parameters we need a uniform bound on the inverse of the derivative
in the unknown. To see these assertions, divide the absolute Taylor
coefficients of total order $j$ by $(j!)^{\nu-1}$.
For $i_1+\cdots+i_l=j$ and all $i_r\ge1$, we have $l!\prod_r i_r!\le j!$.
Thus ordinary composition of convergent power series with positive coefficients
majorizes the normalized coefficients of a composition.
For an implicit equation, expand at each solution, isolate the exact linear
term in the unknown and majorize successively by an analytic implicit equation
with positive coefficients. The uniform inverse bound gives a uniform lower
bound for the radius of convergence of the majorant. In estimating a
difference with a small factor we can first take out that factor.
These arguments use bounds only up to the differentiation order under consideration, so they apply
also to finite truncations of order increasing with $k$.

Choose $A'(z)$ nonincreasing, equal to one for $z\le-0.45\alpha$ and zero
for $z\ge-0.40\alpha$. Take $A=B=0$ on the right and $B'=A$. Then $A=z-b_{\rm lin}$
on the left, where $-0.45\alpha\le b_{\rm lin}\le-0.40\alpha$.
With $\lambda=4k$ and $w=e^{\lambda x}-1$, put
\begin{equation}\label{eq:mixW}
 \mathcal W(z,x)=-\frac{\lambda(w+1)A(z)}{w^2}
        +\frac{\lambda B(z)+A(z)}{xw}
        -\frac{B(z)}{x^2}+\frac{\lambda B(z)+A(z)}{2x}.
\end{equation}
The expansion $\frac{1}{w}=\frac{1}{\lambda x}-\frac{1}{2}+O(\lambda x)$
shows that both negative powers cancel at zero.
In Section~\ref{sec:scattering} this term will remove the nonreal poles
in the angular variable from the variation of one step.

Choose a nondecreasing cutoff $\chi$ equal to zero for $z\le-1.34\alpha$
and one for $z\ge-1.30\alpha$. On the fixed interval $|x|<0.01\alpha$ set
\begin{equation}\label{eq:lowH}
 \begin{aligned}
   H_{\rm lin}&=\frac{x^2}{2}+q(z-b_{\rm lin}),\\
   H&=H_{\rm lin}+
          \chi(z)\left(H_0+qA(z)+q\frac{e^{\lambda z}}{2k}\mathcal W-H_{\rm lin}\right).
 \end{aligned}
\end{equation}
Thus $H=H_0$ for $z\ge-0.40\alpha$. We join the lower orbit to the exterior
one at $z_l=-1.35\alpha$.

To make the horizontal displacement exactly constant above the transition,
replace $f_0$ by a smooth convex function $\bar f_0$ agreeing with it on
$|z|\le1.25\alpha$ and with $2\max(z,0)$ on $|z|\ge1.30\alpha$.
We preserve the mass and first moment of each tail of the even function $f_0''$.
On the positive tail, use a cutoff of fixed shape and width $\frac{1}{k}$
starting at $1.25\alpha$. Since $f_0''(z)=\frac{8k e^{4kz}}{(1+e^{4kz})^2}$,
the distance of the barycenter of the removed mass from $1.25\alpha$
lies between $\frac{c}{k}$ and $\frac{C}{k}$. Add two nonnegative smooth bumps
with centers on either side of this barycenter, choosing their positive
masses to restore the two moments. Reflect to the negative side and integrate
twice, starting with value and slope zero on the left. For each fixed order
we obtain on the whole line
\[
                   \bar f_0-f_0=O_{C^j}(q^{2.5-o(1)}).
\]

Let $\kappa$ be smooth, equal to zero for $v\le 0.30$ and one for $v\ge 0.40$.
Define the second horizontal displacement for $v\ge0$ by
\begin{equation}\label{eq:hsecond}
        h(v)=1-\bar f_0(z)+\frac{q}{2}\kappa(v)-q A'(z),
                    \qquad z=\frac{1}{2}-v ,
\end{equation}
and extend it by oddness. It equals $2v$ near zero and $1-\frac{q}{2}$
for $v\ge 0.552$. Proposition~\ref{prop:discretetime} below specifies a further radial
change supported away from zero in physical momentum.

Write $S_{\rm lin}(z,s)=(z+s,s)$ and, using any choice of primitive, define
\begin{equation}\label{eq:localDb}
     F_b=S_{\rm lin}\Phi_{qA+\int^z\bar f_0},\qquad
      C_b=\Phi_{-\frac{q A}{2}},\qquad
      D_b=F_b^{-1} C_b\Phi_H C_b^{-1}.
\end{equation}
Here $C_b(z,x)=(z,x+\frac{q}{2}A'(z))$ takes the angle $x$ of the continuous
motion to the column coordinate $s$. The local area-preserving map $D_b$
is exactly the identity for $z$ near $z_l$ and for $-0.38\alpha\le z\le C_0\rho$.
In fact, on the left, if $z\le-1.345\alpha$, then $z$ changes by at most
$C_0\rho+2q$ during one step, which stays in the region $H=H_{\rm lin}$.
Its time-one map $(z,x)\mapsto(z+x-\frac{q}{2},x-q)$ becomes $S_{\rm lin}\Phi_{q A}$
under conjugation by $C_b$. On the right, both endpoints lie in $z>-0.40\alpha$,
so the assertion follows from concavity of $z(t)$.

In this local model, start at positive momentum in column $\BBcol$.
Apply $D_b$, write the output as $(\bar z,\bar s)$ and apply the horizontal
shear \eqref{eq:hsecond}. On reaching $\AAcol$, add $0.1$ to the momentum.
Take one more step and add $-0.1-s'$ to the momentum on reaching $\BBcol$.
For $z_l\le z\le C_0\rho$ and $|s|\le C_0\rho$, the angular offset $s_A$
in $\AAcol$ and the final coordinates satisfy
\begin{equation}\label{eq:twocolumn}
 \begin{aligned}
     s_A&=\bar s-\bar f_0(\bar z)+\frac{q}{2}-qA'(\bar z),
               & v_A&=0.6-\bar z,\\
     s'&=s_A-\frac{q}{2},& z'&=\bar z+s'.
 \end{aligned}
\end{equation}
The second horizontal displacement is constant since $v_A>0.56$.
The angular restriction here is on the initial point.
From $0\le\bar f_0(z)\le2\max\{z,0\}+O(k^{-1})$, the intermediate and
final angles lie in the larger interval $|s_A|,|s'|\le(3C_0+1)\rho$.
Its width is much smaller than that of the fixed interval in \eqref{eq:lowH}.
For $z\le-0.38\alpha$ on the shrinking angular interval,
$D_b-\Id=O(q^{1-o(1)})$ by comparison of \eqref{eq:lowH} with
Lemma~\ref{lem:logorbit} over unit time. Section~\ref{sec:scattering}
gives more precise bounds for the variation.

With the two prescribed translations the composition is
$F_bD_b=C_b\Phi_H C_b^{-1}$. To apply \eqref{eq:twocolumn} to an actual
orbit we need $g_A(s_A)=0.1$ and $g_B(s')=-0.1-s'$ at the two translation
points. Section~\ref{sec:columns} ensures these equalities for
$|s_A|,|s'|\le4R\rho-q$, and Section~\ref{sec:phase} verifies this restriction
where we use the formula. At the output of a strong step with $z>\rho$
we use only the part on which $D_b=\Id$. The strong step is applied just once.

\subsection{Time spent at the lower end}

Put
\begin{equation}\label{eq:Estar}
     e^{\lambda z_*}=2kq,\qquad E_*=q(z_*-b_{\rm lin}),\qquad
          \Delta=\frac{q}{k},\qquad d_E=\frac{q}{\lambda}.
\end{equation}
On $H=E$ take the arc from $z=z_l$ to the next intersection with $z_l$.
We measure its passage time by multiplying the flow time by $q$.
Define $\delta T(E)$ by subtracting the corresponding time on $H_{\rm lin}=E$.
Set this difference equal to zero for energies too low to reach the section.
We shall shift the energy origin to $E_*$ and write $e=E-E_*$.

\begin{lemma}\label{lem:lowtime}
There is a fixed $E_0>0$ such that $H_z>0$ in the region needed for
$|E|\le E_0$. In this energy range, the time difference is smooth and satisfies
\begin{align}
 &|\delta T(E)|\le C\sqrt{\Delta+|e|},\nonumber\\
 &|\partial_E^j\delta T(E)|
        \le C^{j+1}(j!)^\nu\Delta^{\frac{1}{2}-j}\qquad(j\ge1).
                                                        \label{eq:lowtime}
\end{align}
For $e\ge d_E$ we have $\delta T(E)=-2\sqrt{2e}+O(\sqrt\Delta)$.
For any fixed $\sigma_0\in(0,0.1)$, on $|e|\ge q^{\sigma_0}$ we also have,
for each fixed $j\ge0$,
\[
        |\partial_E^j\delta T(E)|\le C_{j,\sigma_0} q^{-C_j\sigma_0},
\]
where $C_j$ in the exponent is independent of $\sigma_0$.
\end{lemma}

\begin{proof}
We first locate the angular minimum of $H$ at fixed $z$, writing $Y(z)=\min_x H(z,x)$.
For $E>Y(z)$ let $x_-<x_+$ be the two solutions and write
\[
        \partial_E(x_+-x_-)=\frac{\sqrt{2}\,W_*(z,E)}{\sqrt{E-Y(z)}} .
\]
We need only $z\ge z_l$, $Y(z)\le E_0$ and the linear extension to the left.
For $z\ge-0.40\alpha$ we have $H=H_0$ and $H_z>0$.
Combining the two exponentials in \eqref{eq:logH} into a translated
hyperbolic cosine gives a unique minimum and the width formula
\[
 Y=\frac{\arsinh^2(e^{2kz})}{8k^2},\qquad
 x_+-x_-=\frac{1}{k}\arcosh\frac{\cosh R}{\cosh t},
          \quad R=2k\sqrt{2E},\quad t=2k\sqrt{2Y}.
\]
The minimizer is $\frac{1}{4k}\log(1+e^{4kz})$. Choosing $E_0$ fixed and
sufficiently small keeps all required angles strictly inside the prescribed
interval with a fixed margin. Differentiation gives
\begin{equation}\label{eq:widthD}
  W_*=\frac{\sinh R\sqrt{R^2-t^2}}{R\sqrt{\sinh^2 R-\sinh^2 t}}
    =\frac{\Theta(R)}{\sqrt{\Theta(R+t)\Theta(R-t)}},
                     \qquad \Theta(r)=\frac{\sinh r}{r}.
\end{equation}
On the real axis $\log\Theta$ is convex, whence $0<W_*\le1$.

For $-1.36\alpha\le z\le-0.39\alpha$ write $b_z=e^{\lambda z}$.
On the above angular interval, extended to a complex strip of imaginary
width $\frac{c}{k}$, we have
\begin{equation}\label{eq:exph0}
  H_0=\frac{x^2}{2}+\frac{b_z}{8k^2}\frac{4kx}{e^{4kx}-1}
                    +O(k^C b_z^2).
\end{equation}
Indeed, with $r=2kx$,
\[
 \log\left(\cosh r+\frac{b_z e^{-r}}{2}\right)
          =\log\cosh r+\log\left(1+\frac{b_z}{1+e^{2r}}\right).
\]
The second term is uniformly bounded for $|\Im r|<c$ and $|b_z|<c$.
The function $\arcosh^2(e^w)$ is analytic at $w=0$.
For large positive real part in a narrow strip it grows at most quadratically
by the logarithmic formula. The remaining bounded part lies in the domain of
analyticity as well. Expansion in $b_z$ gives \eqref{eq:exph0}, and Cauchy
estimates in a slightly narrower strip allow any fixed number of angular
derivatives. The same strip gives polynomial bounds in $k$ for $\mathcal W$
by removability in \eqref{eq:mixW} for $|kx|\le c$ and direct estimation elsewhere.

For $-0.45\alpha\le z\le-0.39\alpha$ we have
$\frac{4kx}{e^{4kx}-1}\ge c e^{-4k|x|}$ on the real axis.
Since $|x|<0.01\alpha$, the $z$-derivative of the linear term in
\eqref{eq:exph0} is much larger than $q$ and dominates the derivatives
of the remainder and the mixed term. For $z\le-0.45\alpha$ we have $A'=1$,
and $b_z\le q^{2.6}$ where the left cutoff varies. This proves $H_z>0$.
Also $H_{xx}=1+O(k^C b_z)$, giving uniqueness of the minimizer $x_0(z)$
and the required angular bounds in this region. Farther to the left
the linear formula applies.

To express $\delta T(E)$ as a convolution, set
\[
        h_1=\frac{Y(z)-E_*}{d_E},\qquad Z=\frac{e}{d_E},\qquad
    L_*(h_1,u_1)=\frac{q}{Y'(z)}W_*(z,Y(z)+d_Eu_1).
\]
Since $Y'(z)=H_z(z,x_0)>0$, the variable $z$ is a smooth function of $h_1$.
Integrating $\frac{1}{|H_x|}$ along the two branches and summing yields
the integral of the width derivative; in the linear model $Y'=q$ and $W_*=1$,
and the two Hamiltonians coincide at the left endpoint $z_l$, allowing us
to extend $L_*$ by $1$ beyond that end. Subtracting the linear passage time
and changing variables gives
\begin{equation}\label{eq:timeconvolution}
  \delta T(E)=\sqrt{d_E}\,F(Z),\qquad
  F(Z)=\sqrt2\int_0^\infty
             \big(L_*(Z-u_1,u_1)-1\big)\frac{\dd u_1}{\sqrt{u_1}}.
\end{equation}
This also justifies the extension by zero when the orbit misses the section.

We next estimate the derivatives of $L_*$ in the transition region $z\le-0.39\alpha$.
Set $y=\lambda(z-z_*)$ and use the Gevrey rules above on boxes of fixed
size in $y,kx$. The remainder in \eqref{eq:exph0} retains the factor
$k^C b_z^2$, and the mixed term retains $k^C q b_z$, with the remaining
derivative bounds of the form $C^{j+1}(j!)^\nu$.
Write the critical point equation as $x_0=\chi b_z R_0(y,kx_0)$, where
the corresponding estimates on $R_0$ cost only a fixed power of $k$.
Solving for $kx_0$ and substituting in $H$, we obtain
\[
  Y=qA+\chi\frac{b_z}{8k^2}(1+R_1(y)),\qquad
  |\partial_y^j R_1|\le C^{j+1}(j!)^\nu k^C(b_z+q).
\]
The term $x_0^2$ contains $\chi^2 b_z^2$, so no division at zeros of the
cutoff is needed. Since $\frac{b_z}{8k^2d_E}=e^y$ and $y\ge ck$ wherever
$A-(z-b_{\rm lin})$ is nonzero, it follows that
\[
    h_1=y+e^y(\chi+R_2(y)),\qquad
         |\partial_y^jR_2|\le C^{j+1}(j!)^\nu q^{c_1}
\]
for some fixed $c_1>0$. Where the left cutoff varies, $y\le-ck$.
Thus $\partial_y h_1\asymp 1+e^y$.
For $h_1\ge0$ we invert on intervals of length $c(1+h_1)$ in $h_1$ and
fixed length in $y$, obtaining
\[
  |\partial_{h_1}^j y|\le C^{j+1}(j!)^\nu(1+h_1)^{-j},\qquad j\ge1 .
\]
For $h_1<0$ use intervals of fixed length. The difference $y-h_1$ and its
successive derivatives are bounded by $C^{j+1}(j!)^\nu e^{h_1}$.
This estimates $\frac{q}{Y'}=\partial_{h_1}y$.

For each $y$ introduce the variable
\[
         w_1=(x-x_0)\sqrt{\frac{2(H-Y)}{(x-x_0)^2}} .
\]
Use the integral remainder involving $H_{xx}$ under the square root.
Then $\partial_x w_1=1+O(k^C b_z)$ even in the complex angular strip of
width $\frac{c}{k}$. Narrow the strip slightly and take the inverse
$x=\Lambda(w_1,y)$ close to the identity. Solving for $kx$ at each complex
center bounds $\partial_{w_1}\Lambda-1$ and its $j$th derivatives in $y$
by $C^{j+1}(j!)^\nu k^C b_z$.
Now $W_*$ is precisely the average of $\partial_{w_1}\Lambda$ at
$\pm\sqrt{2d_Eu_1}$. As a function of $d_Eu_1$ this average is analytic
on disks of radius $\frac{c}{k^2}$. The roots can be chosen within
$\frac{C\sqrt c}{k}$ of the real roots, and evenness removes the branch
point at zero. Thus $i$ derivatives in $u_1$ cost only an additional
$i!(C k^2 d_E)^i$. Since $b_z=2kq e^y$, in this region we get
\begin{align*}
 |\partial_{h_1}^j\partial_{u_1}^i(L_*-1)|
      &\le C_{ij}(k^2d_E)^i e^{h_1} &&(h_1<0),\\
 |\partial_{h_1}^j\partial_{u_1}^i L_*|
      &\le C_{ij}(k^2d_E)^i(1+h_1)^{-1} &&(h_1\ge0),
           \qquad C_{ij}=C^{i+j+1}((i+j)!)^\nu .
\end{align*}

On the remaining interval $z>-0.39\alpha$, we have $h_1\ge q^{-c_2}$ for some fixed $c_2>0$,
and the explicit hyperbolic formula for $Y(z)$ above gives
\[
   \frac{q}{Y'}=\frac{q\coth t}{\sqrt{2Y}}
        \le C\left(\frac{1}{1+h_1}+\sqrt{\frac{kq}{1+h_1}}\right).
\]
This bound persists on a complex disk of small fixed radius relative to $Y$,
giving estimates for the $h_1$-derivatives.
In \eqref{eq:widthD} take small fixed complex disks in $R^2,t^2$.
The roots remain in a narrow strip about the real axis, and $\Theta$
has no zeros and has bounded logarithmic derivative on a slightly larger
strip. Since $W_*\le1$ on the real domain and changing the sign of either
root leaves the formula unchanged, $W_*$ is analytic and uniformly bounded
on complex disks in $Y,E$ of radius $\frac{c}{k^2}$. Thus here
\[
 |\partial_{h_1}^j\partial_{u_1}^i L_*|
 \le C_{ij}(k^2d_E)^i
          \left(\frac{1}{1+h_1}+\sqrt{\frac{kq}{1+h_1}}\right).
\]

Keeping $u_1$ fixed in \eqref{eq:timeconvolution}, all $Z$-derivatives
fall on the first argument of $L_*$. On the negative half-line integrate
the bound $e^{h_1}$. On the positive half-line use
\[
  \int_0^Z\left(\frac{1}{1+h_1}+\sqrt{\frac{kq}{1+h_1}}\right)
                    \frac{\dd h_1}{\sqrt{Z-h_1}}\le C .
\]
For the first term split at $\frac{Z}{2}$, and for the second use the convolution
of two inverse square roots. At order zero the constant $-1$ on the positive
half-line contributes $-2\sqrt{2Z}$. This proves \eqref{eq:lowtime}
and the stated asymptotic formula.

Finally, for $e\ge q^{\sigma_0}$ we split \eqref{eq:timeconvolution} by a smooth
partition of unity in $\frac{h_1}{Z}$ supported on $h_1\le\frac{3Z}{4}$ and
$h_1\ge\frac{Z}{2}$. Differentiating the first integral at fixed $h_1$ costs
at most $C_j k^2$ per derivative in the second argument of $L_*$ and at most
$\frac{C_j}{e}$ on the square-root kernel or cutoff; differentiating the
second integral at fixed $\frac{h_1}{Z}$ (where $Y\asymp e$) costs at most
$C_j(k^2+e^{-1})$ per derivative by the two complex-disk bounds just
established, with the same weight factors. Restoring $\sqrt{d_E}$ and using
$k^C\le C_{\sigma_0,C}q^{-\sigma_0}$ at each fixed order yields the stated
estimate, while for $e\le-q^{\sigma_0}$ the time difference vanishes identically.
\end{proof}

\subsection{Discrete-time correction at nonzero momentum}

Estimate \eqref{eq:lowtime} allows large derivatives of high order on the energy
scale $\Delta$. To account for this part of the passage time on the positive disk,
we construct a smooth function $R_f(P)$ supported in $0.64<P<0.76$ whose associated
odd radial angle $t_f(P)=\omega_0\frac{q}{2}R_f'(P)$ ($P\ge0$) satisfies
$\|t_f\|_\infty\le C$ and $\|\partial_{u_0}Q_{t_f}\|_\infty=o(1)$, where $Q_{t_f}$
is defined in Section~\ref{sec:disks}. In one step we
apply the radial shear and then follow a Hamiltonian vector field
with smaller derivatives. We need an accurate interpolation of
this composition by a single autonomous flow. For the analytic
case see Gelfreich--Vieiro~\cite{GV}. We prove the finite-order estimates
needed here and compute the change in the time of a full circuit.

On the circle with coordinate $x$ of period one, take the smooth
even function $Z_0$ supported in $[-l,l]$, with $0<l<\frac{1}{12}$ fixed, given by
\[
   Z_0(x)=\exp\left(1-\left(1-\frac{x^2}{l^2}\right)^{-30}\right)
       \quad (|x|<l),\qquad S(x)=S_* Z_0(x).
\]
On the set where it is positive, the function has a single
nondegenerate maximum at $x=0$, is strictly monotone on either side
and satisfies $|Z_0'|\ge c Z_0\sqrt{1-Z_0}$.

Near an endpoint write $d_x=l-|x|$. On the complex disk
of radius a sufficiently small fixed multiple of $d_x$ about $x$,
the modulus of $Z_0$ is at most $C\exp(-c d_x^{-30})$.
Cauchy's estimate followed by optimization in the distance to the
endpoint gives a Gevrey bound of order $1+\frac{1}{30}<1.04$. Set
\[
        Y_0(P)=V(P_c-P),\qquad H_c(x,P)=Y_0(P)-S(x),\qquad
                                t_0=\frac{q}{2}.
\]

Here $t_0$ is the time of one step on the quotient by
integer angular translations. Fix $0<\epsilon_c<0.1$ and $0<\eta_c<\frac{\epsilon_c}{3}$.
Take a cutoff $\xi_3$ of Gevrey order $\nu$ supported in $[-1,1]$ and equal
to one on $[-0.5,0.5]$. We prescribe the time correction
\begin{equation}\label{eq:singulartarget}
       g_*(e)=-\xi_3\left(\frac{e}{q^{\epsilon_c}}\right)\delta T(e+E_*).
\end{equation}
By Lemma~\ref{lem:lowtime}, with $\sigma_c=1.10$, we have
\begin{equation}\label{eq:singularnorm}
     \|g_*\|_\infty\le C q^{\eta_c},\qquad
     \Delta^j\|\partial_e^j g_*\|_\infty
           \le C^{j+1}(j!)^{\sigma_c} k^{1.4}\sqrt\Delta
                                           \quad (j\ge1).
\end{equation}

For the term of the Leibniz formula with all derivatives on the
cutoff, use $\sqrt{q^{\epsilon_c}}(\frac{\Delta}{q^{\epsilon_c}})^j\le\sqrt\Delta$. The part of the lower passage time left
outside this cutoff is bounded in each fixed order $j$ by $C_{j,\epsilon_c}q^{-C_j\epsilon_c}$,
since for large $k$ we have $\frac{1}{2}q^{\epsilon_c}\ge q^{2\epsilon_c}$. Here and below we take $\epsilon_c<0.05$.

\begin{proposition}\label{prop:discretetime}
Fix an integer $m_0$ and a positive number $M_0$.
Independently of $k$ choose a positive integer $J_0$ so that
for all sufficiently large values of the scaling parameter there
exist a smooth function $a(Y)$ and a smooth Hamiltonian $\widehat H$ with
the following properties.
The integral of $a$ vanishes. For $0\le j\le3k+m_0+10$ it satisfies the bounds
in \eqref{eq:singularnorm} for $g_*$. Its support lies in
\begin{equation}\label{eq:thinstrips}
   \bigcup_{j=0}^{J_0}\{|Y+j S_*|\le b_k\}
              \ \cup\ \{-0.52 S_*<Y<-0.48 S_*\},\qquad b_k=o(S_*).
\end{equation}

Set
\begin{equation}\label{eq:radialchange}
 P_f(Y)=P_c-\frac{Y}{V}-\int_{-\infty}^Y a(t)\dd t,\qquad
       Y_f=P_f^{-1},\qquad R_f(P)=Y_f(P)-Y_0(P).
\end{equation}
Then $R_f$ is supported in $0.64<P<0.76$, and the odd extension of $t_f(P)=\omega_0 t_0 R_f'(P)$ ($P\ge0$) satisfies $\|t_f\|_\infty\le C$ and $\|\partial_{u_0}Q_{t_f}\|_\infty=O(k^{-0.75})=o(1)$.
There is a smooth function $M_f$ such that
\begin{equation}\label{eq:modham}
 \widehat H(x,P)=Y_f(P)-S(x)+\Delta M_f\left(x,\frac{Y_f(P)}{\Delta}\right),
                  \qquad \widehat H_P<0.
\end{equation}

The function $M_f(x,y)$ vanishes when $\Delta y$ lies outside $\supp a$.
For the area-preserving correction we have, in physical coordinates,
\begin{equation}\label{eq:Kcap}
 \mathcal K=\Phi_{\widehat H}^{t_0}
       \left(\Phi_{H_c}^{t_0}\Phi_{R_f}^{t_0}\right)^{-1},
            \qquad \|\mathcal K-\Id\|_{C^{m_0}}\le C q^{M_0}.
\end{equation}

The model can be defined on the entire auxiliary cylinder.
The correction to the composition is supported in the strips
\eqref{eq:thinstrips}, expressed in the variable $Y_0$ and enlarged by $o(S_*)$.
Between the strips, $\widehat H-H_c$ may be constant.

Relative to $H_c=e$, the increase in the time of one circuit on
$\widehat H=e$ is $g_*(e)+r_*(e)$, where
\[
   \|r_*\|_{C^{m_0}}\le q^{\frac{\eta_c}{3}},\qquad
       \supp r_*\subset[-(J_0+2)S_*,0.005 S_*].
\]
The time difference formula also applies when the model is used
only on certain angular intervals. In that case we compare arcs
at the same energy with the same angular projection and the same
endpoints. Each angle at which the time densities can differ must
be traversed once on the corresponding arcs. Any changes on the
remaining intervals contribute their own time differences.
\end{proposition}

\subsection{Approximate linear inversion and Gevrey bounds}

For $\|Va\|_\infty<\frac{1}{4}$, we have $Y_f'=-\frac{V}{1+Va(Y_f)}$. First take in \eqref{eq:modham} the value $M_f=0$.
On the level of energy $e$ we have $Y_f=e+S(x)$, so the time per unit
angle is $\frac{1}{V}+a(e+S(x))$. The increase over one circuit is
\[
              \mathcal A a(e)=\int_{\T_1} a(e+S(x))\dd x .
\]
Fix $d_1>0$ sufficiently small and put $l_*=q^{d_1}$.
On the two regions $S\le l_*$ and $S_*-S\le l_*$ take smooth cutoffs $\chi_0,\chi_1$,
equal to one on the indicated regions and zero beyond the
corresponding threshold $2l_*$. Use fixed profiles in the variables
$S$ and $S_*-S$ divided by $l_*$, respectively.
Write $\chi=\chi_0+\chi_1$ and set
\[
   A_i a(e)=\int_{\T_1}\chi_i(x)a(e+S(x))\dd x,\qquad
                                  A_e=A_0+A_1 .
\]
These averages of translations commute with each other and with
energy differentiation. Write $a_c=|\{Z_0=0\}|>\frac{3}{4}$. Then $A_0=a_c\Id+\mathcal R_0$, where $\mathcal R_0$ is a positive
average of mass at most $1-a_c$ with shifts in $[0,2l_*]$. The shifts in $A_1$
differ from $S_*$ by at most $2l_*$. By nondegeneracy of the
maximum the mass is at most $C\sqrt{\frac{l_*}{S_*}}\le q^{\frac{d_1}{3}}$.

Take $n_2=\lceil k^2\rceil$ and set
\[
     L_1=\frac{1}{a_c}\sum_{i=0}^{n_2}
                    \left(-\frac{\mathcal R_0}{a_c}\right)^i .
\]
The finite geometric sum and $\frac{1-a_c}{a_c}<\frac{1}{3}$ give
$\|\Id-A_0 L_1\|\le C 3^{-n_2}$. Together with the mass bound on $A_1$, this yields
\begin{equation}\label{eq:timeinverse}
 \|L_1\|\le C,\qquad
 \|\Id-A_e L_1\|\le C\bigl(3^{-n_2}+q^{\frac{d_1}{3}}\bigr)
\end{equation}
in the supremum norm and in the supremum seminorm of each energy derivative.
Each application of $L_1$ increases the radii of the neighborhoods of the
centers $-jS_*$ by at most $2n_2 l_*$, without adding any centers.

For the intervening angles we use a different estimate.
Suppose that for $F_1(x,Y)$, holding $Y$ fixed, the derivatives in $x$
of orders zero through $m_0$ are bounded by $C q^{\eta_c}$. Then
\begin{equation}\label{eq:middleangles}
   \left\|\int_{\T_1}(1-\chi(x)) F_1(x,e+S(x))\dd x\right\|_{C^{m_0}_e}
           \le C k^C q^{\eta_c} l_*^{-C_{m_0}}
           \le q^{\frac{\eta_c}{2}} .
\end{equation}
On each of the two intervals of monotonicity change variables to
$Y=e+S(x)$. Derivatives in $e$ now act only on the inverse function,
the density, the cutoff and the angular argument of $F_1$.
Since $|S'|^{-1}\le C k^C l_*^{-2}$, each fixed order of inverse differentiation costs at
most a fixed power of this bound. The cutoff vanishes in the two
end collars, so no boundary terms arise, and choosing $d_1$ small enough that
$C_{m_0}d_1<\frac{\eta_c}{3}$ gives the last inequality in \eqref{eq:middleangles}.

On $(x,y)$ we use the norms
\[
 \|u\|_{B,r}=\max_{0\le j\le r}
      \frac{\sup|D^j u|}{B^j(j!)^{\sigma_c}},\qquad B\ge1,\qquad
                            r\le C_* k .
\]
Here we use the operator norm of each multilinear derivative.
Write $[u]_{B,r}$ for the corresponding bound on derivatives involving at
least one $y$ derivative. We can take all derivatives of $\partial_y u$
and use the total order in the denominator. For maps with unbounded
coordinates we estimate only the displacement.
For $u(y)=a(\Delta y)$ we shall use the bounds
\begin{equation}\label{eq:twoGnorm}
      \|u\|_{B,r}\le A_1^*,\quad [u]_{B,r}\le B_1^*,\qquad
         A_1^*=C q^{\eta_c},\quad B_1^*=C k^{1.4}\sqrt\Delta .
\end{equation}
Write $a_1,b_1$ for these two bounds, with $b_1\le a_1$, and $a_d,b_d$ for
the corresponding bounds on the difference of two inputs.
The constants $C_*,B$ may be fixed arbitrarily large in advance.

The norm of a product is bounded by a constant times the product
of the norms,
since $\sum_{i=0}^j\binom ji^{1-\sigma_c}$ is uniformly bounded. In fact, for $i\le\frac{j}{2}$ we have $\binom ji\ge 2^i$.
For the bound involving a $y$ derivative, estimate the factor
on which that derivative acts by the corresponding $y$ derivative bound.

With $B$ unchanged, differentiation reduces the order from $r$
to $r-1$ at a cost of at most $B r^{\sigma_c}$. Thus in a succession of at most
$k$ directional derivatives along fields of norm at most $d_2$,
each differentiation costs at most $C d_2 k^{\sigma_c}$ and one order of
differentiability. Here $C$ may depend on the fixed $C_*$ and $B$.

For a fixed number of derivatives we may multiply $B$ by a fixed
factor to keep the cost bounded. Likewise, if $h$ has bounded norm,
composition with $(x,y)\mapsto(x,y+h(x,y))$ requires at most an increase in $B$ by a
fixed factor. For sufficiently small $h$, the displacement of the
inverse is bounded by $C\|h\|_{B,r}$ in the norm with the enlarged constant.

These assertions follow from the normalized Taylor coefficients
earlier in this section. More explicitly, to solve $b=-h(x,y+b)$, expand in the
increments at the actual solution. The normalized coefficients
are majorized by the small analytic branch at the origin of
\[
       b_+(t)=C\|h\|_{B,r}\sum_{j\ge1}
                         \big(CB(t+b_+(t))\big)^j .
\]
For estimates involving a $y$ derivative we can first use
$b_y=-\frac{h_y(x,y+b)}{1+h_y(x,y+b)}$, reserving one derivative.

For differences of two compositions or two inverses we integrate
the variation along a line segment at the cost of a fixed number
of extra derivatives. For example,
\[
           h(x,y+b)-h(x,y)
               =b\int_0^1 h_y(x,y+tb)\dd t .
\]

In a difference estimate with a $y$ derivative the difference
and the $y$ derivative may act on the same factor or on distinct
factors. All these rules remain valid as $r$ increases with $k$,
since they involve coefficients only up to the indicated order.
We increase $B$ only a fixed number of times below. During a
succession of $k$ directional derivatives we keep $B$ unchanged.

\subsection{The logarithm of one step and the real-flow error}

For now allow $a$ to have nonzero integral. Then $R_f$ is still
constant at each end. Use the coordinate $y=\frac{Y_f(P)}{\Delta}$ and set
\[
                      \mu_c=\frac{t_0 V S_*}{\Delta}\asymp k^{-1.30}.
\]
Multiply the vector fields by the time $t_0$. The fields of $H_c$
and $R_f$ in $(x,y)$ coordinates become, respectively,
\begin{equation}\label{eq:scaledfields}
  A_0=\left(-t_0 V,-\frac{t_0 V S'(x)}{\Delta(1+Vu(y))}\right),
          \qquad A_1=\left(t_0 V^2\frac{u(y)}{1+Vu(y)},0\right).
\end{equation}

In this subsection $A_0,A_1$ denote vector fields. The product estimate
and the geometric series for the reciprocal of the denominator
bound their norms by $C\mu_c,Ct_0 V^2 a_1$, respectively. The bounds involving a
$y$ derivative are $C\mu_c V b_1,Ct_0 V^2 b_1$, respectively. The field $A_0$ at $u=0$ is
independent of $y$. Subtracting this field gives a difference
bounded by $C\mu_c V a_1$.

As a formal series of pullback operators write
\[
          \log\big(\exp(t A_1)\exp(t A_0)\big)
                                  =\sum_{j\ge1} t^j B_j ,
\]
where the factor order corresponds to following $R_f$ first and then $H_c$.
By the explicit Baker--Campbell--Hausdorff formula of Dynkin \cite{Dyn}, each
$B_j$ equals $\frac{1}{j}$ times the image of the degree-$j$ homogeneous part
of the associative series $\log(\exp(tA_1)\exp(tA_0))$ under left-nested Lie
bracketing of nonempty words. Since the sum of the absolute coefficients of
the associative words at degree $j$ is bounded by the $t^j$-coefficient of
$-\log(2-\exp(2t))$, each $B_j$ is a linear combination of left-nested Lie
brackets of length $j$ whose coefficients have absolute sum bounded by
$C^j$.

Take $n=k$ and $B^{[n]}=\sum_{j=1}^n B_j$. We have $B_1=A_0+A_1$, and every higher term is likewise
Hamiltonian for the original physical area form. For $j\ge2$ take
the corresponding Poisson brackets as Hamiltonians, with no
added constants. Writing $B^{[n]}=t_0 X_{\widehat H}$ gives \eqref{eq:modham}.
Indeed, after division by $t_0\Delta$ the Hamiltonian of the innermost
bracket of two distinct letters is
\begin{equation}\label{eq:innerbracket}
                \pm\frac{t_0 S'(x)V^2}{\Delta}
                                 \frac{u(y)}{1+Vu(y)} .
\end{equation}

We compute it in $(x,P)$ and then express the function in $(x,y)$.
Each outer letter acts on this function by one directional
derivative as in \eqref{eq:scaledfields}. Thus every term of $M_f$ contains $u$ or
one of its derivatives and vanishes for $\Delta y$ outside $\supp a$.

Decompose $M_f$ into its part linear in $u$, denoted by $M_f^{(1)}$,
and the remaining part $M_f^{(\ge2)}$. In the norm with parameters $B,r-n$,
the scalar term of degree $j$ is bounded by
\[
               C\mu_c V a_1(C\mu_c n^{\sigma_c})^{j-2}\qquad (j\ge2).
\]

For bounds involving a $y$ derivative we may replace $a_1$ by $b_1$.
The nonlinear part gains a further factor $C a_1$ since the denominator
in \eqref{eq:innerbracket} or the change in an outer field supplies at least one
additional factor of $u$. We use the product bound to estimate
the geometric series. Selecting the factors on which to take a
difference or a $y$ derivative costs at most a fixed power of the
word length, absorbed in $C^j$. Since $\mu_c n^{\sigma_c}=O(k^{-0.20})$, summation gives
\begin{equation}\label{eq:markedM}
 \begin{aligned}
   \|M_f\|&\le C\mu_c V a_1,&
               [M_f]&\le C\mu_c V b_1,\\
   \|M_f^{(\ge2)}\|&\le C\mu_c V a_1^2,&
               [M_f^{(\ge2)}]&\le C\mu_c V a_1 b_1,\\
   \|\delta M_f\|&\le C\mu_c V a_d,&
               [\delta M_f]&\le C\mu_c V(b_d+b_1 a_d),\\
   \|\delta M_f^{(\ge2)}\|&\le C\mu_c V a_1 a_d,&
               [\delta M_f^{(\ge2)}]&\le C\mu_c V(a_1 b_d+b_1 a_d).
 \end{aligned}
\end{equation}

Here $\delta$ before a function denotes its difference for two inputs,
and square brackets require a $y$ derivative. We take the
differences at the same numerical values of $(x,y)$. Thus the two
heights given by $P_f$ need not be compared on the scale $\Delta$.

For the given $m_0$ retain $r\ge3n+m_0+10$. Apply the associative words of
the logarithmic expansion to the coordinate functions. The first
application gives a component of a vector field. Each subsequent
application costs one directional derivative. Thus
\begin{equation}\label{eq:logbound}
             \|B_j\|_{B,r-n}
                    \le C\mu_c(C\mu_c n^{\sigma_c})^{j-1}.
\end{equation}

For the real flows expand the pullbacks in time through total
degree $n$. For a directional derivative $A$ acting on a smooth
function $h$, the remainder after degree $l$ is
\[
      \int_0^1\frac{(1-t)^l}{l!}
                 (A^{l+1}h)\circ\Phi_A^t\,\dd t ,
\]
where $\Phi_A^t$ is the flow of the vector field.

For the two pullbacks start on the right. Compose each remainder
already obtained with the remaining real flow, and expand each
retained term to the residual order. Every remainder contains at
least $n+1$ directional derivatives, and the number of terms grows
at most exponentially.

Since the fields are uniformly small in
each fixed norm, the derivatives of the real time-one maps through
order $m_0+1$ are uniformly bounded. Thus the total error in the
coordinate displacements in $C^{m_0}$ is at most
$C_{m_0}(C\mu_c n^{\sigma_c})^{n+1}$. By \eqref{eq:logbound} the same estimate holds for the real flow of $B^{[n]}$.

We still need to bound the high-degree terms of the real flow of $B^{[n]}$. In its finite Taylor polynomial substitute
$\sum_{j=1}^n t^j B_j$ for the field. On $|t|=k^{0.04}$, estimate \eqref{eq:logbound} bounds the norm of this
sum by $C k^{0.04}\mu_c$. Since $k^{0.04}\mu_c n^{\sigma_c}\to0$, the polynomial applied to the coordinates,
less the identity, is uniformly bounded in $C^{m_0}$.

Apply Cauchy's
estimate only to this polynomial. At $t=1$ the sum of the terms of
degree greater than $n$ is bounded by $C k^{-0.04 n}$. The terms through
degree $n$ agree exactly with those of the original product by
the definition of the logarithm. The distance between the two
real maps is therefore $O(\exp(-c k\log k))$. The complex circle estimate only
uses the polynomial, so it needs no extension of the Gevrey flow.

Returning to $P$, taking inverses and composing cost at most
$C q^{-C_{m_0}}$ for the prescribed fixed order. In fact, \eqref{eq:radialchange} gives
$|P_f'|\asymp\frac{1}{V},\ |Y_f'|\asymp V$. In returning from $y$ to $P$, the factor $\Delta^{-1}$ and all
the required fixed derivatives are bounded by fixed inverse powers
of $q$. The flows and their inverses have uniform bounds of each
fixed order in $(x,y)$. Thus the error is still bounded by any
prescribed power $q^{M_0}$.

In one actual step $Y_0$ changes by
$O(q k^C)=o(S_*)$. For the difference $Y_f-Y_0$, formula \eqref{eq:radialchange} gives
\[
 Y_f(P)-Y_0(P)=-V\int_{-\infty}^{Y_f(P)}a(t)\dd t .
\]
The support has length $O(S_*)$, giving the bound $O(V S_* q^{\eta_c})=o(S_*)$.
Outside the enlarged strips the two Hamiltonians differ only by
constants and the radial shear is the identity. This proves \eqref{eq:Kcap}
and the support assertion.

\subsection{Time-density cancellation and iterative correction}

Fix $x,e$ and set $z=\frac{e+S(x)}{\Delta}$. To solve \eqref{eq:modham} write
\[
                y+M_f(x,y)=z,\qquad y=z+b_f(x,z).
\]
By \eqref{eq:markedM} we have $\partial_y M_f=o(1)$, so the inverse is single-valued and
$\widehat H_P<0$. In the variable $z$ we write $P=P_f(\Delta y)$. Subtracting $\frac{1}{V}$
from the time density gives exactly
\begin{equation}\label{eq:timeN}
 \begin{aligned}
  W_f(x,z)&=\left(\frac{1}{V}+u(z+b_f)\right)(1+\partial_z b_f)-\frac{1}{V}\\
          &=u(z)-\frac{1}{V}\partial_z M_f^{(1)}(x,z)+N_f(x,z).
 \end{aligned}
\end{equation}

Enlarge $B$ by a fixed factor and retain $r-n-O(1)$ derivatives.
In the two norms above, with $z$ in place of $y$, we have
\begin{equation}\label{eq:nonlintime}
 \begin{aligned}
    \|N_f\|&\le C a_1^2,& [N_f]&\le C a_1 b_1,\\
    \|\delta N_f\|&\le C a_1 a_d,&
         [\delta N_f]&\le C(a_1 b_d+b_1 a_d).
 \end{aligned}
\end{equation}
Indeed, from $b_f=-M_f(x,z+b_f)$ and \eqref{eq:markedM} we obtain
$\|b_f\|\le C\mu_c V a_1,\ [b_f]\le C\mu_c V b_1$. The identity
\[
 b_f+M_f^{(1)}(x,z)
     =-M_f^{(\ge2)}(x,z)
            -b_f\int_0^1\partial_z M_f(x,z+t b_f)\dd t
\]
bounds the norm of the left-hand side by $C\mu_c V a_1^2$ and the norm with
a $z$ derivative by $C\mu_c V a_1b_1$. Differentiate this identity once in
$z$ and expand $u(z+b_f)-u(z)$ by the integral formula above. This gives
the first line of \eqref{eq:nonlintime}. Division by $V$ applies only to terms
which already contain the factor $V$.

For differences of two inputs, variation in the inverse equation gives
\[
     \dot b_f(x,z)=-\frac{\dot M_f(x,z+b_f)}
                               {1+\partial_z M_f(x,z+b_f)}.
\]
The two bounds for $\dot b_f$ are therefore $C\mu_c V a_d$ and $C\mu_c V(b_d+b_1a_d)$, respectively.
Take differences in the two integral expansions just used and
apply the product rule to obtain the second line.
If $\Delta z$ is outside the support of $a$, the unique solution is $y=z$
and $W_f=N_f=0$ in a neighborhood of that point.

Now integrate \eqref{eq:timeN} over a full angular period. The second term
has integral zero. Each bracket term linear in $u$ has precisely
one occurrence of the radial field. The linear part of the
innermost two-letter term \eqref{eq:innerbracket} along $z=\frac{e+S(x)}{\Delta}$ is
\[
                 \pm t_0 V^2\frac{\dd}{\dd x}\int_0^{z(x)}u(t)\dd t.
\]
Every outer letter is the value at $u=0$ of $A_0$ and acts on this
arc as $-t_0 V\frac{\dd}{\dd x}$. Thus each term of $M_f^{(1)}$ is a total derivative of a
periodic function. Write $\partial_z$ as $\Delta\partial_e$ and take the energy
derivative outside the integral. This proves the cancellation.

We use this identity before separating the angular intervals near
the extrema. For arcs defined in pieces at the same energy and
with the same angular projection and endpoints, the integral over
the intervals actually traversed gives the same result whenever
they contain all nonzero contributions.

\begin{proof}[Proof of Proposition~\ref{prop:discretetime}]
Write the contribution of the last term in \eqref{eq:timeN} from the two
angular regions near the extrema as
\[
              \mathcal N(a)(e)=\int_{\T_1}\chi(x)
                         N_f\left(x,\frac{e+S(x)}{\Delta}\right)\dd x .
\]
In the norms for the dimensionless energy $\frac{e}{\Delta}$ this satisfies the
same bounds as \eqref{eq:nonlintime}, since energy differentiation does not act
on $\chi$. By the support property the operator adds at most one
further center, shifted by $S_*$ in the negative direction, and
increases the radii by at most $2l_*$. Starting with $a^{(0)}=0$, set
\begin{equation}\label{eq:raditer}
   r_i=g_*-A_e a^{(i)}-\mathcal N(a^{(i)}),\qquad
                      a^{(i+1)}=a^{(i)}+L_1 r_i .
\end{equation}
At each step, with the same truncation order $n$, recompute $M_f$.
We still allow the integral of the input to be nonzero.
By \eqref{eq:timeinverse} and \eqref{eq:nonlintime},
\[
        r_{i+1}=(\Id-A_e L_1)r_i+
                           \mathcal N(a^{(i)})-\mathcal N(a^{(i+1)}).
\]
If the bounds for $r_i$ in the two norms are $a_1\epsilon_i,b_1\epsilon_i$,
those for $r_{i+1}$ are at most $a_1\epsilon_{i+1},b_1\epsilon_{i+1}$, where
\[
 \epsilon_{i+1}=C\bigl(3^{-n_2}+q^{\frac{d_1}{3}}+a_1\bigr)\epsilon_i
                        \le q^\vartheta\epsilon_i,
 \qquad \vartheta=\frac{1}{2}\min\left\{\frac{d_1}{3},\eta_c\right\}.
\]

Each iteration increases $B$ by at most a fixed factor and
costs at most $n+O(1)$ derivatives. Fix $M_1>m_0+M_0+10$ and choose a
fixed number of iterations $i_0$ with $i_0\vartheta>M_1$.
Work backwards to choose an initial order $r\le C_* k$ leaving at least
$3n+m_0+10$ derivatives at the end. This is possible by \eqref{eq:singularnorm}.
Choose the constants in \eqref{eq:twoGnorm} large enough to absorb twice
the bound for $L_1$ applied to the initial residual. The geometric decay
of $\epsilon_i$ then ensures inductively that all the functions $a^{(i)}$
satisfy \eqref{eq:twoGnorm}. Returning to the physical energy variable,
we obtain for $r_{i_0}$ a bound in $C^{m_0}$ of order $O(q^{M_0+2})$.

Each residual update adds at most one center, since the shifts in $A_e$
and $\mathcal N$ lie within $2l_*$ of $0$ or $S_*$. There are at most
$i_0+1$ centers and the radius of each neighborhood is
$O(q^{\epsilon_c}+i_0(n_2+1)l_*)=o(S_*)$, which fits into the strips in \eqref{eq:thinstrips}. By \eqref{eq:middleangles} the combined contribution of $u$ and $N_f$
on the remaining angular intervals has physical $C^{m_0}$ norm at
most $2q^{\frac{\eta_c}{2}}$. For $N_f$ this uses only angular derivatives at fixed $z$.

Take a fixed Gevrey function $\xi_4$ supported in $(-0.52,-0.48)$ with integral
one and Gevrey order at most $1.04$. Set
\[
         a(Y)=a^{(i_0)}(Y)-\frac{\int_\R a^{(i_0)}}{S_*}
                                          \xi_4\left(\frac{Y}{S_*}\right).
\]
Then $\int_\R a=0$. The extra term is $O(q^{\eta_c})$ in order zero. For derivatives
in $\frac{Y}{\Delta}$ of positive order there is an extra factor $(\frac{\Delta}{S_*})^j$, so \eqref{eq:twoGnorm}
still holds. Its distance from every other strip is at least $c S_*$.
Formulas \eqref{eq:scaledfields}, \eqref{eq:innerbracket} and \eqref{eq:timeN}, at given numerical values of $y,z$,
involve only $u$ and its derivatives. The inverse is the identity
off the support. Thus the new term does not change the time
density on the other strips.

For the added term alone replace the scale $\Delta$ by $S_*$.
The size of the fields is now $O(t_0 V)$. In the variable $\frac{Y}{S_*}$
the same estimates apply with input norm $O(q^{\eta_c})$. Although the scale
in the scalar Hamiltonian has changed, we use exactly the same
truncation of Lie brackets in the physical variables. The extra
time therefore has physical $C^{m_0}$ norm bounded by $C k^C q^{\eta_c}$.
Adding the errors gives the stated bound on $r_*$. Its support
follows from $0\le S\le S_*$ and \eqref{eq:thinstrips}. We may allow for two extra centers
when fixing $J_0$ in advance.

It remains to verify the radial estimates. The zero integral makes
$R_f$ vanish beyond the two outermost ends of the strips.
Since $V\sim k^{-0.90}$, we have $(J_0+2)\frac{S_*}{V}\to0$, and the support is compactly contained
in $0.64<P<0.76$. In radians the angle is
\[
          t_f(P)=\omega_0 t_0 R_f'(P)
                      =\omega_0 t_0 V^2\frac{a(Y_f(P))}{1+Va(Y_f(P))}.
\]
By \eqref{eq:twoGnorm},
\begin{align*}
      \|t_f'\|_\infty &\le C q V^3 k^{1.4}\Delta^{-\frac{1}{2}},\\
      \|t_f''\|_\infty&\le C q V^4 k^{1.4}\Delta^{-\frac{3}{2}}.
\end{align*}

The term involving $a'^2$ has the additional factor $O(k^{1.4}\sqrt\Delta)$ compared
with the second bound. Since the support stays away from the two
endpoints, the Abel formula in \eqref{eq:disks} expresses $\partial_{u_0}Q_{t_f}$ by the
convolution of a first derivative with the inverse square root
kernel. For distances less than $r$ the integral is bounded by
$C\sqrt r\|t_f''\|_\infty$. On the remaining interval integration by parts gives the
bound $C r^{-\frac{1}{2}}\|t_f'\|_\infty$. Taking $r=\min(1,\frac{\|t_f'\|_\infty}{\|t_f''\|_\infty})$ for a nonzero function and treating the
zero function separately, we obtain
\[
 \|\partial_{u_0}Q_{t_f}\|_\infty
 \le C\left(\|t_f'\|_\infty+
             \sqrt{\|t_f'\|_\infty\|t_f''\|_\infty}\right)
 \le C q V^{\frac{7}{2}}k^{1.4}\Delta^{-1}
              =O(k^{-0.75}) .
\]
The angle $t_f$ itself is also uniformly bounded.
This verifies the requirements on the positive disk.
Throughout, one discrete step takes time $t_0=\frac{q}{2}$, while the time
difference is integrated over the full energy arc.
\end{proof}

\section{Ray integrals on a rotationally symmetric plane}\label{sec:rays}

To change the scattering map of the positive disk, we solve two linear
problems. In the first we prescribe the integrals only on rays that stay
a positive distance from the pole. We use this result for the leading terms,
which have finitely many angular Fourier modes. For the smaller remainder
we prescribe the integrals on all rays simultaneously.
In this section and Section~\ref{sec:scattering}, $D$ denotes the radial coefficient
of a metric on the plane. We resume the notation for the annulus
in Section~\ref{sec:sharpening}. The radial variable is $\varrho=\frac{r}{q}$ and the
longitude is $\theta$. The metric and its ray transform are
\[
      g_D=D(\varrho)^2\dd\varrho^2+\varrho^2\dd\theta^2,
      \qquad I_D f=\int_{\rm ray} f\,\dd t ,
\]
where $t$ is arclength. Let $\phi$ be the oriented angle from the outward
radial direction to the velocity in the orthonormal frame. The signed angular
momentum is $v=\varrho\sin\phi$.
Label a ray by $(\chi,v)$, where the turning point has complex coordinate
$v e^{\ii\chi}$. In particular, for $v<0$ its longitude is $\chi+\pi$.
Reversing the ray acts on the labels by
\[
                         \Rmap(\chi,v)=(\chi+\pi,-v).
\]
For $v=0$ the velocity at the pole makes angle $\chi+\frac{\pi}{2}$
with the first coordinate axis. The derivative estimates below hold to
each prescribed finite order, allowing $D$ to vary with $k$.

\subsection{Prescribing integrals on exterior rays}

\begin{lemma}\label{lem:ring}
Let $0<r_a<r_d<r_b$ lie in a fixed compact subinterval of the positive
half-line, with successive gaps bounded below by a fixed negative power of $k$.
Suppose $c\le D\le C$ and $\|D\|_{C^j}\le C_j k^{C_j}$ on
$r_a\le\varrho\le r_b$. Let $G(\chi,v)$ be smooth, real, even under
$\Rmap$ and of angular degree at most $J$. Suppose it vanishes for
$|v|>v_2$, where $r_b-v_2$ is bounded below by a fixed negative power of $k$.
Then there is a smooth real function $f$ of angular degree at most $J$,
depending linearly on the data and supported in $r_a<\varrho\le v_2$, such that
\[
    I_D f=G\quad (r_d\le |v|\le r_b),\qquad
   \|f\|_{C^j}\le C_j k^{C_j} e^{C_j J}\|G\|_{C^{l_j}} .
\]
The integral is taken over the part of the ray inside the outer circle.
The constants $l_j,C_j$ are independent of $J,k$.
\end{lemma}

\begin{proof}
We may assume $v_2>r_d$, since otherwise the zero function suffices.
First multiply the data by a cutoff even in $v$, making them vanish
for $|v|\le\frac{r_a+r_d}{2}$ and leaving them unchanged for $|v|\ge r_d$.
With $y=\log\frac{r_b}{\varrho}$ the geodesic vector field $X$ satisfies
\[
       \varrho D X=Z=-\cos\phi\,\partial_y+
                          \sin\phi(D\partial_\theta-\partial_\phi).
\]
We seek a function $U$ odd in the velocity such that $ZU$ has only vertical
mode zero and, at $y=0$,
\[
             U=\frac{1}{2}\sgn(\cos\phi)\,G(\chi,v).
\]
On each of the incoming and outgoing branches at the outer circle,
the sign convention and the angular displacement over half the ray,
\[
      \int_{|v|}^{r_b}\frac{|v|D(\varrho)}{\varrho\sqrt{\varrho^2-v^2}}\dd\varrho
       =\int_0^{\arccos(\frac{|v|}{r_b})}D\left(\frac{|v|}{\cos t}\right)\dd t
\]
show that $\chi-\theta$ depends only on $v$ and the branch.
On the support of the data its derivatives of each fixed order are bounded
by a fixed power of $k$. Since $G$ vanishes near both the tangential and
the radial directions, the initial value is smooth.

Fix a horizontal mode $e^{\ii n\theta}$ with coefficient $U_n$, and denote the coefficient
of vertical mode $2j+1$ by $(-1)^j v_j(y)$ for $j\ge0$.
The vanishing of mode $2j+2$ of $ZU$ is equivalent to
\begin{equation}\label{eq:vrmode}
      d_j'=a_jv_j+a_{j+1}v_{j+1},\qquad
      d_j=v_j-v_{j+1},\qquad a_j=nD-2j-1 .
\end{equation}
The substitution $\phi\mapsto-\phi,\ n\mapsto-n$ gives the same equations
for the negative odd modes. First truncate to $0\le j\le H_1$,
set $v_{H_1+1}=0$ and prescribe the corresponding modes of the initial
value. Summing \eqref{eq:vrmode} gives the finite triangular system
\[
                     v_j'=a_jv_j+2\sum_{h>j}a_h v_h .
\]

Let $L=\lceil20(1+C|n|)\rceil$ and $H_1>L$. For any nonnegative integer $b_1$
put
\[
      w_j=2^{\min(j,L)}(1+j)^{2b_1+2},\qquad
                   E=\sum_{j=0}^{H_1}w_j|v_j|^2 .
\]
Split $E=E_<+E_\ge$ at $j=L$. For $j\ge L$ put $c_j=-a_j\ge j+1$,
$T_j=\sum_{h=j}^{H_1}c_h v_h$ and $\beta_j=\frac{w_j}{c_j}$.
Since $c_{j+1}=c_j+2$ and $\frac{w_{j+1}}{w_j}\ge1+\frac{2}{j+1}$,
$\beta_j$ is nondecreasing. The triangular system gives
\begin{align*}
 \frac{1}{2} E_\ge'&=-\sum_{j=L}^{H_1}\beta_j(|T_j|^2-|T_{j+1}|^2)\\
 &=-\beta_L|T_L|^2-\sum_{j>L}(\beta_j-\beta_{j-1})|T_j|^2.
\end{align*}
In the lower block $j<L$ we have $|a_j|\le CL$ and, for $j<h<L$,
$\sqrt{\frac{w_j}{w_h}}\le2^{-\frac{h-j}{2}}$. Convolution with this summable
sequence bounds the terms internal to the lower block in $\frac{1}{2} E_<'$
by $CL E_<$. Its coupling to the upper block is bounded by
\[
 2|T_L|\left|\sum_{j<L}w_j\bar v_j\right|
 \le 2|T_L|\sqrt{w_L E_<}
 \le \beta_L|T_L|^2+c_L E_<,
\]
where $\sum_{j<L}w_j\le w_L$. Thus $E'\le CL E$, uniformly in the
truncation order. Since $y$ varies over a bounded interval and the
initial energy is bounded by $C_{b_1}2^L$ times the squared vertical $H^{b_1+1}$
norm of the initial data, Gr\"onwall's inequality gives
\[
 (1+j)^{b_1+1}|v_j(y)|\le E(y)^{\frac{1}{2}}
       \le C_{b_1}e^{C(1+|n|)}\|U_n(0,\cdot)\|_{H^{b_1+1}}.
\]
Consequently each fixed number of $y$-derivatives still allows decay in $j$
of any prescribed power. Each differentiation costs only a fixed number
of extra derivatives of the initial data and fixed powers of $k,1+|n|$.
Pass to a subsequence converging smoothly in each mode.
The tail bounds allow termwise differentiation of all the series.
The energy estimate applies directly to rapidly decreasing infinite sequences,
so the limit is unique and depends linearly on the initial data.
Combine the positive and negative modes, sum over horizontal modes and
set $f=XU$. This function is independent of direction and satisfies the
claimed estimates. The difference of the boundary values gives its ray
integral.

On $\varrho>v_2$, the function $\frac{1}{2}\sgn(\cos\phi)G(\chi,v)$
is invariant under the flow, has the given initial value and vanishes
near tangency. By uniqueness, $f=0$ there. Finally cut $f$ off smoothly
between $r_a$ and $r_d$, making it zero near the inner boundary.
This leaves the required integrals unchanged and costs at most a fixed
power of $k$ at each fixed order. Reality follows by uniqueness, or by
taking the real part.
\end{proof}

\subsection{Prescribing integrals on all rays and the directional average}

Now take a radial metric on the whole plane.
Assume that $D$ is smooth and even at zero, $D(0)=1$,
$1\le D\le\ell_\infty$, $D'\ge0$ and $D=\ell_\infty$ for $\varrho\ge1$,
where $\ell_\infty$ is fixed. We still require $\|D\|_{C^j}\le C_j k^{C_j}$.
Suppose that the curvature is bounded below by a fixed $c>0$
on a fixed small disk about the pole.
Choose a rotationally symmetric auxiliary metric $h_c$ independent of $k$
and equal to $\dd x^2+\dd\theta^2$ for $\varrho\ge2$, where $x=\log\varrho$.
Write $w=\sqrt{1+\varrho^2}$ and $\dd A_{g_D}=J_c\dd A_{h_c}$.
On the cylinder of ray labels, choose a smooth positive even function $a_1(v)$
equal to one for $|v|\le1$ and to $|v|$ for $|v|\ge2$. Use
\[
   \eta(0)=0,\qquad \dd\eta=\frac{\dd v}{a_1(v)},\qquad
   \dd\nu_c=\dd\chi\,\dd\eta,\qquad
                    \langle v\rangle=\sqrt{1+v^2}.
\]
We denote by $H^\infty$ the intersection of the Sobolev spaces of all
nonnegative integral orders.

\begin{proposition}\label{prop:coneinverse}
Let $D$ satisfy the assumptions above and let $g_1$ be real and even under
$\Rmap$, with $\langle v\rangle\langle\eta\rangle g_1\in H^\infty(\nu_c)$,
where $\langle\eta\rangle=\sqrt{1+\eta^2}$.
There is a smooth real function $f$, linear in $g_1$, such that
\begin{equation}\label{eq:coneinverse}
  I_D f=g_1,\qquad
  \|w^2 f\|_{H^j(h_c)}
          \le C_j k^{C_j}\|\langle v\rangle\langle\eta\rangle g_1\|_{H^{l_j}(\nu_c)}
                    \quad (j\ge0)
\end{equation}
for each nonnegative integer $j$ and some fixed $l_j$ depending on the order.
\end{proposition}

The difference $l_j-j$ need not be bounded independently of $j$.
We use this linear inversion only at the given radial metric.

Let $W$ be a compactly supported smooth even function of the ray labels.
Extend it along the rays to a function $U$. Denote its directional average
by $TW$ and put $Z(W)=\|TW\|_{H^1(h_c)}$.
In the outward radial frame write $\zeta=\varrho\cos\phi$.
Identifying the base point with a complex number, we have
\begin{equation}\label{eq:raycoor}
 \begin{aligned}
 \varrho^2&=v^2+\zeta^2,\qquad
      t=\int_0^\zeta D(\sqrt{v^2+b^2})\,\dd b,\\
 \varrho e^{\ii\theta}
    &=e^{\ii\chi}(v+\ii\zeta)
       \exp\left(\ii v\int_0^\zeta\frac{D(\sqrt{v^2+b^2})-1}{v^2+b^2}\,\dd b\right).
 \end{aligned}
\end{equation}
These formulas follow from $\frac{\dd t}{\dd\zeta}=D$ and
$\frac{\dd\theta}{\dd\zeta}=\frac{vD}{\varrho^2}$.
In the frame obtained by orthonormalizing the Cartesian frame by the
positive radial operator, the velocity angle is $\chi+\frac{\pi}{2}$
plus the phase in the exponential. Conversely, $\zeta,v$ are the scalar
product and the oriented area of the position vector and the vector of
velocity components in this frame. The velocity angle then determines $\chi$.
The integral Taylor remainder for $\frac{D(\varrho)-1}{\varrho^2}$ gives
bounds polynomial in $k$ for derivatives of each fixed order of both coordinate
changes on compact sets, even near the pole.

Let $\theta_+$ be the limiting position angle at forward infinity.
Then $\theta_+=\chi+b_+(v)$, where $b_+$ is obtained by taking
$\zeta\to+\infty$ in \eqref{eq:raycoor}.
On compact momentum intervals the tail integral can be differentiated
to any fixed order. On each component of $|v|>1$ the function $b_+$ is constant.

Write $W_+(\theta_+,v)=W(\chi,v)$ and use a hat for the Fourier transform
in $v$ with kernel $e^{-\ii v\xi}$. We claim that
\begin{equation}\label{eq:posweight}
 \int |\xi|\,|\widehat{W_+}(\theta,\xi)|^2\dd\theta\,\dd\xi
       +\int_{|v|\le c_1}|W_+|^2\dd\theta\,\dd v\le C Z(W)^2
\end{equation}
for some fixed $c_1>0$.
Let $V=\partial_\phi$, $H_1=[V,X]$ and $\eta_\pm=\frac{X\mp\ii H_1}{2}$.
With respect to
\[
          \dd\mu=\frac{\dd A_{g_D}\,\dd\phi}{2\pi}
                  =\frac{\dd\chi\,\dd v\,\dd t}{2\pi}
\]
we have $\eta_\pm^*=-\eta_\mp$ and $[\eta_+,\eta_-]=\frac{\ii}{2}K_{g_D} V$.
The volume identity follows from the Jacobian of
$(\varrho,\phi)\mapsto(v,\zeta)$ and \eqref{eq:raycoor}.
Write $U_j$ for the $j$th vertical mode of $U$.
All odd modes vanish, and $XU=0$ gives $\eta_- U_{2j}=-\eta_+ U_{2j-2}$.
Successive integrations by parts give
\begin{equation}\label{eq:rayenergy}
    \|\eta_+TW\|_{L^2(\mu)}^2
      =\sum_{i=1}^j i\int K_{g_D}|U_{2i}|^2\dd\mu+
                      \|\eta_+ U_{2j}\|_{L^2(\mu)}^2 .
\end{equation}
For the negative modes we interchange the two signs.
For each fixed mode the function is $O(\varrho^{-1})$ at infinity and
its first derivatives in the physical orthonormal frame are $O_j(\varrho^{-2})$,
as the formula below shows. We may therefore insert a cutoff before integrating
by parts and let the boundary terms tend to zero.
The Dirichlet integrals of the two metrics are uniformly comparable.
On the small disk the curvature lower bound and \eqref{eq:rayenergy}
control the sum over all nonzero modes, and $Z(W)$ controls the zero mode.
With the constant chosen sufficiently small, each ray with
$|v|\le c_1$ spends at least
a fixed positive time in this disk. This proves the small momentum estimate
in \eqref{eq:posweight}.

For even $j$ and sufficiently large $\varrho$, write
$U_j=u_j(\varrho,\theta)e^{\ii j\phi}$. By reversal it suffices to integrate
over the outward semicircle, giving
\[
 u_j=\frac{1}{\pi}\int
 W_+\left(\theta+\ell_\infty\arcsin\frac{v}{\varrho},v\right)
 \frac{\exp(-\ii j\arcsin\frac{v}{\varrho})}{\sqrt{\varrho^2-v^2}}\,\dd v .
\]
As $j\to\infty$ through positive even integers, take $\varrho=\frac{j}{\xi}$.
Uniformly on compact subintervals of $0<\xi<\infty$ we obtain
\[
   \varrho u_j\longrightarrow\frac{1}{\pi}\widehat{W_+}(\theta,\xi),\qquad
       \varrho|\partial_\varrho u_j|+|\partial_\theta u_j|=O(\varrho^{-1}).
\]
Substitute these estimates into
\[
 \eta_+ U_j=\frac{e^{\ii(j+1)\phi}}{2}
   \left(\frac{1}{\ell_\infty}\partial_\varrho
            -\frac{\ii}{\varrho}\partial_\theta-\frac{j}{\ell_\infty\varrho}\right)u_j ,
\]
and use the area element $\ell_\infty\varrho\,\dd\varrho\,\dd\theta$.
Restricting first to such compact intervals and then exhausting the positive
half-line yields
\[
 \liminf_{j\to+\infty,\ 2\mid j}\|\eta_+ U_j\|_{L^2(\mu)}^2
     \ge \frac{1}{4\pi^2\ell_\infty}\int_0^\infty
                 \xi|\widehat{W_+}(\theta,\xi)|^2\dd\xi\,\dd\theta .
\]
Negative even modes give the other half-line. Since the curvature is
everywhere nonnegative, \eqref{eq:rayenergy} proves \eqref{eq:posweight}.

Suppose now that $W$ has just one horizontal mode $n$. We use $C_{\rm p}$
for bounds of the form $C_j k^{C_j}(1+|n|)^{C_j}$, where $j$ stands
for any prescribed finite order. The bound $C_{\rm p}$ may change from
line to line and is independent of the position of the cutoff at infinity,
the upper frequency cutoff and the regularization parameter below.
Set $\omega_1=\langle\eta\rangle^{-1}$.
It follows from \eqref{eq:posweight} that
\begin{equation}\label{eq:negweight}
  \|\omega_1 W\|_{L^2(\nu_c)}\le C Z(W),\qquad
  \|\omega_1 W\|_{H^{\frac{1}{2}}(\nu_c)}\le C_{\rm p} Z(W).
\end{equation}
Indeed, by Plancherel's formula and
$\int_\R |e^{\ii b\xi}-1|^2\frac{\dd b}{b^2}=C|\xi|$,
the first term in \eqref{eq:posweight} controls the difference integral
of order one half in $v$. For $|\eta-\eta'|\le1$ the measures
$\frac{\dd v\,\dd v'}{|v-v'|^2}$ and
$\frac{\dd\eta\,\dd\eta'}{|\eta-\eta'|^2}$ are comparable.
Divide the $\eta$-axis into short intervals of equal length. Take each
adjacent pair to have total length less than one, and interval zero to lie
in $|v|\le c_1$. Write $m_i$ for the mean on interval $i$, viewed as a function of $\theta$.
The sum of the squared $L^2(\dd\theta)$ differences of adjacent means,
the squared norm of $m_0$, and the sum of the integrated squared deviations
from the means are bounded by $C Z(W)^2$. On the positive half-line the
discrete Hardy inequality gives
\[
 \sum_{i\ge0}\frac{\|m_i\|^2}{(1+i)^2}
     \le C\left(\|m_0\|^2+\sum_{i\ge0}\|m_{i+1}-m_i\|^2\right).
\]
Indeed, put $d_0=m_0$ and $d_i=m_i-m_{i-1}$ for $i\ge1$.
Weighted Cauchy--Schwarz gives
$\|m_i\|^2\le 2\sqrt{1+i}\sum_{h=0}^i\sqrt{1+h}\|d_h\|^2$;
summing after division by $(1+i)^2$ proves the inequality.
The negative half-line is identical. Since $\omega_1\asymp (1+|i|)^{-1}$
on interval $i$, this proves the weighted $L^2$ bound.

The bounded logarithmic derivative of the weight gives the estimate for
nearby differences after multiplication. The weighted zeroth order bound
controls the remaining differences. Passing from $W_+$ back to $W$
introduces a phase factor whose first derivative is at most $C_{\rm p}$,
and differentiation in the angle merely multiplies by $\ii n$.
This proves \eqref{eq:negweight}.

\subsection{Differentiation at infinity and on compact sets}

Write $\mathcal D_\eta=\partial_\eta$ and keep the horizontal mode fixed.
First,
\begin{equation}\label{eq:avgupper}
                         Z(W)\le C_{\rm p}\|W\|_{H^1(\nu_c)} .
\end{equation}
On a compact set, differentiate the directional average, use
\eqref{eq:raycoor} and Cauchy--Schwarz, and apply the uniform upper bound
for the time a ray spends in a fixed disk.
For $\varrho\ge4$ we have
\begin{equation}\label{eq:endaverage}
 TW(e^x,\theta)=\frac{1}{\pi}\int_{-\frac{\pi}{2}}^{\frac{\pi}{2}}
             W_+(\theta+\ell_\infty\phi,e^x\sin\phi)\dd\phi .
\end{equation}
Use a smooth partition into parts supported in $|v|\ge2$ and $|v|\le3$.
In the first part, $\eta$ equals $\pm(x+\log|\sin\phi|)$ plus a constant
on the respective branches. Translation is isometric in $L^2$, so the
integral triangle inequality in \eqref{eq:endaverage} gives the estimate.
In the second part change from $\phi$ back to $v$.
Any prescribed number of $x$-derivatives then acts only on a smooth kernel,
giving a bound of $C_{\rm p}e^{-x}$ times $\|W\|_{L^2}$ on the compact band.

For even $j\ge2$ and each fixed $l$, we also have
\begin{equation}\label{eq:rayend}
 \|T\mathcal D_\eta^j W-\partial_x^j TW\|_{H^l(x>\log4)}
                                \le C_{\rm p} Z(W).
\end{equation}
At fixed $\phi$, applying $\partial_x^j$ to the integrand amounts to applying
$(v\partial_v)^j$. On $|v|\ge2$ this agrees with $\mathcal D_\eta^j$
because $j$ is even, and $b_+$ is constant on each of the two ends.
The difference thus involves only operators of order at most $j$
supported in $|v|\le2$, with polynomially bounded coefficients.
Change back to $v$ and integrate all momentum derivatives by parts onto
the smooth kernel and coefficients. There is no boundary term at $v=0$
since we use the full signed coordinate. The resulting coefficients and
their $x$-derivatives still contain the factor $e^{-x}$, so
\eqref{eq:negweight} gives the claim.

Write $\mathcal A W=(TW,\dd TW)$, with the norm on the right taken in $h_c$.
Choose a smooth radial partition $\xi_c^2+\xi_e^2=1$ with $\xi_e$
supported in $\varrho>4$ and $\xi_c$ in $\varrho<8$.
Put $\mathcal A_c=\xi_c\mathcal A,\ N_c=\mathcal A_c^*\mathcal A_c$.
For $J_0=\{|v|\le12\}$ we claim that
\begin{align}
 \|\mathcal A W\|_{H^j(\varrho\le9)}
   &\le C_{\rm p}\|W\|_{H^{j+\frac{1}{2}}(J_0)} &&(j\ge0),\nonumber\\
 \|[\mathcal D_\eta^j,N_c]W\|_{H^{-\frac{1}{2}}}
   &\le C_{\rm p}\|W\|_{H^{j-\frac{1}{2}}(J_0)}
                             &&(j\ge2\text{ even}).\label{eq:raycompact}
\end{align}
In the compact band norms we may first insert an interior cutoff equal
to one on $|v|\le10$.

We prove these estimates by examining the kernel, to account in particular
for possible conjugate points. A compactly supported directional average
and its base derivatives of order one are finite sums of averages $T_b$
with smooth amplitudes acting on the label function and its first derivatives.
Taking $j$ further derivatives on the base requires at most $j+1$
label derivatives in all. For two such averages consider $T_b^*T_c$,
with labels $y=(\chi,\eta)$ and $y'$.
Fix the first ray. The variables of integration are time $t$ on this ray
and the relative angle $\psi$ of a second direction at the same point.
This second direction determines the second label.
Writing $P(v,\zeta)$ for the real phase in the exponential in
\eqref{eq:raycoor}, we have
\begin{align*}
 v'&=v\cos\psi+\zeta\sin\psi,\qquad
             \zeta'=\zeta\cos\psi-v\sin\psi,\\
 \chi'&=\chi+\psi+P(v,\zeta)-P(v',\zeta').
\end{align*}
Since $P_\zeta=v\frac{D(\varrho)-1}{\varrho^2}$,
\[
 \det\frac{\partial(\chi',v')}{\partial(\zeta,\psi)}
     =P_\zeta(v,\zeta)\zeta'-\sin\psi-P_\zeta(v',\zeta')\zeta
      =-D(\varrho)\sin\psi .
\]
In the coordinates $(t,\psi)$ and $(\chi',\eta')$ the Jacobian is
$-\frac{\sin\psi}{a_1(v')}$, also at the pole by continuity.
Away from $\psi$ equal to $0,\pi$, local changes of variables therefore
give smooth kernels.

Near $\psi=0$ take a local lift and write $y'-y=\psi B(y,t,\psi)$.
Dividing the Jacobian by $\psi$ and passing to the limit shows that
$B,B_t$ are linearly independent at $\psi=0$.
On either side of zero in $\psi$ we can thus use the distance $|y'-y|$ and direction
$\frac{y'-y}{|y'-y|}$ as local coordinates all the way down to distance zero.
Near $\psi=\pi$ first reverse the second label.
Apart from smooth kernels, we have reduced the problem on each patch
to a kernel of the form
\[
          |y'-y|^{-1}
           b_0\left(y,|y'-y|,\frac{y'-y}{|y'-y|}\right)
\]
or its composition with reversal of the second label.

By \eqref{eq:raycoor}, all fixed-order derivatives of the coordinates
used here and the reciprocals of the lower bounds for the nonvanishing
determinants cost at most fixed powers of $k$.
More precisely, near $0,\pi$ the limiting determinants and first derivative
bounds give angular intervals of width a fixed negative power of $k$.
On the complement $|\sin\psi|$ has a lower bound of the same type.
At each center the inverse differential and the second derivative bound
give an inverse function neighborhood of radius a fixed negative power of $k$.
Time and position range over fixed compact sets. Thus the number of patches
and the derivatives of the cutoffs also have polynomial bounds.
This gives uniform estimates for the amplitudes regardless of any other
intersections of the two rays.

Decompose in the difference variable $y'-y$ at radii $2^{-h}$.
Derivatives in $y$ at fixed difference preserve the form of the kernel.
On each piece, integration by parts bounds its Fourier transform in
the difference variable by $C_{\rm p}2^{-h}(1+2^{-h}|\lambda|)^{-l}$
for any fixed positive integer $l$.
Summation and Fourier transformation in $y$ bound the kernel from frequency
$\lambda$ to frequency $\zeta_1$ by
\[
              C_{\rm p}\langle\zeta_1-\lambda\rangle^{-l}
                                    \langle\lambda\rangle^{-1}.
\]
Taking $l$ large and applying the convolution inequality gives a bound
from $H^s$ to $H^{s+1}$ for each fixed real $s$. Taking $c=b$ and
$s=-\frac{1}{2}$ gives
\[
 \|T_bW\|_{L^2}^2=\langle T_b^*T_bW,W\rangle
   \le \|T_b^*T_bW\|_{H^{\frac{1}{2}}}\|W\|_{H^{-\frac{1}{2}}}
   \le C_{\rm p}\|W\|_{H^{-\frac{1}{2}}}^2 .
\]
Applying this estimate to the averages with at most $j+1$ label derivatives
proves the first estimate in \eqref{eq:raycompact}.
In $N_c$ the kernel has at most one label derivative on each side.
Commuting with $\partial_\eta$ differentiates the coefficients at fixed
difference, so the commutator with its $j$th power costs at most
$j-1$ further derivatives. For the reversed kernel move reversal to the
far right first. Then $\mathcal D_\eta^j$ commutes with reversal since
$j$ is even. Hence the commutator is bounded from $H^{j-\frac{1}{2}}$ to
$H^{-\frac{1}{2}}$. This proves \eqref{eq:raycompact}.

\subsection{The variational equation and regularity}

\begin{proof}[Proof of Proposition~\ref{prop:coneinverse}]
Fix the horizontal mode $n$. Evenness under reversal means
$W_n(-\eta)=(-1)^n W_n(\eta)$. By \eqref{eq:avgupper} and approximation
by compactly supported functions, the norm estimates
\eqref{eq:negweight}--\eqref{eq:raycompact} apply to $W$ in the unweighted
space $H^\infty(\nu_c)$. Only these norm estimates are extended here.
We no longer use the pointwise decay obtained for compactly supported data.
Set $Z_j=Z(\mathcal D_\eta^j W)$ and
\[
            G=\frac{a_1(v)}{2\pi}g_1,\qquad
                   Y_j=\|\omega_1^{-1}G\|_{H^j(\nu_c)}.
\]
For now $g_1$ denotes its $n$th mode.
For even $j\ge2$, \eqref{eq:negweight} gives
\begin{align}
 \|\omega_1 W\|_{H^{j+\frac{1}{2}}}
        &\le C_{\rm p}(Z_0+Z_j),\nonumber\\
 \|W\|_{H^{j-\frac{1}{2}}(J_0)}
        &\le C_{\rm p}(\lambda_1 Z_j+
                       \lambda_1^{-C_j}Z_0)\qquad (0<\lambda_1<1).
                                                        \label{eq:rayinterp}
\end{align}
For the first inequality apply the weighted estimate of order one half to
$W,\mathcal D_\eta^j W$ and transfer the derivatives to the weighted function.
The logarithmic derivatives of the weight are bounded, so unweighted
interpolation absorbs the lower order terms. An angular derivative multiplies
by $\ii n$. On the compact set the weight is bounded below by a positive
constant, and another interpolation gives the second inequality.

Take the closed subspace with $\eta$-frequencies in $[-L,L]$ satisfying
the reversal condition. In this subspace, for $\delta_1>0$ solve
\begin{equation}\label{eq:varcone}
 \langle\mathcal A W,\mathcal A Z\rangle
       +\delta_1\langle W,Z\rangle_{H^1(\nu_c)}
                          =\langle G,Z\rangle_{L^2(\nu_c)}
\end{equation}
for every $Z$ in the same space. By \eqref{eq:avgupper} the left side
defines a Hilbert inner product equivalent to the $H^1$ inner product,
so the solution exists and is unique. Taking $Z=W$ and using
\eqref{eq:negweight} gives
\[
               Z_0+\sqrt{\delta_1}\|W\|_{H^1}\le C Y_0.
\]
The frequency bound puts all derivatives of the solution in the unweighted
space.

Take $Z=\mathcal D_\eta^{2j}W$ with $j\ge2$ even.
The regularizing term is $\delta_1\|\mathcal D_\eta^j W\|_{H^1}^2$.
Integrating by parts $j$ times on the right gives an absolute bound
$C_j Y_j Z_j$. The compact part of the left side is
\[
  \|\mathcal A_c\mathcal D_\eta^j W\|^2+
        \langle[\mathcal D_\eta^j,N_c]W,\mathcal D_\eta^j W\rangle .
\]
By \eqref{eq:raycompact}, \eqref{eq:rayinterp} and compact support of
the commutator, the absolute value of the second term is at most
\begin{equation}\label{eq:raycommcharge}
 C_{\rm p}(\lambda_1 Z_j+\lambda_1^{-C_j}Z_0)(Z_j+Z_0).
\end{equation}
On the exterior write $\mathcal A W$ as $(TW,\partial_x TW,\partial_\theta TW)$.
By \eqref{eq:rayend} the exterior term is
\[
        \langle \xi_e^2\mathcal A W,\partial_x^{2j}\mathcal A W\rangle
                                      +O(C_{\rm p}Z_0^2).
\]
After $j$ integrations by parts the leading term is
$\|\xi_e\partial_x^j\mathcal A W\|^2$.
By \eqref{eq:rayend} this differs from
$\|\xi_e\mathcal A\mathcal D_\eta^j W\|^2$ by at most
$C_{\rm p}Z_0(Z_j+Z_0)$. Each remaining term contains a derivative of
$\xi_e^2$, with at most $j-1$ derivatives of $\mathcal A W$ on one side
and at most $j$ on the other. These terms have compact support, so
\eqref{eq:raycompact} and \eqref{eq:rayinterp} again give
\eqref{eq:raycommcharge}. All derivatives used in these integrations by parts
on the exterior belong to $L^2$.

Take $\lambda_1$ to be the reciprocal of a sufficiently large polynomial
and then use the inequality for products to absorb the terms in $Z_j^2$.
Using \eqref{eq:raycompact} on the compact set and \eqref{eq:rayend}
outside, together with interpolation at the fixed angular mode, we get
\[
                  Z_j+\|TW\|_{H^{j+1}(h_c)}\le C_{\rm p}Y_j .
\]
Because the constants are independent of $L$ and $\delta_1$, we may pass
to the limit as $L\to\infty$ and $\delta_1\downarrow0$: any weak limit
$d_1$ of $TW$ in $H^1(h_c)$ lies in the closure of $T(H^1_{\rm even})$ in
the chosen mode, and since the regularizing term in \eqref{eq:varcone}
vanishes on test functions of bounded frequency support, density and
\eqref{eq:avgupper} yield
\[
               \langle d_1,TZ\rangle_{H^1(h_c)}
                         =\langle G,Z\rangle_{L^2(\nu_c)} .
\]
This identity determines $d_1$ uniquely in that closure, so the operator
is linear and weak lower semicontinuity preserves the higher-order bounds.
Summing over all angular modes---absorbing the polynomial factor
$(1+|n|)^{C_j}$ at each order into a fixed number of additional angular
derivatives of the data---gives the full solution $d_1$, which is real
whenever the prescribed data are real.

Set $f=J_c^{-1}(1-\Delta_{h_c})d_1$.
Since derivatives of $\frac{w^2}{J_c}$ of each fixed order are polynomially
bounded, we obtain the norm estimate in \eqref{eq:coneinverse}.
For every smooth compactly supported test function $Z$ even under reversal,
integration by parts and the volume formula in ray coordinates give
\[
 \frac{1}{2\pi}\int g_1\overline Z\,\dd\chi\,\dd v
       =\int f\,\overline{TZ}\,\dd A_{g_D}
       =\frac{1}{2\pi}\int I_Df\,\overline Z\,\dd\chi\,\dd v .
\]
Sobolev embedding on the cylindrical end bounds $f$ and its derivatives
in cylindrical coordinates by $O(w^{-2})$. This bound is uniformly integrable
at both ends of rays with labels in a compact band.
By \eqref{eq:raycoor}, or radial integration at infinity, the same integrable
bound holds after differentiation in the labels. Thus $I_D f$ is smooth
and even under reversal. The identity against test functions gives
$I_D f=g_1$.
\end{proof}

\section{Scattering and conformal deformation of the positive disk}\label{sec:scattering}

\subsection{The radial metric}

We first choose the principal rotation with a smooth transition and then
realize the nonradial deformation needed for \eqref{eq:twocolumn}.
Fix a smooth nondecreasing function $\xi_0$ equal to zero on
$(-\infty,0]$ and one on $[1,\infty)$, with strictly positive derivative
on $(0,1)$. For $0<l<t$ put
\begin{equation}\label{eq:mainprofile}
 \beta(t,l)=\frac{2\pi M}{t-l\int_0^1(1-\xi_0(b))\dd b},
 \qquad U_{t,l}'(v)=\beta(t,l)\xi_0\left(\frac{t-|v|}{l}\right),\quad
 U_{t,l}(0)=0 .
\end{equation}
The angle is exactly $2\pi M$ for $v\ge t$. In this section we use
\[
      d_0=d-\frac{1}{100k},\qquad U_o=U_{d_0,\frac{1}{k}} .
\]

Two further angular displacements are needed in the upper region.
Fix a smooth cutoff $\chi_{\rm top}(p)$ equal to zero for $p\le 0.89$
and one for $p\ge 0.95$. Let $R_f(p)$ be the smooth function supported in $0.64<p<0.76$
constructed in Proposition~\ref{prop:discretetime}, and extend
\[
          t_f(p)=\omega_0\frac{q}{2}R_f'(p)\qquad (p\ge0)
\]
by oddness. By Proposition~\ref{prop:discretetime}, $\|t_f\|_\infty\le C$ and
$\|\partial_{u_0} Q_{t_f}\|_\infty=o(1)$, where $Q_{t_f}$ is defined in
Section~\ref{sec:disks}.

On the positive side replace $h$ in \eqref{eq:hsecond} by
\[
 h(v)+\chi_{\rm top}(p)\left(\frac{q}{2}-\frac{1}{2K+1}\right)
                       +\frac{q}{2}R_f'(p),\qquad p=qv,
\]
and take the odd extension to negative momentum.
Continue to write $h(v)$ for the resulting angle and
$\Tmap_h(u,v)=(u+h(v),v)$ for the full second shear. In radians put
\[
       \tau(p)=U_o(v)+\omega_0 h(v),\qquad
              \Tmap_{\rm rad}(\sigma,p)=(\sigma+\tau(p),p).
\]
This gives $a=1+M+\frac{1}{4}\frac{2K}{2K+1}$ in \eqref{eq:disks}.
The support of the derivative of the rotation angle stays a fixed distance
from $|p|=1$. We can therefore fix the common collar and the order $m$
in Proposition~\ref{prop:smallmap} after choosing $M$ and before choosing $k$.

\begin{lemma}\label{lem:radial}
The radial metric just defined has strictly positive curvature everywhere.
On the positive disk put $\varrho=\frac{r}{q}$ and $A_o(\varrho)=A_+(q\varrho)$.
Take
\[
       0<\tau_1\le\frac{1}{10(m+10)},\qquad
       R_c=q^{-1+\tau_1},\qquad r_c=qR_c .
\]
There exist a coefficient $D$ satisfying the assumptions of
Proposition~\ref{prop:coneinverse} with $\ell_\infty=1+2M+\frac{1}{2}$
and a radial coefficient $D_q$ equal to $A_o$ on $\varrho\le4R_c$ and
to $D$ on $\varrho\ge5R_c$, such that
\begin{equation}\label{eq:Dq}
  0<c\le D_q\le C,\qquad
         \|D_q-D\|_{C^j(h_c)}\le C_j k^{C_j}q^{2\tau_1}.
\end{equation}
Divide the metric on the positive disk by $q^2$. Its curvature on
$\varrho\le 2R_c$ is at least $cq^2$. For $\beta_1=0.465$ or $0.575$,
this curvature is at least $k^{-C} q^{2\beta_1}$ on
$\varrho\le\frac{1}{2}+\beta_1\alpha$.
\end{lemma}

\begin{proof}
For an angle $U(v)$ whose derivative has fixed compact support,
the corresponding term in $Q_\tau(1-q^2\varrho^2)$ and its derivative are
\[
     \Lambda_U(\varrho)=\frac{1}{\pi}
       \int_\varrho^\infty\frac{w U'(w)}{\sqrt{w^2-\varrho^2}}\dd w,\qquad
    -\frac{\Lambda_U'(\varrho)}{\varrho}=\frac{1}{\pi}
       \int_\varrho^\infty\frac{-U''(w)}{\sqrt{w^2-\varrho^2}}\dd w .
\]
The second identity follows by integrating by parts before differentiating.
Taking $U=U_o+\omega_0(1-\bar f_0(\frac{1}{2}-v))$ on $v\ge0$, we have $U''\le0$.

Define
\[
               D(\varrho)=\ell_\infty-\Lambda_U(\varrho).
\]
Since $\Lambda_U(0)=2M+\frac{1}{2}$, we have $D(0)=1$, $D'\ge0$
and $D=\ell_\infty$ on $\varrho\ge1$.
The support of $U''$ lies in a fixed interval away from zero.
Using $w^2-\varrho^2$ as the integration variable gives even smoothness at
the pole and polynomial bounds for derivatives of each fixed order.
The negative of the second derivative of the second angle has mass bounded
below by a positive constant on $|w-\frac{1}{2}|\le\frac{1}{k}$.
Thus $\frac{D'(\varrho)}{\varrho}$ has a positive lower bound on a fixed
small disk.

Now include the small terms containing $q$ in \eqref{eq:hsecond}.
Where $A'$ varies, $\bar f_0''$ is much larger than $q$, so at least half
of the above density remains. The variation of $\kappa$ is confined to $v\in[0.30,0.40]$ and contributes
at most $Cq$ to the second integral for $\varrho\le 0.40$, which is absorbed
by the fixed positive mass.
If $\varrho\le\frac{1}{2}+\beta_1\alpha$, the density on the interval
\[
 w\in\frac{1}{2}+\beta_1\alpha+
                       \left[\frac{1}{k},\frac{2}{k}\right]
\]
is at least $c k q^{2\beta_1}$, giving the stronger lower bound.
For both choices of $\beta_1$ this interval lies on the side where $A'$
is already constant. The other two terms contribute $o(1)$ to the derivative
of $Q_\tau$ in the physical variable $u_0$. For the $\chi_{\rm top}$ term
this follows from the fixed cutoff and the amplitude $O(q)$.
Thus the strict bound for the background in Section~\ref{sec:disks}
persists. The full coefficient $A_+$ satisfies $\partial_{u_0}A_+\le -c u_0^{-\frac{3}{2}}$.
Off any fixed collar of the seam, monotonicity and the values on the
collar bound $A_+$ uniformly. Rescaling gives the lower bound $cq^2$
for the curvature. The stronger bounds from the density follow from
the formula $\frac{A_o'(\varrho)}{\varrho A_o(\varrho)^3}$.

Let $t_1$ denote the part of the angle whose derivative is supported
away from zero in physical momentum. On the positive half-line this
support is contained in $[0.60,0.98]$. For $r=q\varrho\le10r_c<0.60$,
\[
 Q_{t_1}(1-r^2)-Q_{t_1}(1)=
       \frac{1}{\pi}\int_{0.60}^{0.98}
                 \left(\frac{p}{\sqrt{p^2-r^2}}-1\right)t_1'(p)\dd p,
\]
by the substitution $t=1-p^2$ in the Abel formula.
Integrating by parts gives $O(r^2)$ with only $\|t_1\|_\infty$ on the
right, also after any fixed number of cylindrical derivatives.
For $\varrho\le2$ this is $\varrho^2$ times a smooth even coefficient
of order $O(q^2)$. Treat the background near the pole in the same way.
All constant terms cancel by $A_+(0)=D(0)=1$.
The small angular terms involving $q$ give $O_{C^j}(k^{C_j}q)$.
Thus $A_o-D$ satisfies the estimate in \eqref{eq:Dq} on
$\varrho\le10R_c$, as does the difference of the two metrics in Cartesian
coordinates near the pole. Cutting off $A_o-D$ smoothly as a function
of $\frac{\varrho}{R_c}$ and adding it to the radial background gives $D_q$.
\end{proof}

\subsection{The target map and cancellation of small denominators}

In the remainder of this section we deform the radial positive disk of
Lemma~\ref{lem:radial} so as to realize the target factor $\Tmap_o$ of
the return map through the incoming involution \eqref{eq:physicalinvolution}.
We first express the exact correction $D_b$ at the lower end in terms of
finitely many angular modes and a small remainder, then apply
Lemma~\ref{lem:ring} and Proposition~\ref{prop:coneinverse} on the
auxiliary plane, and finally absorb on the sphere all errors introduced by
truncating the planar construction.

We first calculate $D_b$ for $-1.20\alpha\le z\le-0.39\alpha,\ |s|\le 3C_0\rho$,
where we may use $f_0$ and $H$ without cutoffs. In terms multiplied by $q$,
temporarily replace $q$ by an independent variable $a_2$ while keeping
$k$ fixed. Write $b_z=e^{\lambda z}$ and $F_0=\Phi_{H_0}$ with $H_0$ from \eqref{eq:logH}.
By \eqref{eq:lowH} and \eqref{eq:localDb}, in this region
\[
 D_b(a_2)=\Phi_{-a_2 A} F_0^{-1}
                \Phi_{-\frac{a_2 A}{2}}\Phi_H\Phi_{\frac{a_2 A}{2}},
               \qquad D_b(0)=\Id.
\]
Let $J(a_2)$ be a Hamiltonian for the right logarithmic derivative in $a_2$,
$\partial_{a_2}D_b(a_2)\circ D_b(a_2)^{-1}$.
For each factor, compose the Hamiltonian of its right logarithmic derivative
with the inverse of the product to its left and sum the resulting functions.
For the term due to $\Phi_H$, the variation formula for the flow integrates
$\partial_{a_2}H$ along the inverse flow from time zero to time one.
We obtain
\begin{equation}\label{eq:J0var}
 J(0)=-\frac{A(z)+A(z+s-f_0(z))}{2}
       +\int_0^1 \left(A+\frac{b_z}{2k}\mathcal W\right)
                                      \circ\Phi_{H_0}^t(z,s)\,\dd t .
\end{equation}
Here $b_z$ in the integrand is also evaluated along the flow.

To justify simultaneous Taylor expansion in $a_2,b_z$ to any fixed order,
fix the initial value of $z$ and write the exponential in the field at $z'$
as $b' e^{\lambda(z'-z)}$, letting $b'$ range from zero to $b_z$.
Here $b_z\le q^{0.78}$. Allow slightly larger variations of order $O(\rho)$
in angle and $z$. By \eqref{eq:exph0}, each derivative in $b'$ costs
at most an additional factor $k^C e^{Ck\rho}$.
For $|a_2|\le q$ on this same domain the field differs from the free field
$(x,0)$ by a perturbation tending to zero with all fixed-order spatial
derivatives. Thus the orbits stay in the enlarged domain up to time one.
The variational equations bound all prescribed mixed derivatives by
$k^C e^{Ck\rho}=q^{-o(1)}$. The bound persists for any fixed number of
spatial derivatives after restoring $b'=b_z$.

To compute the linear term in \eqref{eq:J0var}, write $w_1=e^{\lambda s}-1$.
By Lemma~\ref{lem:logorbit},
\[
 z(t)=z+ts-\frac{b_z}{2k}
   \left(\frac{(1+w_1)(e^{\lambda ts}-1)}{w_1^2}
                              -\frac{t}{w_1}\right)+O(q^{-o(1)}b_z^2).
\]
Indeed, with $u_1=2ks$, the function $\exp(-2k(z(t)-z))$ is a linear
combination of $e^{\pm t\theta}$ with
$\cosh\theta=\cosh u_1+\frac{b_z e^{-u_1}}{2}$.
At $b_z=0$ it equals $e^{-tu_1}$. For $u_1\ne0$ the first-order
coefficient divided by $e^{-tu_1}$ is a linear combination of
$1,t,e^{2tu_1}$. Its values at $t=-1,0,1$ are $0,0,1$, respectively.
Solving for the coefficients gives the expression in parentheses.
At $s=0$ take the continuous limit.

Write $A_e=A(z+s)$, $B_e=B(z+s)$ and set
\[
   I_A=\int_0^1 A(z+ts)\dd t,\qquad
          L_C=\int_0^1 e^{\lambda ts} C(z+ts)\dd t .
\]
In $\int_0^1 A(z(t))\dd t$ the coefficient of $\frac{b_z}{2k}$ is
\begin{align*}
 &-\frac{1+w_1}{w_1^2}\left(L_{A'}-\int_0^1 A'(z+ts)\dd t\right)
                      +\frac{1}{w_1}\int_0^1 t A'(z+ts)\dd t\\
 &\hspace{25mm}=-\frac{A_e}{s}+
             \frac{(1+w_1)\lambda L_A}{w_1^2}-\frac{I_A}{s w_1}.
\end{align*}
The other integral contributes $L_{\mathcal W(\cdot,s)}$ to this coefficient.
By \eqref{eq:mixW} the terms containing $w_1^{-2}$ cancel exactly.
The identities
\[
    \lambda L_B+L_A=\frac{e^{\lambda s}B_e-B(z)}{s},\qquad
                             I_A=\frac{B_e-B(z)}{s},
\]
then cancel the terms containing $w_1^{-1}$. We obtain
\begin{equation}\label{eq:J11}
 \begin{aligned}
   J(0)&=J_{10}+\frac{b_z}{2k}J_{11}+O(q^{-o(1)}b_z^2),\\
   J_{10}&=I_A-\frac{A(z)+A_e}{2},\\
   J_{11}&=\frac{A'_e}{2}
       +\frac{B_e-L_B+\frac{e^{\lambda s}B_e-B(z)}{2}-sA_e}{s^2}.
 \end{aligned}
\end{equation}
The last numerator vanishes to second order at $s=0$. Represent the quotient
by the integral Taylor remainder of order two. All angular exponential
factors depending explicitly on $k$ are then entire.

Next set $J_{20}=\frac{1}{2}\partial_{a_2}J(0)$ at $b'=0$.
Use the product rule above with $F_0=S_{\rm lin},\ H=\frac{x^2}{2}+a_2 A$.
One derivative in $a_2$ at zero involves only fixed-order derivatives
of the potential, integrals along free straight lines and finite products
of these. Thus the Gevrey bounds of order $\nu$ have constants independent
of $k$. We must determine the two constants at the ends.
On the left, where $A(z)=z-b_{\rm lin}$ as in \eqref{eq:lowH}, the three shears and the intervening flow give
\begin{align*}
 J(a_2)={}&-A(z)-\frac{A(z+s-a_2)}{2}+\frac{A(z)}{2}\\
  &+\int_0^1 A\left(z+(1-t)s-a_2\left(1-\frac{3t}{2}+\frac{t^2}{2}\right)\right)\dd t
     =\frac{a_2}{12}.
\end{align*}
On the right, where $A=0$, the result is zero.
Henceforth subtract $\frac{1}{24}$ from $J_{20}$, giving zero on the left
and $-\frac{1}{24}$ on the right. This leaves the local Hamiltonian vector
field unchanged.

The first two derivatives of $D_b(a_2)$ and
$\Phi_{a_2J(0)+\frac{a_2^2}{2}\partial_{a_2}J(0)}$ at $a_2=0$ agree.
After restoring $a_2=q$, the discarded terms are
$O(q^{-o(1)}(q^3+q^2 b_z+q b_z^2))=O(q^{2.5-o(1)})$.
For $z\le-1.20\alpha$ direct comparison with the linear formula gives
$D_b-\Id=O(q^{2.4-o(1)})$, since $A$ is affine and $b_z\le q^{2.4}$.
For $z\ge-0.39\alpha$ in the small angular interval under consideration,
the whole trajectory stays in $z>-0.40\alpha$ up to time one, so $D_b=\Id$.

For $|s|\le 3C_0\rho$ the support of $J_{10}$ lies in
$[-0.46\alpha,-0.39\alpha]$. Outside this band $J_{20}$ takes the two constant
values just computed. Cut $J_{11}$ off to zero for $z\le-0.57\alpha$,
preserving its values for $z\ge-0.55\alpha$.
The omitted term, after multiplication by $\frac{q b_z}{2k}$,
is $O(q^{2.1-o(1)})$. The function already vanishes for $z\ge-0.39\alpha$.
Cut off the constant value of $J_{20}$ at the right end smoothly to zero
in $1.2\rho\le z\le1.4\rho$. With the same notation for the modified
functions, we have on $z_l\le z\le1.1\rho$ and $|s|\le2C_0\rho$
\begin{equation}\label{eq:lowpoly}
  D_b=\Phi_{\mathcal G}+O_{C^j}(q^{2.08}),\qquad
        \mathcal G=q J_{10}+\frac{q b_z}{2k}J_{11}+q^2J_{20}
\end{equation}
for each fixed $j$. The last cutoff is outside the prescribed range.

\subsection{Finitely many angular modes and an exact local correction}

Use $X_1=\frac{\sin(\pi s)}{\pi}$ as the angular variable.
Expand the three functions in \eqref{eq:lowpoly} at $X_1=0$ to degree
\[
                 J_*=\left\lfloor\frac{10k}{\log k}\right\rfloor .
\]
Substitution gives a trigonometric polynomial $\mathcal G_*$ of degree
at most $2J_*$ in the physical angle $\sigma=\omega_0 u$,
with the same values in the two antipodal charts.
Here $s$ is any representative of $u+1$ modulo two.
Denote the three terms, including their coefficients, by
$\mathcal G_{10},\mathcal G_{11},\mathcal G_{20}$.
On the full circle their respective bounds in each prescribed $C^j$ norm are
\[
                   q^{0.995},\qquad q^{1.775},\qquad q^{1.995}.
\]
The first and last terms are supported in $z\ge-0.46\alpha$ and the middle
one in $z\ge-0.57\alpha$. On $|s|\le 2C_0\rho$ the polynomial differs from
the original function by $O(q^4)$ in the same norms.

To prove the estimates, first remove the factors $q,\frac{q b_z}{2k},q^2$.
On the real interval $|X_1|\le C\rho$ the angular derivative of order
$j_1$ divided by $j_1!$ is bounded by
\[
     k^C e^{Ck\rho} C^{j_1+1}
           \sum_{i=0}^{j_1}\frac{(Ck)^i}{i!}
                          ((j_1-i)!)^{\nu-1},\qquad  j_1\le J_*+O_j(1).
\]
For the nonexponential terms use the Gevrey composition rule and
\eqref{eq:J11} with the singularity removed. For $e^{\lambda t s(X_1)}$
use Cauchy's estimate on the complex disk of radius $\frac{i}{k}$
for $i\ge1$. The resulting factor $e^{Ci}$ is absorbed in the bound.
Fixed additional derivatives in $z$ and angle cost only fixed powers.
Since $J_*\log\frac{k}{J_*}=o(k)$, we have $\frac{(Ck)^i}{i!}\le e^{o(k)}$
in this sum. Substituting on the whole circle costs at most $e^{O(J_*)}$,
so the total loss is at most $\exp((10(\nu-1)+o(1))k)$.
The bounds on the full circle now follow from $10(\nu-1)<0.005\alpha$
and $b_z\le q^{0.78}$ on the support of the second term.
The local Taylor remainder has the further factor
$(C\rho)^{J_*+1-O_j(1)}=\exp(-9.6 k+o(k))$, proving the local estimate.
The right-hand constant of $J_{20}$ is independent of angle and is unchanged
by the expansion.

We now restore the difference map $D_b\Phi_{\mathcal G_*}^{-1}$ exactly
on smaller angular intervals. It preserves area, differs from the identity
by $O_{C^j}(q^{2.08})$ and is the identity in the end collars
$z\le-1.345\alpha$ and $z\ge-0.39\alpha$ under consideration.
Recall that for an area-preserving map $(x,y)\mapsto(X,Y)$ close to the
identity the form
\[
                     (y-Y)\dd x+(X-x)\dd Y
\]
in the mixed variables $(x,Y)$ is closed.
After normalization at one point the primitive is controlled by the
displacement estimates for the map. Conversely, if a primitive is sufficiently
small up to second order, the two coefficients determine an area-preserving map.

Here take $x=s,\ y=z$. Choose the same primitive on the two angular intervals,
normalized to zero on the left and equal to a common constant
$c_2=O(q^{2.08})$ on the right. Subtract $c_2$ times a smooth function
of the new momentum $Y$ alone, zero in the left collar and one
in the right, with transition in $-1.20\alpha<Y<-0.39\alpha$.
Multiply the difference by an angular cutoff equal to one for
$|s|\le1.5C_0\rho$ and zero for $|s|\ge1.9C_0\rho$. Add back
the subtracted function of $Y$ on the entire circle. Finally cut
the right-hand constant off to zero in $1.2\rho<Y<1.4\rho$.
Each fixed number of derivatives costs
only a fixed power of $k$, so the generating function is $O(q^{2.07})$
to the required orders.

Compose the resulting map on the left of $\Phi_{\mathcal G_*}$ to obtain
a smooth area-preserving map $D_+$ of period two in $u$. Because the
displacements at each stage are smaller than the reserved widths, $D_+$
agrees with $D_b$ in $(z,s)$ on column $\BBcol$ for $|s|\le C_0\rho$ and
$z_l\le z\le1.1\rho$ (recalling $z=\frac{1}{2}-v$, $z_l=-1.35\alpha$ and
$D_b$ from \eqref{eq:localDb}). Because the generating functions are
constant or zero on the whole circle in both intervals below,
\[
   D_+=\Id\quad\text{if }z\le-1.349\alpha
   \quad\text{or}\quad -0.38\alpha\le z\le1.15\rho;
\]
the upper limit $1.15\rho$ lies inside both cutoffs at $1.2\rho$ and
covers $z\le1.14\rho$ (that is, $v\ge d-0.14\rho$ above
$-0.38\alpha$). For $z<-0.465\alpha$ a fixed
separation from the supports of $\mathcal G_{10},\mathcal G_{20}$ gives
$D_+-\Id=O_{C^j}(q^{1.7})$ for each fixed order $j$.

\subsection{A primitive for the scattering map in midpoint coordinates}

On the auxiliary plane use the metric
\[
                 g_{q,\psi}=e^{2\psi}
             (D_q^2\,\dd\varrho^2+\varrho^2\,\dd\theta^2).
\]
Put $|\psi|_j=\|w^2\psi\|_{H^j(h_c)}$ and, for ray data,
$[G]_j=\|\langle v\rangle G\|_{C^j(\theta,\eta)}$.
Initially suppose $\psi$ is smooth, with all these base norms finite
and the required finitely many norms at most $q^{0.9}$.
For each fixed order of an estimate below we may first increase the
number of derivatives required on the input.

Again label the turning point $v_t e^{\ii\chi}$ by $(\chi,v_t)$ with
the velocity direction in the orthonormal frame as in Section~\ref{sec:rays}.
Here $v_t$ is the signed turning radius. Angular momentum may vary with time.
Let $E_{\pm,\psi}$ take this label to the limiting position angle and
angular momentum $(\theta,v)$ at future and past infinity, respectively.
We verify below that both limits exist and give smooth diffeomorphisms.
Put
\begin{align*}
   &\mathscr S_\psi=E_{+,\psi} E_{-,\psi}^{-1},\qquad
      \mathcal I_\psi=J_0\mathscr S_\psi,\qquad J_0(\theta,v)=(\theta,-v),\\
   &C_q(\theta,v)=\left(\theta+\frac{\Gamma_q(v)-\pi}{2},v\right),\qquad
     \Gamma_q(v)=2\int_0^{\frac{\pi}{2}}D_q\left(\frac{v}{\cos t}\right)\dd t
                                                  \quad (v>0).
\end{align*}
Extend $\Gamma_q-\pi$ by oddness.
For smoothness at zero use \eqref{eq:raycoor} and split the integral involving
$D_q-1$ into a compact part and a tail. Away from $v$ equal to zero,
differentiate the formula directly in cylindrical coordinates.
This bounds derivatives of $C_q^{\pm1}$ of all prescribed orders by
polynomials. The signed convention at the turning point gives
\[
  C_q\mathcal I_0 C_q^{-1}=F,\qquad
               L_0(\chi,v_t)=C_q E_{-,0}(\chi,v_t)
                            =\left(\chi-\frac{\pi}{2},v_t\right).
\]
Indeed, on the negative branch the position angle is $\chi+\pi$
and the incoming half of the ray contributes the negative of the angle
for the positive branch.

The scattering map $\mathscr S_\psi$ preserves $\omega=\dd v\wedge\dd\theta$,
the map $\mathcal I_\psi$ is an antisymplectic involution and
$E_{-,\psi}\Rmap=J_0 E_{+,\psi}$.
Using the lift close to the identity, take midpoints in the lifted angle
and the momentum $v$,
\begin{equation}\label{eq:scattermid}
 \begin{aligned}
     Q_\psi&=C_q\mathcal I_0\mathcal I_\psi C_q^{-1}
             =C_q\mathscr S_0^{-1}\mathscr S_\psi C_q^{-1},
              & M_\psi&=\frac{\Id+Q_\psi}{2},\\
      Y_\psi&=(Q_\psi-\Id)M_\psi^{-1},
              & L_\psi&=M_\psi C_q E_{-,\psi}.
 \end{aligned}
\end{equation}
As in \eqref{eq:midpoint}, $Y_\psi$ is divergence free and
$Y_\psi(Fz)=-\dd F\,Y_\psi(z)$. Its angular and momentum components
are $O(\langle v\rangle^{-2})$ and $O(\langle v\rangle^{-1})$,
respectively. Thus $\iota_{Y_\psi}\omega$ is closed and its period
around the cylinder vanishes by evaluation at infinity.
The primitive has limits at both ends. Composition with $F$ changes it
by a constant, which vanishes since $F^2=\Id$, so the limits coincide.
We can therefore impose the unique normalization
\[
      \dd\mathfrak h_q(\psi)=\iota_{Y_\psi}\omega,\qquad
        \mathfrak h_q(\psi)\longrightarrow0\quad(v\to\pm\infty).
\]
The primitive is even under $F$ and determines $Q_\psi$ uniquely.
Conversely, a small primitive of this kind gives an antisymplectic
involution by $Q=(\Id+\frac{Y}{2})(\Id-\frac{Y}{2})^{-1}$ and
\eqref{eq:scattermid}. Also $L_\psi\Rmap=F L_\psi$, since
$M_\psi FQ_\psi=F M_\psi$.

\begin{lemma}\label{lem:scattervariation}
Let $I_{q,\psi}$ denote integration in arclength over complete rays of
$g_{q,\psi}$. Suppose all the above base norms of $\psi,f$ are finite
and $\psi$ satisfies the preceding smallness conditions. Then
\begin{equation}\label{eq:scatdiff}
      \dd\mathfrak h_q(\psi)[f]\circ L_\psi= I_{q,\psi}f ,
\end{equation}
where the left side uses the variation with respect to the conformal
exponent. Set $\mathcal L f=(I_D f)\circ L_0^{-1}$.
For each fixed $j$ there is a fixed $l$ such that
\begin{equation}\label{eq:scatest}
 [\dd\mathfrak h_q(\psi)[f]-\mathcal L f]_j
              \le C k^C(q^{2\tau_1}+|\psi|_l)|f|_l
                       \qquad (|\psi|_l\le q^{0.9}).
\end{equation}
If $\psi$ is supported in a fixed compact disk, we also have
\begin{equation}\label{eq:scattaylor}
 \mathfrak h_q(\psi)=\mathcal L_q\psi+\mathcal B_q(\psi,\psi)
                        +O_{C^j}(k^C|\psi|_l^3),\qquad
                \mathcal L_q f=(I_{D_q} f)\circ L_0^{-1},
\end{equation}
where $\mathcal B_q$ is half the second variation and satisfies the
corresponding bilinear estimates of fixed order.
\end{lemma}

\begin{proof}
To estimate the ray-coordinate maps and arclength integrals, put
$b_1(\varrho)=\int_0^\varrho D_q(b)\dd b$.
Before the conformal deformation the Hessian of $b_1^2$ has eigenvalues
$2,\frac{2 b_1}{\varrho D_q}$, with fixed positive upper and lower bounds.
The conformal change introduces an error controlled by $C w|\nabla\psi|$,
which is small by \eqref{eq:Dq} and Sobolev embedding.
Thus on each unit-speed geodesic the second derivative of $b_1^2$
has fixed positive upper and lower bounds. Each ray escapes at both ends
and has a unique turning time, taken to be $t=0$.
For $V_1\asymp\langle v_t\rangle$ with $V_1\ge1$ we have
\[
      w\asymp\sqrt{V_1^2+t^2},\qquad
          L=e^{2\psi}\varrho^2\dot\theta,\qquad
         \dot L=\partial_\theta\psi,\qquad
                          |L-v_t|\le C|\psi|_l V_1^{-1}.
\]
The last bound follows by integration from the initial momentum
$v_t e^{\psi(v_t e^{\ii\chi})}$.

First compare the actual ray with the corresponding ray of $g_D$ on
$|t|\le C_0' V_1$. For $V_1$ sufficiently large divide time and radius by
$V_1$. On the resulting fixed compact annulus the radial coefficient
differs from $\ell_\infty$ by $O(k^C q^{2\tau_1})$ to every prescribed
order. The conformal change is $O(|\psi|_l V_1^{-2})$.
Finite-time estimates for ordinary differential equations therefore
control the corresponding variations in $\chi,\frac{v_t}{V_1}$.

For bounded $V_1$ use Cartesian coordinates in a fixed large disk,
identifying velocities radially with the same circle bundle.
Apply the inverse flow of $g_D$ to the actual trajectories.
In these coordinates \eqref{eq:raycoor} and its inverse have polynomial bounds
on compact sets at any fixed order. Hence the transformed perturbation
field and its required derivatives are bounded by $C k^C(q^{2\tau_1}+|\psi|_l)$.
Its Lipschitz constant tends to zero. Integrating for bounded time,
taking successive variations and returning to the original coordinates
give the same bound for the differences of orbits and of their required
label derivatives. In comparing $g_{q,\psi}$ with $g_{q,0}$ alone we
can drop $q^{2\tau_1}$ at both scales, since we may also use the radial
inverse flow for $D_q$. The same argument allows any fixed number of
additional parameter derivatives. At each order the inhomogeneous terms
in the variational equation use only lower order variations and finitely
many derivatives of the field.

For the ends take $\varrho\ge C_1 V_1$ with $C_1$ large.
Choose $C_0'$ so that both transverse crossings of this circle occur
within the interval considered above. On each end write $x=\log\varrho$
and $Q_1=\sqrt{e^{2\psi}-\frac{L^2}{\varrho^2}}\ge c$. Then
\begin{equation}\label{eq:longray}
   \frac{\dd\theta}{\dd x}=\pm\frac{D_q L}{\varrho Q_1},\qquad
   \frac{\dd(\frac{L}{V_1})}{\dd x}
           =\pm\frac{\varrho D_q e^{2\psi}\partial_\theta\psi}{V_1 Q_1}.
\end{equation}
With $\theta,\frac{L}{V_1}$ as unknowns, the right-hand sides and their
required derivatives are bounded by $C_j\frac{V_1}{\varrho}$,
with an additional factor $|\psi|_l V_1^{-2}$ in the second equation.
In comparing two metrics, their difference on the right has the
corresponding extra small factor. The coefficient is integrable in $x$.
Successive differentiation of the integral equations gives the limits at
both ends and the same bounds on their variations, at the cost of finitely
many extra derivatives. For smoothness at each fixed $k$, higher derivatives
need only be finite. The coefficient of the highest variation still involves
just the first differential.

It follows that $E_{\pm,\psi}$ are sufficiently close in cylindrical $C^1$
to the radial angular shears. After composition with the inverse radial
maps they are global diffeomorphisms close to the identity. Taking the
limit of the area-preserving maps on large finite circles gives
$\mathscr S_\psi^*\omega=\omega$, and reversing the motion gives the
involution identities.

In particular, the cylindrical derivatives of the two components of
$Q_\psi-\Id$ are $O(k^C|\psi|_l V_1^{-2})$ and $O(k^C|\psi|_l V_1^{-1})$,
respectively. The displacement is small in first order also in the
ordinary momentum coordinate, so the midpoint map and its inverse are
well defined. Both components of $L_\psi-L_0$ in cylindrical coordinates
are $O(k^C|\psi|_l V_1^{-2})$.

To integrate $f$ on each outer annulus $\varrho\asymp 2^i V_1$, use
$\left|\frac{\dd t}{\dd x}\right|=\frac{\varrho D_q e^{2\psi}}{Q_1}$.
The function $f$ and its prescribed cylindrical derivatives are bounded
there by $C|f|_l(2^i V_1)^{-2}$. Hence this part of the integral and
its label derivatives are bounded by $C|f|_l(2^i V_1)^{-1}$.
On the middle segment use rescaled time and smooth dependence of the
transverse crossing times. For the difference of the two integrals
one needs just one more derivative of $f$ and the orbit comparison
factor above. Composition with $L_\psi^{-1}$ keeps the scales comparable.
Thus \eqref{eq:scatest} follows as soon as we prove \eqref{eq:scatdiff}.
For compact support two further differentiations in the parameter
still have polynomial cost and give \eqref{eq:scattaylor}.

We now establish the exact variation formula \eqref{eq:scatdiff}.
Consider first the scattering map $\mathscr S$ from incoming to outgoing
data on a fixed large circle, letting $T$ denote the segment length and
a dot denote variation of $\psi$ in direction $f$, and set
$W_1=\dot{\mathscr S}\circ\mathscr S^{-1}$.
Since $\mathscr S^*(v\dd\theta)=v\dd\theta+\dd T$ with fixed incoming
base point and the boundary term $-\mathscr S^*((v\dd\theta)(W_1))$ cancels
the endpoint variation at exit, the first variation of arclength yields
\[
  \mathscr S^*\iota_{W_1}\omega
     =\dd\big(\dot T-\mathscr S^*((v\dd\theta)(W_1))\big)
     =\dd\int_{\text{segment}} f\,\dd t .
\]
Letting the circle radius tend to infinity, the uniform tail bounds and
compact-band convergence proved above give
\[
 \mathscr S_\psi^*\iota_{\dot{\mathscr S}_\psi\circ\mathscr S_\psi^{-1}}\omega
                  =\dd\left((I_{q,\psi} f)\circ E_{-,\psi}^{-1}\right).
\]
On the other hand, let $B=(\dd Y_\psi)\circ M_\psi$.
Differentiating \eqref{eq:scattermid} gives
$\dot Y_\psi\circ M_\psi=(1-\frac{B}{2})\dot Q_\psi$ and
$(1+\frac{B}{2})\dd M_\psi=\dd Q_\psi$.
Since $\tr B=0$, the transpose of $1-\frac{B}{2}$ with respect to $\omega$
is $1+\frac{B}{2}$. Hence
\[
          M_\psi^*\dd\dot{\mathfrak h}_q
                 =Q_\psi^*\iota_{\dot Q_\psi\circ Q_\psi^{-1}}\omega .
\]
Substituting \eqref{eq:scattermid} and pulling back by $C_q E_{-,\psi}$
gives the exterior derivative of \eqref{eq:scatdiff}; since both sides
vanish at infinity and the parameter-derivative bounds above justify
differentiating under the integral defining the normalized primitive,
the additive constants agree as well.
\end{proof}

\subsection{The prescribed ray data}

First compare two radial maps. Let $\mathcal W_\infty^0$ be the map
from past infinity on the auxiliary plane to the incoming section at
$\varrho=R_c$, and let $\mathcal W_c^0$ take data at the seam of the
original sphere to the incoming section at $r=r_c$.
At the seam use $\sigma$ from \eqref{eq:sigma}.
Identify the two incoming sections by the same longitude and $p=qv$.
On $|p|\le\frac{r_c}{3}$ define the area-preserving angular shear
\[
                    h_0=(\mathcal W_c^0)^{-1}\mathcal W_\infty^0 .
\]
Both maps have uniformly bounded derivatives of each fixed order in
the angle and $\frac{p}{r_c}$. On the physical side we differentiate in
angular momentum only through the explicit kernel of the radial integral.
The estimate follows from $\frac{|p|}{r}\le\frac{1}{3}$ and
\[
                  r_c\int_{r_c}^1 A_+(r) r^{-2}\dd r\le C.
\]
For this last integral use \eqref{eq:collar} at the seam and the uniform
upper bound for $A_+$ elsewhere. The same argument applies on the auxiliary
side, and the angular shift in \eqref{eq:sigma} has fixed-order bounds.
In $(\theta,v)$ the derivatives of $h_0$ and its inverse are likewise
bounded at each fixed order.

The radial metrics agree inside the incoming sections, and in the exterior
we use the same map for incoming and reversed outgoing rays.
Let $C_1$ be the shear adding $\frac{\tau(p)}{2}$ to the angle on this band.
Then
\[
         h_0 C_q^{-1}=C_1^{-1},\qquad
               h_0\mathcal I_0 h_0^{-1}=F\Tmap_{\rm rad}.
\]
Indeed, the turning label on the sphere is
$\chi=s+\frac{\Gamma_+(p)}{2}=\sigma+\frac{\pi}{2}+\frac{\tau(p)}{2}$.
The first equality holds also on the negative branch by the signed
turning convention. On the auxiliary plane the same label is the angle
given by $C_q$ plus $\frac{\pi}{2}$. This proves the identities, including
the equality of the two involutions after conjugation.

For now take $D_+$ as constructed above on all of $v>0$, equal to the
identity near zero and for large $v$. Prescribe $F\Tmap_{\rm rad}D_+$
on the positive side as the map from incoming data to reversed outgoing
data. It maps the positive side diffeomorphically onto the negative side.
Use its inverse on the negative side. Near zero both prescriptions give
the radial involution. Transfer this involution to the auxiliary plane
using $h_0$ and extend by $\mathcal I_0$ outside the band.
Call the result $\mathcal I_{\rm tar}$. Define $Q_{\rm tar}$ and the
midpoint primitive $G$ as in \eqref{eq:scattermid}.
On the positive side we have exactly
\[
              Q_{\rm tar}=C_q h_0^{-1} D_+ h_0 C_q^{-1}.
\]
In radians the area form $\dd z\wedge\dd s$ used for $D_+$ is replaced
by $\dd v\wedge\dd\sigma=-\omega_0\dd z\wedge\dd s$.
Replacing $D_+$ by $\Phi_{\mathcal G_*}$ gives on the right the time-one
map with Hamiltonian $-\omega_0\mathcal G_*\circ h_0 C_q^{-1}$, using
$\iota_X\omega=\dd H$. Extend this primitive to the negative side by
evenness under $F$. The order of the nonradial map and the angular shear
is essential in this computation.

For a small autonomous field $X$ the time-one displacement at the initial
point is $X+\frac{1}{2}\dd X\,X$ up to terms of order three.
Composition with the inverse midpoint map cancels the quadratic term.
If $X$ and finitely many higher derivatives are $O(\epsilon_2)$, direct
differentiation of the flow equation gives a remainder $O(\epsilon_2^3)$
in each prescribed lower norm.
The extra correction from the generating function in mixed variables
contributes only $O(k^C q^{2.07})$. All displacements are supported in a
fixed momentum band. Thus bounds for the differential of the midpoint
primitive imply bounds for the primitive itself by normalization at both
ends. We obtain
\begin{equation}\label{eq:targetdecomp}
 \begin{aligned}
 G&=G_1+G_2+E_1,\qquad [E_1]_j\le q^{2.05},\\
 \supp G_1&\subset\{|v|\le 0.5+0.465\alpha\},\qquad [G_1]_j\le q^{0.99},\\
 \supp G_2&\subset\{|v|\le 0.5+0.575\alpha\},\qquad [G_2]_j\le q^{1.76}.
 \end{aligned}
\end{equation}
Here $G_1$ comes from $\mathcal G_{10}+\mathcal G_{20}$ and $G_2$ from
$\mathcal G_{11}$ with the factor and change of angle above.
Since $h_0 C_q^{-1}$ is an angular shear, their angular degrees are still
at most $2J_*$. The estimates hold to any prescribed finite order.
In particular $G$ is constant in a full neighborhood of the circle $v=d$.

Take $r_a=d-0.4\rho,\ r_d=d-0.25\rho,\ r_b=1$ and apply
Lemma~\ref{lem:ring} to $D_q$ with data $G_1\circ L_0$.
Since $L_0$ is a constant angular translation and $e^{C J_*}=q^{-o(1)}$,
this gives $\psi_1'$ of angular degree at most $2J_*$ with
\[
       \mathcal L_q\psi_1'=G_1\quad(|v|\ge r_d),\qquad
                     |\psi_1'|_j\le q^{0.99-o(1)}.
\]
The quadratic term $\mathcal B_q$ sends a pair of pure angular modes to
their sum frequency, by rotation equivariance. If both inputs are supported
in $\varrho\le r_2$, the radial rays with $|v|>r_2$ are unaffected and the
corresponding primitive vanishes there by normalization at the two ends.
Consequently $G_2-\mathcal B_q(\psi_1',\psi_1')$ has angular degree at most
$4J_*$, is supported within the second radius in \eqref{eq:targetdecomp},
and has norm of each fixed order bounded by $q^{1.76-o(1)}$.
A second application of Lemma~\ref{lem:ring} gives $\psi_2'$ satisfying
\[
   \mathcal L_q\psi_2'=G_2-\mathcal B_q(\psi_1',\psi_1')
           \quad (|v|\ge r_d),\qquad |\psi_2'|_j\le q^{1.76-o(1)}.
\]
The outer radii of the supports of $\psi_1',\psi_2'$ are at most the two
respective bounds in \eqref{eq:targetdecomp}. Set $\psi_*=\psi_1'+\psi_2'$.
The remaining quadratic terms in \eqref{eq:scattaylor} are
$O_{C^j}(q^{2.75-o(1)})$ and the cubic remainder is
$O_{C^j}(q^{2.97-o(1)})$. Thus
\[
    G-\mathfrak h_q(\psi_*)=O_{C^j}(q^{2.04})\qquad (|v|\ge r_d).
\]

By Lemma~\ref{lem:radial}, the rescaled radial curvature is at least
$k^{-C}q^{0.93}$ on the support of $\psi_1'$ and at least $k^{-C}q^{1.15}$
on the support of $\psi_2'$. The coefficients of the Laplacian
cost only a fixed power of $k$. Applying
$K_{e^{2\psi_*}g}=e^{-2\psi_*}(K_g-\Delta_g\psi_*)$
on the two regions separately shows that these changes preserve at least
half the basic curvature lower bound of Lemma~\ref{lem:radial}.

Take a smooth cutoff $\xi_d$ even in $v$, zero on $|v|\le d-0.24\rho$
and one on $|v|\ge d-0.15\rho$. Put
\begin{equation}\label{eq:Gd}
  G_d=\mathfrak h_q(\psi_*)+
              \xi_d(G-\mathfrak h_q(\psi_*)),\qquad
           [G_d-\mathfrak h_q(\psi_*)]_j\le q^{2.03}.
\end{equation}
Use $G_d$ to determine the involution $\mathcal I_*$ on incoming data.
Set $I_d=h_0\mathcal I_* h_0^{-1}$, extend by $F\Tmap_{\rm rad}$ outside
the band and put $\Tmap_o=F I_d$.
For $|v|\ge d-0.14\rho$ this still gives exactly the prescribed map,
since the midpoint and endpoint momenta differ by less than $0.01\rho$
and $C_q,h_0$ preserve momentum. On the entire band $|v|\le1$ we have
$\Tmap_o-\Tmap_{\rm rad}=O_{C^j}(q^{0.96})$ by \eqref{eq:Gd},
\eqref{eq:scattaylor} and the polynomial bounds for the angular shears.
On the positive side $v\ge d-0.14\rho$ we obtain
$\Tmap_o=\Tmap_{\rm rad}D_+$, and reversal determines the negative side.

\subsection{Iterative correction on the plane and return to the sphere}

The difference in \eqref{eq:Gd} is supported in a fixed momentum band.
To return to the sphere we must reduce it to any prescribed power of $q$
on a band expanding with $k$.
Proposition~\ref{prop:coneinverse} gives a right inverse $\mathscr L$ for
$\mathcal L$, incorporating the constant angular translation $L_0$.
Fix $D_*>m+20$ and an integer $N_1$ such that $2N_1\tau_1>D_*$.
Take smooth even cutoffs $\chi_i$, $0\le i\le N_1$, equal to one on
$|v|\le\frac{R_c}{7}$ and zero on $|v|\ge\frac{R_c}{5}$, with $\chi_i=1$
on the support of $\chi_{i+1}$. Taking these cutoffs as functions of
$\frac{v}{R_c}$ bounds all cylindrical derivatives uniformly.
On the cutoff band we have $\langle\eta\rangle\le C(1+\log R_c)$,
with cylindrical volume $O(1+\log R_c)$. Thus \eqref{eq:coneinverse} gives,
for even data and each fixed $j$, a fixed $l$ such that
\[
 |\mathscr L(\chi_i G')|_j
   \le C k^C(1+\log R_c)^{\frac{3}{2}}[\chi_i G']_l
   \le C k^C[\chi_i G']_l .
\]

Starting at $\psi^{(0)}=\psi_*$, set successively
\[
      g_i=G_d-\mathfrak h_q(\psi^{(i)}),\qquad
      u_i=\mathscr L(\chi_i g_i),\qquad
                        \psi^{(i+1)}=\psi^{(i)}+u_i .
\]
Since $\mathcal L u_i=\chi_i g_i$, integration of \eqref{eq:scatest}
in Lemma~\ref{lem:scattervariation} along $\psi^{(i)}+t u_i$ gives
on the next cutoff
\[
 [\chi_{i+1}g_{i+1}]_j
      \le C k^C(q^{2\tau_1}+|\psi^{(i)}|_l+|u_i|_l)|u_i|_l .
\]
Choose the finite orders required at each step by working backwards from
the last one. Starting with \eqref{eq:Gd}, induction gives
\begin{align*}
 [\chi_i g_i]_j&\le C k^C q^{2.03+2i\tau_1},\qquad
 |u_i|_j\le C k^C q^{2.03+2i\tau_1}\quad(i<N_1),\\
 |\psi^{(i)}-\psi_*|_j&\le q^{2.02}.
\end{align*}
Here the polynomial bounds may depend on the step and on the prescribed
orders, but the number of steps is fixed. Indeed, the inverse estimate
bounds $u_i$ by the second estimate, and summing the corrections gives the
third estimate for sufficiently large $k$. Since $|\psi_*|_l\le q^{0.97}$
and $2\tau_1<0.9$, the segments of integration satisfy the smallness
condition of Lemma~\ref{lem:scattervariation}, and the factor
$q^{2\tau_1}+|\psi^{(i)}|_l+|u_i|_l$ is $O(q^{2\tau_1})$.
The residual estimate then gives the first bound at the next step.
Set $\widetilde\psi=\psi^{(N_1)}$. The midpoint formula gives on
$|v|\le\frac{R_c}{8}$ and a slightly larger open neighborhood
\begin{equation}\label{eq:artificialaccuracy}
         \mathcal I_{\widetilde\psi}-\mathcal I_*
                     =O_{C^j(\theta,v)}(q^{D_*}).
\end{equation}
Indeed, changing from cylindrical coordinates to $v$ costs at most a
factor $1+R_c$ for the displacement, while ordinary momentum derivatives
cost no more than cylindrical ones. Derivatives of $C_q^{\pm1}$ to the
required orders grow at most polynomially in $k$, and the displacement
inverting the midpoint map is much smaller than the reserved width.
Each $u_i$ is smooth and hence so is the full correction.

\begin{proposition}\label{prop:positivedisk}
The radial positive disk of Lemma~\ref{lem:radial} admits a smooth
conformal deformation supported in $r\le2 r_c$ that preserves strict
positivity of curvature everywhere. For the resulting incoming involution
$I_c$ there is an area-preserving change of coordinates $k_2$ such that
\[
       k_2^{-1}I_c k_2=F\Tmap_o,\qquad
       \|k_2-\Id\|_{C^m(\sigma,p)}=o(1),\qquad
                k_2=\Id \quad(|p|\ge4r_c).
\]

In rescaled coordinates on $|v|\le1$ we have
$\Tmap_o-\Tmap_{\rm rad}=O_{C^j}(q^{0.96})$, where here and below $j$
can be any fixed order prescribed in advance.
For $v\ge d-0.14\rho$,
\begin{equation}\label{eq:positiveD}
   \Tmap_o=\Tmap_{\rm rad}D_+ ,
\end{equation}
where $D_+$ has period two in $u$ and satisfies:
\begin{enumerate}
\item In column $\BBcol$ on $|s|\le C_0\rho$, $z_l\le z\le1.1\rho$,
one has $D_+=D_b$ in $(z,s)$.
\item Throughout $v\ge d-0.14\rho$ with $z\ge-0.38\alpha$, and also for
$z\le-1.349\alpha$, one has $D_+=\Id$ at every angle.
\item For $z<-0.465\alpha$ one has $D_+-\Id=O_{C^j}(q^{1.7})$.
\end{enumerate}
The negative side is determined by $F\Tmap_o F=\Tmap_o^{-1}$; in
particular, $\Tmap_o=\Tmap_{\rm rad}$ at all angles for $||v|-d|<0.09\rho$
and for $|v|\ge 0.554$. In rescaled coordinates the conformal exponent decomposes as
$\psi=\psi_*+\psi_1$, where $\psi_*$ is supported in $\varrho<1$ with
$\psi_*=O_{C^j}(q^{0.97})$ and $w^2\psi_1=O_{C^j(h_c)}(q^{2.02})$.

Moreover, for incoming labels $(u,v)$ transformed by $k_2$ on any fixed
compact band, and for any local transversal in the bounded-$\varrho$ core
whose defining function has derivatives up to the required order bounded
by $k^C$ and flow derivative bounded below in modulus by $k^{-C}$ on a
neighborhood of size $k^{-C}$ (including transversals where radial
velocity passes through zero, as well as reversed outgoing rays), the
local map to the transversal differs from the radial one by
$O_{C^j}(k^C q^{c_3})$ for some $c_3>0$.
\end{proposition}

\begin{proof}
On the actual positive disk in rescaled coordinates take
$\psi=\xi(\frac{\varrho}{R_c})\widetilde\psi$, where $\xi$ is a fixed
smooth cutoff equal to one up to radius one and zero beyond radius two.
The function $\psi_*$ is supported in $\varrho<1$.
For the remaining part, the preceding estimates and cylindrical Sobolev
embedding give $w^2(\psi-\psi_*)=O_{C^j(h_c)}(q^{2.02})$.
Thus after the change by $\psi_*$, the further change in rescaled curvature
is only $O(k^C q^{2.02})$. The lower bound $cq^2$ ensures that the positive
disk retains strictly positive curvature. This conformal change is supported
in $r\le2r_c$, is smooth at the pole and leaves the collar of the seam
unchanged.

To match the exterior maps on the plane and the sphere,
let $\mathcal W_\infty,\mathcal W_c$ take incoming data from infinity
and from the actual seam, respectively, to the same incoming section after
the changes by $\widetilde\psi,\psi$. Identify momenta by $p=qv$ as before.
On $|p|\le\frac{r_c}{4}$ we have
\[
      h_1=\mathcal W_c^{-1}\mathcal W_\infty,\qquad
      h_1 h_0^{-1}-\Id
           =O_{C^j(\sigma,\frac{p}{r_c})}
                    (k^C q^{2.02}R_c^{-2}) .
\]
Indeed, $\psi_*$ vanishes on these exterior arcs and the remaining
conformal terms and their cylindrical derivatives are $O(q^{2.02}\varrho^{-2})$.
On the auxiliary plane take $V_1=R_c$. The incoming rays are transverse,
so $Q_1$ in \eqref{eq:longray} has a fixed positive lower bound starting
at $\varrho=R_c$. We can integrate the equations from infinity with the
given limiting values. Comparison with the corresponding radial equations
gives the required estimate. On the actual exterior arcs only the interval
$[r_c,2r_c]$ changes. Rescaling by $r_c$ gives the same finite-time estimate,
and we already have uniform derivative bounds for the remaining radial
maps. These estimates also ensure that the inverses are defined on a
slightly smaller band.

On this annulus $h_1 h_0^{-1}$ is exact symplectic, meaning that the
pullback of $p\,\dd\sigma$ differs from it by an exact form.
On finite segments the actual length gives a primitive, and the conformal
metrics agree on the common end section. At infinity first take a large
finite circle and then use first-order convergence to preserve the zero
period around the cylinder. Radial angular shears are exact as well.
There is therefore a single-valued generating function in the mixed
variables $(\sigma,\frac{p'}{r_c})$, with differential given by the two
displacement components. Normalizing at one point gives bounds of the
same order. Cutting this function off in momentum yields an area-preserving
map $h_1'$ of the full annulus, equal to $h_1h_0^{-1}$ for
$|p|\le\frac{r_c}{6}$ and to the identity for $|p|\ge\frac{r_c}{5}$.
The error in physical $C^{m+4}$ costs at most an additional factor
$C r_c^{-(m+4)}$ and still tends to zero.

We next compare the incoming involutions.
For the involution $I_c$ on incoming data of the positive disk we have
\begin{equation}\label{eq:reversetransfer}
        I'=(h_1')^{-1}I_c h_1'
           =h_0\mathcal I_{\widetilde\psi} h_0^{-1}
                       \quad \left(|p|\le\frac{r_c}{8}\right).
\end{equation}
The two metrics agree inside the incoming section, and we use the same
change of coordinates $h_1$ at entry and at the reversed exit.
Both endpoint momenta remain within $\frac{r_c}{6}$ by the exterior
comparison above and the bound on $|L-v_t|$. Since $I_d=h_0\mathcal I_*h_0^{-1}$ satisfies $F I_d=\Tmap_o$ with
\eqref{eq:positiveD}, the difference $I'-I_d$ satisfies the bound in
\eqref{eq:artificialaccuracy} here in the coordinates $(\sigma,v)$.

For $\frac{r_c}{10}\le |p|\le 3r_c$ use $(\sigma,\frac{p}{r_c})$ instead.
The radial rays cross $r=10r_c$ transversely twice and have minimum radius
$|p|$. Inside that circle divide radius and time by $r_c$.
On $\frac{1}{20}\le\frac{r}{r_c}\le10$ the radial coefficient and its
required derivatives are uniformly bounded by the estimate up to $10R_c$
in the proof of Lemma~\ref{lem:radial}. The time spent in this annulus
is uniformly bounded and the nonradial terms are $O(q^{2.02}R_c^{-2})$.
Finite-time variation and the two transverse crossings keep the corresponding
actual rays in the same compact annulus during passage.
Thus on $\frac{r_c}{10}\le|p|\le3r_c$ we have
$I'-I_d=O_{C^j(\sigma,\frac{p}{r_c})}(k^C q^{2.02}R_c^{-2})$, which still tends to zero in physical $C^{m+4}$.
For $|p|\ge3r_c$ the original radial trajectories miss the support entirely
and the two involutions agree.

Finally, to upgrade this approximation to an exact conjugacy, observe
that on $|p|<5r_c$ the shear $C_1$ adding $\frac{\tau(p)}{2}$ to the angle
conjugates $F\Tmap_{\rm rad}$ to $F$. Its derivatives and those of its
inverse in $(\sigma,v)$ are bounded to each prescribed order by powers of
$k$. It is a constant angular translation on each component of $1<|v|<5R_c$.
For $|p|\ge4r_c$ temporarily replace the common radial part of $I_d,I'$
by the continuation with constant angle, extending $C_1$ accordingly.
The maps remain involutions because the outer band preserves $|p|$ and
the complementary region is invariant as well.

For an antisymplectic involution $J_1$ close to $F$, apply \eqref{eq:midpoint}
to $FJ_1$. The corresponding involutions $I_t$ and the flow of
$\frac{1}{2}\dot I_t\circ I_t$ give an area-preserving conjugacy between
$J_1$ and $F$. If $J_1=F$ on a reversal-invariant outer band, the conjugacy
is the identity there. At each prescribed order the estimate for its
distance from the identity uses only smallness of $J_1-F$ at a slightly
higher fixed order.

First apply this construction to $C_1 I_d C_1^{-1}$ to obtain
$C_d I_d C_d^{-1}=F$. Here $C_d$ equals $C_1$ outside a fixed compact
band in rescaled coordinates, and its derivative bounds in $(\sigma,v)$
are still polynomial. Apply the construction again to $C_d I' C_d^{-1}$
to obtain $\Psi_1$ with
\[
                    C_d I' C_d^{-1}\Psi_1=\Psi_1 F .
\]
In the inner region the displacement and its prescribed derivatives in
$(\sigma,v)$ are now $O(k^C q^{D_*})$. In the outer region the conjugacy
converges to the identity in physical $C^{m+2}$.
The regions can overlap near $|p|=\frac{r_c}{9}$ because the displacements
of the midpoint and the flow are both much smaller than $r_c$ there,
and $C_d$ is a constant angular translation.

Complete all compositions in the inner region before converting back
to physical $C^m$, at a cost of at most $q^{-m}$.
The table gives the costs of passing to physical coordinates in the
comparison of $I'$ with $I_d$. For the other change of coordinates $h_1'$
use the second estimate on its whole support.
\[
\begin{array}{c|c|c|c}
  \text{Range}&\text{Momentum}&\text{Error bound}&
                    \text{Physical-coordinate bound}\\ \hline
 |p|\le\frac{r_c}{8}&v&
    C k^C q^{D_*}& C k^C q^{D_*-m}\\
 \frac{r_c}{10}\le|p|\le3r_c & \frac{p}{r_c} &
    C k^C q^{2.02}R_c^{-2}&C k^C q^{4.02-(m+6)\tau_1}
\end{array}
\]
The first row uses order $m$ and the second retains derivatives up to
order $m+4$. Both exponents are strictly positive.

Set
\begin{equation}\label{eq:k2}
              k_2=h_1' C_d^{-1}\Psi_1 C_d .
\end{equation}
Substituting the two conjugacies in order gives
\begin{align*}
 I_c k_2&=h_1'I'C_d^{-1}\Psi_1 C_d
       =h_1'C_d^{-1}\Psi_1F C_d\\
        &=h_1'C_d^{-1}\Psi_1 C_d I_d=k_2 I_d.
\end{align*}
The bound on the error in $h_1'$ only needs to ensure smallness of the
physical change of coordinates. On the compact band $|v|\le1$ the estimate
for $C_d^{-1}\Psi_1 C_d$ uses the inner bound on $I'-I_d$, from which
$h_1'$ has already been removed exactly by \eqref{eq:reversetransfer}.
Thus $k_2$ tends to the identity in physical $C^m$ and is the identity
for $|p|\ge4r_c$. We can now restore the two original involutions on the
outer band without any estimates on higher derivatives of $t_f$.

Finally, for the local transversal estimate in the core, the error in
$C_d^{-1}\Psi_1 C_d$ in \eqref{eq:k2} on the core can be made smaller than
any prescribed power of $q$, while for $h_1'$ changing from $\frac{p}{r_c}$
to $v$ costs at most a factor $R_c$. We apply \eqref{eq:longray} from
$\varrho=R_c$ down to a fixed radius enclosing the transversal and
exceeding $2\max(1,\sup|v|)$ on the band, and use the inverse flow
estimates of \eqref{eq:raycoor} on the remaining compact segment; at a
radial turning point $\zeta$ remains transverse because
$\frac{\dd\zeta}{\dd t}=D_q^{-1}$ has a fixed positive lower bound in the
radial model, and the same estimates hold for reversed outgoing rays.
\end{proof}

\section{Changing the rotation along the curve of tangency}\label{sec:sharpening}

Only after fixing the geometry of Section~\ref{sec:scattering} do we choose
\[
            0<\delta<\frac{1}{1000k},\qquad U_\sharp=U_{d,\delta}.
\]
The estimates below require no lower bound on $\delta$.
This allows us to make the transition layer sufficiently narrow after
determining the map at high momentum.

\begin{proposition}\label{prop:sharp}
There is a further smooth change of the metric in the positive disk,
supported in $r=O(q)$, with the following properties. Curvature remains
strictly positive everywhere. For the new involution $\widehat I_c$ define,
using \eqref{eq:k2},
\[
      F\Tmap=k_2^{-1}\widehat I_c k_2,\qquad
       D_\sharp=k_2^{-1} I_c\widehat I_c k_2,\qquad
                  \Tmap=\Tmap_o D_\sharp .
\]
Recalling $\omega_0=\frac{\pi}{2}$ from Section~\ref{sec:bottom} and the radial profile $U_o$ of \eqref{eq:mainprofile}, put $S_U(u,v)=(u+\frac{U(v)}{\omega_0},v)$ for any angle function $U$.
There is a constant $c_4>0$ such that, with $\mu_1=q^{c_4}$,
\begin{equation}\label{eq:Dsharp}
   D_\sharp=\Id\quad (|v|\ge d),\qquad
   \|D_\sharp-S_{U_\sharp-U_o}\|_{C^1(u,v)}\le\mu_1 .
\end{equation}
For $0<y=d-v\le\frac{1}{200k}$ write
$D_\sharp(u,v)=(u-W,v+E_2)$ in the lift close to the identity.
Then
\begin{equation}\label{eq:weaksharp}
 \begin{aligned}
   0<H=-W_v&\le10M,\qquad 0<W\le Cy H,\qquad
                               |E_2|\le C\mu_1 y W,\\
     \dd D_\sharp&=
       \begin{pmatrix}1+O(\mu_1 y H)& H\\
                       O(\mu_1 y^2 H)&1+O(\mu_1 y H)\end{pmatrix}.
 \end{aligned}
\end{equation}
\end{proposition}

\subsection{The envelope of the rays and the curvature}

We first construct coordinates at tangency and obtain the absolute error
estimate in Proposition~\ref{prop:sharp}. In the narrowest layer we then
prove the relative bounds. Throughout this section use the rescaled radius
on the positive disk and divide the metric by $q^2$.
In the proof $\mu$ denotes small quantities of the form $C k^C q^c$
with fixed $c>0$. We allow finitely many multiplications by fixed powers
of $k$ and extractions of square roots, choosing a common $c_4$ at the end.
The original metric on the positive disk is
\[
              e^{2\psi}(A_o(\varrho)^2\dd\varrho^2+\varrho^2\dd\theta^2).
\]
Use incoming labels $(u,v)$ after the change of coordinates by $k_2$.
For $v$ in a fixed small neighborhood of $d$, the radial reference ray
has $\varrho_{\min}=v$ and $\theta_{\min}=\omega_0 u+\alpha_1(v)$ at its
turning point. The derivatives of $\alpha_1$ of every prescribed order
are polynomially bounded. By Proposition~\ref{prop:positivedisk}, the actual map to a transversal
differs from the radial one by $O(\mu)$ to the required fixed orders.

Consider the whole family of actual rays with $v=d$.
Near the turning point, use longitude as the independent variable and
write $\varrho=\varrho(u,\theta)$. At the turn in the radial model we have
\[
       \varrho_\theta=0,\qquad
       \varrho_{\theta\theta}=\frac{d}{A_o(d)^2}\ge c>0,
           \qquad \varrho_{u\theta}=-\omega_0\varrho_{\theta\theta}.
\]
By the implicit function theorem the equation $\varrho_u=0$ for the
actual rays has a unique nearby solution
$\theta_*(u)=\omega_0 u+\alpha_1(d)+O_{C^j}(\mu)$.
The polynomial bound one derivative higher allows a neighborhood of
radius a fixed negative power of $k$, larger than $\mu$.
Since $\theta_*$ has degree one and positive derivative, we get a smooth
simple curve
\[
                \varrho=d+f_1(\theta),\qquad
                             \|f_1\|_{C^j}=O(\mu).
\]
It is tangent to each ray at the corresponding point since $\varrho_u$
vanishes there. By Proposition~\ref{prop:positivedisk},
$F\Tmap_o$ maps the entire circle $v=d$ onto $v=-d$;
the image rays form the reversed family and are tangent to the
same curve.

In a fixed narrow collar of this curve use $\varrho-f_1(\theta)$ as the
new radius. Take the new angle $s$ constant along its gradient lines and
set $s=\theta$ on the curve. With the new radius as independent variable
on each gradient line, the angular equation has right-hand side $O(\mu)$
with all prescribed derivatives, so these coordinates exist on a collar
of fixed width. Denote the new radius again by $\varrho$. The original
metric takes the form
\begin{equation}\label{eq:orthogonal}
    A(\varrho,s)^2\dd\varrho^2+B(\varrho,s)^2\dd s^2,\qquad
       A-A_o=O_{C^j}(\mu),\quad B-\varrho=O_{C^j}(\mu).
\end{equation}
Here $A,B$ are local metric coefficients in this section.
Cut off the coordinate displacement in a slightly wider annulus so that
the change of coordinates is the identity near the pole and outside
this annulus. Orthogonality is needed only in the fixed narrow collar.

For the profile \eqref{eq:mainprofile} write
\[
  \Lambda_{t,l}(\varrho)=\frac{\beta(t,l)}{\pi}
    \int_\varrho^t \sqrt{b^2-\varrho^2}\,
                         \frac{\xi_0'(\frac{t-b}{l})}{l}\,\dd b
                       \quad(\varrho<t)
\]
and extend by zero for $\varrho\ge t$.
This is $\Lambda_{U_{t,l}}$ in Lemma~\ref{lem:radial}.
It is nonincreasing and satisfies, for $\varrho$ near $t$ with $\varrho<t$,
\begin{equation}\label{eq:sharplambda}
 |\Lambda_{t,l}^{(j)}(\varrho)|
       \le C_j(t-\varrho+l)^{\frac{1}{2}-j},\qquad j=0,1,2 .
\end{equation}
When $t-\varrho\ge2l$ differentiate directly.
Otherwise set $b=\varrho+l b_2$ to put the derivatives on the smooth
factors on a fixed bounded interval. At a fixed positive distance from $t$
the bounds at every order are independent of $l$.

Set
\[
        J(\varrho)=\Lambda_{d_0,\frac{1}{k}}(\varrho)-
                            \Lambda_{d,\delta}(\varrho).
\]
This function vanishes with all its derivatives for $\varrho\ge d$.
It is smooth and even at the pole and vanishes there to second order,
since both kernels have value $2M$ at zero.
In the orthogonal collar \eqref{eq:orthogonal} replace $A$ by $A+J$.
In the remaining interior add
$(2\sqrt{g_{\varrho\varrho}}+J)J\dd\varrho^2$ to the original metric $g$.
Near the pole $\sqrt{g_{\varrho\varrho}}=e^\psi A_o$ is smooth in Cartesian
coordinates, as is $\varrho^2\dd\varrho^2$. Thus the modified metric is
smooth everywhere.

The new radial reference coefficient $A_\sharp=A_o+J$ is precisely the
one obtained by replacing $U_o$ by $U_\sharp$.
By the proof of Lemma~\ref{lem:radial}, $A_\sharp$ has fixed positive
upper and lower bounds here and $\frac{A_\sharp'}{\varrho}\ge c>0$ for
$0\le\varrho\le d$. Indeed, the negative second derivative of the second
angle has mass bounded below by a positive constant in
$|v-\frac{1}{2}|\le\frac{1}{k}$, an interval above $d$.
In the orthogonal collar the actual curvature is
\[
     -\frac{1}{(A+J)B}
       \left(\partial_\varrho\frac{B_\varrho}{A+J}
                             +\partial_s\frac{A_s}{B}\right).
\]
The only derivative that may become large as $\delta$ decreases is
$A_\sharp'$. Its coefficient is $\frac{B_\varrho}{(A+J)^3 B}\ge c>0$.
The remaining error is $O(\mu)$. In the rest of the interior the distance
from $d$ is bounded below, so $C^2$ closeness to the radial reference
suffices. The metric remains positive definite with strictly positive
curvature everywhere. The passage argument of Section~\ref{sec:disks}
excludes rays trapped in the disk after the change.

\subsection{Turning-point equations and uniform first derivatives}

In the orthogonal collar take $\mathscr A=A$ or $A+J$.
For an actual unit speed ray write
\[
 \mathscr A\dot\varrho=\cos\phi,\qquad B\dot s=\sin\phi,\qquad
           \zeta=\varrho\cos\phi,\qquad P=\varrho\sin\phi.
\]
The local variable $P$ coincides with the original label $v$ in the
radial model only. The Euler--Lagrange equations give
$\mathscr A B\dot\phi=A_s\cos\phi-B_\varrho\sin\phi$, so
\begin{equation}\label{eq:sharpode}
 \begin{aligned}
   \mathscr A\dot\zeta=L
       &=1+\left(\frac{\varrho B_\varrho}{B}-1\right)\frac{P^2}{\varrho^2}
                  -\frac{A_s P\zeta}{B\varrho}=1+O_{C^j}(\mu),\\
  \frac{\dd P}{\dd\zeta}
       &=\frac{1}{L}\left[
        \left(1-\frac{\varrho B_\varrho}{B}\right)\frac{P\zeta}{\varrho^2}
                             +\frac{A_s\zeta^2}{B\varrho}\right],\\
  \frac{\dd s}{\dd\zeta}
       &=\frac{P\mathscr A}{\varrho BL},\qquad
       \frac{\dd\varrho}{\dd\zeta}=\frac{\zeta}{\varrho L},
                     \qquad \varrho=\sqrt{P^2+\zeta^2}.
 \end{aligned}
\end{equation}
In particular $\zeta$ increases strictly. The right side of the equation
for $P$ is $\zeta O_{C^j}(\mu)$ and does not involve $J$.
In the angular equation $J$ enters linearly. Thus a ray turning in the
collar turns exactly at $\zeta=0$.

For labels in a fixed small neighborhood of $d$ take a common interval
$[-\zeta_0,\zeta_0]$ with both endpoints on the side $\varrho>d$ by a
fixed margin and the whole segment in the orthogonal collar.
First choose the interval for the radial model and then verify these
properties for both families of actual rays using the equation for $P$.
Subscripts $o,\sharp$ denote the metrics before and after the change.
Tangency and the estimates for the original map give
\[
       P_o(0,u,d)=d,\qquad
             \partial_v P_o(0,u,v)=1+O(\mu) .
\]
Thus precisely the rays with $v<d$ in this neighborhood enter the modified
interior. For larger $v$ in a fixed compact band, comparison of the
original map with the radial one shows that the rays miss this region.
For large $v$ with $|p|<\frac{r_c}{8}$, the matching at entry in
\eqref{eq:reversetransfer} and the estimate for $|L-v_t|$ on the auxiliary
plane also place the minimum radius far above $d$.
For the remaining momenta use the outer annulus estimate following
that formula and the unchanged radial rays. The same reasoning applies
in reverse. Consequently $D_\sharp$ is the identity for $|v|\ge d$.

For $y=d-v\ge0$, on the above turning segment we have
\begin{equation}\label{eq:sharpP}
        |P_o(\zeta)-v|+|P_\sharp(\zeta)-v|
                                \le C\mu(y+\zeta^2).
\end{equation}
For the first term use exact tangency and the momentum derivative bound
at $\zeta=0$ and integrate in $\zeta$. For the second term the path
agrees with the original one until entry. By \eqref{eq:sharpode},
$\zeta^2\asymp y$ at entry, so we may integrate the equation for $P$
in $\zeta$ from that point. This keeps the position error at the turning point
proportional to $y$ even as $y$ tends to zero.

For any path of \eqref{eq:sharpode} and any $b>0$ the last equation gives
\[
           \int_{\{\varrho<b\}}\frac{\dd\zeta}{\sqrt{b^2-\varrho^2}}\le C .
\]
Indeed, on either side of zero, if the path reaches radius $b$
at $\zeta=\zeta_b$, then $b^2-\varrho^2\asymp\zeta_b^2-\zeta^2$.
If it has not reached that radius by the end of the segment, decrease
$b$ to the endpoint radius to get an upper bound.
Integrate this estimate in $b$ against the weight in $\Lambda_{t,l}$.
For the second angle use the analogous formula in Lemma~\ref{lem:radial},
whose second derivative density has uniformly bounded total variation.
The remaining background terms are smooth and separated from the support
of the change at high momentum. We obtain
\begin{equation}\label{eq:sharpL1}
     \int\big(|A_o'(\varrho)|+|A_\sharp'(\varrho)|+|J'(\varrho)|\big)
                                \dd\zeta\le C .
\end{equation}
Thus the coefficients of the first variational equation in $(s,P)$ for
\eqref{eq:sharpode} have uniformly bounded integrals in absolute value.

Put $\varrho_0=\sqrt{v^2+\zeta^2}$ and
$\varrho_1=\sqrt{P_\sharp^2+\zeta^2}$. We claim that
\begin{equation}\label{eq:sharpslope}
     \int\left|\Lambda_{d,\delta}'(\varrho_1)
                      -\Lambda_{d,\delta}'(\varrho_0)\right|\dd\zeta
                                                   \le C\sqrt\mu .
\end{equation}
For $y=0$ both terms vanish. For $y>0$ the comparison is needed only on
$|\zeta|\le C\sqrt y$, where \eqref{eq:sharpP} bounds the difference
of radii by $C\mu y$. Set $b_2=d-\varrho_0$ and take $C_2$ sufficiently
large. In the two end intervals $|b_2|\le C_2\mu y$ we have
$|\zeta|\asymp\sqrt y$. Use the respective radii as variables.
By \eqref{eq:sharplambda} and
$|\Lambda_{d,\delta}'|\le C(d-\varrho)^{-\frac{1}{2}}$
each interval contributes at most $C\sqrt\mu$.
For $b_2<-C_2\mu y$ both terms vanish. On the rest, the second derivative
bound in \eqref{eq:sharplambda} and the mean value theorem give
\[
              C\mu y\int_{C_2\mu y}^y
                        \frac{\dd b_2}{b_2^{\frac{3}{2}}\sqrt{y-b_2}}
                                  \le C'\sqrt\mu .
\]
Likewise, integrating the first derivative bound gives
$\sup|\Lambda_{d,\delta}(\varrho_1)-\Lambda_{d,\delta}(\varrho_0)|\le C\sqrt\mu$.

At $\zeta=-\zeta_0$ the incoming data and their first differentials differ
from the radial reference data by $O(\mu)$.
Thus \eqref{eq:sharpode}, \eqref{eq:sharpP} and the zeroth order comparison
just proved bound the difference in $(s,P)$ between the modified path
and its new radial reference by $O(k^C\sqrt\mu)$.
The coefficients of the variational equations also differ in $L^1(\dd\zeta)$
by $O(k^C\sqrt\mu)$. In fact \eqref{eq:sharpslope} controls the difference
of the rapidly varying derivatives. When multiplied by a small factor,
each derivative needs only \eqref{eq:sharpL1}, and all other terms have
polynomial bounds. The integral equation for the first variation and the
uniform integral bound therefore give a $C^1$ error of $O(k^C\sqrt\mu)$
at exit, $\zeta=\zeta_0$. The exterior incoming and outgoing segments
both lie in $\varrho>d$, so their maps to the original section do not
depend on $\delta$ and cost at most fixed powers of $k$ in these coordinates.

For rays penetrating more deeply, with $v$ a fixed positive distance
below $d$, we have a positive lower bound on $|\zeta|$ on both segments
crossing the region of rapid variation. Use $\varrho$ as independent
variable by multiplying the equations for $s,P$ in \eqref{eq:sharpode}
by $\frac{\varrho L}{\zeta}$. Variation in the initial data now requires
no derivatives of $J$, so we can compare directly with the new radial
reference. Farther inside, on a compact region a fixed positive distance
from $d$, use the radial inverse flow in \eqref{eq:raycoor} for comparison
and Cartesian coordinates at the pole. For this comparison we may
extend the radial coefficient to a positive constant before the
thin collar, using a cutoff a fixed distance from $d$. This leaves
the inner reference segment unchanged and bounds the required
derivatives by powers of $k$ independently of $\delta$.
The regions overlap with positive margins, covering all rays that enter
the modified region. For negative momentum near $-d$, use the same curve
of tangency and the negative branch of $P$.
The estimates are identical with depth $d-|v|$.

Let $I_c$ and $\widehat I_c$ be the original and modified involutions.
Reversing the outgoing vector and following the original disk back
gives precisely $I_c\widehat I_c$. More explicitly, let $A_2$ take the
incoming labels after the change by $k_2$ to the incoming section at
$\varrho=2$. Denote the original and modified involutions inside this
circle by $B_o,B_\sharp$. Rays entering the modified region cross the
circle twice, with a fixed margin of transversality at both crossings.
The comparison above keeps the outgoing data in the domain of the
common exterior map. Since the change is confined to the interior
of the circle, we have exactly
\[
      k_2^{-1}\widehat I_c k_2=A_2^{-1}B_\sharp A_2,\qquad
            D_\sharp=A_2^{-1}B_o B_\sharp A_2.
\]
In the radial model the addition of angles in Section~\ref{sec:disks}
gives $S_{U_\sharp-U_o}$ for the same relative map.
For the comparison with the actual maps the outermost inverse is the
one for the original disk, whose second derivatives cost only a fixed
power of $k$. Thus we need only the first derivative estimate for the
modified disk. The bounds for $k_2$ at both ends give \eqref{eq:Dsharp}.

\subsection{Relative bounds for arbitrarily shallow entry}

\begin{proof}[Proof of Proposition~\ref{prop:sharp}]
It remains to prove \eqref{eq:weaksharp}.
Take $0<y\le\frac{1}{200k}$. Let $L_\zeta$ denote the map in the original
disk from incoming labels $(u,v)$ to $(s_o(\zeta),P_o(\zeta))$.
Then
\[
      s_o(\zeta)=\omega_0 u+\alpha_\zeta(v)+O_{C^j}(\mu),\qquad
      P_o(\zeta)=v+O_{C^j}(\mu),
\]
where the required derivatives of $\alpha_\zeta$ are $O(k^C)$.
Along the new path use $L_\zeta^{-1}$ to recover the varying original
label $a=(\bar u,\bar v)$. Thus $a(-\zeta_0)=(u,v)$ and
$a(\zeta_0)=D_\sharp(u,v)$.
The inverse is defined along this path. For fixed $u$ the estimate
$\partial_v P_o=1+O(\mu)$ allows us to solve for $v$ in terms of $P$
in a fixed neighborhood of $d$. At fixed $P$ the derivative of $s_o$
in $u$ is $\omega_0+O(\mu)$ and the map of angular circles has degree
one, so $u$ is then uniquely determined.

The endpoint identity follows because the new and original rays agreeing
at $\zeta_0$ follow the same exterior segment thereafter and have the
same reversed outgoing label. Subtracting the two systems
\eqref{eq:sharpode} gives exactly
\begin{equation}\label{eq:movinglabel}
 \begin{aligned}
        a'&=V(\zeta,a)J(R),\qquad R=\sqrt{P_o(\zeta,a)^2+\zeta^2},\\
        V(\zeta,a)&=(\dd L_\zeta(a))^{-1}
                   \begin{pmatrix}\frac{P_o}{RBL}\\0\end{pmatrix}.
 \end{aligned}
\end{equation}
In the region $R<d$ where the perturbation acts,
$|\zeta|\le C\sqrt y$ and $d-R\le(1+C\mu)y$,
where the bound on $d-R$ follows from \eqref{eq:sharpP} at $\zeta=0$ and radial
monotonicity on each side. Here $\bar v<d$, since otherwise the original
ray could not enter this region. Use \eqref{eq:sharpP} for the original
label and $P_o(\zeta,a)=P_\sharp(\zeta,u,v)$.
Absorbing $C\mu|d-\bar v|$ from the right gives $|d-\bar v|\le C y$.
Since $R>d_0$,
\[
               J=-\Lambda_{d,\delta}<0,\qquad
                     J'>0,\qquad -J\le C y J' .
\]
The last inequality follows by comparing $\sqrt{b^2-R^2}$ with
$\frac{R}{\sqrt{b^2-R^2}}$ in the integral for $\Lambda_{d,\delta}$.
It holds even at the flat end of the layer of width $\delta$.

Since $P_o(0,\bar u,d)$ is identically $d$ and the right side of the
equation for $P$ in \eqref{eq:sharpode} has a factor $\zeta$, for
$j=1,2$ we have $\partial_{\bar u}^j P_o=O(\mu y)$ where the perturbation
acts. Indeed, tangency and the mixed derivative bounds on the original
map give
\[
 \partial_{\bar u}^j P_o(0,\bar u,\bar v)
      =\int_d^{\bar v}\partial_b\partial_{\bar u}^j P_o(0,\bar u,b)\dd b
                                 =O(\mu|\bar v-d|).
\]
Integrating the $\bar u$-variations of the $P$ equation from zero gives
$O(\mu(|\bar v-d|+\zeta^2))$. Substituting in the inverse of the two by
two matrix in \eqref{eq:movinglabel} yields
\begin{align*}
 R_{\bar u}&=O(\mu y),&
 R_{\bar v}&=1+O(y+\mu),\\
 V_1&=\frac{\bar v}{\omega_0(\bar v^2+\zeta^2)}+O(\mu),&
 V_2&=O(\mu y),\\
 \partial_{\bar u}V_1&=O(\mu),&\partial_{\bar v}V_1&=O(1),\\
 \partial_{\bar u}V_2&=O(\mu y),&\partial_{\bar v}V_2&=O(\mu).
\end{align*}
In the determinant and its derivatives, $\alpha_\zeta'$ and its higher
derivatives occur multiplied by derivatives of $P_o-\bar v$,
so their polynomial factors have been absorbed into $\mu$.

Put $b(\zeta)=V_1 R_{\bar v}J'(R)$ and $b_0=\int b(\zeta)\dd\zeta$.
Where the perturbation acts, $b>0$, and \eqref{eq:sharpL1} gives
$0<b_0\le C$. Integrating \eqref{eq:movinglabel} gives
$0<W\le C y b_0,\ |E_2|\le C\mu y W$.
The first variational equation has coefficient matrix
\[
          b(\zeta)
              \begin{pmatrix}
                     O(\mu y)&1+O(y)\\
                     O(\mu y^2)&O(\mu y)
              \end{pmatrix}.
\]
The upper bound on $b_0$ first bounds the fundamental matrix uniformly.
For the first column integrate the lower equation and substitute in
the upper one to get lower entry $O(\mu y^2 b_0)$ and upper entry
$1+O(\mu y b_0)$. In the second column the lower equation first gives
$1+O(\mu y b_0)$ for the lower entry. Substitution in the upper equation
then gives $b_0(1+O(y+\mu y))$ for the upper entry $H$,
and \eqref{eq:Dsharp} with $U_o'=0$ on this interval
gives $H\le10M$. Choose $c_4$ sufficiently small that all preceding
quantities of the forms $\mu$, $k^C\sqrt\mu$ are at most $q^{c_4}$.
This proves \eqref{eq:weaksharp}.
\end{proof}

\subsection{Strong points and the remainder of a step}

We now return to the factor $D$ on the annulus introduced in
Section~\ref{sec:criterion}. Set
\begin{equation}\label{eq:action}
 D=\Tmap_h^{-1}\Tmap,\qquad R_h=F\Tmap_h,\qquad
    \mathcal I=F\Tmap=R_hD,\qquad
        \Pmap_{\rm f}=\Bmap\Tmap_h,\qquad \Pmap=\Pmap_{\rm f}D.
\end{equation}
We choose $\Bmap$ later. The two antisymplectic involutions give
$R_h D R_h=D^{-1}$. When $\Bmap$ satisfies \eqref{eq:PBT} we also have
$R_h\Pmap_{\rm f}R_h=\Pmap_{\rm f}^{-1}$.
Choose a smooth $\chi_1(v)$ equal to zero for $v\ge 0.35$ and satisfying
$\chi_1(v)+\chi_1(-v)=1$. Put
\begin{equation}\label{eq:wcoord}
        \Theta(v)=\chi_1(v)h(v),\qquad w=u+\Theta(v).
\end{equation}
In $(w,v)$ coordinates, $R_h(w,v)=(w+2,-v)$.
On $|v|\le d$ the first two derivatives of $h$ are uniformly bounded.
Indeed, on the logarithmic part the second derivative is bounded by
$C k e^{-4k\rho}$, and we are away from the change at high momentum.
Define the set of strong points by
\begin{equation}\label{eq:strongset}
       \Dset=\{x:\ |v(x)|<d-\delta,\quad |v(Dx)|<d-\delta\}.
\end{equation}
The map $D$ is the identity on $v=\pm d$ and hence preserves the band
$|v|<d$. Within this band,
\begin{equation}\label{eq:Drough}
                    D=S_{U_\sharp}+O_{C^1}(\mu_1)
\end{equation}
in both $(u,v)$ and $(w,v)$ coordinates, after decreasing $c_4$ if necessary.
This follows from the estimate on $\Tmap_o$ and \eqref{eq:Dsharp}.
Only the second derivatives of $S_{U_o}$ introduce a fixed power of $k$.
The map $S_{U_\sharp}$ commutes with the shear defining $w$.
For $0<d-v\le\frac{1}{200k}$, \eqref{eq:weaksharp} gives
$v(D_\sharp x)>d_0$ within the purely radial collar, so $D=D_\sharp$.
On the negative side use $R_h D R_h=D^{-1}$.

In $(w,v)$ coordinates write $D(w,v)=(w',v')$ and $Y=\frac{d-|v|}{\rho}$.
On $\Dset$ we have
\[
       \dd D=\begin{pmatrix}1+e_1&H\\e_3&1+e_2\end{pmatrix},
       \qquad H=(8+o(1))M,\qquad
                          |v'-v|+\sum_i |e_i|\le C\mu_1.
\]
If also $Y\le3$, then in the angular lift near the boundary
\begin{equation}\label{eq:Dnear}
 \begin{aligned}
   w'&=w-\sgn(v) W,\qquad c H\rho Y\le W\le C H\rho Y,\\
       |v'-v|&\le\mu_1\rho Y^2,\qquad
            |e_1|+|e_2|\le\mu_1Y,\qquad |e_3|\le\mu_1 Y^2 .
 \end{aligned}
\end{equation}
In fact, at the positive end integrate the derivative error in
\eqref{eq:Drough} from the boundary, where the maps agree.
For $\rho Y\ge\delta$ the magnitude of the reference displacement satisfies
\[
 \frac{\beta(d,\delta)}{\omega_0}\int_0^{\rho Y}\xi_0\left(\frac{t}{\delta}\right)\dd t
        \ge \frac{\beta(d,\delta)}{\omega_0}\rho Y\int_0^1\xi_0(t)\dd t>0 .
\]
If $\rho Y\le\frac{1}{200k}$, the remaining relative bounds follow
from \eqref{eq:weaksharp}. Otherwise fixed powers of $k$ in the rough
estimates suffice. On the negative side reverse the motion and take
inverses. The ratio of the depths at the two endpoints tends to one,
so the same estimates apply, with a slightly smaller threshold near
$\frac{1}{200k}$ if needed. We may decrease $c_4$ once more to cover
all these bounds.

By \eqref{eq:Drough}, $\partial_v v'>\frac{1}{2}$ on each vertical line
at fixed $w$. The two open conditions in \eqref{eq:strongset} therefore
intersect in an interval containing zero. Hence $\Dset$ is connected.
It is invariant under $\mathcal I$, since $\mathcal I=R_hD$ and
$D\mathcal I=R_h$. By \eqref{eq:weaksharp} and the rough estimate,
either $|v|<d-2\delta$ or $|v'|<d-2\delta$ suffices for a strong visit.
Call points in $|v|\ge d$ ordinary points, and points in $|v|<d$ outside $\Dset$ weak points.
Every weak point $x$ satisfies
\[
   0<d-|v(x)|\le2\delta,\qquad 0<d-|v(Dx)|\le2\delta.
\]
For fixed $k$ as $\delta\downarrow0$, the displacement of a weak step
tends to zero, and every limit of its differential is of the form
\[
   \begin{pmatrix}1&h_1\\0&1\end{pmatrix},\qquad 0\le h_1\le10M.
\]
Near the positive edge the depth remains positive
and its relative change tends to zero. Reversal gives the same conclusion
at the negative edge.

Finally we specify where the other formulas are exact.
For $v\ge d$ we have $D=D_+$, and for $v\ge 0.554$ we have $D=\Id$.
If $d\le v\le 0.554$ and $|s|\le C_0\rho$ in column $\BBcol$,
Proposition~\ref{prop:positivedisk} identifies $D$ exactly with $D_b$
of Section~\ref{sec:bottom}. The full two-step return map also involves $\Bmap$
constructed in Sections~\ref{sec:columns} and~\ref{sec:phase}.
We may use the composition in \eqref{eq:twocolumn} only after verifying
both vertical translations. From the output of a strong step to the
input of the next, we apply only $\Pmap_{\rm f}$ in the first step and
the full $\Pmap_{\rm f}D$ at each intermediate step.
Starting at a strong output with $z=O(\rho)$ in $\BBcol$, if both
translation angles satisfy $|s_A|,|s'|\le4R\rho-q$, then by
Lemma~\ref{lem:logorbit} the two free steps still follow $H_0$ exactly.
The actual input and output angles of a strong step may lie in different
angular regions. The small map in physical coordinates required by
Proposition~\ref{prop:smallmap} is chosen according to \eqref{eq:finalconjugacy}.
Since $k_2$ is independent of $\delta$, this realization leaves us free to
decrease $\delta$ later.

\section{Two-column translations, upper arcs and the return map}\label{sec:columns}

On the angular circle we prescribe a periodic potential with a
minimum at $s=0$ and a maximum at $|s|=\frac{1}{2}$. Near the minimum we need the
two steps of Section~\ref{sec:bottom}. Near the maximum the changes in momentum
in the two columns must have different constant terms. To join these
regions we let the gain in momentum over a pair of steps approach
the combined width $2d$ of the positive and negative parts of $|v|<d$
in a common momentum coordinate and then decrease.
Two adjacent folds occur in this transition. We first construct the
functions that describe both folds.

\subsection{The double fold and the periodic potential}

Let $h_b^0=0.4$ and take a smooth nonnegative even probability kernel $\eta_{\beta_0}$
supported in $[-\beta_0,\beta_0]$, with $0<\beta_0<0.001$ sufficiently small. Set
\[
 B_0(t)=
    \begin{cases}
       \frac{1+t^2}{2},& |t|\le1,\\
       |t|,& |t|\ge1,
    \end{cases}\qquad
  B_f=B_0*\eta_{\beta_0},\qquad a_0=B_f(0),\qquad
                U_f(t)=2(B_f(t)-a_0).
\]
Then $B_f$ is smooth, even and convex, with $B_f\ge|t|$ and equality for $|t|\ge1+\beta_0$.
We have $0.5\le a_0<0.501$ and $0\le B_f''\le1$. For $|t|\le1-\beta_0$ we have $U_f(t)=t^2$.

With $\beta_0$ fixed, choose $\varepsilon_0>0$ sufficiently small that, in particular,
$(2+\beta_0)\varepsilon_0<10^{-4}$. Put $h_b=h_b^0-\varepsilon_0 a_0$ and define
\begin{equation}\label{eq:foldH}
 \mathfrak h(y)=4y+\varepsilon_0 U_f\left(\frac{y-h_b^0}{\varepsilon_0}\right)
      +2\varepsilon_0\left(B_f\left(\frac{y+h_b}{\varepsilon_0}\right)
                                 -\frac{y+h_b}{\varepsilon_0}\right).
\end{equation}
The intervals on which the two corners are smoothed are disjoint.
For $y\le 0.39$ we have $\mathfrak h(y)=2\varepsilon_0 B_f(\frac{y+h_b}{\varepsilon_0})$, and for $y\ge-0.39$ the last term of \eqref{eq:foldH} vanishes.
Thus
\begin{equation}\label{eq:foldbounds}
 \begin{aligned}
   &\mathfrak h(y)\ge\max\{4y,2(y+h_b),2\varepsilon_0 a_0\},
          \qquad \mathfrak h(y)=4y\ \Longleftrightarrow\ y=h_b^0,\\
   &\mathfrak h(y)=-2y-2h_b\quad(y\le-0.41),\\
   &\mathfrak h(y)=6y-2h_b^0-2\varepsilon_0 a_0\quad(y\ge 0.41).
 \end{aligned}
\end{equation}
For $r\ge0,\ t=\frac{r-h_b^0}{\varepsilon_0}$ we also have
\[
  \mathfrak h'(r)+\mathfrak h'(-r)
      =4+2(B_f'(t)-B_f'(t+a_0))\ge4-2a_0>2.99 .
\]

Set $B_*=1.74$. Modify $\mathfrak h$ on the left to obtain a function $\mathfrak h_c$ which agrees
with it for $y\ge-1.1$, is constant for $y\le-1.5$ with value $B_*$, and satisfies
$-2\le\mathfrak h_c'\le0$ in between. Since $\mathfrak h(-1.1)=1.4+2\varepsilon_0 a_0$, we can take as derivative a smooth step
decreasing from zero to $-2$ and translate it to give the required
integral.

Choose $\chi_\mu$ supported in $|y-0.4|<0.02$ and equal to one near $0.4$.
For a small parameter $\mu_f$ set
\begin{equation}\label{eq:foldGD}
       G_f(\zeta)=\mathfrak h(-\zeta),\qquad
        D_f(\zeta)=\mathfrak h_c(\zeta)+\mu_f\chi_\mu(\zeta).
\end{equation}
Both functions are strictly positive. The modification on the left
only increases the derivative there, so $D_f'-G_f'>2.5$.
Section~\ref{sec:parabolic} gives the remaining conditions on $\beta_0,\varepsilon_0$ and explains
the choice of $\mu_f$ in the actual equations for the four phases.

Fix $R>100$ sufficiently large, choose the constant $C_0$ of
Section~\ref{sec:bottom} with $C_0>20R$, and recall $L,V,S_*,P_c,W_0$ from \eqref{eq:scales2}.
Put
\[
     s_*=(4R+200)\rho,\qquad
         \zeta=\frac{s-s_*}{2\rho},\qquad s_{\rm end}=s_*+40\rho .
\]
On $0\le s\le 0.5$ we construct $\ell(s)$ and extend it as an odd function of period
one. We take the even potential of period one satisfying $U(0)=0,\ U'=\ell$.

On $0\le s\le4R\rho$ set $\ell=s$. For $-30\le\zeta\le20$ set
\begin{equation}\label{eq:foldell}
                       \ell(s)=W_0-\rho G_f(\zeta).
\end{equation}
For $\zeta\le-0.41$ the slope in \eqref{eq:foldell} is three.

In the intervening interval first vary the slope smoothly from one
to three. Then add a nonnegative bump to the derivative so that the
value at the right endpoint agrees with \eqref{eq:foldell}. Place the transition
just to the right of $4R\rho$ in an interval of length $20\rho$. Support the
bump in the next interval of length $100\rho$, keeping its shape fixed
and adjusting its mass. The increase before adding the bump is
$O_R(\rho)$, so the required mass is $W_0+O_R(\rho)>0$. This gives $\ell'\ge1$ throughout the
joining interval. The function $\ell$ attains its unique maximum on
the interval of \eqref{eq:foldell}, and for $\zeta\ge 0.41$ we have $\ell'=-1$.

Write $\ell_{\rm end}=\ell(s_{\rm end})$. On $s_{\rm end}\le s\le 0.5$ require
$1\le-\ell'\le6$, with $s\le 0.02$ implying $\ell'=-1$ and $s\ge 0.35$ implying $\ell=0.5-s$.
It suffices to start with $-\ell'=1$ and add a smooth nonnegative function
supported in $(0.02,0.34)$ with integral $\ell_{\rm end}+s_{\rm end}-0.5=0.6+O_R(\rho)$ and supremum less than five.
We may multiply a fixed bump of mass one by this integral.
Hence $\ell$ has uniform bounds of every order on this interval.

The resulting $\ell$ is positive on $(0,0.5)$ and bounded above by $W_0-2\rho\varepsilon_0 a_0$.
On the whole circle its derivatives of each fixed order are
bounded by a polynomial in $k$.

For $0\le s\le 0.5$ the condition $U(s)\le6S_*$ implies $s=O_R(\rho)$.
Between the left endpoint of the bump on the increasing branch and the first point where
$\ell$ reaches any fixed small positive value, $U$ increases by at
least a positive constant depending on this value times $\rho$.
Indeed, after dividing the angle by $\rho$, the function $\ell$ on this
interval converges uniformly to the cumulative integral of a fixed
nonnegative bump. Hence all points with $U(s)\asymp S_*$ are on the increasing
branch, with $\ell(s)=o(1)$. Since $U(s)\le s\ell(s)$, we have $\ell(s)\ge c_R\frac{S_*}{\rho}$. This gives a lower
bound by an inverse power of the large parameter when we solve
for the angle in terms of energy.

\subsection{Vertical translations and area coordinates}

For the angle $u$ use the coordinate of Section~\ref{sec:bottom}, denoted by
$s$ in either column. Near zero momentum we prescribe $\Bmap$ in
$(u,v)$ coordinates by $(u,v+g(u))$, where $g$ has period two.

In column $\AAcol$ define $g_A$ first. On the increasing branch,
at the double fold and wherever $\ell\ge 0.75$ on the subsequent
decreasing branch, put $g_A(\pm s)=0.1$. On the rest of the decreasing branch take two
smooth nonincreasing functions $b_+(t),b_-(t)$. Both decrease from $\frac{1}{2}$ to zero,
with transition intervals $[0.18,0.22]$ and $[0.50,0.70]$, respectively. At points
symmetric about the corresponding midpoint their values sum to $\frac{1}{2}$.
Write
\[
   a_+(s)=0.1+\int_{\ell(s)}^{0.75} b_+(t)\dd t,\qquad
   a_-(s)=0.1-\int_{\ell(s)}^{0.75} b_-(t)\dd t .
\]

On the decreasing branch where $\ell\le 0.15$ we have $a_+=0.20-\frac{\ell}{2},\ a_-=-a_+$.
Take a smooth cutoff $\chi_2$ equal to one for $t\le 0.15$ and zero for $t\ge 0.17$.
Set
\[
                   g_A(\pm s)=a_\pm(s)-\frac{q}{8}\chi_2(\ell(s)).
\]
We use this prescription only on the indicated decreasing branch.

In column $\BBcol$ let $J_B$ be a smooth odd function, zero for $|s|\le 0.36$ and,
for $|s|\ge 0.40$, equal to $0.1\sgn s$. Use a fixed smooth nondecreasing interpolation
and extend by constants a little beyond the two ends of the column.
Set
\begin{equation}\label{eq:vertical}
 \begin{aligned}
 J_A(s)&=J_B\left(s+\frac{q}{2}\right)
             +\frac{U(s-\frac{q}{2})-U(s)}{q}-g_A(s),\\
 g(u)&=\frac{U(u-\frac{q}{2})-U(u)}{q}
                           +J\left(u-1+\frac{q}{2}\right)-J(u),
 \end{aligned}
\end{equation}
where $J$ is obtained by joining $J_A,J_B$ on the two columns.

In the collar at the right end of $\AAcol$ we have $U(0.5+x)=U(0.5)-\frac{x^2}{2}$.
The difference quotient is $\frac{x}{2}-\frac{q}{8}$ and $J_A=-0.1$. The same computation in
the left collar gives $J_A=0.1$. Both values agree with the adjacent
values of $J_B$. Hence $J,g$ are smooth of period two, $\int_0^2g=0$, and on
$\AAcol$ we have $g=g_A$.

On $\BBcol$ substitution of the first identity gives
\[
  g_B(s)=-\ell_q(s)-g_A\left(s+\frac{q}{2}\right)+J_B(s+q)-J_B(s),
    \qquad \ell_q(s)=\frac{U(s+\frac{q}{2})-U(s-\frac{q}{2})}{q},
\]
where we also extend $g_A$ by its affine formulas in the end collars.
In particular, on $|s|\le 4R\rho-q$ the translations are $0.1$
in the first column and $-0.1-s$ in the second. On the increasing branch and near the double
fold we have $g_B(s)=-0.1-\ell_q(s)$. In the chart across the stationary points $u=\pm 0.5$ of $U$ we have exactly
\begin{equation}\label{eq:positiveRoot}
          g\left(\pm 0.5+x\right)=\pm 0.20+\frac{x}{2}-\frac{q}{8}
                                              \qquad (|x|\le 0.095).
\end{equation}
Writing the difference quotients as integrals gives polynomial bounds
for all fixed orders of differentiation of $J,g$.

On the middle part of the decreasing branch, where $0.055\le\ell(s)\le 0.80$, write $\gamma_s=-\ell'(s)$.
Extend $a_\pm$ for $\ell\ge 0.75$ by the value $0.1$. Up to errors of order $O(q)$
in each fixed norm we obtain
\begin{equation}\label{eq:transtable}
\begin{array}{c|cccc}
 u\bmod 2 & s & s-1 & -s & 1-s\\ \hline
  g & a_+ &-a_+-\ell &a_- &\ell-a_-\\
  g'&\gamma_s b_+&\gamma_s(1-b_+)&\gamma_s b_-&\gamma_s(1-b_-)
\end{array}
\end{equation}

Here $b_\pm$ are evaluated at $\ell(s)$.
In column $\BBcol$ both slopes of the vertical translations are at
least $0.49$. In column $\AAcol$ both are nonnegative up to an error $O(q)$,
and whenever the slope is sufficiently small, $g_A>0.07$. In fact,
monotonicity bounds the absolute value of the integral by $0.75 b_\pm(\ell(s))$.
The same integrals also give $0.1\le a_+\le 0.20,\ |a_-|\le 0.20$ and $0.20\le\ell+a_+\le 0.91,\ 0.20\le\ell-a_-\le 0.8$.

Recalling $b_{\rm lin}$ and $z_l=-1.35\alpha$ from \eqref{eq:lowH} and $E_*$ from \eqref{eq:Estar}, put
\begin{equation}\label{eq:actualmark}
 \begin{aligned}
    c_0&=-\frac{1}{2}\int_0^2 J(u)\dd u,\qquad
          x=u-\frac{q}{2},\qquad P=p+q(c_0+J(u)),\\
    P_0&=q(c_0+0.5),\qquad P_l=q(c_0+0.5-z_l),\qquad
                c_q=q(c_0+0.5-b_{\rm lin})-E_* .
 \end{aligned}
\end{equation}
We have $|c_0|\le 0.11$. In fact $J_B$ has integral zero, and a shift by $\frac{q}{2}$
changes its integral over an interval of length one by only $O(q)$.
The difference quotient of $U$ integrates to zero on this interval,
and $|g_A|\le 0.21$. Thus $P_l>P_0>0$.

The change of coordinates satisfies $\dd x\wedge\dd P=\dd u\wedge\dd p$. Near the bottom of the
physical momentum range it takes the map
\[
   u'=u+1-\frac{q}{2},\qquad v'=v+g(u')
\]
to $x'=x+1-\frac{q}{2},\ P'=P+U(x')-U(x)$, by direct substitution of \eqref{eq:vertical}.
This is the translation of the angle by one unit composed with
the flow of
\begin{equation}\label{eq:baseH}
               \HH_b(x,P)=U(x)+c_q-P
\end{equation}
for time $\frac{q}{2}$. The coordinate $x$ still has period four, while the
Hamiltonian depends only on $x\bmod1$. In all $(x,P)$ coordinates our
convention is $\dot x=\HH_P,\ \dot P=-\HH_x$.

In column $\BBcol$ for $|s|\le 4R\rho-q$ we measure the angle from the center of
the column. Thus $x=s-\frac{q}{2}$ and $P=q(v+c_0)$. In a collar of $z=z_l$ we obtain
\[
            \HH_b(x,P)=H_{\rm lin}(z,x)-E_*=H(z,x)-E_* .
\]

By \eqref{eq:localDb}, the map $C_b^{-1}$ takes $s$ to $x$ in this collar.
When the intermediate and final samples also satisfy $|s_A|,|s'|\le4R\rho-q$, we can
use \eqref{eq:twocolumn} at the intermediate sample in column $\AAcol$. Each of the
two actual steps then advances by the above time $\frac{q}{2}$ and adds
one unit of angle.

For $P<P_l$ at small angles we shall replace arcs
of the level sets of $\HH_b$ by those of $H-E_*$. We shall only need the
replacement in the corresponding low range of $E$.
Section~\ref{sec:phase} identifies the actual coordinates on these arcs.

The two levels serve different purposes. At $P_l$ we change
Hamiltonians. We use $P_0$ to measure the time along the upper
part of an energy level. Given $e=E-E_*$, if $e+P_0-c_q$ belongs to $U([0,0.5])$, set
\begin{equation}\label{eq:sE}
             s_E=U^{-1}(e+P_0-c_q)=U^{-1}(E+qb_{\rm lin})\in[0,0.5].
\end{equation}
Call the oriented arc from $x=-s_E$ to $x=-1+s_E$, with both endpoints on
$P=P_0$, the upper arc. These endpoint angles specify the lift.
Write $qT_B(s_E)$ for its passage time. When $E+qb_{\rm lin}<0$ we do not use this
description. If we continue the arc below its two endpoints by
\eqref{eq:baseH}, the additional time is exactly $2s_E$. This extension gives
the reference motion before we insert the actual lower arc.

\subsection{Passage time on the upper arc and low-energy circuits}

We now prescribe $T_B(s)$ for $s\ge R\rho$, $s<0.5$. We measure $T_B$ in units
of a pair of steps. For $\zeta=\frac{s-s_*}{2\rho}\le14.1$ take
\begin{equation}\label{eq:TBstart}
        T_B(s)=K-\frac{1}{2}-\frac{\Lambda(s)}{\ell(s)},\qquad
            \Lambda(s)=\rho D_f(\zeta).
\end{equation}
In particular, for $\zeta\le-1.5$ we have $\Lambda=B_*\rho$. In the fixed bounded range of $\zeta$ used at the double fold,
we keep \eqref{eq:foldell} and \eqref{eq:TBstart}. Thus $\Lambda$ is the time deficit relative to the reference value,
multiplied by $\ell$. Throughout $R\rho\le s<0.5$, write
\[
          \Lambda(s)=\ell(s)\left(K-\frac{1}{2}-T_B(s)\right).
\]

On $14.1<\zeta<15$ increase $\Lambda'(s)$ smoothly and monotonically from three to
six, keeping the slope constant near each endpoint. On $15\le\zeta\le20$
prescribe $T_B'$ directly. The area condition will determine the
parameter $c$ in $(1,100)$. At $\zeta=20$ require
\[
              q T_B(s_{\rm end})=c,\qquad
                  T_B'(s)=110\frac{\ell'(s)}{\ell(s)}
                            \quad\text{in a neighborhood of this point}.
\]
We can do this with $-\ell T_B'\ge5$. Indeed $\ell'=-1$, and at the initial point
continuation with $\Lambda'=6$ gives $-\ell T_B'=6+\frac{\Lambda}{\ell}$.

Interpolate smoothly by a convex combination with the prescribed
derivative at the other end, and subtract from $T_B'$ a smooth
nonnegative bump supported in the interior. Before this last
change the total drop is $O(\rho)$. Since $K-\frac{c}{q}\sim K$, we can adjust the mass
of the bump to attain the desired final value. With the shape
fixed, $T_B$ depends affinely on $c$ with nonnegative slope.
Each fixed derivative of $qT_B$ is bounded by a fixed power of $k$.
On this interval $\Lambda>4\rho$ since $K-\frac{1}{2}-T_B$ is nondecreasing,
$\Lambda>50\rho$ holds initially, and $\ell=W_0+O(\rho)$.

For $s\ge s_{\rm end}$ take a smooth nondecreasing function $\tau_2$ equal to zero
for $s\le 0.35$ and one for $s\ge 0.425$. Start with
\begin{equation}\label{eq:TBend}
  q T_B(s)=(1-\tau_2(s))\left(c+110q\log\frac{\ell(s)}{\ell_{\rm end}}\right)
                                  +\tau_2(s)(1-2s),
\end{equation}
where for $\tau_2=1$ we take the second term alone.

To compensate for the term in \eqref{eq:foldGD} involving $\mu_f$, take a nonzero
nonnegative smooth function $\theta_2(s)$ supported in the interior of
$0.68<\ell(s)<0.72$ on the decreasing branch. We can fix its angular support since
$\ell$ has a fixed limiting profile there and the absolute slope
has fixed positive upper and lower bounds. Writing \eqref{eq:TBend} in terms of $T_B$, add to $T_B$ the correction
\begin{equation}\label{eq:zeroarea}
     \rho\mu_f
       \frac{\int_0^{0.5}\chi_\mu(\frac{s-s_*}{2\rho})\dd s}
            {\int_0^{0.5}\ell(s)\theta_2(s)\dd s}\theta_2(s).
\end{equation}

The integral of this term cancels that of the term in \eqref{eq:TBstart} involving
$\mu_f$, with weight $\ell(s)\dd s$. The interpolation of slopes up to $\zeta=15$
contains no $\mu_f$ since $\chi_\mu$ vanishes on the whole interval.
Thus the integral of $qT_B$ with respect to energy over any interval
containing both supports is independent of $\mu_f$.

The correction \eqref{eq:zeroarea} is $O(\rho^2|\mu_f|)$ in each fixed order.
It follows that from $s_{\rm end}$ to $s=0.43$,
\begin{equation}\label{eq:slopetime}
               -\ell(s) T_B'(s)\ge100\gamma_s,\qquad
                                \gamma_s=-\ell'(s).
\end{equation}
On the transition interval of $\tau_2$ we have $c+110q\log\frac{\ell}{\ell_{\rm end}}>1-2s$, and the derivative
of the final expression alone is $-2$. The interpolation therefore
preserves the inequality. In particular, on this part of the
decreasing branch where $\ell\ge 0.77$ we still have $\Lambda>4\rho$.

From $\zeta\ge10$ up to $s_{\rm end}$ we have $\ell'=-1$ and at least one of the inequalities
\[
                   \Lambda'\ge3,\qquad -\ell T_B'\ge5 .
\]
Use the first for $\zeta\le15$ and the second for $15\le\zeta\le20$.
For $\zeta\ge10$ up to $s_{\rm end}$ we also have $\Lambda>4\rho$ throughout.
For $0.425\le s<0.5$ the passage time along the upper arc agrees with
that of \eqref{eq:baseH}:
\[
   qT_B(s)=1-2s.
\]

Take a parameter $0<\varepsilon<0.01$ which we may later make arbitrarily small.
Let $\varphi_\varepsilon$ be a smooth nondecreasing step from zero to one,
centered at $\frac{B_*}{1-\varepsilon}$ with half-width $0.012$. Its values at symmetric
points sum to one. Set
\begin{equation}\label{eq:drift}
     f(X)=\varepsilon X+
              (1-\varepsilon)\int_0^X\varphi_\varepsilon(t)\dd t .
\end{equation}
Thus for $X\le1.7$ we have $f(X)=\varepsilon X$, and for $X\ge1.8$ we have $f(X)=X-B_*$.

Take $\chi_Q(X)$ smooth, equal to one for $X\le3$ and zero for $X\ge R-2$;
we refer to the energy range $E\le\frac{1}{2}(R-2)^2\rho^2$ covering its support as the low-energy window.
It may change sign in the transition region.
Section~\ref{sec:phase} prescribes its integral in \eqref{eq:chiQ}. For now we only
need uniform bounds for each fixed order. For $E>0$ set
\[
         X=\frac{\sqrt{2E}}{\rho},\qquad
                     \Gamma_\varepsilon(X)=\frac{f(X)}{X}-\varepsilon\chi_Q(X).
\]
Then $\Gamma_\varepsilon$ vanishes for $X\le1.7$. We take the increment to be zero
also for $E\le0$. It will give the increase in the time of one
circuit over $L$.

For $e\le 0.03S_*$ we first prescribe the time $T_g(e)$ of a complete reference
circuit, measured in the time units of the physical area form.
Where $E+qb_{\rm lin}\ge U(R\rho)$ fails, take the first expression below.
For $s_E\ge2R\rho$ take the second. Interpolate by a convex combination
with a fixed smooth cutoff in $\frac{s_E}{R\rho}$. The two expressions are
\begin{equation}\label{eq:twotimes}
  \begin{aligned}
    T_{\rm in}(e)&=q(L+\Gamma_\varepsilon(X))-\delta T(E),\\
    T_{\rm out}(e)&=qT_B(s_E)+2s_E
          =q\left(K-\frac{1}{2}-\frac{B_*\rho}{\ell(s_E)}\right)+2s_E .
  \end{aligned}
\end{equation}

The last equality holds because $U(s_E)=O(S_*)$, so $s_E$ is still on the
initial part of the increasing branch. In the first formula, if
we replace the arc below $P_l$ by the actual motion, the time
of a full circuit becomes exactly $q(L+\Gamma_\varepsilon)$. In the second, the
upper arc above $P_0$ takes precisely time $q T_B$. We construct the corresponding Hamiltonians in the remainder of
this section and in Section~\ref{sec:phase}.

\begin{lemma}\label{lem:twoclocks}
For $R\rho\le s_E\le3.75R\rho$ we have, in each fixed order,
\begin{equation}\label{eq:qoffset}
                 \delta T(E)+2s_E=2q+q\,O_{C^j}(k^{-\infty}).
\end{equation}
Consequently $\frac{T_{\rm in}-T_{\rm out}}{q}=O_{C^j}(k^{-\infty})$. Throughout the positive energy range $X\le3.7R$
we can write
\begin{equation}\label{eq:realdrift}
  \frac{T_g(e)+\delta T(E)}{q}
        =L+\frac{f_{\rm r}(X)}{X}-\varepsilon\chi_Q(X),
\end{equation}
where, if $s_E$ is undefined or $s_E\le R\rho$, we have $f_{\rm r}=f$.

On the remaining part $f_{\rm r}=X-B_*+O_{C^j}(k^{-\infty})$.
\end{lemma}

\begin{proof}
In the given overlap $s_E^2=2E+2qb_{\rm lin}$. The time from $z=z_l$ back to the
same line for the linear model is
\[
           2\sqrt{s_E^2-2qz_l}
             =2s_E-\frac{2qz_l}{s_E}+O(q^2 k^C).
\]
Put $a_2=\sqrt{2E}$. By \eqref{eq:logorbit} the time for $H_0$ to return from the same
level is
\[
    \frac{q}{k a_2}\arcosh\left(e^{-2kz_l}\sinh(2ka_2)\right)
         =q\left(2-\frac{2z_l}{a_2}+O(k^C e^{-4ka_2})\right).
\]

Where $H$ can differ from $H_0$, namely $z_l\le z\le-0.40\alpha$,
we have $H-H_0=O_{C^j}(q k^C)$ and, on both branches, $|H_x|,|(H_0)_x|\ge c_R\rho$.
Indeed $E\asymp_R\rho^2$, and both functions differ from $\frac{x^2}{2}$ by exponentially
small terms. On these branches take $z$ as independent variable,
solve for the angle and integrate $\frac{q}{|H_x|}$. The time difference is
at most $C q^2k^C$, with the same bound for each prescribed number of
derivatives in $s_E$. Since $a_2-s_E=O(qk^C)$, this proves \eqref{eq:qoffset}.

On this overlap $\chi_Q=0$, $\ell(s_E)=s_E$ and $f(X)=X-B_*$; substituting
\eqref{eq:qoffset} and $L=K+\frac{1}{2}$ into \eqref{eq:twotimes} shows that
$T_{\rm in}$ and $T_{\rm out}$ differ by $q\,O_{C^j}(k^{-\infty})$. Since
differentiating the interpolation cutoff and changing variables to $X$
cost at most fixed powers of $k$, this establishes \eqref{eq:realdrift}.
\end{proof}

In \eqref{eq:qoffset} the term $2q$ accounts for two full pairs of steps. We use the small smooth error only in \eqref{eq:realdrift}. The lifted angle
determines the integer number of actual steps along each orbit.

\subsection{Energy graphs and the remaining time correction}

On the quotient of the $(x,P)$ cylinder by integer angular translations,
we now construct a smooth Hamiltonian $\HH$. In a collar of $P=0$ of width
at least a fixed inverse power of $k$ it agrees with \eqref{eq:baseH}, which
also extends it to negative momenta. The upper arcs up to $P=1$ realize
the passage times prescribed in Lemma~\ref{lem:twoclocks}.
We start with the linear reference motion at the lower end and
replace the lower arc in Section~\ref{sec:phase}, retaining $t_0=\frac{q}{2}$,
$S=S_*Z_0$ and $Y_0$ from Section~\ref{sec:bottom} together with $U$, $\ell$,
$P_0,P_l$ and $c_q$ above.

Set $e_l=0.02 S_*$ and $e_c=2S_*$. For $e\le e_l$ and on a collar extending just beyond this range
we describe the energy curves as graphs $P=P(x,e)$ on the level $\HH=e$.
Above $e_l$ we use only the upper arc $s_E\le x\le 1-s_E$, where $s_E$ is defined by
\eqref{eq:sE}. On these graphs the area form $\dd x\wedge\dd P$ gives time density $-\partial_e P$ with
decreasing angle.

Let $\chi_3$ be smooth and nonincreasing, equal to one up to four
and zero from six onwards. Take $\chi_4$ smooth and nondecreasing,
zero up to $-0.8$ and one from $-0.2$ onwards. We start with
\begin{equation}\label{eq:baselevels}
 \begin{aligned}
    P_b&=U(x)+c_q-e,\qquad P_t=P_c-\frac{e+S(x)}{V},\\
    A&=\chi_3\left(\frac{U(x)}{S_*}\right)\chi_4\left(\frac{e}{S_*}\right),
                 \qquad P^{(0)}=A P_b+(1-A)P_t .
 \end{aligned}
\end{equation}

For $e\le2.4S_*$, on the support of $A$ the distance of $x$ from the
nearest integer is $O_R(\rho)$. Thus $Z_0(x)>0.99$, and since $e\ge-0.8S_*$ we have
$P_t<P_c-0.19\frac{S_*}{V}$. Also $P_t=P_c+O(\frac{S_*}{V})$, whereas $P_b=O(S_*)$. As $\partial_e A\ge0$, we obtain
\[
        -\partial_e P^{(0)}
          =A+\frac{1-A}{V}+\partial_e A(P_t-P_b)\ge1 .
\]
For $e\ge-0.2 S_*$ and $U\le4S_*$ we have $P^{(0)}=P_b$.

At the top, where $e\le-0.08 V$, replace $P_t$ by
\[
 P=P_c-\frac{e+\bar S+\chi_5(e)(S(x)-\bar S)}{V},
                 \qquad \bar S=\int_{\T_1} S(x)\dd x .
\]

Here $\chi_5$ is a fixed smooth function of $\frac{e}{V}$, equal to one for
$e\ge-0.08V$ and zero for $e\le-0.18V$. In this region $A=0$ and $-\partial_e P=\frac{1}{V}(1+O(\frac{S_*}{V}))$.
The angular integral is exactly $\frac{1}{V}=q L$. Put
\begin{equation}\label{eq:topenergy}
       e_{\rm t}=V(P_c-1)-\bar S,\qquad E_{\rm t}=e_{\rm t}+E_* .
\end{equation}
At $e=e_{\rm t}$ we have exactly $P=1$. On a fixed momentum collar about
this level, $\HH_P=-V$ and $\HH_x=0$. Thus after adding one unit of angle
each step advances by
\[
                  1-t_0 V=1-\frac{1}{2K+1}=\frac{2K}{2K+1}.
\]

In the band
\begin{equation}\label{eq:radregion}
         -(J_0+5)S_*<Y_0<0.16S_*
\end{equation}
use Proposition~\ref{prop:discretetime} to replace $H_c=Y_0-S$ by $\widehat H$.
Take $m_0\ge m+10$, increasing the fixed order first if necessary,
and $M_0>m+10$. The original Hamiltonian agrees with $H_c$ on the
whole support needed for this modification.

In fact, where
$A>0$ the change in $P$ from $P_t$ is downwards, so $Y_0>0.19S_*$.
The cutoff at the top acts only at $|e|\ge 0.08V$, away from \eqref{eq:radregion}.
Also, by \eqref{eq:radialchange} and \eqref{eq:markedM},
\[
               |Y_f-Y_0|+\Delta |M_f|=o(S_*).
\]

If the time densities differ, $e+S(x)$ must lie in \eqref{eq:thinstrips}.
Hence $e\le o(S_*)$. If also $U(x)\le6S_*$, then $e\le-0.99 S_*+o(S_*)$, so again $A=0$ at this angle. Every nonzero contribution therefore
occurs once on the corresponding energy circle.
The Hamiltonians agree on open collars at both ends of \eqref{eq:radregion}.
At a given energy both the angles and the points of entry and
exit are consequently the same. Since $\widehat H_P<0$, the level is still
a single-valued graph. This verifies the conditions for integrating
over a complete circle in Proposition~\ref{prop:discretetime}.

Let $T_b(e)$ denote the time of a full circuit after these two changes,
with the linear reference motion still in place.
For $e\le 0.03 S_*$ set $b(e)=T_g(e)-T_b(e)$. Then
\begin{equation}\label{eq:residualhigh}
 \begin{aligned}
    &b(e)=0\quad(e\le-(J_0+3)S_*),\\
    &|b|\le C\frac{\rho}{S_*},\qquad
                       \int_{e_{\rm t}}^{0.03 S_*}|b|\dd e\le C\rho,\\
    &\|b\|_{C^j}\le C k^{C_j}q^{-C_j\epsilon_c}\qquad (j\le m_0).
 \end{aligned}
\end{equation}
In fact the integral over the angle of the difference between
the time density of \eqref{eq:baselevels} and $\frac{1}{V}$ is at most $C\rho(1+\frac{1}{V}+\frac{1}{S_*})$ in absolute value.
Flattening the top preserves the total time.

The time change in Proposition~\ref{prop:discretetime} is $g_*+r_*$, so the most rapidly varying
part of the first expression in \eqref{eq:twotimes} has already been subtracted.
In the range where we use that expression, $\delta T$ is $O_R(\rho)$.
The remaining fixed order estimates follow from Lemma~\ref{lem:lowtime} away
from $e=0$. In the second expression $s_E=O_R(\rho)$ and $\ell(s_E)\ge R\rho$, so each
differentiation costs at most a fixed power of $k$.

The changes are supported on energy intervals of total length
$O(S_*)$, which gives the integral bound. The exponents $C_j$ for
fixed orders can be taken independent of $\epsilon_c$. The coefficient
$C$ may depend on $\epsilon_c$ and $J_0$.

Choose two fixed small angular intervals where $Z_0$ differs
from $0.05$ and $0.15$, respectively, by at most $0.002$. Keep both a positive distance
from angle zero. We may include their reflected copies symmetrically.

For $-(J_0+3)S_*\le e\le 0.03S_*$, on at least one of the two intervals $e+S(x)$ stays at
a distance from all the strips in \eqref{eq:thinstrips} of at least $0.02 S_*$.
Indeed the two sets of possible values are separated by between
$0.096 S_*$ and $0.104 S_*$. The strip used to give zero integral has width
$0.04 S_*$ and lies at distance at least $0.48 S_*$ from every integer multiple
of the basic spacing.

For $e\ge-0.005S_*$ always use the interval with $Z_0$
near $0.15$. In both intervals the original $A$ vanishes and we
are far from the modification at the top. Even if $R_f$ has a
nonzero constant value between two strips, the time density
there is still $\frac{1}{V}$.

Cover the indicated range of $\frac{e}{S_*}$ by a finite chain of successively
overlapping open intervals. For each interval choose one of the
angular intervals just found and a nonnegative smooth density
$\theta_i$ there of integral one. Use the angular interval near $0.15$
on the last energy interval and denote its density by $\theta$.

Arrange that only this last interval meets $e_l$ and a collar on
either side. This is possible by taking short intervals first and
combining those at this end.

Take a subordinate partition of unity
$\varphi_i(e)$, and choose $\beta_i(e)$ of integral one supported in the overlap
of intervals $i,i+1$. The profiles are fixed after scaling in $\frac{e}{S_*}$,
so $\|\beta_i\|_\infty\le C S_*^{-1}$. Set
\[
  m_i=\int_{e_{\rm t}}^{0.03 S_*}\varphi_i(e)b(e)\dd e,\qquad
  M_i=\sum_{j\le i}m_j,\qquad
  b_i=\varphi_i b+M_{i-1}\beta_{i-1}-M_i\beta_i ,
\]
with the incoming term in the first interval and the outgoing term
in the last both zero. Then $\sum b_i=b$, and all but the last summand
have integral zero. To each momentum graph add
\begin{equation}\label{eq:safeshift}
              -\sum_i\theta_i(x)\int_{e_{\rm t}}^e b_i(a)\dd a .
\end{equation}

Only the last term can leave a constant multiple of $\theta(x)$ at the
end of its interval. By \eqref{eq:residualhigh} the change in height is $O(\rho)$, and
that in density is $O(\frac{\rho}{S_*})=o(\frac{1}{V})$. Hence the graphs are still monotone
in energy. Since $V\rho=o(S_*)$, the changes do not reach any of the narrow
strips of \eqref{eq:thinstrips}. The angular integral of the time density changes
by precisely $b$, so the circuit now takes time $T_g$.

\subsection{Upper-arc area and fixed boundary collars}

For $e_l\le e\le2.4S_*$ consider only the upper arc. Both the correction of
Proposition~\ref{prop:discretetime} and the cutoff at the top are absent here.
For the reference graph \eqref{eq:baselevels} the time along this arc is
\begin{equation}\label{eq:baseupperclock}
   \mathcal L_0(e)=\frac{1}{V}
                  +\left(1-\frac{1}{V}\right)I_\chi-2s_E,\qquad
                      I_\chi=\int_{\T_1}\chi_3\left(\frac{U(x)}{S_*}\right)\dd x .
\end{equation}
Indeed $\chi_4=1$, so deleting the extension into $P<P_0$ from a full
circuit removes exactly an angular interval of length $2s_E$
and density one.

Put $\mathcal L(e)=q T_B(s_E)$. In the indicated energy range,
$s_E$ lies on the increasing branch and is $O_R(\rho)$. Hence
\[
        \mathcal L(e)=q\left(K-\frac{1}{2}
                         -\frac{B_*\rho}{\ell(s_E)}\right),\qquad
                 |\mathcal L-\mathcal L_0|\le C\frac{\rho}{V}.
\]

At $e_l$ and in an open collar about it, \eqref{eq:twotimes} and \eqref{eq:baseupperclock} give
$b=\mathcal L-\mathcal L_0$ since we have removed the same interval of length $2s_E$
from both graphs. Thus the formula extending from this collar
up to $2.4 S_*$ is
\begin{equation}\label{eq:uppercollar}
       P(x,e)=P^{(0)}(x,e)+C(x)-
                     \theta(x)\int_{e_l}^e(\mathcal L-\mathcal L_0)(t)\dd t .
\end{equation}

Here $C(x)$ is exactly the value of \eqref{eq:safeshift} at $e_l$,
a multiple of $\theta(x)$ by a constant of size $O(\rho)$.
This constant need not vanish. We still have $-\partial_e P>0$. All fixed
order derivatives of \eqref{eq:uppercollar} are bounded by fixed powers of $k$
since $C(x)$ depends only on the total already integrated.
This gives a common open collar for the two constructions.

At $e=e_c=2S_*$ write $P_*(x)=P(x,e_c)$. It coincides on $U\le4S_*$ with $P_b$ and on
$U\ge6S_*$ is $P_c+O(\frac{S_*}{V}+\rho)$. The entire graph lies below $P_c-\frac{S_*}{V}$.
Write $E_c=e_c+E_*$. For $s_{E_c}\le x\le1-s_{E_c}$ we obtain
\[
 \mathcal A_*=\int_{s_{E_c}}^{1-s_{E_c}}(P_*(x)-P_0)\dd x
                              =P_c+O\left(\frac{S_*}{V}+\rho\right).
\]

We must fill precisely this area. Write $V_0(x)=U(x)+c_q-P_0,\ e_{\max}=V_0(0.5)$ and require
\begin{equation}\label{eq:volumechoice}
               \int_{e_c}^{e_{\max}}\mathcal L(e)\dd e=\mathcal A_* .
\end{equation}

The left-hand side is affine in $c$. For $c=1$ the contribution
up to $s_{\rm end}$ is $O(qK\rho)=o(1)$ since $\dd e=\ell(s_E)\dd s_E$ and the angular width is $O_R(\rho)$.
Beyond this point $\mathcal L\le1+o(1)$ and the energy interval has length at
most $0.55$. The total is therefore less than $\mathcal A_*$.
For $c=100$ the interval $0.05\le s_E\le 0.20$ alone has $\ell\ge 0.30$ and contributes more
than one. This determines a unique value in $(1,100)$ for $c$. The slope
has a fixed positive lower bound. By \eqref{eq:zeroarea} the choice
is independent of $\mu_f$.

The region lies between $P=P_0$ and $P=P_*(x)$ with angles between
$s_{E_c}$ and $1-s_{E_c}$. We first construct reference arcs as momentum
graphs $P_b^*(x,e)$ for $e_c\le e\le V_0(x)$. Near $e_c$ they must agree with \eqref{eq:uppercollar}.
Along the lower boundary and for $e\ge e_h=V_0(0.43)$ they must agree with $P_b$.

Write
\[
        \Delta_*(x)=P_*(x)-P_0,\qquad R(x)=V_0(x)-e_c .
\]
For $U(x)\le4S_*$ we have $\Delta_*(x)=R(x)$, and throughout this region $\Delta_*(x)\ge R(x)$.
In fact $P_t>P_b$ in the interpolation region. At angles with the
extra change in height we have $P_t\ge 0.67-o(1)$ and $P_b\le 0.55+o(1)$.

We first choose a density where $U(x)\ge3.5 S_*$. Here $R(x)\ge1.4 S_*$.
At the upper boundary take a cutoff $e_1$ equal to one for
$0\le e-e_c\le k^{-C_1}$ and zero for $e-e_c\ge2k^{-C_1}$. Use $a(x,e)=-\partial_e P(x,e)$ from \eqref{eq:uppercollar}.
Choose $C_1$ so large that $\int e_1 a\,\dd e=o(S_*)$ uniformly.

At the lower boundary take $e_2$ equal to one for $V_0(x)-e\le\frac{S_*}{10}$ and zero
beyond twice this width. Also require it to be one for $e\ge e_h-\epsilon_h$,
dropping this extra condition for $e\le e_h-2\epsilon_h$. Both cutoffs have values
in $[0,1]$. To combine two collars on which a cutoff is one,
multiply the complementary cutoffs and subtract from one.

Here $\epsilon_h>0$ is fixed and so small that $e_h-2\epsilon_h>V_0(0.425)$. Thus on the extra
collar the prescribed time already agrees with that for $P_b$.
The supports of $e_1,e_2$ are disjoint. On $[e_c,V_0(x)]$ set
\begin{equation}\label{eq:capdensity}
 \begin{aligned}
 a_{\rm cap}(x,e)&=e_1 a+e_2+(1-e_1-e_2)c_1(x),\\
 c_1(x)&=\frac{\Delta_*(x)-\int_{e_c}^{V_0(x)}(e_1 a+e_2)\dd e}
                     {R(x)-\int_{e_c}^{V_0(x)}(e_1+e_2)\dd e}.
 \end{aligned}
\end{equation}

To see that the denominator of $c_1(x)$ is at least $\frac{R(x)}{2}$, note that
whenever $[e_c,V_0(x)]$ meets the upper collar near $e_h$, the height $R(x)$ has a
fixed positive lower bound (since $\ell=0.5-s$ for $s\ge 0.35$ and $\ell\ge 0.15$
on $[0.20,0.35]$), whereas that collar has width at most
$V_0(0.5)-V_0(0.43)+2\epsilon_h=\frac{0.07^2}{2}+2\epsilon_h$, less than one
quarter of the lower bound on $R(x)$; when the upper collar is not met, $R(x)\ge1.4S_*$
gives the inequality directly.

The numerator is also at least $\frac{R(x)}{2}$, since $\Delta_*\ge R,\ \int e_1a\,\dd e=o(S_*)$. Hence $c_1$
has a fixed positive lower bound and polynomial bounds for each
fixed order of derivatives. For $3.5S_*\le U(x)\le4S_*$ we have $a=1,\ \Delta_*=R$, so $c_1=1$.
On the rest of the region with smaller $U(x)$ we can take $a_{\rm cap}=1$.

Set
\[
                  P_b^*(x,e)=P_0+\int_e^{V_0(x)} a_{\rm cap}(x,t)\dd t .
\]
By \eqref{eq:capdensity} we have $P_b^*(x,e_c)=P_*(x)$. The energy derivative in the upper collar
agrees with that of \eqref{eq:uppercollar}, so the graphs coincide throughout
that collar. At the lower boundary the integral starts at $V_0(x)$
when read in the direction of decreasing energy, giving $P_b^*=P_b$
on the lower collar.

Let $\mathcal L_b(e)$ be the passage time along the
reference arc. In open collars of $e_c,e_h$ we have $\mathcal L_b=\mathcal L$.

\subsection{Adjusting the area density along the arcs}

In the rectangle $e_c\le e\le e_h$ parametrize the reference graphs by
\[
       y=\frac{x-s_E}{1-2s_E}\in[0,1],\qquad
                 \Psi(e,y)=(x,P_b^*(x,e))
\]
where $\ell(s_E)$ is bounded below by a fixed inverse power of $k$ and
$1-2s_E\ge 0.14$. Thus $\Psi$ and its inverse have polynomial bounds in each
fixed order. We have
\[
       \Psi^*(\dd x\wedge\dd P)=f_1(e,y)\dd e\wedge\dd y,
       \qquad f_1=(1-2s_E)a_{\rm cap}(x,e).
\]

This density is bounded below by a fixed positive constant, and
$\int_0^1 f_1\dd y=\mathcal L_b(e)$. Take $\omega_1(y)$ smooth, zero on collars of width $k^{-C_2}$ at the two
ends, equal to one beyond twice this width, and satisfying $0\le\omega_1\le1$.
Put
\[
     U_1(e)=\int_0^1 \omega_1(y) f_1(e,y)\dd y,\qquad
     g_1=f_1\left(1+\omega_1\frac{\mathcal L-\mathcal L_b}{U_1}\right).
\]

The time $\mathcal L$ has a fixed positive lower bound in this rectangle.
Take $C_2$ large enough that $\mathcal L_b-U_1$ is smaller than half that lower
bound. Then $g_1\ge k^{-C}$. The two densities agree in a collar of the
entire boundary of width bounded below by an inverse power of
the large parameter. Derivatives of either density of each fixed
order have polynomial bounds.

Here we use that for the times in
\eqref{eq:TBstart}--\eqref{eq:zeroarea}, after multiplication by $q$ even the rapid decrease
costs only fixed powers of $k$ under differentiation.
Integrating in $y$ gives for $g_1$ precisely $\mathcal L$.
By \eqref{eq:volumechoice} and agreement for $e\ge e_h$, its total integral equals that
of $f_1$.

We give a change of coordinates that fixes a boundary collar and
has polynomial derivative bounds. Map the rectangle affinely to
the unit square with scale factors bounded above and away from
zero. Write the new coordinates as $x_1,y_1$ and the transformed
densities as $f,g$.

Take smooth cutoffs $c_1(x_1),c_2(y_1)$ with values in $[0,1]$,
zero in slightly smaller collars at either end and equal to one
before the collars of agreement end. Put
\begin{align*}
          h&=(1-c_1c_2)f=(1-c_1c_2)g,\\
       R_1(x_1)&=\int_0^1 (g-h)(x_1,t)\dd t,\qquad
       S_1(y_1)=\int_0^1 (f-h)(t,y_1)\dd t,\\
        m_1&=\int_0^1 R_1=\int_0^1 S_1,\qquad
        \mu_0(x_1,y_1)=h(x_1,y_1)+\frac{R_1(x_1)S_1(y_1)}{m_1}.
\end{align*}

Then $\mu_0$ has the column integrals of $g$ and the row integrals
of $f$, and agrees with both near the boundary. Both $m_1$
and $\mu_0$ have lower bounds by inverse powers of the large parameter,
since $h\ge(1-c_1c_2)k^{-C}$ and $\frac{R_1 S_1}{m_1}\ge c_1c_2 k^{-C'}$. Solve the two one-dimensional equations
successively,
\begin{align*}
       \int_0^{y_1'}\mu_0(x_1,t)\dd t &=\int_0^{y_1}g(x_1,t)\dd t,\\
       \int_0^{x_1'}f(t,y_1')\dd t &=\int_0^{x_1}\mu_0(t,y_1')\dd t .
\end{align*}

Both changes of variables are diffeomorphisms. Each is exactly
the identity on both end collars by equality of the total
integrals. In the end collars of the other variable, the three
densities already agree along the entire column or row.
Implicit differentiation gives polynomial bounds in each fixed
order for the changes of variables and their inverses.
Composing and returning to the rectangle yields $\Psi_1$ with
\[
        \Psi_1^*(f_1\,\dd e\wedge\dd y)=g_1\,\dd e\wedge\dd y.
\]

At $\Psi\Psi_1(e,y)$ set $\HH=e$ and join to the original Hamiltonian
along the four sides. The resulting arcs are regular and are traversed
in the direction of decreasing $y$, since $\iota_{X_{\HH}}(g_1\,\dd e\wedge\dd y)=\dd e$.
Thus their passage times equal $\mathcal L$ exactly. The arcs need no
longer be graphs of momentum over angle after the rearrangement.

All interior points still satisfy $P>P_0$. Near $P_0$ we retain
\eqref{eq:baseH} on a collar of width bounded below by an inverse power of
the large parameter. This follows also from the polynomial bounds
for $\Psi,\Psi_1$ and their inverses, since the parameter rectangle has
boundary collars of this width.

Above $e_h$ we use $P_b$ directly.
Although the endpoint $x=0.5,\ P=P_0$ is a point of tangency, $\dot x=-1$ still holds.
Below $e_c$ the graphs in \eqref{eq:baselevels} and \eqref{eq:uppercollar} also give \eqref{eq:baseH} near the
bottom.

In fact, for $|P-P_0|$ sufficiently small compared with $S_*$,
if $e\le e_c$ then $e\ge-0.2S_*$ and $U(x)<4S_*$. Everywhere else the height exceeds
$P_0$ by at least a fixed multiple of $S_*$. Thus we may extend
into $P\le P_0$ by $\HH_b$, and this formula holds throughout $|P|\le k^{-C}$.

The resulting $\HH$ is smooth on the whole cylinder up to $P=1$.
For $e\le e_l$ the full circuit, including any segment in the extension
into $P<P_0$, takes time $T_g(e)$. When $s_E$ is defined and $s_E\ge2R\rho$, the upper arc
obtained by removing the extension takes exactly time $qT_B(s_E)$.
Its angular lift runs from $-s_E$ to $-1+s_E$ since the rearrangement
of the rectangle fixes the boundary and the interior of the arc
stays in a single lift of $0<x<1$.

\subsection{Removing the radial shear and composing the return map}

In \eqref{eq:radregion} set
\begin{equation}\label{eq:regularhigh}
        H_{\rm reg}=\HH-R_f(P)-
                    \Delta M_f\left(x,\frac{Y_f(P)}{\Delta}\right)
\end{equation}
and take $H_{\rm reg}=\HH$ elsewhere. Both subtracted terms vanish on full
collars at the two ends of this band.

In the momentum strips corresponding to \eqref{eq:thinstrips} and in their
neighborhoods of width $cS_*$ in the variable $Y_0$ we have $\HH=\widehat H$
and hence $H_{\rm reg}=H_c$. Here $c>0$ denotes a sufficiently small collar constant, distinct from
the parameter in the area equation. The cutoff at the
lower end, the displacement \eqref{eq:safeshift} and the rearrangement of the
upper arcs all avoid these neighborhoods.
On the support of \eqref{eq:safeshift} we may need to subtract from $\HH$ a
nonzero constant value of $R_f$, but $R_f'=M_f=0$.

Therefore on a fixed compact cylinder in physical coordinates,
\begin{equation}\label{eq:regsmall}
        \|H_{\rm reg}\|_{C^{m+4}}
                   \le C k^C q^{-C_m\epsilon_c},\qquad
                               C_m\epsilon_c<\frac{1}{4}.
\end{equation}
Indeed, once we have removed the rapidly varying terms in \eqref{eq:regularhigh},
on the angular intervals where we correct the time it suffices
to differentiate $P(x,e)$ implicitly. The lower bound for $-\partial_eP$
and the estimates \eqref{eq:residualhigh} give the stated bound. Elsewhere the
cost is only polynomial.

First take $m_0$ sufficiently large and
then choose $\epsilon_c$ so that \eqref{eq:regsmall} holds. Only then fix the number
of iterations and the integer $J_0$ in Proposition~\ref{prop:discretetime}.
The number of patches and the constants of the fixed cutoffs
may depend on $\epsilon_c$, but the number of factors in each product
arising from implicit differentiation depends only on $m$.
At time $t_0$ the flow $\Phi_{H_{\rm reg}}^{t_0}$ and its inverse converge to the
identity in physical $C^m$ by the variational equations.

Set
\[
   S_f=\Phi_{R_f}^{t_0},\qquad
      \mathcal K_0=\Phi_{\HH}^{t_0}
                         \left(\Phi_{H_{\rm reg}}^{t_0} S_f\right)^{-1}.
\]
For each step that can meet a strip in \eqref{eq:thinstrips}, the map $\mathcal K_0$
coincides with the correction in \eqref{eq:Kcap}, namely $\mathcal K$.
Elsewhere the two fields agree and $S_f=\Id$, so $\mathcal K_0=\Id$.

To check the localization, use \eqref{eq:modham} and \eqref{eq:markedM} on the strips to
bound the first derivatives of $\widehat H$ uniformly.
On the remaining region use \eqref{eq:regsmall}. All the required forward
and inverse flows and $S_f^{\pm1}$ have one-step displacements bounded
by $C k^C q^{\frac{3}{4}}$, smaller than every collar used to separate the changes.
Thus no short orbit segment needed for the comparison can meet
both types of modification. This gives $\|\mathcal K_0-\Id\|_{C^m}\le C q^{M_0}$.
The map preserves area and commutes with translation of the
angle by one.

Returning to the angle of period four and the physical momentum, put
\[
   R_1(u,p)=(u+1,p),\qquad
   A_{\rm top}(u,p)=
      \left(u-\frac{q}{2}+
          \chi_{\rm top}(p)\left(\frac{q}{2}-\frac{1}{2K+1}\right),p\right),
\]
where $\chi_{\rm top}$ is the upper-collar cutoff of Section~\ref{sec:scattering}.

By Propositions~\ref{prop:positivedisk} and~\ref{prop:sharp}, for $p\ge 0.554q$ we have
\begin{equation}\label{eq:highT}
                      \Tmap=R_1 A_{\rm top} S_f .
\end{equation}
Modulo four the $M$ full turns of the principal angle disappear,
and the angle $\omega_0 t_0 R_f'$ in radians gives precisely the horizontal
displacement of $S_f$ in our angular units.

Next extend \eqref{eq:actualmark}. By the choice of $c_0$ the function $c_0+J(u)$
has a primitive $G_0(u)$ of period two. Take a momentum cutoff $\zeta_0$
equal to one for $|p|\le 0.10$ and zero for $|p|\ge 0.20$. Define
\begin{equation}\label{eq:physicalZ}
    Z=\Phi_{-\frac{q}{2}p\zeta_0(p)}^1
                   \Phi_{-q G_0(u)\zeta_0(p)}^1 .
\end{equation}
The vertical translation precedes the angular translation.
For $|p|\le 0.08$ the map $Z$ therefore yields the coordinates of
\eqref{eq:actualmark}, namely $(x,P)$. For $|p|\ge 0.20$ we have $Z=\Id$.
Hence $Z$ and $S_f$ have disjoint supports and commute.
The map $Z$ also commutes with $R_1^2$ and satisfies $Z^{\pm1}-\Id=O_{C^m}(q k^C)$.

On the nonnegative half-cylinder and in an open collar on the
negative side set
\begin{equation}\label{eq:Bpos}
       \Bmap_+=Z^{-1}R_1\mathcal K_0\Phi_{H_{\rm reg}}^{t_0}
                                      Z R_1^{-1} A_{\rm top}^{-1}.
\end{equation}
Lift every one-step flow using its actual short time.
By the preceding estimates $\Bmap_+$ preserves area, has period two
in the angle and satisfies $\|\Bmap_+-\Id\|_{C^m}=o(1)$. By \eqref{eq:highT}, on $p\ge 0.554q$ we have exactly
\begin{equation}\label{eq:highstep}
               \Bmap_+\Tmap= Z^{-1}R_1\Phi_{\HH}^{t_0} Z .
\end{equation}
Here we only used that $S_f$ commutes with $Z$ and that the three
angular shears commute with one another. This identity holds
for the indicated step even if the final momentum is negative.
We then continue on the actual negative side.

On $|p|\le k^{-C_3}$, with $C_3$ fixed sufficiently large,
\eqref{eq:Bpos} also gives exactly
\begin{equation}\label{eq:actualvertical}
                       \Bmap_+(u,p)=(u,p+qg(u)).
\end{equation}

In fact $R_1^{-1}A_{\rm top}^{-1}$ first gives $(u-1+\frac{q}{2},p)$ and applying $Z$ then gives
$x=u-1,\ P=p+q(c_0+J(u-1+\frac{q}{2}))$.
Following $\HH_b$ for half a pair of steps decreases $x$ by $\frac{q}{2}$
and increases $P$ by $U(u-\frac{q}{2})-U(u)$. Finally $Z^{-1}R_1$ recovers the original
angle $u$ and subtracts $q(c_0+J(u))$ from the momentum, as in \eqref{eq:vertical}.

The whole motion stays in the collar where \eqref{eq:baseH} is exact,
since the collar may first be chosen of width at least $2k^{-C_3}$
and $qk^C=o(k^{-C_3})$. Thus \eqref{eq:actualvertical} applies after any low-momentum step on the
positive disk.
On a fixed collar near $p=1$ we have $\HH_P=-V$ and $t_0 V=\frac{1}{2K+1}$, so $\Bmap_+=\Id$.

Finally define
\begin{equation}\label{eq:Bpair}
    \Bmap_0=
       \begin{cases}
            \Bmap_+,&p\ge0,\\
            F\Bmap_+^{-1}F,&p<0 .
       \end{cases}
\end{equation}
Extend the flow into negative momenta by $\HH_b$. By \eqref{eq:actualvertical} both
the domain and range of $\Bmap_+$ contain the nonnegative half-cylinder
and an open collar on the negative side.
Since $g(u+2)=g(u)$, the two expressions in \eqref{eq:Bpair} agree near zero.
It follows that $\Bmap_0$ is smooth and preserves area on the closed annulus.
It has period two in the angle, converges to the identity in
physical $C^m$ and is the identity near both boundary circles.

Its lift close to the identity extends by the identity beyond
the boundary. The displacement has Lipschitz constant less than
one, so the map is a diffeomorphism. Also
\[
                      F\Bmap_0 F=\Bmap_0^{-1}.
\]

In fact a crossing of zero momentum can start only at $|p|=O(q)$,
where the assertion follows directly from \eqref{eq:actualvertical} in the common
collar. At every other point it follows from the definitions
on the two sides. We can now write the left-hand side of \eqref{eq:highstep}
as $\Bmap_0\Tmap$. In Section~\ref{sec:phase} we insert a further small map
supported away from zero momentum.

\section{Phase coordinates and the ends of the annulus}\label{sec:phase}

At low energies the level circles of Section~\ref{sec:columns} go
once around the angular quotient. After insertion of the actual
lower arc many of them have exactly the same period. We must
modify the motion of orbits on which no sample enters $|v|<d$.
On the cylinder of phases and energies we construct a small
area-preserving perturbation that brings these orbits back to
the region where we test for entry, except on separatrices.

\subsection{The two half-steps on the lower arc}

We work first on the positive side, recalling the energy shift $e=E-E_*$ from \eqref{eq:Estar} and the momentum levels $P_0,P_l,c_0$ from \eqref{eq:actualmark}. Set
\[
          I=\frac{E}{\rho^2},\qquad I_{\rm t}=\frac{E_{\rm t}}{\rho^2},
            \qquad X=\sqrt{2I}\quad(I>0).
\]
By \eqref{eq:topenergy} we have $-I_{\rm t}\asymp k^{1.02}$. Consider the range
\[
                  E_{\rm t}\le E\le\frac{(3.7 R\rho)^2}{2}.
\]

Here $e<e_l=0.02S_*$. On each reference circle obtained from \eqref{eq:baselevels} after the time
correction, replace the arc $P\le P_l$, if present, by $H(z,x)-E_*=e$.
At the lower end we identify the momentum by $P=q(c_0+0.5-z)$, so
$\dd x\wedge\dd P=q\,\dd z\wedge\dd x$. The two Hamiltonians agree on a full collar of $P_l$.
If the level does not reach this cut
we make no replacement. Even when \eqref{eq:sE} is undefined the decision
uses only the level $P_l$. By Lemma~\ref{lem:lowtime} we have $H_z>0$, so the actual
arc is still traversed in the direction of decreasing angle.
The curves remain disjoint graphs on the angular quotient.

To locate the angular interval used here, note that on the lower
part with $|x|\le 4R\rho$ we have $H-H_0=O(q k^C)$. In \eqref{eq:logH} the inverse hyperbolic cosine
differs from the logarithm of its argument by at most $\log2$. Hence
\begin{equation}\label{eq:energymax}
 \sqrt{2\max(H,0)}=\max\{|x|,2z-x\}+O(k^{-1}).
\end{equation}

On these lower arcs $|x|,\max(z,0)\le(3.7R+o(1))\rho$. Indeed at $|x|=4R\rho$ the energy
is already outside the prescribed range, and at the cut we have
$x^2=2(E-q(z_l-b_{\rm lin}))$. For $z>-0.40\alpha$ use the exact logarithmic formula. Hence the entire
lower arc stays in this chart. The angle $s_E$, when defined,
also lies in the interval where the potential is quadratic.

On the lower arc in column $\BBcol$ let $\iota_B(z,x)$ be the map that applies
$C_b$ of \eqref{eq:localDb} to obtain $(z,s)$ and then recovers the actual angle and momentum.
Here and throughout this section the actual angle refers to the
section coordinates after the change by $k_2$.

We temporarily omit the map $D$ at strong and weak
points in this auxiliary motion. Use the first row of \eqref{eq:twocolumn} for the
map from $\BBcol$ to $\AAcol$, denoted by $F_1$, and the second row for
$F_2$. For $z\ge-0.38\alpha$ use $D_b=\Id$, including the part $z>1.1\rho$. This is exactly
the remaining step after the action at a strong point.
Set
\begin{equation}\label{eq:Ahfp}
                  \iota_A=F_1\iota_B\Phi_H^{-\frac{1}{2}}.
\end{equation}
Since $F_2 F_1\iota_B=\iota_B\Phi_H$, each actual passage from one column to the other
in these coordinates follows $\Phi_H^{\frac{1}{2}}$. The intermediate height is
$v_A=0.6-\bar z>0.56$, so the intermediate horizontal displacement is exactly
the constant one. The angle offset $s_A$ differs from that in
the next column $\BBcol$ by $\frac{q}{2}$.

Let us verify both vertical translations used in \eqref{eq:twocolumn}.
On the entire lower arc the angular offset in $\BBcol$ has absolute
value at most $(3.7R+o(1))\rho$, and the intermediate offset $s_A$ is at most
$\frac{q}{2}$ larger in absolute value. An extra pair of steps near the
cut in the linear collar costs only $O(q)$ in angle.
Thus the angles at the two translations satisfy $|s_A|,|s'|<4R\rho-q$.
By \eqref{eq:actualvertical} and \eqref{eq:vertical} the translations are indeed $0.1,-0.1-s'$.

At an actual sample in $\BBcol$ with $v\ge d$ the motion just described
includes $D_+$ exactly. At a weak point we first apply $D$ and
then follow the remaining motion. At a strong point we use only
the side adjacent to the free segment.

In \eqref{eq:Ahfp} the point obtained by going back half a step
lies on the same energy arc. Near the cut we can extend the formula by a full pair of
steps with the linear model. The change in $z$ there is
$O_R(\rho)+O(q)$, smaller than the fixed deficit margin.

In the linear collar of $P_l$ the coordinates given by \eqref{eq:Ahfp}
and \eqref{eq:actualmark} agree exactly. In fact, in $\AAcol$ we have
\[
     P=q(v_A+c_0-0.1)+U(s_A-\frac{q}{2})-U(s_A),\qquad
                            x=s_A-\frac{q}{2}.
\]
Here $s_A$ is the continuous angle of the preceding sample in $\BBcol$,
so this is precisely half a step of $\HH_b$.

In the nonlinear part we must use \eqref{eq:Ahfp}.
We check that this chart does not overlap the upper chart.
The deficit varies by $O_R(\rho)+O(q)$ between any two times of the
half-step. For $z\le-0.39\alpha$ this follows from \eqref{eq:exph0} and the estimates for
$H_x$. For $z\ge-0.40\alpha$ we have by \eqref{eq:logorbit} the bound $|\dot z|\le\sqrt{2E}$. At the point given by
\eqref{eq:Ahfp}, computing the reference height by \eqref{eq:actualmark} would therefore give
\[
       q(c_0+0.5-\bar z)+U(s_A-\frac{q}{2})-U(s_A)
                       =q(c_0+0.5-z)+O_R(q\rho).
\]

For $z\le-1.345\alpha$ the entire half-step lies in the linear collar $z\le-1.34\alpha$, and
the coordinates agree exactly. For $z\ge-1.345\alpha$ the reference height lies
below $P_l$ by at least a fixed positive multiple of $q$.
In column $\BBcol$ the height equals $q(c_0+0.5-z)$. Thus the two replacement
charts agree with the original parametrization in an outer
collar. Elsewhere they are disjoint from the region $P\ge P_l$.

Each chart is a composition of area-preserving coordinate
changes, and the four angular charts are separated by a fixed
angular distance. These coordinates locate actual points in
the stated low energy range. The condition $P\ge P_0$ alone would not
justify using \eqref{eq:highT}.

For the remaining points, first observe that on every energy level
\begin{equation}\label{eq:safeheight}
        P\ge P_0+q\quad\Longrightarrow\quad v\ge 0.554
                           \qquad ((u,p)=Z^{-1}(x,P)).
\end{equation}
When $|p|\le 0.08$, formula \eqref{eq:vertical} gives
$|J_A|\le 0.1+\frac{1.1}{2}+0.21=0.86,\, |J_B|\le 0.1$ and hence $v\ge1.5-0.86$. Elsewhere the conclusion follows from the
closeness of $Z$ to the identity.

In the low energy range of
this section, if $P_l\le P\le P_0+q$ then \eqref{eq:baseH} gives $U(x)=E+qb_{\rm lin}+P-P_0\le\frac{(3.7R\rho)^2}{2}+O(q)$. Thus the angular
distance to an integer is less than $3.8R\rho$. Here $J_B=0,\,J_A=-0.1+O_R(\rho)$, so the
bounds in the two columns, in the same order, are $v\ge 0.554$ and $v\ge 0.654-O_R(\rho)$.
Consequently \eqref{eq:highstep} applies in this region too.

\subsection{Four angular charts and two tests for entry}

Use the time $t$ along the circuit as coordinate, measured in
units of $q$. By the preceding parametrization and Lemma~\ref{lem:twoclocks},
formula \eqref{eq:realdrift}, the period is
\begin{equation}\label{eq:loop}
 T(E)=
 \begin{cases}
    L,& E\le0,\\
    L+\frac{f_{\rm r}(X)}{X}-\varepsilon\chi_Q(X),& E>0 .
 \end{cases}
\end{equation}

For $X\le1.7$ the period is again $L$. When $X\ge 0.85$ let $t=0$ be the time of
maximum $z$ on the lower arc. This maximum is positive,
and the peak and the short segment used below lie in the region
of $H_0$. For $X\le 0.75$ or $E\le0$ let $t=0$ correspond to $x=0$ on the
angular quotient. In the overlap $0.75\le X\le 0.85$, formula \eqref{eq:logorbit} shows that
the time from the peak to $x=0$ is precisely $\frac{1}{2}$, with $z>0.3\rho$
in between. A smooth cutoff shifts the time origin by this
half-step. Since $\dot x<0$ and the coordinates agree at the lower
junction, the time coordinates on the energy curves are smooth
up to the top for fixed $k$.

For the physical area form we have $\iota_{\partial_t}(\dd x\wedge\dd P)=q\dd E$. Thus on each chart the area form
is $q\rho^2\dd t\wedge\dd I$. A shift of the time origin depending only on energy
preserves this identity.

Write $x(t,E)$ for the lifted angle on the quotient, with
$x(t+T(E),E)=x(t,E)-1$. Before returning to the original coordinates, use
$-1+j+x(t,E)$ for the angular charts, where $j\in\Z/(4\Z)$. At the lower end in
$\BBcol$ the index $j$ is even, and in $\AAcol$ it is odd.
Use $Z^{-1}$ or the corresponding $\iota_B,\iota_A$ to recover the original
coordinates. The reference step and the identification at the
seam are, respectively,
\begin{equation}\label{eq:seamphase}
    (t,j)\longmapsto(t+\frac{1}{2},j+1),\qquad
                     (t+T(E),j)\sim(t,j-1).
\end{equation}

In the region of constant period set
\begin{equation}\label{eq:quotphase}
                     \xi=t-\frac{j}{2}\pmod{2}.
\end{equation}
By \eqref{eq:seamphase}, rewriting $(t+L,j)$ as $(t,j-1)$ changes the representative by
$\frac{1}{2}-L=-K$. Since $K$ is even, $\xi$ is an exact invariant of the
discrete motion.

On a full circuit in the original annulus we use
the coordinate $t-jL\bmod 4L$, and a step adds $-K$. Since $\gcd(K,4K+2)=2$, each pair
$(\xi,I)$ corresponds to exactly $2K+1$ points on the annulus, forming
one discrete period. This description concerns the reference
motion before inserting the phase map and applying $D$ in the band.

Write
\[
        \lambda_0=2k\rho,\qquad
        W_X(U_1)=\frac{1}{\lambda_0}
                   \log\frac{\sinh(\lambda_0 X)}{\cosh(\lambda_0 U_1)}.
\]
On the lower arc with $z\ge 0.85\rho$, at a sample in $\BBcol$ set
\begin{equation}\label{eq:testcoords}
         b=\frac{z}{\rho},\qquad z_1=\frac{s}{\rho},\qquad
               Y=1-b=\frac{v-d}{\rho},\qquad Z_1=z_1-b .
\end{equation}
Thus $b$ is the rescaled momentum deficit.
The whole arc from the maximum to this sample follows
$H_0$, and $C_b$ is the identity here. By \eqref{eq:logorbit},
\begin{equation}\label{eq:WX}
          b=W_X(tX),\qquad z_1=W_X(tX)-W_X(tX-X).
\end{equation}

The second term in the expression for the angle is part of the
parametrization. It entails no extra step on the modified part
of the arc farther away. The area identity is
$\dd Z_1\wedge\dd Y=\dd z_1\wedge\dd Y=\dd t\wedge\dd I$. In the phase coordinates below we use $\dd\xi\wedge\dd I$ locally.
For a fixed label we have $\dd t=\dd\xi$.

For $X\le1.7$, a sample with $b\ge 0.90$ satisfies $|t|\le1-\frac{0.90}{X}+o(1)<0.48$.
During one circuit successive samples in $\BBcol$ are separated
by a full pair of steps. There is therefore at most one such
sample on this segment. By \eqref{eq:quotphase}, for $j=0,2$ the values of $t$
are respectively $\xi,\xi+1$ modulo two. To test both positions,
subtract the nearest integer from $\xi$. If $\xi$ has two nearest
integers, the distance is $\frac{1}{2}$ and neither position reaches the
threshold.

The two charts thus correspond to the two angular
labels for the same test in one circuit. Conversely, as the
actual half-steps pass the maximum of $z$ on each circuit,
\eqref{eq:seamphase} gives every time in the sequence of $\BBcol$ samples spaced
one full pair apart. Thus a candidate with $|t|<0.48$ is necessarily
sampled. The corresponding $\AAcol$ samples all have exactly the
constant horizontal displacement.

For $Y<0$ the sample lies inside the band where we apply $D$.
At $Y=0$ both $D$ and its differential are the identity.
When $\sinh(\lambda_0 X)\ge e^{\lambda_0}$, the condition $Y\le0$ gives precisely the two arcs
\[
       |\xi-i|\le d_{\lambda_0}(X),\qquad i=0,1,\qquad
       d_{\lambda_0}(X)=
            \frac{\arcosh(e^{-\lambda_0}\sinh(\lambda_0 X))}{\lambda_0 X}.
\]
On each fixed compact subinterval of $X>1$ we have $d_{\lambda_0}(X)=1-\frac{1}{X}+O(e^{-c\lambda_0})$,
including any prescribed fixed number of derivatives.
Below the threshold there are no such arcs.

\subsection{Boundary of the phase disk}

Set $X_a=1.38$. For the sole purpose of constructing a function,
collapse the circle $I=I_{\rm t}$ to a point and use the plane coordinates
\begin{equation}\label{eq:quotdisk}
      (X_1,X_2)=\sqrt{\frac{2(I-I_{\rm t})}{\pi}}\,
                                (\cos(\pi\xi),-\sin(\pi\xi)).
\end{equation}
Thus $\dd X_1\wedge\dd X_2=\dd\xi\wedge\dd I$. Let $\Omega_0$ be the region with $I\le\frac{X_a^2}{2}$ where neither test
gives $Y<0$, including the origin. This is a closed star-shaped
disk. Indeed, along a radius in the range where $Y=0$ can occur,
in \eqref{eq:WX} we take $t$ to be the fixed phase $\xi$ minus the
corresponding integer. Then $\partial_X b=\coth(\lambda_0 X)-t\tanh(\lambda_0 tX)\ge1-|t|>0$.

On the boundary two test arcs $Y=0$ alternate with two circular
arcs $X=X_a$. The four intersections are transverse since $t\ne0$ and
$\partial_t b\ne0$ there. In the plane $\xi\mapsto\xi+1$ is a half-turn exchanging the
two test arcs. The area of $\Omega_0$ is at least one, since the
whole region $I\le\frac{1}{2}$ belongs to the disk.

We now prescribe the phase Hamiltonian $Q$ on and outside the
two test arcs. By \eqref{eq:logH},
\[
   \cosh(\lambda_0 X)=e^{\lambda_0 b}\cosh(\lambda_0 Z_1)
                                     +\frac{1}{2}e^{-\lambda_0 z_1}.
\]
For $b\ge 0.85$ and $X$ bounded above by a fixed constant, the ratio
of the second term to the first is at most $e^{-2\lambda_0 b}$. Hence
\begin{equation}\label{eq:Qrad}
   X=\psi_{\lambda_0}(Z_1,Y)
     =1-Y+\frac{\log(2\cosh(\lambda_0 Z_1))}{\lambda_0}
                            +O_{C^j}(e^{-c\lambda_0}).
\end{equation}
Along $Y=0$ the variable $Z_1$ is a regular coordinate since the
Hamiltonian flow of $I$ satisfies $\dot Z_1=I_Y=X\partial_Y\psi_{\lambda_0}<-0.8$. The two test charts
with $b\ge 0.90$ are disjoint for $X\le1.7$.

Choose a smooth even convex function $B_m$ which on $|Z_1|\ge 0.18$ equals
$|Z_1|$ and on $|Z_1|<0.18$ satisfies $B_m''>0$, with $0<B_m(0)<0.09$.
For instance convolve the absolute value with a smooth even
probability kernel supported on the closure of $(-0.18,0.18)$, strictly
positive in the interior and with mass concentrated near zero.
Set
\[
        q_b(Z_1)=-\frac{1}{2}(1+B_m(Z_1))^2,\qquad
           Q_r=-I=-\frac{1}{2}\psi_{\lambda_0}(Z_1,Y)^2 .
\]

Take a smooth even cutoff $\chi_6$ equal to one for $|Z_1|\le 0.22$ and zero
for $|Z_1|\ge 0.30$. On the outer collar $-\eta_0\le Y\le0$ and locally on the inner collar $0\le Y\le\eta_0$ set
\begin{equation}\label{eq:testQ}
         Q=\chi_6(Z_1)(q_b(Z_1)-Y)+(1-\chi_6(Z_1))Q_r .
\end{equation}
For $Y\le-2\eta_0$ take $Q=Q_r$ and interpolate by a smooth convex combination
depending only on $Y$ in between. Choose $0<\eta_0<0.01$ fixed and
sufficiently small. Throughout $X_a\le X\le3$ and at all angles we set
$Q=-I$. Indeed, the modification occurs only where $|Z_1|\le 0.30,\ |Y|\le2\eta_0$, and
\eqref{eq:Qrad} then gives $X<X_a$ with a fixed positive margin.

For $X\le1.7$, in the charts with $Y\le0$ and in a small adjacent collar,
derivatives in $(z_1,Y)$ satisfy
\begin{equation}\label{eq:Qhess}
    -Q_{z_1 z_1}\ge c>0,\qquad
   |Q_{z_1Y}|+|Q_{YY}|\le C|Q_{z_1 z_1}|,\qquad |\nabla Q|\le C .
\end{equation}
In fact $-q_b''=B_m'^2+(1+B_m)B_m''$ has a fixed positive lower bound, and
\[
       (Q_r)_{Z_1 Z_1}=-\tanh^2(\lambda_0 Z_1)
                    -X\lambda_0\sech^2(\lambda_0 Z_1)+O(e^{-c\lambda_0}).
\]

In \eqref{eq:testQ}, on the transition interval of $\chi_6$, the functions
$q_b(Z_1)-Y$ and $Q_r$ and their first two pure $Z_1$ derivatives differ
by $O(|Y|)+O(e^{-c\lambda_0})$. The transition in $Y$ merely takes convex combinations
of pure $Z_1$ derivatives. When we change to $z_1=Z_1+1-Y$, all possibly
large second derivatives come from $\partial_{Z_1}^2 Q_r$, with the same
nonnegative weight as in the pure second derivative in $z_1$.
All other terms are uniformly bounded. This proves \eqref{eq:Qhess}.

Write $Q_b(Z_1)=Q(Z_1,0)$. It attains its maximum only at zero and has equal
endpoint values. Denote by $a$ the value of $Q$ and set
\[
            a_a=-\frac{X_a^2}{2},\qquad
              a_m=q_b(0),\qquad a_*=\frac{a_a+a_m}{2}.
\]

For each $a_a<a<a_m$ there are two points on each test arc. From the point
with $Z_1>0$ the flow of $Q$ enters $\Omega_0$. It leaves the disk at
the point with $Z_1<0$, since $\dot Y=-Q_{Z_1}$.

Near the two endpoint values the model gives the respective
passage times along the complete regular arcs
\begin{equation}\label{eq:Qtimes}
     T_r(a)=1-2d_{\lambda_0}(\sqrt{-2a}),\qquad
                        T_m(a)=2 q_b^{-1}(a).
\end{equation}

The first is the time from one test arc to the other, by $\dot\xi=-1$.
The second is the time between two points of the same test arc
near the maximum, by $\dot Z_1=-1$. We use the positive inverse branch.
We can retain these formulas on whole arcs in fixed small energy
intervals at the two ends, with $T_r'>c,\ T_m'<-c$ uniformly for large $k$.

\subsection{Extension to the disk with one flat saddle}

\begin{lemma}\label{lem:flatQ}
On $\Omega_0$ we can complete the definition of $Q$ smoothly while
preserving the half-turn symmetry, the prescribed function on
the outside and the formulas on fixed small energy intervals
at both ends. We retain the local extension on an inner collar
of the boundary. Away from the endpoint intervals the width of
this collar may depend on $k$.

The origin is the only interior critical point and $Q-a_*$ is
flat there to all orders; in the disk the critical level has two
separatrices approaching this point and two leaving it, forming a single flat saddle.

For $a_a<a<a_*$ there are two regular arcs joining distinct test arcs.
For $a_*<a<a_m$ there are two regular arcs with both ends on the same
test arc. The arcs in each pair have the same passage time $T_Q(a)$.
Uniformly for sufficiently large $k$ there is $c>0$ such that
\begin{equation}\label{eq:timeQder}
    T_Q'(a)>c\quad(a_a<a<a_*),\qquad
                     T_Q'(a)<-c\quad(a_*<a<a_m).
\end{equation}
On both branches the passage time diverges as the energy tends to
$a_*$ and is integrable in $a$.
\end{lemma}

\begin{proof}
We first construct a planar model carrying the same boundary data.
Choose a smooth even function $\Phi$ flat at zero with $\Phi(0)=0$ and
$\Phi''(x)>0$ for $x\ne0$, equal to $e^{-\frac{1}{x^2}}$ for small $x\ne0$
and to $x^2-c_0'$ on $|x|\ge1$; such a profile is obtained by joining the
prescribed positive second derivatives on $(0,\infty)$ with a small positive
bridge, adding a nonnegative bump to make $\int_0^1\Phi''(x)\,\dd x=2$,
and integrating twice from zero.

In the oriented plane $(x_1,x_2)$ put
\begin{equation}\label{eq:modelsaddle}
   J_1=a_*+\Phi(x_2)-\Phi(x_1),\qquad
   \Omega=\{J_1\ge a_a,\ J_1+\nu_1 x_1^2\le a_m\},
\end{equation}
with $\nu_1>0$ fixed and sufficiently small. On $J_1=a_a$ we have $|x_1|>|x_2|$.
As $r\Phi'(r)$ is strictly increasing for positive radii, $J_1$ is strictly
decreasing along the radius there.

On $J_1+\nu_1x_1^2=a_m$, if $|x_2|\ge|x_1|$, the left-hand side is strictly increasing along
the radius. Otherwise $\nu_1 x_1^2\ge a_m-a_*$, and $\Phi(x_1)-\Phi(x_2)\le a_*-a_a$ shows that both coordinates
have absolute value greater than one. The derivative of the
left-hand side along $x_1\partial_{x_1}+x_2\partial_{x_2}$ is then exactly $2(a_m-a_*)$.

Also the right-hand side of the equation for the upper boundary,
$\Phi(x_2)=a_m-a_*+\Phi(x_1)-\nu_1 x_1^2$,
is strictly positive throughout the interval under consideration.
Hence $\Omega$ is a compact star-shaped disk with two upper sides and
two lower sides meeting transversely in four corners at $x_1^2=\frac{a_m-a_a}{\nu_1}$.

The relations
\[
            \Phi(x_2)-\Phi(x_1)=a-a_*,\qquad
                        \nu_1 x_1^2\le a_m-a
\]
give the connections in the lemma, with the upper sides
corresponding to the test arcs. The origin is the only interior
critical point. The critical level consists of the lines $x_2=\pm x_1$
within the disk. For any smooth positive area density, no branch
of this level away from the origin can reach it in finite time.

Next we identify the boundary collars of $\Omega$ and $\Omega_0$ by an
energy-preserving diffeomorphism. On the upper sides in \eqref{eq:modelsaddle} use the correspondence
$a_m-\nu_1 x_1^2=Q_b(Z_1)$ and match branches according to the positive boundary
orientation. For instance the upper side with $x_2>0$ runs from
$x_1>0$ to $x_1<0$, corresponding to the test arc from $Z_1<0$ to $Z_1>0$.
Near the peak we are matching two nondegenerate maxima.
Taking smooth positive square roots of the quadratic factors
shows that the correspondence is smooth with nonzero derivative.
Use $(J_1,x_1)$ and $(Q,Z_1)$ as coordinates nearby, retaining the same
correspondence between the second coordinates.

At other regular points on the upper sides use energy and signed
arclength along the corresponding level arc from the boundary.
Near the two lower sides identify the entire small energy strips
using energy and normalized arclength from the adjacent upper
side. These coordinates are regular also at the four corners.

Where two charts overlap, write both images in a common
coordinate along the arc. At fixed energy their derivatives have the same
sign, and the values agree on the edge. A convex combination
with cutoff depending only on energy joins them smoothly.
Extend by the half-turn to the opposite side. Local invertibility
and injectivity on the boundary give an orientation-preserving
diffeomorphism on a sufficiently small collar.

We extend this correspondence to an orientation-preserving
diffeomorphism $F_1\colon\Omega\to\Omega_0$ commuting with the half-turn
and fixing the origin. We must preserve the complete arcs in
\eqref{eq:Qtimes} on energy intervals independent of $k$.

Cut off the ends along the regular arcs at $a_a+2\delta_0$ and
$a_m-2\delta_0$ for a fixed sufficiently small $\delta_0>0$.
The polar angle increases strictly on these arcs and their images
in the positive boundary orientation of the remaining disk.
In the model this follows from the sign of
$x_2\Phi'(x_2)-x_1\Phi'(x_1)$. In $\Omega_0$ we have $Q=-I$
near the lower end. At the upper end $Q=q_b(Z_1)-Y$ and
$|q_b'(Z_1)|=O(\sqrt{\delta_0})$ by the nondegenerate maximum.
At fixed phase, \eqref{eq:WX} gives
$-\partial_XY>\frac{1}{2}$ and $|\partial_XZ_1|\le4$ there.
Thus $\partial_X Q>0$ on the upper cut.

Move the intervening boundary arcs slightly inwards in the collar
and round the corners, leaving the smaller end strips of width
$\delta_0$ outside the curve. At each corner take the oriented
tangent in the positive cone spanned by the two neighboring
oriented tangents. Since the polar angle increases strictly on
both sides in both disks, the curve and its image can be taken
smooth and star-shaped.

Normalize both star-shaped curves radially to unit circles by
integrating a positive radial derivative equal to a small constant near the
origin plus an outer bump of the required total integral. Writing the
resulting outer-collar map near $r=1$ in polar coordinates as
$(r,\theta)\mapsto(R_1,\Theta_1)$ with $\partial_\theta\Theta_1>0$ and
$\partial_r R_1>0$, extend $\Theta_1$ inward by a radially cut-off convex
combination of its angular lift with $\theta$, and in variables
$(r,\Theta_1)$ extend $\partial_r R_1$ inward to a positive function equal
to $1$ near $r=0$ of total radial integral $1$. Keeping each step
half-turn equivariant makes the map a linear dilation near the origin and
yields a diffeomorphism $F_1\colon\Omega\to\Omega_0$ with $Q\circ F_1=J_1$
on a boundary collar and on both retained strips of complete arcs.

We now construct a half-turn invariant area form on $\Omega$ that
realizes the required passage times while matching the total area of
$\omega=F_1^*(\dd X_1\wedge\dd X_2)$. For any positive area form $\sigma_1$, the Hamiltonian
time of $J_1$ is determined by $\dd t\wedge\dd J_1=\sigma_1$. Thus the time along any
regular arc depends linearly on the density. We use half-turn
invariant densities throughout, so both arcs at the same energy
take equal times. Since the critical level is a finite union of
curves of zero area, the passage time $T_Q(a)$ must satisfy
\[
   2\int_{a_a}^{a_m}T_Q(a)\,\dd a=\int_\Omega\omega.
\]

Starting from $b_0\,\dd x_1\wedge\dd x_2$ with $b_0>0$ smaller than the
minimum density of $\omega$, we interpolate smoothly to $\omega$ across a
narrow boundary collar and two narrow endpoint energy strips contained in
the matched complete-arc bands above, obtaining a form $\sigma_0\le\omega$
that coincides with $\omega$ on slightly smaller endpoint strips. Its
passage time $T_0$ therefore equals $T_r$ and $T_m$ on those inner strips
and is bounded above by them across the transitions; by \eqref{eq:Qtimes}
and $1-2(1-\frac{1}{1.38})<0.46$, we may choose the endpoint strips so
narrow that $T_r,T_m<0.55$ and their $\omega$-area is below $0.01$.
Shrinking the remaining boundary collar and decreasing $b_0$ further gives
$\int_\Omega\sigma_0<0.02$ and makes $T_0$ arbitrarily small on every
compact energy interval away from $a_*$ and the endpoint strips, since
transversality at the boundary bounds the collar transit time while $b_0$
controls the interior contribution.

Put $h=|a-a_*|$. For small $h$, on a branch with $a>a_*$ integrate
in $x_1$. For $a<a_*$ interchange $x_1,x_2$. In both cases
\begin{equation}\label{eq:flatperiod}
      T_0(a)=2b_0\int_0^{r_0}
          \frac{\dd u}{\Phi'(\Phi^{-1}(h+\Phi(u)))}+O_{C^1}(b_0).
\end{equation}
Here $r_0>0$ is fixed sufficiently small and $\Phi^{-1}$ is the positive
inverse branch. Beyond this cut we have a smooth family of
arcs away from the origin. Near the critical value choose
coordinates in the boundary collar given by energy and arclength
from the boundary along the arc. With a cutoff in arclength
independent of energy we can make the contribution of this
collar and its first derivative smaller than $b_0$. This gives
the stated remainder, with constants allowed to depend on the
fixed $k$.

For sufficiently small $w=h+\Phi(u)$ the integrand equals
$\frac{1}{2w|\log w|^{\frac{3}{2}}}$. The negative of its derivative in $h$ is comparable to
$\frac{1}{w^2|\log w|^{\frac{3}{2}}}$. On $0\le u\le|\log h|^{-\frac{1}{2}}$ we have $h\le w\le2h$, so the time and its derivative
towards the critical value both tend to positive infinity.

The ratio of this derivative to the time tends to positive
infinity as well. In fact, by restricting $w$ to a sufficiently
small right neighborhood of zero we can make the lower bound on the
negative logarithmic derivative arbitrarily large. The integral
over the rest of the range and its derivative stay bounded as
$h\to0$. The integrability of $T_0$ in energy follows from the
finite total area of $\sigma_0$.

Starting at $a_a$ and $a_m$ and moving towards $a_*$, construct
a function $S_1(a)$ on each side. Begin with $T_r,T_m$. Beyond the
transitions of $\sigma_0$ at the ends, join the inward derivative
smoothly to a small positive constant. We may arrange $0<S_1<0.75$
with inward derivative everywhere at least $2c>0$, where $c$
is independent of large $k$.

At the first end use the uniform
positive lower bound and local upper bound on $T_r'$. At the
second end follow the prescribed formula across a fixed narrow
strip at the maximum, then join the derivatives over a still
shorter interval. On these end strips $S_1\ge T_0$.

Choose small neighborhoods on the two sides of $a_*$ where
the inward derivative of the main term of \eqref{eq:flatperiod} dominates
the derivative of the remainder. We can choose these
neighborhoods before fixing $b_0$. Then decrease $b_0$ and
narrow the boundary collars so that outside these neighborhoods
and the end strips $T_0$ lies strictly below $S_1$ with a positive
margin.

Within the neighborhoods of the critical value, wherever
$T_0$ reaches half the positive lower bound of $S_1$ there, we may
also require the inward derivative of $T_0$ to exceed $2c$.
Indeed, after division of \eqref{eq:flatperiod} by $b_0$ the remainder stays
uniformly bounded together with its first derivative,
and the ratio of the inward derivative of the main term to its
value tends to infinity.

In the neighborhoods of the critical value take a smooth maximum
of $S_1,T_0$, and elsewhere use $S_1$. More precisely, convolve the
positive part function with a smooth even probability kernel of
sufficiently small support and add to $S_1$ the value of this
convolution at $T_0-S_1$. This majorizes both arguments.
Its partial derivatives are nonnegative and sum to one.
It agrees with the larger argument when the difference lies outside
the smoothing interval.

Choose the support small enough that
the transition occurs only where the above derivative bounds
hold. The time then satisfies \eqref{eq:timeQder} and equals, sufficiently
near $a_*$ and the two endpoints, the original time $T_0$.
The resulting total area is at most
\[
           2\cdot 0.75(a_m-a_a)+\int_\Omega\sigma_0+o(1)<1,
\]
where $a_m-a_a<0.46$ and the error $o(1)$ tends to zero with the kernel width.

We next increase the total area to $\int_\Omega\omega$. Before taking the smooth
maximum, add to both branches of $S_1$ a smooth function multiplied
by a common nonnegative parameter. Choose the function nondecreasing
towards the critical value, zero on the end strips and already
equal to one before the neighborhoods of the critical value.

The derivative bounds and endpoint conditions persist.
The interval near the critical value where the result equals
$T_0$ may shrink as the parameter increases.
The area depends continuously on the parameter and tends to
infinity, so we can choose the required value. Denote the
resulting time by $T_Q$. The difference $T_Q-T_0$ is nonnegative
and compactly supported in the two open energy intervals.

Choose finitely many regular flow boxes in the interior whose
energy projections cover this compact support.
In each box use coordinates $(t,a)$ with $\sigma_0=\dd t\wedge\dd a$. Take a nonnegative
partition of unity on the support subordinate to these energy
intervals. In each box choose a smooth nonnegative function
of $t$ with integral one and support in the interior of the
time interval. Multiply the corresponding partition function
and this function by $T_Q-T_0$ and $\dd t\wedge\dd a$. Add the resulting form in
the flow box and copy it by the half-turn on the corresponding
arc. The area form $\sigma_1$ so obtained gives the prescribed times
on both branches. It has the same total area as $\omega$ and agrees
with it in an open boundary collar and on the smaller end strips
we have retained.

Finally, removing a smaller boundary collar and the two retained end
strips (which form small caps along the two lower edges and near the maxima
of the two upper edges) leaves a connected region containing the origin,
inside which we choose a half-turn invariant smooth closed subdisk
$\Omega'\subset\Omega$ containing $\supp(\omega-\sigma_1)$ in its interior.
Since $\int_{\Omega'}(\omega-\sigma_1)=0$, compactly supported de~Rham
cohomology on the contractible open disk $\operatorname{int}\Omega'$ yields
a smooth one-form $\alpha_1$ compactly supported in
$\operatorname{int}\Omega'$ with $\dd\alpha_1=\omega-\sigma_1$; replacing
$\alpha_1$ by $\frac{1}{2}(\alpha_1+(-\Id)^*\alpha_1)$ preserves
$\dd\alpha_1=\omega-\sigma_1$ and forces $\alpha_1(0)=0$. By the
volume-form isotopy theorem of Moser \cite{Mos}, the time-one flow $\Psi_1$ of the
vector field $\iota_{X_t}((1-t)\sigma_1+t\omega)=-\alpha_1$ is a
half-turn equivariant diffeomorphism of $\Omega$ fixing the origin, the
boundary collar and the retained strips, with $\Psi_1^*\omega=\sigma_1$.
Then $Q=J_1\circ(F_1\circ\Psi_1)^{-1}$ has all the required properties,
since flatness to all orders relative to a constant value is preserved
under smooth diffeomorphisms.
\end{proof}

Pull $Q$ back to the phase cylinder by \eqref{eq:quotdisk}.
Taking any fixed number of derivatives in $I$ costs only a
fixed inverse power of the polar radius. Hence $Q-a_*$ is flat to
all orders along $I=I_{\rm t}$. Removing the center turns the four
branches of the critical level into orbits approaching or
leaving the actual end of the cylinder. The collapse only serves
to construct the function. The points on the original angular
circle remain distinct.

For $X\ge X_a$ extend $Q$ by $Q_I=-\chi_Q(X)$, with $\chi_Q=1$ up to $X=3$ and zero for
$X\ge R-2$. Require
\begin{equation}\label{eq:chiQ}
                  \int_3^{R-2} X\chi_Q(X)\dd X=-\frac{9}{2}-a_* .
\end{equation}
This is achieved by adding to a fixed cutoff a suitable multiple
of a smooth bump in the transition region. This is the function
used in \eqref{eq:twotimes}. Its derivatives of every fixed order have uniform
bounds, and it may change sign. Thus for $X_a\le X\le3$ we have $Q=-I$,
while $Q=a_*$ for $X\ge R-2$. We choose $\chi_Q$ using only
$a_a,a_m$, independently of $\varepsilon$.

\subsection{One phase change per circuit}

Write $W(\xi,I)=Q(\xi,I)-a_*$. On the lifted time axis take a smooth function $\chi_7(t)$
with a fixed profile, rising from zero to one between $\frac{L}{2}-3$
and $\frac{L}{2}+3$ and constant on either side.
On sheet $j$ use the area form $\dd t\wedge\dd I$ and set
\begin{equation}\label{eq:phaseinsert}
 \begin{aligned}
       B_j&=\Phi_{\chi_7(t) W(t-\frac{j}{2},I)}^\varepsilon,\qquad
                 S_0(t,I)=(t+\frac{1}{2},I),\\
       D_{j+1}&=B_{j+1} S_0 B_j^{-1} S_0^{-1}.
 \end{aligned}
\end{equation}
We use the flow of the product Hamiltonian, so the equation
for $\dot I$ includes the term $-\chi_7' W$.

With $k$ fixed take $\varepsilon$
so small that the change in the time coordinate under the flows
and their inverses is less than $\frac{1}{20}$ and the change in energy
is as small as desired. Before the time window $|t-\frac{L}{2}|<6$ the map $B_j$ is the identity;
after this window $B_{j+1}=S_0 B_j S_0^{-1}$. Thus $D_{j+1}$ is supported in $|t-\frac{L}{2}|<6$ and
extends by the identity to the actual sheets.
It preserves area and has the same infinite jet as the identity
on $I=I_{\rm t}$. Half-turn symmetry gives $D_{j+3}=D_{j+1}$.

Let us locate this window in the original coordinates.
The support of $S$ and the angular intervals used in \eqref{eq:safeshift}
lie in an interval of length less than $\frac{1}{6}$ centered at angle
zero. Denote this interval by $J_{\rm ang}$.
For $E\le\frac{(3.7R\rho)^2}{2}$, outside $J_{\rm ang}$ the energy graph stays a fixed positive
distance from $P=0$ and the time density is $\frac{1+o(1)}{V}$.
Indeed the cutoff near angle zero is absent there. At the top
we use the formula flattening the graph and in the radial
correction region the uniform bound in order zero from \eqref{eq:timeN}.

The time of a full circuit in the Hamiltonian coordinates is $\frac{1}{V}+O_R(q)$, so the total time
in $J_{\rm ang}$ is at most $\frac{|J_{\rm ang}|+o(1)}{V}$.

The time origin at the lower end is either at $x=0$ or between
the maximum of $z$ and this point, hence in $J_{\rm ang}$.
Because all time densities are positive, the time window $|t-\frac{L}{2}|<6$
(together with a slightly wider buffer) lies outside $J_{\rm ang}$ at a
fixed positive distance from $P=0$; there the coordinate map $Z$ of
\eqref{eq:physicalZ} is the identity and each step follows \eqref{eq:highstep}.

Use these four charts to transfer $D_{j+1}$ to the endpoint
coordinates of the actual step and extend by the identity
elsewhere. Denote the resulting map by $D_{\rm top}$. This definition
is unambiguous because the window stays away from both seams
and for $X\ge R-2$ the function $W$ vanishes identically.

The map $D_{\rm top}$ commutes with $R_1^2$, is supported on the positive
side a fixed distance from zero momentum, and agrees with the
identity to all orders at $p=1$.

Fix $k$. In the physical coordinates we then have $D_{\rm top}-\Id=O_k(\varepsilon)$
in any prescribed finite order.
Indeed we can choose $I_{\rm t},Q,\chi_Q$ before $\varepsilon$.
The reference coordinates of Section~\ref{sec:columns} in this window are
obtained by integrating smooth positive densities and inverting
the resulting functions. For fixed $k$ their derivatives of
every order are bounded on a small compact interval $0\le\varepsilon\le\varepsilon_1$.

More explicitly, the step in \eqref{eq:drift} is a translate of a fixed
profile. The increment involving $\varepsilon$ in \eqref{eq:twotimes} is $q$ times
a smooth function. Where $Q$ acts nonradially the time of
a full circuit is always $qL$. Both \eqref{eq:singulartarget} and \eqref{eq:raditer} are independent
of $\varepsilon$.

The remaining increments enter through \eqref{eq:safeshift} and \eqref{eq:uppercollar}.
The area equation \eqref{eq:volumechoice} has slope bounded below by a positive
constant. Thus $c$ can also be chosen smoothly in $\varepsilon$.
The heights in the upper region may vary with $\varepsilon$.
Together with the constant angular displacement near the top,
these facts give the required derivative bounds on the coordinates.

On the positive side, after applying $D_{j+1}$ at the endpoint of the
actual step, the step in the window is exactly $B_{j+1}S_0 B_j^{-1}$.
Time still advances strictly. In a product of consecutive steps
the intermediate factors cancel. Before entry $B_j=\Id$. After exit the remaining operation apart
from the translation is the flow of $W(t-\frac{j}{2},I)$ for time $\varepsilon$. Thus a complete passage through the phase window acts on $(\xi,I)$ by $\Phi_Q^\varepsilon$. For a starting point inside the window,
first undo the change of coordinates with $B_j^{-1}$.

Where the phase motion changes the energy, the period is
identically $L$. Crossing the seam therefore adds no displacement
to $\xi$ modulo two.

For $X\ge X_a$ the complete operation in the window preserves energy
and subtracts $\varepsilon\chi_Q(X)$ from the phase. By \eqref{eq:loop} and \eqref{eq:seamphase} the seam
further decreases $\xi$ by $\frac{f_{\rm r}(X)}{X}-\varepsilon\chi_Q(X)$. The total amount subtracted is
$\frac{f_{\rm r}(X)}{X}$. The energy may vary temporarily inside the window, since
the cancellation uses the entire passage.

Finally take the map applied after the positive disk to be
\begin{equation}\label{eq:finalB}
       \Bmap=D_{\rm top}\Bmap_0 (F D_{\rm top}^{-1}F).
\end{equation}

\begin{proposition}\label{prop:finalB}
For fixed sufficiently large $k$ and $0<\varepsilon\le\varepsilon_1$,
the map $\Bmap$ in \eqref{eq:finalB} is a smooth area-preserving
diffeomorphism of the closed annulus of period two in the angle
satisfying $F\Bmap F=\Bmap^{-1}$ and agreeing to all orders with
the identity at $p=\pm1$. Moreover $\|\Bmap_0-\Id\|_{C^m}\to0$ as
$k\to\infty$ uniformly for $0\le\varepsilon\le\varepsilon_1$, while
$\|D_{\rm top}-\Id\|_{C^m}=O_k(\varepsilon)$, and:
\begin{enumerate}
\item On $|p|\le k^{-C_3}$ one has $\Bmap(u,p)=(u,p+qg(u))$ as in
\eqref{eq:actualvertical}.
\item On $p\ge 0.554q$ one has $\Bmap\Tmap=D_{\rm top}Z^{-1}R_1\Phi_{\HH}^{t_0}Z$,
reducing to \eqref{eq:highstep} outside the support of $D_{\rm top}$.
\item In the low-energy charts of Section~\ref{sec:phase}, each complete
passage through the phase window advances $(\xi,I)$ by $\Phi_Q^\varepsilon$.
\end{enumerate}
\end{proposition}

\begin{proof}
By \eqref{eq:Bpair} and the properties of $D_{\rm top}$ above, the map
$\Bmap$ preserves area, has period two in the angle, satisfies
$F\Bmap F=\Bmap^{-1}$ and agrees to all orders with the identity at the
two boundary circles, with the stated $C^m$ bounds.

At high positive momentum after $\Tmap$ the rightmost factor on
the negative side acts as the identity. Thus $D_{\rm top}$ acts exactly
at the endpoint of \eqref{eq:highstep}, and the phase-window calculation
preceding \eqref{eq:finalB} gives the third assertion. In an open collar
of zero momentum both extra factors act as the identity, so
\eqref{eq:actualvertical} still holds exactly, even when the initial and
final momenta have opposite signs. At high negative momentum we use the
reversed order given by the involution.
\end{proof}

With $k$ fixed we take $\varepsilon$ so small
that $\Bmap$ meets the required smallness condition in physical
$C^m$. We are still free to choose $\delta$ arbitrarily small and
positive as in Proposition~\ref{prop:sharp}. Together with \eqref{eq:finalconjugacy} this gives
a realization on the sphere of $\Pmap=\Bmap\Tmap$. We study this same map
throughout the rest of the proof.

\section{Strong steps and returns at low energy}\label{sec:inner}

We now verify the hypotheses of Proposition~\ref{prop:criterion}.
We sample only in the open annulus, at the input of each step $\Pmap=\Pmap_{\rm f}D$.
A string of consecutive samples outside the strong set is maximal
if it cannot be extended at either end by another such sample.
The string may be infinite in either or both directions.
Between consecutive strong visits, the free segment runs from the
output of the first $D$ to the input of the second $D$.
It includes every intervening $D$.
We cut the segment just before and just after each weak step and
multiply the differentials in the order of the actual orbit.

\subsection{Strong frames and a single vertical translation}

Write
\[
    H_t=\begin{pmatrix}1&t\\0&1\end{pmatrix},\qquad
    V_b=\begin{pmatrix}1&0\\b&1\end{pmatrix},\qquad
                 J_2=\operatorname{diag}(1,-1).
\]
Take $\tau_0=0.008$, a sufficiently large constant $A_*$ and small
$\lambda_1>0$, with $\gamma=\lambda_1^{\frac{3}{2}}$.
Choose $A_*$ before the number $M$ of full turns, subject to
\[
            8M>2A_*+4,\qquad
           \lambda_1\to0,\qquad \mu_1=o(\lambda_1^2).
\]
We may take $\lambda_1=\frac{1}{\log k}$. All constants in the lower bounds on $A_*$
below are independent of $M$. We estimate the small errors
after fixing $M$.

Recall the factors $D,R_h,\mathcal I,\Pmap_{\rm f}$ from \eqref{eq:action} and the sheared angular coordinate $w=u+\Theta(v)$ from \eqref{eq:wcoord}.
For $|v|<d$ write $y_*=\frac{d-|v|}{\rho}$; this coincides with $Y$ in \eqref{eq:Dnear},
whereas at the positive test points of \eqref{eq:testcoords} we have $Y=-y_*$.
Let $s_w$ be the signed displacement of $w$ from the nearest point of $-1+2\Z$.
We use it only for $|s_w|<0.03$.
Take three smooth cutoffs $\vartheta,\zeta_1,\zeta_2$ with values in $[0,1]$.
Each is the product of two one-variable cutoffs, as specified in the table.
\[
\begin{array}{c|cc|cc}
 &\multicolumn{2}{c|}{\text{one if both hold}}&
        \multicolumn{2}{c}{\text{zero if either holds}}\\
 & |s_w|\le & y_*\le & |s_w|\ge & y_*\ge\\ \hline
 \vartheta & 0.01 & 1.5 & 0.02 & 2\\
 \zeta_1 &5\rho & 0.82 &6\rho & 0.90\\
 \zeta_2 &7\rho & 1&8\rho &1.1
\end{array}
\]
The first derivatives of $\vartheta$ in $(w,y_*)$ are bounded by a fixed constant.
All three cutoffs vanish near $v=0$. Set
\begin{equation}\label{eq:incline}
 \begin{aligned}
   l_0(w,v)&=\lambda_1 v(1-\vartheta)
             -\gamma\,\sgn(v)\frac{s_w}{\rho} y_*\zeta_2,\\
      l_i&=l_0-\lambda_1\tau_0(1-\zeta_1),\qquad
      l_o=l_0+\lambda_1\tau_0(1-\zeta_1),\\
              C_i&=H_{A_*}V_{l_i},\qquad C_o=H_{-A_*}V_{l_o}.
 \end{aligned}
\end{equation}

We call $l_i,l_o$ the vertical frame tilts (or simply the tilts). Since $l_i(w+2,-v)=-l_o(w,v)$, we have $C_i(R_h x)J_2=J_2 C_o(x)$.
By \eqref{eq:action}, a free segment is an alternating composition with $\Pmap_{\rm f}$
as both its first and its last factor.
Reversing the factors and their order gives the free segment
traversed backwards from its final point.
If the forward matrix in the frames $(C_i,C_o)$ is $N$, the backward matrix satisfies
\begin{equation}\label{eq:framerev}
                 N_{\rm rev}=J_2 N^{-1}J_2 ,
\end{equation}
which interchanges the two diagonal entries of $N$.
The same rule holds for a strong step.
We may therefore treat negative momentum by following the corresponding
positive orbit segment in reverse. In doing so we use $\mathcal I=R_hD$.
The strong input corresponds under $R_h$ to the strong output
of the reversed segment.

\begin{lemma}\label{lem:strongpositive}
At every point of $\Dset$ all four entries of $C_o(Dx)\dd D_x C_i(x)^{-1}$ are strictly positive.
\end{lemma}

\begin{proof}
In the notation preceding \eqref{eq:Dnear}, let $D(w,v)=(w',v')$ and set $b=l_o(w',v'),\ a=l_i(w,v)$.
Then
\begin{equation}\label{eq:lowerleft}
    (V_b\dd D V_{-a})_{21}
              =e_3+b-a+b e_1-a e_2-abH .
\end{equation}
If $\zeta_1=0$ at least at one endpoint, the two terms involving
$1-\zeta_1$ contribute at least $\lambda_1\tau_0$ to $b-a$, the terms
containing $\gamma$ are $O(\gamma)=o(\lambda_1)$, and the variation of
$\lambda_1 v(1-\vartheta)$ across the step is $o(\lambda_1)$: indeed, if
$\vartheta\ne0$ at either endpoint then $y_*\le3$ at both, so \eqref{eq:Dnear}
gives angular displacement $O_M(\rho)$ and $\delta y_*=o(1)$ while
$\vartheta$ has bounded $(w,y_*)$-derivatives, whereas if $\vartheta=0$ at
both ends it suffices that $v'-v=O(\mu_1)$. Hence \eqref{eq:lowerleft} is
strictly positive in this case.

If instead $\zeta_1>0$ at both endpoints, then $\vartheta=\zeta_2=1$ at
both, the angular displacement is $O_M(\rho)$, and $|s_w|,|s_{w'}|<6\rho$
lies in a single lift. Decomposing $b=b_0+b_1$ and $a=a_0-a_1$ into the
$\gamma$-terms and the nonnegative $(1-\zeta_1)$-terms $a_1,b_1\ge0$, we
obtain from \eqref{eq:Dnear}
\begin{align*}
       b_0-a_0&\ge \gamma\left(\frac{W y_*}{\rho}
                -\frac{|s_{w'}|}{\rho}|y_*'-y_*|\right)
                                 \ge c\gamma H y_*^2,\\
       |a_0|+|b_0|&\le C\gamma y_*,\qquad
         ab\le C\gamma^2y_*^2+C\gamma y_*(b_1+a_1).
\end{align*}
Absorbing $abH$ and $be_1-ae_2$ into $(b_0-a_0)+(b_1+a_1)$ and noting that
$|e_3|\le\mu_1 y_*^2=o(\gamma y_*^2)$, we see that \eqref{eq:lowerleft}
remains strictly positive for arbitrarily small $y_*>0$. Multiplying
$V_b\dd D V_{-a}$ on both sides by $H_{-A_*}$ leaves the lower-left entry
unchanged and sets the remaining three entries to $1$, $H-2A_*$ and $1$
up to $o(1)$; since $H=(8+o(1))M>2A_*+4$, all four entries are positive.
\end{proof}

We shall use the following observation several times.
If a family of matrices $N$ of determinant one satisfies
\begin{equation}\label{eq:dominantentry}
                    N_{21}\ne0,\qquad \|N\|\le C|N_{21}|,
\end{equation}
then multiplication at either end by a uniformly bounded horizontal shear
changes only the constant in the comparison. Additional vertical shears tending to the
identity at the two ends preserve both the sign of the lower left
entry and the comparison, with a possibly larger constant.
All entries of $H_{A_*} N H_{A_*}$ have the same sign for $A_*>4(C+1)$, and their moduli
are bounded below by a fixed positive multiple of $|N_{21}|$.
Indeed, the upper right entry is $A_*^2 N_{21}+A_*(N_{11}+N_{22})+N_{12}$, and the diagonal entries
both increase by $A_* N_{21}$.
The argument also works with different, sufficiently large horizontal
shears at the two ends. When the intermediate factors include
nonnegative horizontal shears depending on $M$, we first determine
the signs of the coefficients in those shear parameters.
This keeps the lower bound on $A_*$ independent of $M$.

If the free segment consists of a single $\Pmap_{\rm f}$, it is given in
the original coordinates $(u,v)$ by the horizontal shear through
the second angle followed by vertical translation by $g$.
Consider such a segment with
\begin{align*}
       &u'=u+h(v),\qquad v'=v+g(u'),\qquad \dist(u',-1+2\Z)>0.03,\\
       &g(u')\ge 0.07,\qquad -C q\le\kappa=g'(u')\le C .
\end{align*}
This includes the case of a small derivative of the translation
on $\AAcol$. We have $\vartheta=0$ at both ends.
Indeed, if the initial point satisfies $v>d-2\rho$, then $v'>0.56$,
which rules out a strong input at the other end.
If the final point lies in the corresponding strip at negative momentum,
the initial height is less than $-0.56$, which is also impossible.
For a final point in the positive strip we have $w'=u'$.
For an initial point in the negative strip we have $w=u'$.
Both angles lie outside the angular support of the cutoff.

In $(w,v)$ the matrix is
\[
  N=H_{t_2}V_\kappa H_{t_1},\qquad
          t_1=h'(v)-\Theta'(v),\qquad t_2=\Theta'(v').
\]
The bounds on $t_1,t_2$ are independent of $M$.
With $b=l_i(w',v')$ and $a=l_o(w,v)$, we get
\begin{equation}\label{eq:singleleg}
 \begin{aligned}
  (V_b N V_{-a})_{21}
   &=\kappa+\lambda_1(v'-v-2\tau_0)
                      +O(\lambda_1|\kappa|+\lambda_1^2)\\
   &\ge\frac{1}{2}\max\{0,\kappa\}+0.04\lambda_1 .
 \end{aligned}
\end{equation}
Here $q=o(\lambda_1)$. Multiply at both ends by $H_{A_*}$, with $A_*>2+\max_i|t_i|$.
At $\lambda_1=\kappa=0$ the other three entries already have fixed positive
lower bounds. For $\kappa\ge0$ these entries can only increase when the tilts vanish, so they remain strictly positive throughout
the stated range.

\subsection{First returns at small amplitude}

At the lower end of the positive momentum region we use the rescaled amplitude $X=\frac{\sqrt{2E}}{\rho}$,
the strip coordinates $(z_1,Z_1,Y)$ of \eqref{eq:testcoords} and the disk Hamiltonian $Q$ of Lemma~\ref{lem:flatQ}.
A sample in $\BBcol$ with $Y<0$ will be called a visit to the strip. It may be strong or weak.
When following an orbit backwards, we first reach the output of $D$.
We then use \eqref{eq:strongset} to decide whether its input is strong.
At a visit with $X\le1.8$, formula \eqref{eq:energymax} gives
$|z_1|\le1.8+o(1)$ and $0<-Y\le 0.8+o(1)$.
Here $w=u$ and $\vartheta=\zeta_1=\zeta_2=1$, so both tilts in \eqref{eq:incline} are exactly
\[
                       l(z_1,Y)=\gamma z_1 Y .
\]
The rescaling by the same factor $\rho$ at both ends leaves the matrix unchanged.

Put $\widehat\delta=\frac{\delta}{\rho}$. At a weak point, the initial value of $Y$ and, after
applying $D$, the new value of $Y$ both belong to $[-2\widehat\delta,0)$.
The displacement in $(z_1,Y)$ is $O_M(\widehat\delta)$.
After fixing $k$ we first take $\varepsilon$ sufficiently small, then
$\widehat\delta$ sufficiently small. In particular, we may arrange that $\widehat\delta=o(\varepsilon^2)$.

Start at a strong output with $X\le1.63$.
In the range $X\le1.7$, between any two visits we traverse the whole
window of \eqref{eq:phaseinsert} at least once. Indeed, on a single circuit
at most one sample in $\BBcol$ has $b\ge 0.90$.
In the absence of intermediate visits, $n$ consecutive circuits
act on the test phase by exactly $\Phi_Q^{n\varepsilon}$.
The times of all other samples have already been taken into account
in \eqref{eq:seamphase}. This formula also determines the differential when the
actual number of steps is fixed. On the open test chart of each
visit the label determines the integer lift of $\xi$.
Thus $\dd t=\dd\xi$, and passage across the seam subtracts only a constant.
At an intermediate sample with $Y=0$, both $D$ and its differential
are the identity, so the same chain rule applies.

For now, stop at the first exit from $X<1.7$.
The nonradial part of the phase flow does not cross $X=X_a$.
Elsewhere, each complete circuit preserves $X$.
We shall see that there are at most two weak points between consecutive
strong visits. Each changes $X$ by at most $O_M(\widehat\delta)$,
which rules out this first exit.

Suppose that the very next circuit gives a strong point.
Let $D_t$ denote the differential of $\Phi_Q^t$ in $(z_1,Y)$
and evaluate $l_t$ at that time. Differentiation gives
\begin{equation}\label{eq:singlepositive}
 \left.\frac{\dd}{\dd t}\right|_{t=0}
             (V_{l_t}D_t V_{-l_0})_{21}
     =-Q_{z_1 z_1}+2l_0 Q_{z_1Y}-l_0^2 Q_{YY}+\dot l_0 .
\end{equation}
By \eqref{eq:Qhess} and $|l|+|\dot l|\le C\gamma$, the right-hand side of \eqref{eq:singlepositive} is bounded
below by a fixed positive constant. For fixed $k$, take $\varepsilon$
small enough that the lower left entry is at least $c\varepsilon$ and
the matrix is close to the identity. After multiplication
on both sides by $H_{A_*}$, all four entries are positive.

If the next circuit does not give a strong point, then
$|Y_0|\le C\varepsilon+2\widehat\delta$. Indeed, $Y_0<0$ at the initial point.
For fixed $k$, one circuit stays in a slightly larger collar of
the test chart, and we use the speed bound in \eqref{eq:Qhess}.
Fix a small $r>0$ and first suppose that $|Z_{1,0}|\le r$.
By the choice of the end strips in Lemma~\ref{lem:flatQ},
in a fixed small box around the maximum the map is exactly
\[
      (Z_1,Y)\longmapsto
       (Z_1-\varepsilon,\ Y+q_b(Z_1-\varepsilon)-q_b(Z_1)).
\]

Index the initial strong output by zero and take all subsequent
samples just before any weak step.
As long as the orbit stays in the box and has not returned
to the strong set,
\[
   Z_{1,j+1}-Z_{1,j}=-\varepsilon+O_M(\widehat\delta),
\]
and
\begin{equation}\label{eq:peaksecond}
 Y_{j+1}-2Y_j+Y_{j-1}\le -c_1\varepsilon^2+C_M\widehat\delta
                                               \le-c_2\varepsilon^2 .
\end{equation}
To see this, write the two successive increments as differences
of the same function $q_b$ and use $q_b''\le-c_1$ and the bound on its first derivative.
The first increment is at most $C(r+\varepsilon)\varepsilon$. Hence
\[
 Y_j\le C(r+\varepsilon)j\varepsilon
                      -\frac{c_2 j(j-1)}{2}\varepsilon^2 .
\]

There must be a strong visit by the time $j\varepsilon$ reaches a sufficiently
large fixed multiple of $r$. Until then $|Z_1|$ is at most another
fixed multiple of $r$. By $q_b'(0)=0$, $|Y_0|=O(\varepsilon)$ and the increment bounds,
we have $|Y_j|\le C' r^2$. Fix these multiples first, then decrease $r$ and take
$\varepsilon\ll r^2$. The estimates up to the first exit from the fixed box now
exclude such an exit.
If three weak points occurred at times $i<j<h$, inequality \eqref{eq:peaksecond}
would put the middle height at least $\frac{c_2}{2}(j-i)(h-j)\varepsilon^2$ above the linear
interpolation of the other two. All three lie in $[-2\widehat\delta,0)$,
a contradiction.

In this box each intervening free differential in $(Z_1,Y)$ is $V_b$
with phase time $t=n\varepsilon>0$ and
\[
               b=q_b'(Z_1-t)-q_b'(Z_1),\qquad ct\le b\le Ct.
\]

Fix $k,\varepsilon$ and let $\delta\to0$. If strict agreement of signs were to fail
along a sequence of such segments, the bound on the number of steps
would allow us to pass to a subsequence on which the step counts,
the points of each segment and the weak differentials all converge.
Each weak differential tends to $H_h,\ 0\le h\le10M$.
For the change $Z_1=z_1+Y-1$ the differential is $H_1$,
which commutes with these limits.
The intermediate product thus consists of at most three positive
vertical shears and at most two nonnegative horizontal shears.
At the initial and final ends the additional factors,
on the right and left respectively, are
\[
              H_1 V_{-l_i} H_{A_*},\qquad H_{A_*} V_{l_f}H_{-1}.
\]

For $l_i=l_f=0$ the horizontal shear parameters at the two ends
are $A_*+1,A_*-1$. The lower left entry is at least $c\varepsilon$,
and the other three have fixed positive lower bounds.
At the actual endpoints $|Y_i|+|Y_f|\le C\varepsilon$, since the sample preceding
the last one was outside the strong set and the speed in
the last circuit is bounded.
As the shear parameters $b$ are uniformly bounded, the total error due to
the tilts is at most $C(A_*,M)\gamma\varepsilon$. Taking $\gamma$ sufficiently small
gives the contradiction.

\subsection{Long passages near the saddle}

Suppose $|Z_{1,0}|>r$ and the first circuit fails to give a strong visit.
Then necessarily $Z_{1,0}>r$.
Indeed, on the negative part of the boundary $\dot Y<-c_r$.
For fixed $k$ and small $\varepsilon$ a point on that side gives a strong
visit after one circuit.
On the positive, incoming side, $\dot Y>c_r$.
If the first point is weak, the next circuit gives $Y>0$.
Starting at the last weak output before entry, or at the initial
strong output if there is no weak step, the continuous orbit takes
at most $O(\varepsilon)$ time to reach the entrance at $Y=0$.
Here the value $a=Q$ stays a fixed positive distance below the maximum.
For $X\ge X_a$, formula \eqref{eq:Qtimes} for $T_r$ continues to apply
throughout the range $X<1.7$.
Its derivative still has a fixed positive lower bound.

In the disk, except at $a=a_*$, a regular arc leads to the exit,
where $Z_1<0$ is bounded away from zero.
There can be at most one weak step on exit, followed by a strong one.
The formulas for the times near the two ends of the energy range
and \eqref{eq:timeQder} give a fixed positive lower bound on the travel time
along any such regular arc. A small step cannot skip the arc
from its entrance.
All intermediate samples follow the same phase flow.
Every test inside the continuous arc satisfies $Y\ge0$.
Even if a sample lies on the boundary, $D$ changes neither the point
nor the differential there.

Let $T(a)$ be the travel time along this arc and $(z_i,0),(z_f,0)$ its endpoints,
each in the corresponding test chart. Write
\[
     b_j=Q_{z_1}(z_j,0),\qquad a_j=Q_Y(z_j,0)\quad (j=i,f),\qquad
                 N_a=\dd\Phi_Q^{T(a)}(z_i,0),
\]
where in $N_a$ we hold time fixed when differentiating with respect
to the initial point. We have $b_i<0<b_f$ and $|b_j|\ge c_r'>0,\ |a_j|+|b_j|\le C$.
Differentiate $\Phi_Q^{T(a)}(z_i(a),0)=(z_f(a),0)$ with respect to the energy and use the invariance
of the vector field under the flow. We obtain
\begin{align*}
      N_a e_1&=\frac{b_i}{b_f}e_1-b_i T'(a)(a_f,-b_f)^\top,\\
      N_a(a_i,-b_i)^\top&=(a_f,-b_f)^\top .
\end{align*}
Here $e_1,e_2$ are the standard coordinate vectors. Consequently
\begin{equation}\label{eq:saddletransfer}
      (N_a)_{21}=b_i b_f T'(a),\qquad
      |(N_a)_{21}|\ge c_3>0,\qquad
                           \|N_a\|\le C_3 |(N_a)_{21}|.
\end{equation}
The constants are independent of $k$ and apply on both sides
of $a_*$. We need no upper bound on $T(a)$.

For the discrete segment we retain the full matrix $N_a$ of this
continuous arc. If there is a weak step at entry, $a$ is the actual
energy just after that step. Fix the times of the successive pieces
on the orbit under consideration before multiplying their matrices.
At each end, the free phase time outside the arc is at most $O(\varepsilon)$,
so the corresponding factors are $\Id+O_k(\varepsilon)$.
Each weak differential has the form $H_h+o_{\delta\to0}(1)$, $0\le h\le10M$.
At the endpoints $l_i,l_f=O(\gamma\varepsilon)$.
Thus the matrix in \eqref{eq:freecriterion} differs from
\[
                           H_{A_*+h_f}N_a H_{A_*+h_i}
\]
by at most $(O_{k,A_*,M}(\varepsilon)+o_{\delta\to0}(1))|(N_a)_{21}|$, where we put $h=0$ at an end with no weak step.
Choose $A_*>4(C_3+1)$ first, then $M$ and finally $\varepsilon,\delta$.
By \eqref{eq:saddletransfer} all four entries have the same strict sign.
For $a=a_*$ the incoming orbit approaches the saddle and there is
no finite return along this arc.

We must also check that a discrete orbit starting inside an arc
cannot repeatedly skip the strip. Away from the maximum,
$\dot Y$ has a strictly negative upper bound at the exit.
For fixed $k$, compactness gives a uniform positive interval
of time after exit on which $Y<0$.
Near the maximum, $Z_1\le0$ on the exit side and $Y(t)=q_b(Z_1-t)-q_b(Z_1)$ gives
the same conclusion.
At the maximum itself we have $Y<0$ for small nonzero times
of either sign. Choose $\varepsilon$ smaller than these time intervals.
Every regular arc then gives a visit to the strip $Y<0$ after exit.
If this visit is weak, start from its output and apply either the transverse
crossing argument or the second-difference estimate near the maximum,
counting the first weak point in the second-difference case
as one of the three possible visits.

In a small collar on the transverse entrance side, the first weak
point lies within $2\widehat\delta$ of the boundary.
The inward velocity has a fixed positive lower bound, so the step
after the weak output goes strictly inside.
At a transverse exit the next step must be strong.

Thus from any intermediate sample there are at most two weak points
before the first strong visit in forward time.
In reverse time the entrance and exit are interchanged,
and replacing the step size by $-\varepsilon$ in the box around the maximum
leaves the sign of the second difference unchanged.
An infinite itinerary with no strong visit in that direction
can lie only on a half-orbit of the critical level or its integer
iterates, or on an actual boundary circle.
The local lifts from the phase cylinder to the actual circles are
smooth. The images and preimages of these curves under finite
iterates form at most a countable family and have zero area.

\subsection{Two types of passage at larger amplitudes}

Now let $1.6\le X\le3.7R$. Put $U_1=tX$, evaluate both endpoints by \eqref{eq:WX},
and write $f=f_{\rm r}$ for the drift profile of \eqref{eq:realdrift} (recalling $B_*=1.74$ from Section~\ref{sec:columns}).
On this fixed interval there is a constant $c_0'>0$ such that
\begin{equation}\label{eq:fmargin}
      1+3c_0'<X-f<2-3c_0',\qquad
                      0<\frac{f}{X}\le f'\le1.01 .
\end{equation}
For the original function in \eqref{eq:drift} this follows from convexity
and the monotonicity of $X-f$. On the interval of the correction
in \eqref{eq:realdrift} use $f=X-B_*+O_{C^j}(k^{-\infty})$ and the fixed upper bound on $X$.
A circuit in this region changes only the phase.
If there are $m_2$ circuits and $n$ actual steps between visits,
we have
\begin{equation}\label{eq:outerphase}
    U_1'=U_1+bX-m_2 f(X),\qquad X'=X,\qquad
           b=\frac{n-m_2(2K+1)}{2}\in\Z .
\end{equation}
Indeed, $n-m_2$ is even because the initial and final labels of
$\BBcol$ are even and each crossing of the seam reduces the label by one.
A complete passage through \eqref{eq:phaseinsert} translates phase time by $-\varepsilon\chi_Q(X)$.
Combining this with the period in \eqref{eq:loop} gives the asserted formula.
Even when there is no complete circuit, consecutive tests in
$\BBcol$ are one full pair of steps apart.

Set
\[
     D_X=\frac{\arcosh(e^{-\lambda_0}\sinh(\lambda_0 X))}{\lambda_0}
                         =X-1+O_{C^j}(e^{-c\lambda_0}).
\]
A visit occurs precisely when $|U_1|<D_X$.
By \eqref{eq:fmargin} we may arrange that
\[
          f<D_X-2c_0',\qquad
          2D_X<X+f-2c_0',\qquad X-D_X>2c_0'.
\]
Until the first visit the sampling lattice modulo $X$ shifts
to the left by $f$ on each circuit.
Within $\lceil\frac{X}{f}\rceil+1$ circuits a representative belongs to $[0,f)$,
so a visit occurs. This also applies to a starting point
in the interior of an upper arc.

Starting at the output of a visit, the integers in \eqref{eq:outerphase} that
give the next visit can be of only two types,
\[
 \begin{array}{c|c|c|c}
          & b&m_2&\text{phase condition}\\ \hline
    \mathrm{I}&0&1& U_1'=U_1-f\\
    \mathrm{II}&1&\ge0& U_1<-c_0',\quad U_1'>c_0'.
 \end{array}
\]
If the next pair on the same circuit gives a visit, then
$U_1<D_X-X$ and $U_1'>X-D_X$, which is type~II.
Otherwise $U_1+X\ge D_X$. No sample with $b\le-1$ on the next circuit
gives a visit, since $U_1-f-X<D_X-f-X<-D_X$.
If $U_1-f>-D_X$, we get type~I.
Otherwise $U_1\le f-D_X<-2c_0'$ and no subsequent sample with $b\le0$ gives a visit.
The candidate for $b=1$ starts at $U_1+X\ge D_X$ and decreases by $f$
on each circuit. When it first falls below $D_X$, it is still
at least $D_X-f>2c_0'$. A larger $b$ cannot enter earlier.
This gives type~II and includes the case in which a sample lands
on the boundary, where the action is trivial.

At a weak point $U_1$ must be close to either $-D_X$ or $D_X$.
We call the phase of the weak point negative or positive, respectively.
For fixed $k,\varepsilon$, the change of $U_1,X$ at a weak step is $O_M(\widehat\delta)$
by the invertibility of the differential in \eqref{eq:WX}.
We also compute the Jacobian below.
Take $\widehat\delta$ much smaller than the minimum of $f$ on this compact interval.
A weak output with positive phase must be followed by a passage
of type~I. Its final phase is greater than $c_0'$ and lies at least
$\frac{f}{2}$ inside the interval of visits.
Between this final phase and the positive endpoint, the derivative
of deficit with respect to phase is bounded away from zero in modulus.
The final point is therefore strong. The preceding passage must be of type~II, since otherwise
the previous phase would exceed $D_X$.
Reading backwards from a weak point of negative phase, we likewise
find a preceding passage of type~I with strong initial point and
initial phase less than $-c_0'$. The following passage must be of type~II.
Thus there are at most two weak points between strong visits.
If both occur, the negative phase precedes the positive one.

\subsection{Differential of the phase map}

Write
\[
      A=\tanh(\lambda_0 U_1),\quad B=\tanh(\lambda_0 U_1'),\quad
      C=\coth(\lambda_0 X),\quad D_-=\tanh(\lambda_0(X-U_1)).
\]
Denote the value of $D_-$ at the final point by $D_-'$.
By \eqref{eq:WX},
\begin{equation}\label{eq:phasejac}
  J(U_1,X)=\frac{\partial(z_1,Y)}{\partial(U_1,X)}
          =\begin{pmatrix}-A-D_-&D_-\\ A&-C\end{pmatrix},
             \qquad C(A+D_-)-AD_-=1 .
\end{equation}
The determinant identity also follows directly from the addition
formula for the hyperbolic tangent.
With the actual number of steps fixed, the differential and its
lower left entry are
\begin{equation}\label{eq:phasematrix}
 \begin{aligned}
      N&=J(U_1',X) H_{b-m_2 f'} J(U_1,X)^{-1},\\
      N_{21}&=C(A-B)-(b-m_2 f')AB .
 \end{aligned}
\end{equation}
For type~II we have $A=-1+O(e^{-c\lambda_0})$ and $B=1+O(e^{-c\lambda_0})$, so
\[
          N_{21}\le-\frac{1}{2}(1+m_2 f'),\qquad
                            \|N\|\le C'(1+m_2 f').
\]
This estimate holds also for any composite segment with $b=1$,
$m_2\ge0$ and the same margins on the initial and final phases.

For type~I, $U_1'=U_1-f$ and $A>B$.
When $X\ge1.8$, we have $f\ge 0.05$ and $f'=1+o(1)$.
If $AB<0$ we use $|AB|\le\frac{A-B}{2}$.
If the two have the same sign and both moduli are at least $\frac{1}{2}$,
we use the term $f'AB$.
In the remaining cases $\lambda_0 f\to\infty$ and one of the hyperbolic tangents
has modulus at most $\frac{1}{2}$, so $A-B$ has a fixed positive lower bound.
Thus $N_{21}$ has a fixed positive lower bound and $\|N\|$ a fixed upper bound.
In the case $AB<0$ we also used a fixed positive lower bound on $A-B$,
which follows because the interval crosses zero and $\lambda_0 f\to\infty$.
Tilts of size $o(1)$ at the ends preserve these bounds.

For $1.6\le X\le1.8$ we must allow arbitrarily small $f$.
Put $N^\natural=V_{l_e} N V_{-l_s}$, where $l_s,l_e$ are the values of $\gamma z_1 Y$ at the start and end of the segment.
The determinant identity in \eqref{eq:phasejac} gives
\begin{equation}\label{eq:tilted0}
 \begin{aligned}
  (N^\natural)_{21}
    &=(C-l_s D_-)(C-l_e D_-')
                              (a_1-b_1+f'a_1 b_1),\\
  a_1&=\frac{A}{C}-\frac{l_s}{C(C-l_sD_-)},\qquad
  b_1=\frac{B}{C}-\frac{l_e}{C(C-l_eD_-')}.
 \end{aligned}
\end{equation}
Indeed, the initial vector $(1,-l_s)^\top$ in the coordinates $(U_1,X)$ is
$-(C-l_sD_-)(1,a_1)^\top$. Substitution in \eqref{eq:phasematrix} gives the formula.
Since $X-U_1$ and $X-U_1'$ stay a fixed distance from zero,
$D_-'-D_-=O(f)$. Between these points the matrix in \eqref{eq:phasejac} is bounded,
so $l_e-l_s=O(\gamma f)$. Hence
\[
        a_1-b_1=\frac{A-B}{C}+O(\gamma f),\qquad
                                |a_1|,|b_1|\le1+O(\gamma).
\]
If $A,B$ have the same sign and both moduli are at least $\frac{1}{2}$,
then $a_1 b_1$ has a fixed positive lower bound and $f'\ge\frac{f}{X}$ absorbs
the error above. Otherwise,
\[
                     A-B\ge c\min(\lambda_0 f,1).
\]
The interval of arguments of the hyperbolic tangent crosses zero
or one endpoint gives a value of modulus at most $\frac{1}{2}$.
Its intersection with $[-2,2]$ thus has length at least $c\min(\lambda_0 f,1)$.
It follows that $a_1-b_1\ge c'f$. If $a_1 b_1<0$, we also have $|a_1 b_1|\le\frac{1+O(\gamma)}{2}(a_1-b_1)$.
Substituting these bounds and $f'\le1.01$ into \eqref{eq:tilted0} gives
\[
                          (N^\natural)_{21}\ge c'' f>0 .
\]

For type~I all entries are bounded by a fixed constant.
Whenever $(N^\natural)_{21}$ is below a sufficiently small fixed positive number,
both diagonal entries exceed $\frac{1}{2}$.
Otherwise take a sequence with $k\to\infty,\ \gamma\to0$ along which the lower left entry
tends to zero and the diagonal bound fails.
Pass to a subsequence on which $A,B,f'$ have limits.
The preceding calculation gives $A=B$ and $f'A^2=0$ in the limit.
Since $C,D_-,D_-'\to1$, formula \eqref{eq:phasejac} shows that both diagonal entries tend
to one, a contradiction.
We can therefore take $A_*$ uniformly large so that all four entries
of $H_{A_*}N^\natural H_{A_*}$ are positive for type~I.
When the lower left entry is small, use the diagonal bound.
In the other cases use \eqref{eq:dominantentry}.
For type~II the lower left entry and the norm still satisfy \eqref{eq:dominantentry}
after the endpoint tilts, and the four entries are negative.
In particular, for type~I we have, entry by entry,
\begin{equation}\label{eq:edgepieces}
        H_{A_*}N^\natural e_1>0,\qquad
                     e_2^\top N^\natural H_{A_*}>0
\end{equation}
for all the allowed endpoint phases. For type~II and the composite
segments with $b=1$ considered above, both signs are reversed.

\subsection{Composition with weak steps and intermediate starting points}

Fix $k,\varepsilon$ and let $\delta\downarrow0$.
The integer step counts between visits are bounded on this compact
region, since $f$ has a positive lower bound.
If strict agreement of signs fails along a sequence, we can therefore
take a subsequence with fixed integer counts on each segment,
convergent endpoints and convergent weak differentials.
In the limit each weak step has zero displacement and differential
$H_h,\ 0\le h\le10M$. For $X\le1.8$ the limiting tilt at a weak point is zero.
For $X\ge1.8$ we use zero tilt at the intermediate cuts and use
\eqref{eq:incline} only at the actual initial and final endpoints.
Then \eqref{eq:edgepieces} still holds by the fixed margins.
Both conventions apply at $X=1.8$.
We keep the integers of the subsequence even if the limiting orbit
is tangent to the boundary, where recomputing the time of the next
visit could give a different answer.

With two weak points the successive passages are of type~I,
a weak step of negative phase, type~II, a weak step of positive phase
and type~I. Let $S_1,S_2$ denote the two matrices $N^\natural$ of type~I
and $N_2$ the matrix $N^\natural$ of type~II. We must consider
\[
           H_{A_*} S_2 H_{h_2} N_2 H_{h_1} S_1 H_{A_*}.
\]
When either or both weak shears are omitted in expanding the product,
the composite segment containing $N_2$ still has
$b=1,\ m_2\ge0$, initial phase less than $-c_0'$ and final phase greater than $c_0'$.
Indeed, the other endpoint of the type~I passage preceding the weak
point of negative phase or following the weak point of positive phase
has the corresponding margin.
The coordinate changes in \eqref{eq:phasejac} cancel at the intermediate points,
as do the vertical tilts.
Thus the constant term has four negative entries.

Using $H_h=\Id+h e_1e_2^\top$, the coefficient of $h_1$ is
\[
              (H_{A_*}S_2 N_2 e_1)(e_2^\top S_1 H_{A_*}),
\]
and is strictly negative entry by entry in view of \eqref{eq:edgepieces}.
The same holds for the coefficient of $h_2$.
The quadratic coefficient,
\[
        (H_{A_*}S_2 e_1)(e_2^\top N_2 e_1)(e_2^\top S_1 H_{A_*}),
\]
also has all entries negative.
With a single weak point we omit the weak shear and the outer
type~I passage at the appropriate end. The conclusion is unchanged.
This excludes every sequence of counterexamples.
The elementary passages alone determine the required lower bound
on $A_*$ before we choose $M$.

\begin{lemma}\label{lem:lowcover}
Suppose a maximal string of consecutive samples outside the strong
set contains a point in the low energy coordinates of
Section~\ref{sec:phase} with $E\le0$ or $X\le3.4R$.
If there are strong points at both ends, the four entries in
\eqref{eq:freecriterion} have the same strict sign.
If there is no strong point in either direction, the sample
belongs to the set of zero area formed by the lifts of the critical
level of the phase disk and their iterates.
\end{lemma}

\begin{proof}
It remains to check that the charts for $E\le0$ or $X<3.7R$ apply
from the given position all the way to both ends.
If the starting point is in the window, first undo the change
in \eqref{eq:phaseinsert} by applying $B_j^{-1}$.
The temporary displacement in $I$ can be made arbitrarily small.

Once outside the window, proceed from any intermediate point
to the next passage through the lower end.
If there is no intervening application of $D$ in the band, the
region $X<X_a$ is invariant, and elsewhere each complete circuit
preserves the amplitude.
Each weak step changes $X$ by $O_M(\widehat\delta)$.
The two criteria overlap for $1.6<X<1.65$. We can switch at $1.63$
and make the sum of four such changes smaller than the margin
in this overlap.

From an intermediate point, choose the criterion according to the
position of the initial amplitude relative to $1.63$.
Apply it in both directions up to the actual strong output or input. If the amplitude at the strong output is slightly above
$1.63$ in the overlap, we may restart from this endpoint with
the larger amplitude criterion. The amplitude on the whole
segment is then greater than $1.6$.
If the first exit from the larger chart preceded a strong visit,
the order of weak points up to that exit would give at most two
weak points in each direction, too few to cause an exit.
Hence the whole free segment can be recovered from an intermediate
point.

Consequently, all four entries in \eqref{eq:freecriterion} share the same
strict sign on every finite free segment in this range (evaluating each
strong endpoint only on the side adjacent to the free segment), every
two-sided infinite exception lies in the null set described above, and
the frame-reversal identity \eqref{eq:framerev} extends the conclusion
to negative momentum.
\end{proof}

\section{The difference equation at the double fold}\label{sec:parabolic}

We turn to the returns near the two folds described in
Section~\ref{sec:columns} by \eqref{eq:foldH}. Between consecutive strong visits an orbit
may turn back arbitrarily many times.
As the length of the itinerary increases, its smallest angle
may approach that of a parabolic periodic orbit.
We first study the corresponding difference equation under small
perturbations; Section~\ref{sec:events} derives this equation
for the return map.

\subsection{Four phases and the data at the ends}

Let $x_i,b_i^-$ denote the angle and the rescaled momentum deficit before a horizontal step
and $y_i,b_i^+$ their values afterwards. We choose the sign of the angle
according to the phase. We start at the output of the horizontal
step at $i=0$ and stop at the input at $i=n$, where $n\ge1$.
Each transition between consecutive horizontal steps, which we call a vertical leg
(or an ordinary leg when it joins ordinary points), preserves area and has the form
\begin{equation}\label{eq:foldvertical}
  (x_{i+1},b_{i+1}^-)=(-y_i,\mathfrak h_i(y_i)-b_i^+)+o_{C^1}(1),
                         \qquad 0\le i<n .
\end{equation}
In a cycle of four phases, $\mathfrak h_i$ alternates between
$\mathfrak h$ and $\mathfrak h_c+\mu_f\chi_\mu$, recalling the double-fold profiles $\mathfrak h,\mathfrak h_c,U_f$, constants $h_b^0,h_b$ and tuning parameter $\mu_f$ from \eqref{eq:foldH}--\eqref{eq:foldGD}.
The four maps for the ordinary steps repeat periodically,
including their errors. All orbits use the same maps and extensions
in each phase, and the same parameter $\mu_f$ applies to all phases.
Two phases of the same type may have different small errors.
We work in a prescribed bounded region and a slightly larger
fixed neighborhood.

The intermediate horizontal steps also preserve area.
At an ordinary point,
\begin{equation}\label{eq:foldhorizontal}
    (y_i,b_i^+)=(x_i+\phi_k(b_i^-),b_i^-)+o_{C^1}(1),\qquad
          \phi_k(b)=\frac{\log(1+\exp(4k\rho b))}{4k\rho}.
\end{equation}
Thus $\phi_k$ converges uniformly to $b_+=\max\{0,b\}$, with derivative in $[0,1]$.
Off any fixed neighborhood of zero the convergence holds in
every fixed order of differentiation.
At a weak step, $b_i^\pm=1+o(1)$ and $y_i=x_i+1+o(1)$, and the differential of the
horizontal step is $H_{\ell_i}+o(1)$ with $\ell_i\ge1$.
We may prescribe an arbitrarily large upper bound on $\ell_i$ before
requiring the errors to be sufficiently small.
The deficits along a finite itinerary satisfy
\begin{equation}\label{eq:foldgates}
       b_0^+, b_n^-\ge 1-o(1),\qquad
                   b_i^\pm\le 1+o(1)\quad(0<i<n).
\end{equation}
For a two-sided infinite itinerary without strong visits the
interior conditions hold at every step.

We also need the following regularity.
On an ordinary segment with $y_i,y_{i+1}\ge 0.004$,
equations \eqref{eq:foldvertical} and \eqref{eq:foldhorizontal} give $b_{i+1}^-=y_i+y_{i+1}+o(1)>0.007$.
We require that the vertical legs used here and the ordinary
horizontal steps with $b\ge 0.006$ be small area-preserving $C^5$ perturbations
of their respective leading maps on a slightly larger fixed region.
We allow the ordinary formula to extend across the deficit threshold
on the rectangle of adjacent angles.
Near $y_i=y_{i+1}=h_b^0$ we require the same convergence after one differentiation
with respect to $\mu_f$.
Except when choosing this parameter, we take $\mu_f=o(1)$ throughout.

Our goal in this section is to show that, for fixed sufficiently small
$\beta_0,\varepsilon_0$ chosen in this order and every sufficiently small
perturbation satisfying the preceding conditions, one can tune $\mu_f=o(1)$
so that every finite itinerary satisfies \eqref{eq:dominantentry}
uniformly in length and weak-shear bounds while the only bounded two-sided
itineraries without strong visits come from a single four-periodic orbit.
Here and below a bounded itinerary is required to stay in the prescribed
region. In the arguments by contradiction that follow we keep
$\beta_0,\varepsilon_0$ fixed, and convergence of the perturbations to
zero includes $k\to\infty$, with constants allowed to depend on the fixed
region. We first treat orbits that reach a strong point in a bounded
number of steps.

\subsection{Small and negative angles}

Suppose $y_i=-r\le 0.004$ for some leg.
Write $p=b_i^+,\,p'=b_{i+1}^-$ for the two deficits on this leg, so $p+p'=\mathfrak h_i(-r)+o(1)$.
We compute the leading terms over a bounded number of steps,
using all strict margins after fixing $\varepsilon_0$.
If $p$ is not at a strong endpoint, the next angle to the left
and the deficit one step farther satisfy
\[
       y_L=r+p_++o(1),\qquad p_L\ge 2h_b+2r+|p|+o(1).
\]
Indeed, $y_L\ge-0.004-o(1)$, so we can use \eqref{eq:foldbounds}, and the deficits on the two sides
of a weak step differ by $o(1)$. The same argument applies to the right.
For $r\ge 0.12$ each side reaches a strong point by this step at the latest.
If $-0.004\le r<0.12$ and $p_L$ still does not give a strong point, then
$|p|\le 0.21-2r$, $-0.01<y_L<0.23$ and $p_L>0.78$.
In this case $\mathfrak h'(y_L)=2$, and one step farther to the left we have
\[
        y_{LL}=p_L-y_L+o(1)\ge 2h_b+r+o(1)>0.78 .
\]
Here the slope is six and the next deficit exceeds $1.1$,
so the point is strong. Both sides cannot have this extra step.
Otherwise $p+p'\le 0.42-4r$, whereas the sum is $2h_b-2r+o(1)$.

After removing an overall minus sign, the leading differential
of a vertical leg is $V_{-\mathfrak h_i'(y_i)}$.
If there is an extra step on the left, let its horizontal shear
parameter be $l\ge1$, up to an error of order $o(1)$.
For the first column of the product we have
\[
 V_{-2}H_l V_{-6}\binom{1}{0}
      =(1-6l)V_{-a_{\rm eff}}\binom{1}{0},\qquad
                  a_{\rm eff}=2-\frac{6}{6l-1}\in[0.8,2).
\]
For an extra step on the right the same identity holds for
the last row, with the order of the matrices reversed.
The common factor has modulus at least $1+l$.
We can thus eliminate these extra steps when computing
the lower left entry.

Assume first that neither side is strong.
Let $t$ be the leading term of $\mathfrak h_i'(-r)$ and $a,b$ the slopes
at the neighboring angles to the left and right, using $a_{\rm eff}$
on a side with an extra step.
Write $u,v$ for the leading terms of the two horizontal shear parameters.
After extracting the factors just computed, the lower left
entry of $V_{-b}H_v V_{-t}H_u V_{-a}$ is
\begin{equation}\label{eq:foldshort}
 C(u,v)=ab\left(u+v-\frac{1}{a}-\frac{1}{b}
              -t\left(u-\frac{1}{a}\right)\left(v-\frac{1}{b}\right)\right).
\end{equation}
The sum of the deficits has a strictly positive lower bound.
Thus at least one horizontal parameter is at least one,
again up to $o(1)$.

First suppose $r\ge 0.12$. We have $a,b\ge2$, $-2\le t\le2$ and $a,b\ge 4-2a_0-t$.
Indeed, both neighboring angles are at least $r$ in the limit,
the slope is nondecreasing for positive angles and the sum
of the slopes satisfies the inequality in Section~\ref{sec:columns}.
Where flattening the left end changes $\mathfrak h$, we have $a=b=6$
and these inequalities still hold.
Interchanging left and right if necessary, first consider
$0\le u\le1,v=1$. We have
\begin{align*}
        C(1,1)&\ge a+b-2,\\
        C(0,1)&=b(a-1)-a+t(b-1).
\end{align*}
For $t\ge 0.1$ the second expression is at least $0.1$.
For $0\le t<0.1$ we have $a,b>2.89$.
For $t<0$, we have $a+t>2.99$ and the second expression
$=(b-1)(a+t)-b$ also has a uniform positive lower bound.
By \eqref{eq:foldshort}, $C(u,1)$ is affine in $u$, giving a lower bound
throughout the interval.

If $v$ comes from a weak step, $p'=1+o(1)$.
On the unmodified part with $t\ge0$ the sum of the deficits is less than $0.82$,
so $u=0$. In the region $y_i<-1.1$ affected by flattening, the sum
is between $1.39$ and $1.82$, with $a=b=6$ and $t\le0$.
In all cases
\[
          \partial_v C=ab\left(1-t\left(u-\frac{1}{a}\right)\right)
\]
has a fixed positive lower bound. For $t<0$ we use $a+t>2.99$.
If both steps are weak, the sum of the deficits tends to two.
This forces $t=-2,a=b=6$ and the mixed coefficient is also positive.
Interchanging the two sides gives the same conclusions.

For $-0.004\le r<0.12$ we have $t=2$ and the sum of the deficits is less than $0.82$.
If there is an extra step, place it on the left.
Then $a\ge 0.8,b\ge2$ and $p\le 0.22,p'>0.3$, so $v\ge1$.
In the absence of an extra step we may also take $v\ge1$.
Now
\[
             C(1,1)=a+b-2,\qquad C(0,1)=b(a+1)-a-2\ge a .
\]
If $v$ corresponds to a weak step, then $p<-0.17$ and $u=0$.
The coefficient of $v$ again has a positive lower bound.

Finally, if the left side is already strong and the right is not,
the entry to consider is $-t-b+tbv$.
On the unmodified part with $t\ge0$ we have $v=0$ and, even with
the extra step, $b\ge 0.8$. For $t<0$ we use $b+t>2.99$.
On the flattened part we even have $b=6$.
If the step on the right is weak, the sum of the deficits is at least
$2-o(1)$, which forces $t=-2$. The linear coefficient is strictly negative.
If both sides are already strong, we again have $t=-2$.
Interchanging the two sides treats the case in which only
the right side is strong.

In all cases the modulus of the lower left entry is at least
a fixed positive multiple of the product of $1+\ell_i$ over all weak steps.
The full matrix norm is bounded above by a constant times
the same product.
Divide each weak horizontal shear by $1+\ell_i$ in these finite products.
The factors are now bounded, so by compactness the strict margins
persist for the small errors allowed in \eqref{eq:foldvertical}--\eqref{eq:foldgates}.
In particular, once $y_i\le 0.004$ occurs, the itinerary cannot continue
indefinitely in either direction without a strong visit.

\subsection{The tridiagonal matrix for positive angles}

From now on $y_i>0.004$ throughout.
Cut immediately before and after each weak step and again
index the intervening segments by $0,\ldots,n$.
A cut at the end may be a strong endpoint.
First consider the unperturbed equations and temporarily put $h=h_b^0=0.4$.
The horizontal displacement equals the deficit. Set
\[
       t_i=\frac{y_i-h}{\varepsilon_0},\qquad
        t_{-1}=\frac{b_0^+-2h}{\varepsilon_0}-t_0,\qquad
        t_n=\frac{b_n^--2h}{\varepsilon_0}-t_{n-1}.
\]
Using $b_i^+=b_i^-=y_{i-1}+y_i$ at the intermediate steps and \eqref{eq:foldH} gives
\begin{equation}\label{eq:foldrec}
 t_{i-1}+t_{i+1}=W(t_i),\quad W(t)=2t+U_f(t),\quad
          \lambda(t)=W'(t)=2+U_f'(t),\quad 0\le i<n .
\end{equation}
In particular, $\mathfrak h'(y_i)=2+\lambda(t_i)$.
For $n\ge2$ the variations $\eta_i=\delta y_i$ satisfy
\begin{equation}\label{eq:foldRobin}
      L\eta=e_0\delta b_0^++e_{n-1}\delta b_n^- ,
\end{equation}
where $e_i$ is the $i$-th coordinate vector.
The real symmetric tridiagonal matrix $L$ has adjacent entries
$-1$, interior diagonal entries $\lambda(t_i)$, and boundary rows
\[
   (\lambda(t_0)+1)\eta_0-\eta_1=\delta b_0^+,\qquad
   -\eta_{n-2}+(\lambda(t_{n-1})+1)\eta_{n-1}=\delta b_n^-,
\]
since the equation at fixed deficit contains one additional angle
variation at each end.

\begin{lemma}\label{lem:foldindex}
Suppose that $t_0,t_{n-1}>16$, that the interior equations in
\eqref{eq:foldrec} hold, and that $\min_i t_i=-a<0$.
For sufficiently small fixed $\beta_0$, the matrix $L$ in
\eqref{eq:foldRobin} is nonsingular and has exactly one negative eigenvalue.
The assertion still holds if both endpoint diagonal entries
are reduced from five to two.
\end{lemma}

\begin{proof}
Choose an index $m$ realizing the minimum and consider
the two arms extending from it to the left and right.
Renumber each arm starting at $j=0$.
The increments $v_j=t_j-t_{j-1}$ on each arm are nonnegative and nondecreasing;
in these local indices $t_0=-a$ and the two values of $v_1$ add up
to $U_f(-a)$.
In the original indexing set $q_i=(-t_i)_+$, which vanishes at both
endpoints $i=0,n-1$; convexity of $U_f$ and strict convexity near zero
imply $(Lq)_i\le U_f(t_i)-t_i U_f'(t_i)<0$ wherever $t_i<0$, providing at
least one negative direction for $L$. Eliminating backward along each arm
from the endpoint pivot $r_l\in\{2,5\}$ via
\[
                  r_j=\lambda(t_j)-\frac{1}{r_{j+1}},\qquad j<l ,
\]
we see that it suffices to prove $r_j>0$ for all $j\ge2$ on each arm
together with $r_1^-+r_1^+>0$: indeed, if $r_1^-,r_1^+>0$ then deleting
the central row and column leaves a positive definite block, whereas if
one of $r_1^\pm$ is nonpositive the remaining $3\times3$ central block
has a positive diagonal direction and negative determinant
$\lambda(-a)r_1^-r_1^+-(r_1^-+r_1^+)<0$ because $\lambda(-a)\ge0$.

Consider first the regime $a\ge1-\beta_0$.
As $\beta_0\downarrow0$, the functions $U_f,\lambda$ converge uniformly to
\[
       U_0(t)=
       \begin{cases}t^2,&|t|\le1,\\2|t|-1,&|t|\ge1,\end{cases}
             \qquad \lambda_0(t)=2+2\max\{-1,\min\{1,t\}\}.
\]
The errors are at most $\beta_0^2,2\beta_0$, respectively, since $B_0'$
has Lipschitz constant one, the kernel is even and $B_0$ is convex.
Hence $t+U_f(t)\ge-0.25-\beta_0^2$, $W(t)\ge-2a_0$ and
\begin{equation}\label{eq:foldlambda}
       t_-+t_+\ge-2a_0\quad\Longrightarrow\quad
                        \lambda(t_-)+\lambda(t_+)>1.9 .
\end{equation}
For the last implication use the linear expression for the limit
when $t_\pm\in[-1,1]$. If one argument is below $-1$, the other is at least
$1-2a_0$. If one exceeds one, its term alone suffices.

Whenever an arm has a second site, $t_2\ge a-2a_0>-0.003$ and
$v_2=a+t_1+U_f(t_1)>0.74$, whence $t_j>0.73$ and $r_j\ge2$ for all
$j\ge3$ while $r_2>1.45$. Consequently, if the first site on each arm is
interior, \eqref{eq:foldlambda} gives $r_1^-+r_1^+>1.9-\frac{2}{1.45}>0$,
and the same inequality holds if either first site is an endpoint (where
the diagonal entry is at least $2$).

Assume for the remainder of the proof that $0<a<1-\beta_0$ and set
$b=1-a$. Because the two initial increments sum to $a^2$, each arm
satisfies $-a\le t_1\le-ab$ and $-ab\le t_2=a+2t_1+t_1^2\le1$, with both
sites interior since $t_l>16$; the two first diagonal entries sum to
$2(1+b^2)$, reducing the claim on each arm to
\begin{equation}\label{eq:armpivot}
        r_j>0\quad(2\le j\le l),\qquad r_2>\frac{1}{1+b^2}.
\end{equation}
Note that whenever $t_j\ge d$ for some $d\in[0,0.25]$ and $R\in[1,2]$
satisfies $R+\frac{1}{R}\le2+2d=\lambda(d)$, monotonicity of $\lambda$
and $r_l\ge2$ yield $r_i\ge R$ for all $i\ge j$ by backward induction.
In particular, \eqref{eq:armpivot} holds immediately if $t_2\ge0$.

Suppose therefore that $t_2<0$, and consider first $0<a\le 0.21$. Let $N$
be the first index with $t_N\ge0$, and write $z=t_N$ and $v=v_N$. Since $v_{N-1}\le a+t_{N-1}$,
\[
        0\le z\le v\le a+t_{N-1}+t_{N-1}^2\le a .
\]
Thus $N<l$ and all sites through $N$ are in the exact quadratic range.
Put $v_0=v_1-a^2$ and $E_j=v_j^2+v_jt_j^2-\frac{2}{3}t_j^3$. The recurrence gives
\[
 E_j-E_{j-1}=\frac{1}{3}v_j^3\quad(1\le j\le N),\qquad
 E_0=v_1^2-v_1a^2+\frac{2}{3}a^3\ge a^3\left(\frac{2}{3}-\frac{a}{4}\right).
\]
Since $0\le z\le v$, we have $E_N\le v^2+\frac{1}{3}v^3$ and
$E_N\ge E_0+\frac{1}{3}v^3$. Hence
\[
                  v^2\ge a^3\left(\frac{2}{3}-\frac{a}{4}\right)\ge(1.7a^2)^2.
\]
Since $t_{N+1}\ge v\ge1.7a^2$, applying the backward-induction comparison
at $j=N+1$ with $d=1.7a^2$ and $R=\frac{1}{1-1.5a}$ (which holds because
$2.25\le3.4(1-1.5a)$ for $a\le 0.21$) yields
\begin{equation}\label{eq:exitpivot}
                   r_N\ge1+2z+1.5a .
\end{equation}

Set $h_0=1.03a$, $d_0=0.53a^2$ and
\[
       w_j=v_j+\frac{t_j^2}{2}-h_0t_j-d_0,\qquad 1\le j\le N .
\]
Then $w_1=a^2+(1-2.03a)v_1+\frac{v_1^2}{2}\ge a^2$ and
$v_2=v_1+(a-v_1)^2\ge a^2$. Hence
\[
 w_2-w_1=\frac{t_1^2+t_2^2}{2}-h_0v_2
      \le a^2\left(\frac{1+b^2}{2}-1.03a\right)\le b^2 w_1 .
\]
For $2\le j<N$ we have $w_j\ge v_2-d_0>0$, and
$w_N\ge v(1-1.03a)-d_0>0$.

For $2\le j<N$, writing $x=-t_j\in(0,ab]$ (so that $v_j\le a-x$) and
substituting the recurrence gives
\[
 \lambda(t_j)w_j-w_{j-1}-w_{j+1}
      =x\left(2d_0-(h_0+v_j)x-\frac{x^3}{2}\right)\ge0 ,
\]
because $(h_0+a-x)x+\frac{x^3}{2}$ is increasing on $[0,ab]$ and its
value at $x=ab$, divided by $a^2$, satisfies
$b(1.03+a+\frac{a}{2}b^2)\le1.03+0.47a-2.18a^2<1.06=2d_0 a^{-2}$.
Since $w_{N-1}=v-\frac{(v-z)^2}{2}+h_0(v-z)-d_0$,
\eqref{eq:exitpivot} gives
\begin{align*}
 r_Nw_N-w_{N-1}
 &\ge (2z+1.5a)(v-d_0-h_0z)-h_0v+\frac{(v-z)^2+z^2}{2}\\
 &=0.47av-0.795a^3+(v-2.605a^2)z+(1-2.06a)z^2+\frac{v^2}{2}\\
 &\ge\frac{v^2+z^2}{2}-0.54vz>0 ,
\end{align*}
where we used $v\ge1.7a^2$ and $a\le 0.21$. Backward induction
now gives $r_j>\frac{w_{j-1}}{w_j}$ down to $j=2$.
Since $w_2\le(1+b^2)w_1$, this proves \eqref{eq:armpivot}.

Next let $0.21\le a\le0.4$. Since
$v_2=a^2+(1-2a)v_1+v_1^2\ge a^2$ and $-ab\le t_2<0$,
monotonicity of the increments gives, at each existing site $j\ge3$,
\[
                t_j\ge t_2+(j-2)(a^2+t_2^2).
\]
Using monotonicity of $x+x^2$ and $x+2x^2$ on $[-\frac{1}{4},0]$ and
$x+mx^2\ge-\frac{1}{4m}$ for $m>0$, we obtain
\[
\begin{aligned}
 t_2&\ge F_2(a)=-ab, &t_3&\ge F_3(a)=-ab+a^2+a^2b^2,\\
 t_4&\ge F_4(a)=-ab+2a^2+2a^2b^2, &t_5&\ge F_5(a)=3a^2-\frac{1}{12},\\
 t_6&\ge4a^2-\frac{1}{16}>\frac{9}{80}.
\end{aligned}
\]
The functions $F_2,\ldots,F_5$ are convex. Let $T_j$ be the tangent to $F_j$
at $a=\frac{2}{7}$, put $p_6=\frac{8}{5}$, and define
\[
           p_j=2+2\min\left\{T_j(a),\frac{1}{4}\right\}-\frac{1}{p_{j+1}},\qquad j=5,4,3,2.
\]
Successive substitution gives the following strict rational lower bounds:
\[
\begin{array}{c|rrrr}
 a&p_5&p_4&p_3&p_2\\ \hline
 0.21&1.438&1.228&0.976&0.6325\\
 0.4 &1.87 &1.79 &1.35 &0.755
\end{array}
\]
The functions $\min\{T_j,\frac{1}{4}\}$ are concave and take values in $[-0.3,\frac{1}{4}]$.
Since $x\mapsto-\frac{1}{x}$ is increasing and concave on $x>0$, backward induction
using the endpoint bounds shows that all $p_j$ are positive and concave.
The recursion also gives $p_j\le2$. If $l\ge6$, the backward comparison with
$d=\frac{9}{80}$ and $R=\frac{8}{5}$ gives $r_j\ge\frac{8}{5}$ for $j\ge6$. If $l<6$, start with
$r_l\ge2\ge p_l$. In either case, $t_j\ge T_j(a)$ and monotonicity of $\lambda$
give $r_j\ge p_j$ down to $j=2$. By concavity and the endpoint bounds,
\[
         r_2\ge p_2>\frac{1}{2}+\frac{5}{8}a>\frac{1}{1+b^2}.
\]
The last inequality follows from
$\left(\frac{1}{2}+\frac{5}{8}a\right)(1+b^2)-1
=\frac{a}{8}(5b^2-4b+1)>0$.

Finally, let $0.4\le a<1-\beta_0$. Since $v_2=a+t_1+t_1^2\ge a-0.25$ and
$t_2\ge-0.25$ gives $t_2+t_2^2\ge-\frac{3}{16}$, any existing sites among
$j=3,4,5$ satisfy
\[
 t_3\ge a-\frac{7}{16},\qquad
 t_4\ge2a-\frac{11}{16}\ge 0.1125,\qquad
 t_5\ge3a-\frac{15}{16}\ge 0.2625 ,
\]
and the backward-induction comparison with $d=0.25$, $R=2$ gives $r_j\ge2$
for all $j\ge5$.
Hence $r_4\ge1.725$ if present and $r_3\ge\min\{2,0.54+2a\}$,
also when either site is the endpoint. It follows that
\[
        r_2\ge\min\left\{1,1.5-\frac{1}{0.54+2a}\right\}
                            >\frac{1}{1+b^2}.
\]
Indeed, on $[0.4,0.73]$ the second term exceeds
$\frac{1}{2}+\frac{5}{8}a$ by concavity and comparison at both
ends. For $a\ge 0.73$ the minimum is one.
This proves \eqref{eq:armpivot} in the remaining case.
\end{proof}

\subsection{Endpoint variation and tuning at the periodic solution}

Prescribe the two endpoint deficit variations on an unperturbed
segment with positive angles, and put
$m_b=\max\{|\delta b_0^+|,|\delta b_n^-|\}$.
If $n=1$, then $\mathfrak h(y_0)\ge2$ and $\mathfrak h'(y_0)=6$, so $|\eta_0|\le\frac{m_b}{3}$.
We claim that for $n\ge2$ the system \eqref{eq:foldRobin} has a unique solution and
\begin{equation}\label{eq:unperturbedbound}
                    \max\{|\eta_0|,|\eta_{n-1}|\}\le 0.58m_b .
\end{equation}

First suppose $y_i\ge h-0.1$ for all $i$.
At the first endpoint we have
\[
       0.2\le b_0^+-2h=\varepsilon_0(t_0+W(t_0)-t_1),
                         \qquad W(t_0)\le4(t_0)_+ .
\]
The same holds at the other end.
Thus at both ends $y_i>h+0.015$ and $t_i>16$. Put $E_0=(e_0,e_{n-1})$.
If all $t_i\ge0$, both $L$ and $L-3E_0E_0^\top$ are positive definite,
since the diagonal entries are at least two.
Otherwise Lemma~\ref{lem:foldindex} shows that both matrices are nonsingular
of negative index one, with a common negative direction $q$
satisfying $E_0^\top q=0$. In both cases,
\begin{equation}\label{eq:Schurfold}
               0\le E_0^\top L^{-1}E_0<\frac{1}{3}\Id .
\end{equation}
For the lower bound, in the indefinite case the two columns
of $L^{-1}E_0$ are orthogonal to $q$ for the form defined by $L$.
For the upper bound, apply the Schur-complement inertia identity to the two
diagonal blocks of
$\left(\begin{smallmatrix}L&E_0\\ E_0^\top&\frac{1}{3}\Id\end{smallmatrix}\right)$.
In this case \eqref{eq:unperturbedbound} therefore holds with constant $\frac{\sqrt2}{3}$.

Suppose next that $y_m=\min_i y_i<h-0.1$. The minimum cannot be attained
at the first endpoint---otherwise the first equation would give
$t_1=t_0+W(t_0)-\frac{b_0^+-2h}{\varepsilon_0}<t_0$---and the last endpoint
is ruled out similarly. Hence $m$ is interior, $\lambda(t_m)=0$,
$t_{m-1}+t_{m+1}=-2a_0$, and $\lambda(t_{m-1})+\lambda(t_{m+1})>1.9$ by
\eqref{eq:foldlambda}. Whenever $m\pm2$ lies in the segment, we have
\[
                y_{m\pm2}\ge h+0.1-2a_0\varepsilon_0>0.499 ,
\]
where $\mathfrak h>2.1$ exceeds the maximum sum $2$ of two adjacent interior
deficits; thus any site at distance two from $m$ is an endpoint, so each
arm has length $1$ or $2$.
On an arm of length two, eliminating the endpoint changes
the diagonal at the first site to $\lambda-0.2$ and multiplies the original
endpoint load by $0.2$.
On an arm of length one, the diagonal is $\lambda+1$ and the load is unchanged.

The central equation is precisely $\eta_{m-1}+\eta_{m+1}=0$.
Subtracting the equations at the first sites on the two arms
now determines both variations uniquely.
Consider in turn the cases of two, one and zero arms of length one.
Using only that the sum of the two original $\lambda$ values exceeds $1.5$,
we obtain
\[
  \max\{|\eta_{m-1}|,|\eta_{m+1}|\}
      \le\max\left\{\frac{2}{3.5},\frac{1.2}{2.3},\frac{0.4}{1.1}\right\}m_b
          \le 0.58m_b .
\]
For the endpoint of an arm of length two the original last row
gives the bound $0.32m_b$.
Either neighboring equation determines the central value.
This proves \eqref{eq:unperturbedbound}.

We return to the actual positive-angle segments.
For the ordinary map taking the output of horizontal step $i$
to the next output, denote the two states by $(y,p)$ and $(Y,P)$.
To leading order,
\[
                (Y,P)=(\mathfrak h_i(y)-p-y,\mathfrak h_i(y)-p).
\]
Since $\partial_pY$ is close to $-1$, we may use $y,Y$ as coordinates.
Area preservation makes $p\,\dd y-P\,\dd Y$ closed.
Hence there is a generating function $S_i(y,Y)$ with $p=\partial_1S_i,\ P=-\partial_2S_i$.
After a choice of additive constant, $S_i$ is $C^5$-close
on this rectangle to
\[
           \int_0^y\mathfrak h_i(s)\,\dd s-\frac{y^2}{2}-yY-\frac{Y^2}{2}.
\]
The equation at an interior site is
\begin{equation}\label{eq:foldEL}
          \partial_2S_{i-1}(y_{i-1},y_i)+\partial_1 S_i(y_i,y_{i+1})=0 .
\end{equation}

Take cyclic indices for the four phases. We obtain the critical point
equations for the cyclic action $\sum_i S_i(y_i,y_{i+1})$.
In the unperturbed case with $\mu_f=0$, the constant sequence $y_i=h$
is a solution and the second variation is $\sum_i(\eta_i-\eta_{i+1})^2$.
Write $y_i=h+t+\nu_i$ with $\sum_i\nu_i=0$.
Applying the implicit function theorem to the projection
of the equations onto the space of mean zero gives $\nu$.
Denote the remaining scalar equation for the mean by $\mathcal R(t,\mu_f)=0$.
At the origin in the unperturbed problem,
\[
   \mathcal R=\mathcal R_t=0,\qquad
      \mathcal R_{tt}=\frac{2}{\varepsilon_0},\qquad
                  \mathcal R_{\mu_f}=\frac{1}{2}.
\]
Indeed, $\nu_t=0$, the cyclic differences average to zero and only
two of the four phases vary the sum of the deficits.
We can thus solve $\mathcal R=\mathcal R_t=0$ simultaneously to obtain $t=o(1),\mu_f=o(1)$ for the
actual map. The implicit function theorem applies to small
$C^1$ perturbations of the two equations since the hypotheses
include the required mixed derivatives.

Denote the resulting periodic sequence by $y_i^*$.
The periodic Hessian has a kernel vector with strictly positive
components
\[
                 w_i=1+\partial_t\nu_i=1+o(1),\qquad w_{i+4}=w_i .
\]
The Hessian remains positive definite on the mean-zero subspace.
A second, independent variation along the periodic orbit
cannot be periodic. To see this, write the unknowns in
the homogeneous system as $w_i z_i$ and multiply row $i$ by $w_i$.
The new rows sum to zero, and the negatives of the adjacent
off-diagonal entries are positive edge weights.
The edge weight times $z_{i+1}-z_i$ is therefore constant.
A nonzero constant gives a nonzero net change over one period.
Thus the derivative over one period is a nonidentity unipotent matrix.

For any ordinary segment with positive angles make the substitution
\[
       y_i=y_i^*+\varepsilon_0w_i u_i,\qquad
       S_i^*(u_i,u_{i+1})=\frac{S_i(y_i,y_{i+1})}{\varepsilon_0^2}.
\]
Write the left-hand side of \eqref{eq:foldEL} with $S_i^*$ in place of the original
generating functions as $E_i(u_{i-1},u_i,u_{i+1})$, and put
\[
      U_i(t)=E_i(t,t,t),\qquad B_i(r,s)=-\partial_{12} S_i^*(r,s).
\]
On a slightly enlarged fixed range of positive angles, the $u_i$
belong to a fixed compact interval and
\[
    B_i=1+o_{C^2}(1),\qquad U_i(0)=U_i'(0)=0,\qquad
                                      U_i''=U_f''+o(1).
\]
The two exact zeros follow from the periodic point and the kernel
of the periodic Hessian, respectively.
Thus $U_i(t)>0$ for $t\ne0$, and $U_i'(t)$ has the sign of $t$, with $|U_i'(t)|\ge c|t|$.
Here we use $U_f''(t)=2$ near zero and a positive lower bound on $|U_f'|$
outside a neighborhood of zero.

Write $v_i=u_i-u_{i-1}$. Integrating along each edge gives
\begin{equation}\label{eq:foldflux}
 \begin{aligned}
   B_i^+v_{i+1}-B_i^-v_i&=U_i(u_i),\\
   B_i^+&=\int_0^1 B_i(u_i,u_i+t v_{i+1})\,\dd t,\\
   B_i^-&=\int_0^1 B_{i-1}(u_i-tv_i,u_i)\,\dd t .
 \end{aligned}
\end{equation}
All $B_i^\pm$ tend to one.
The two coefficients computed at opposite ends of the same edge
differ by $o(1)|v_{i+1}|$. The increments can change sign only from negative
to nonnegative, so the total variation along a bounded itinerary
is bounded. Choose $c_i>0$ so that $c_{i+1}B_{i+1}^-=c_iB_i^+$ and normalize one of them
at an arbitrary interior site to be one.
All the other $c_i$ then have uniform positive upper and lower bounds,
since $|\log c_{i+1}-\log c_i|\le C|v_{i+1}|$.
Consequently the flux $c_i B_i^+v_{i+1}$ is nondecreasing.
On a bounded two-sided itinerary it tends to zero at both ends,
and hence vanishes identically. This forces $u_i=0$.

\subsection{Unbounded segments, weak steps and two-sided itineraries}

For all sufficiently small perturbations the linearized boundary
value problem with prescribed endpoint deficits between two cuts
still has a unique solution, and
\begin{equation}\label{eq:actualRobin}
  |\delta y_0|,\ |\delta y_{n-1}|\le
    \begin{cases}
      0.34m_b,&n=1,\\
      0.60m_b,&n\ge2 .
    \end{cases}
\end{equation}
Here we evaluate $y_{n-1}$ just before the last vertical leg.

For $n\ge2$ the initial equation is $\partial_1 S_0=b_0^+$.
At the final end we can solve \eqref{eq:foldvertical} for $b_{n-1}^+=B(y_{n-1},b_n^-)$, where
$B(y,p)=\mathfrak h(y)-p+o_{C^1}(1)$. Thus the last equation is $\partial_2 S_{n-2}+B=0$.
Differentiating gives a symmetric tridiagonal matrix,
with coefficients $1,1+o(1)$ multiplying the respective endpoint
deficit variations on the right.
Apply the congruence by $\operatorname{diag}(w_i)$ and again denote the resulting
matrix by $L$. In the next formula a coefficient $B_i$
with no argument means $B_i(u_i,u_{i+1})$. The interior rows satisfy
\begin{equation}\label{eq:foldrow}
\begin{aligned}
 (Lz)_i&=B_{i-1}(z_i-z_{i-1})+B_i(z_i-z_{i+1})+Q_i z_i,\\
 Q_i&=U_i'(u_i)+o(1)(|v_i|+|v_{i+1}|),\\
 (Lu)_i&=U_i'(u_i)u_i-U_i(u_i)+o(1)(u_i^2+v_i^2+v_{i+1}^2).
\end{aligned}
\end{equation}
The second equation follows by summing the three partial
derivatives of $E_i$. Replacing both neighbors by $u_i$
changes this sum by at most $\|B_j-1\|_{C^1}=o(1)$ times the sum of the absolute
increments on the adjacent edges.
The third equation uses in addition \eqref{eq:foldflux}, the estimate $|B_i-B_i^+|=o(1)|v_{i+1}|$
and the corresponding estimate for the left edge.
All errors are uniform in the row index.

If \eqref{eq:actualRobin} or invertibility failed as the perturbations tend to zero,
then for bounded lengths we could pass to a convergent subsequence
giving an unperturbed itinerary. The limit may have $y_i=0.004$,
since the sum of two adjacent angles is still at least $0.008$.
The strict margins in the unperturbed estimate for one leg
and in \eqref{eq:unperturbedbound} rule out such a limit.
It remains to consider $n\to\infty$.

Let $u_m=\min_i u_i$. We claim that $u_m\to0$ along the sequence with
$n\to\infty$ and perturbations tending to zero. Otherwise, extracting a limit
outward from the minimum along the longer arm (including the case of an
endpoint minimum) gives a bounded nondecreasing half-orbit $(\bar u_j)_{j\ge0}$
with $\bar u_0\ne0$. By \eqref{eq:foldflux} the limit satisfies
\[
    \bar u_{j+1}-2\bar u_j+\bar u_{j-1}=U_f(\bar u_j)\ge0,
    \qquad j\ge1.
\]
Its increments are nonnegative, nondecreasing and summable, so they all
vanish. Since $U_f$ vanishes only at zero, this contradicts $\bar u_0\ne0$.
Using the endpoint deficit equations and $u_m\to0$ as in
the proof of \eqref{eq:unperturbedbound}, we obtain $y_i>h+0.015$ at both ends.
The endpoint diagonal entries are therefore $5+o(1)$.

Consider $L$ and $L-3E_0E_0^\top$ together.
If $u_m\ge0$ both are positive definite.
At the interior sites we have $U_i'(u_i)\ge c u_i$, and at each endpoint
a fixed positive margin remains after subtracting the adjacent
edge weight. To absorb the errors, use on each edge the inequality
\[
    (u_i+u_{i+1})(z_i^2+z_{i+1}^2)
       \le C\left(u_i z_i^2+u_{i+1} z_{i+1}^2+(z_i-z_{i+1})^2\right).
\]
The upper bound on $u_i$ is fixed and $|v_{i+1}|\le u_i+u_{i+1}$.
Summation gives a constant independent of the length.

Suppose now that $u_m=-a<0$, so that $a\to0$ and the minimum is attained
at an interior site. By \eqref{eq:foldflux} and $U_m(-a)=O(a^2)$ the first increments
outwards on both sides are $O(a^2)$.
Renumber each arm from $i=0$, reversing the edge weights and
the two endpoint coefficients when reversing the direction.
Write
\[
     r=\sqrt a,\qquad P_i=\frac{u_i}{a},\qquad
               V_i=\frac{B_{i-1}v_i}{ar}\quad(i\ge1).
\]
Then $P_0=-1,V_1=O(r)$.
On every fixed bounded set of values of $(P_i,V_i)$ we have
\begin{equation}\label{eq:foldscale}
     V_{i+1}=V_i+r(P_i^2+o(1)),\qquad
                 P_{i+1}=P_i+r(1+o(1))V_{i+1}.
\end{equation}
Indeed, \eqref{eq:foldflux} first gives $O(ar)$ for the next increment.
Replacing the averaged edge weights by the actual weights produces
an error $o(1)(v_i^2+v_{i+1}^2)$, and $U_i(u_i)=(1+o(1))u_i^2$.
With time $\tau=ir$ we obtain the limiting equations
\[
            P'=V,\qquad V'=P^2,\qquad P(0)=-1,\quad V(0)=0 .
\]
The solution has $V>0$ for all positive times of existence
and reaches $P=1$ in finite time.
Choose a slightly later time $\tau_*$ at which the solution is still
bounded. The convergence is uniform on $[0,\tau_*]$.
To see this, choose a compact rectangle containing the limiting
trajectory in its interior.
Up to the first exit, successive comparisons using the Lipschitz
constant of the vector field give a cumulative error at most
$e^{C\tau_*}(O(r)+\tau_*o(1))$. This prevents exit.
Nor can the segment end earlier, since $u_i$ has a fixed positive
lower bound at the endpoint.

Take $Y_0=0$ and solve the interior rows of $LY=0$ with $Z_1=1$,
where $Z_i=\frac{B_{i-1}(Y_i-Y_{i-1})}{r}$. By \eqref{eq:foldrow},
\[
 Z_{i+1}=Z_i+r(2P_i+o(1))Y_i,\qquad
           Y_{i+1}=Y_i+r(1+o(1))Z_{i+1}.
\]
The same comparison gives convergence to the solution of $Y''=2PY,\ Y(0)=0,\ Y'(0)=1$.
This solution is precisely $Y=P'=V$.
Thus $Y_i>0$ on every compact time interval under consideration
that stays away from zero.
On a short initial interval $Z_i>\frac{1}{2}$ also gives $Y_i>0$ for $i>0$.
At sites near $\tau_*$, all three quantities $P_i,Y_i,Z_i$ are strictly positive.

Thereafter $u_i$ is positive and nondecreasing, $0\le v_i\le u_i$,
and \eqref{eq:foldflux} together with $U_i(u_i)\le C u_i$ gives $v_{i+1}\le C' u_i$.
Hence \eqref{eq:foldrow} implies $Q_i>0$, and both $Y_i$ and its flux remain positive.
Even when reduced to $2+o(1)$, the last diagonal entry exceeds the
adjacent edge weight.
The matrices on the two arms obtained by deleting the minimum
are therefore positive definite.
More explicitly, the tridiagonal recurrence gives the leading
principal minor from the first site through interior site $j$ as
$\frac{Y_{j+1}}{Y_1}\prod_{i=1}^j B_i$. At the last row, the last diagonal entry times $Y_l$
minus $B_{l-1}Y_{l-1}$ is again strictly positive.

To exhibit the single negative direction in the case $u_m=-a<0$, set
$q_i=(-u_i)_+$ in the original indexing.
By the limit of \eqref{eq:foldscale} the support has size $O(a^{-\frac{1}{2}})$, and there
$|v_i|+|v_{i+1}|=O(a^{\frac{3}{2}})$. On a short initial interval $P<-\frac{1}{2}$, so $\sum_i q_i^3\ge c a^{\frac{5}{2}}$.
The vector with components $q_i$ vanishes at both endpoints,
the adjacent matrix entries are nonpositive and $U_i'(u_i)u_i-U_i(u_i)=(1+o(1))u_i^2$
holds on the support. It follows from \eqref{eq:foldrow} that
\[
   q^\top Lq\le-\sum_i q_i(Lu)_i
            \le-c_1\sum_i q_i^3+o(a^{\frac{5}{2}})<0 .
\]
Because $q_0=q_{n-1}=0$, modifying the endpoint diagonal entries leaves
this inequality intact; combined with the positive definiteness on the
two arms proved above, both $L$ and $L-3E_0E_0^\top$ are nonsingular of
negative index one.
For either sign of $u_m$ the proof of \eqref{eq:Schurfold} now applies.
Returning to the angle variables multiplies the loads and
the endpoint values only by factors $1+o(1)$.
The maximum modulus at the two endpoints is therefore at most
$(\frac{\sqrt 2}{3}+o(1))m_b$. This contradicts the assumed failure and proves \eqref{eq:actualRobin}.

\begin{proposition}\label{prop:fold}
Fix $\beta_0,\varepsilon_0$ sufficiently small in this order.
For every sufficiently small perturbation satisfying the conditions of
this section there is a choice of $\mu_f=o(1)$ with the following
properties. For every finite itinerary, the differential $N$ of the
passage from $(y_0,b_0^+)$ to $(x_n,b_n^-)$ satisfies
\eqref{eq:dominantentry}, with constant independent of both the length of
the itinerary and the prescribed upper bound for the weak shears.
Moreover, the only bounded two-sided itineraries with no strong visit are
a single sequence of period four, its cyclic shifts and identical copies.
\end{proposition}

\begin{proof}
First consider finite itineraries.
We have dealt with small and negative angles, so we may assume
that every angle exceeds $0.004$.
Let $m_*$ be the maximum modulus of the deficit variations at
the strong ends and on both sides of every weak step.
At a weak step write $z^\pm=\delta b_i^\pm$ and $\eta_L=\delta y_{i-1},\eta_R=\delta y_i$.
By \eqref{eq:foldvertical}, using $y_{i-1},b_i^-$ as coordinates gives $\delta x_i=-\eta_L+o(1)(|\eta_L|+|z^-|)$. Hence
\begin{equation}\label{eq:foldweak}
 \begin{aligned}
       z^+&=z^-+o(1)(|\eta_L|+|z^-|),\\
       \eta_L+\eta_R&=\ell_i z^-+o(1)(|\eta_L|+|z^-|).
 \end{aligned}
\end{equation}
If the maximum $m_*>0$ is attained here, then \eqref{eq:actualRobin} and the first
equation of \eqref{eq:foldweak} give $|z^-|\ge(1-o(1))m_*$.
Also $y_{i-1}+y_i=1+o(1)$, so at least one angle is at least $0.5-o(1)$.
The sum of the deficits on the corresponding leg exceeds $2.1$,
and we immediately reach a strong point on that side.
By the single-leg and general bounds of \eqref{eq:actualRobin},
we have $|\eta_L|+|\eta_R|\le(0.34+0.60)m_*$, contradicting the second equation.
Thus $m_*$ is the maximum modulus of the two endpoint deficit
variations.

In particular, if both endpoint deficit variations vanish,
the deficit variations on both sides of each cut vanish.
Uniqueness on each segment then makes all variations zero.
This proves that the linear map from the two initial variations
to the endpoint deficit variations is an isomorphism.
By \eqref{eq:foldvertical} on the last leg and \eqref{eq:actualRobin}, we get $|\delta y_0|+|\delta x_n|\le C m_*$.
Write $N=\left(\begin{smallmatrix}a&b\\j&d\end{smallmatrix}\right)$. Then $j\ne0$, $\delta y_0=\frac{\delta b_n^--d\,\delta b_0^+}{j}$ and $\delta x_n=\frac{a\,\delta b_n^--\delta b_0^+}{j}$.
Taking the two coordinate unit loads bounds $\frac{1}{|j|},\frac{|d|}{|j|},\frac{|a|}{|j|}$.
The identity $ad-bj=1$ now gives \eqref{eq:dominantentry}.

On a two-sided itinerary with no strong visit, a weak step
would force an immediate strong visit on one side by the preceding
argument on the positions.
Hence all steps are ordinary and all angles are positive.
The conclusion following \eqref{eq:foldflux} leaves only $y_i=y_i^*$, with the
deficits uniquely determined by the generating functions.
\end{proof}

\section{Actual itineraries near the double fold}\label{sec:events}

We first relate the data at the two ends of an upper arc.
Near the double fold the endpoint deficits determine which
odd number of steps carries the orbit across the region of high
momentum. A passage between the strong set in one column and that in the other
requires two more reference steps than a passage near their outer edges.
We verify both counts along the orbit and use them to fix
the tuning parameter $\mu_f$ of Proposition~\ref{prop:fold}.

\subsection{Travel times at the ends of an upper arc}

Recalling the upper-arc endpoint angle $s_E$ and level $P_0$ from \eqref{eq:actualmark} and \eqref{eq:sE}, denote $s_E$ temporarily by $\sigma_*$ and assume $2R\rho\le\sigma_*\le 0.45$.
Closer to $0.5$ we shall use the quadratic potential directly
in Section~\ref{sec:outer}. Here $\ell(\sigma_*)\ge c_R\rho$.
The phase change \eqref{eq:phaseinsert} leaves these arcs unchanged since their
energies lie above its support.
In each step \eqref{eq:highstep} we use $Z$ coordinates, follow $\HH$ for
time $\frac{q}{2}$ and add one to the angle.

We first identify where this formula applies to successive steps.
By \eqref{eq:safeheight} it remains to check $P<P_0+q$.
The part of the upper arc with $P_0\le P\le P_0+Cq$ lies in the collar where
the lower formula is exact, for any prescribed constant $C$.
Thus $P-P_0=U(x)-U(\sigma_*)$, and the height restriction can hold only near the two ends.
More precisely, $U$ is strictly increasing on $(0,0.5)$.
On either side of $\sigma_*$, within angular distance $O(\frac{q}{\ell(\sigma_*)})$,
the relative variation of $\ell$ is $o(1)$, since its derivatives
have polynomial bounds.
Taking the constant in this distance larger than $2(C+1)$ suffices
to cover both ends. Here $\dot x=-1$, so at most $O(\frac{1}{\ell(\sigma_*)})$ samples at
each end require a separate check.
These conclusions remain valid if we extend the two ends by
$O(q)$ in height within the collar. Even if the rearranged
upper arc fails to be a graph over $x$ in its interior,
there are no other branches in these two thin strips.

Calling the right-hand side of \eqref{eq:highstep} (extended by
\eqref{eq:baseH} into the lower collar) the reference step, we note that
to apply it along the actual orbit we must have
$v\ge 0.554$ or separately justify the conversion at the ends.
Take the initial and final reference angles in $\BBcol$ to be
$1-s_i,s_f-1$ modulo two, with $s_i,s_f>0$, and both endpoints in the collar.
Let the unscaled endpoint deficits $z_i=0.5-v_i,\ z_f=0.5-v_f$ be bounded.
The reference arc satisfies
\begin{equation}\label{eq:virtualenergy}
  U(\sigma_*)=U\left(s_i+\frac{q}{2}\right)+q(z_i-J_B(-s_i))
            =U\left(s_f-\frac{q}{2}\right)+q(z_f-J_B(s_f)).
\end{equation}
This follows from \eqref{eq:actualmark}, \eqref{eq:baseH} and \eqref{eq:sE}. Set
\begin{equation}\label{eq:naturalpressure}
 \begin{aligned}
    \tau_i&=\frac{\sigma_*-s_i-\frac{q}{2}}{q},
        &\widehat z_i&=\ell(\sigma_*)\tau_i+J_B(-\sigma_*),\\
    \tau_f&=\frac{\sigma_*-s_f+\frac{q}{2}}{q},
        &\widehat z_f&=\ell(\sigma_*)\tau_f+J_B(\sigma_*).
 \end{aligned}
\end{equation}
Here $\tau_i$ is the signed time from the initial sample to the start
of the upper arc and $\tau_f$ the signed time from its end to the final sample,
both in units of $q$.

If the passage takes $n$ reference steps, then $n$ is odd and
\begin{equation}\label{eq:sumpressure}
     \widehat z_i+\widehat z_f
       =\ell(\sigma_*)\left(\frac{n}{2}-T_B(\sigma_*)\right)
       =\Lambda(\sigma_*)+j\ell(\sigma_*),\qquad
                             j=\frac{n-(2K-1)}{2}\in\Z .
\end{equation}
Indeed, $\tau_i+\tau_f=\frac{n}{2}-T_B$, and the two terms involving $J_B$ cancel.
The angular lift along $\HH$ runs from $-\sigma_*$ to $-1+\sigma_*$,
with an additional translation by $n$.
Thus the initial column center increases by $n-1$.
Both endpoints belong to $\BBcol$ precisely when $n-1$ is even.
Conversely, if the endpoints given by \eqref{eq:virtualenergy} and \eqref{eq:sumpressure} lie in their
respective collars and $n>0$ is odd, the time along the arc,
including the signed extensions, is exactly $\frac{nq}{2}$.
The endpoint computed in this way is therefore reached after
$n$ steps, with the copy determined by the lift.
We still have to check for earlier visits along the actual orbit.

At either end the change of variables $(s,z)\mapsto(\sigma_*,\widehat z)$ is
$\Id+O_{C^m}(q k^{C_m})$ for each prescribed finite order $m$.
For example, at the initial end set $s_i+\frac{q}{2}=r_i$.
Then $\tau_i\int_0^1 \ell(r_i+t q\tau_i)\dd t=z_i-J_B(-s_i)$, where the integral has an inverse polynomial lower bound.
Implicit differentiation gives polynomial bounds for every derivative
of $\tau_i$. Replacing $\ell$ under the integral by $\ell(\sigma_*)$ still leaves a
factor $q$ in the error. This gives the desired estimate.
At the final end the same argument applies with the opposite shift.
On angular intervals where $\ell$ has a fixed positive lower bound
and uniform derivative bounds of every order, the error is $O_{C^m}(q)$.

In the original coordinates $(u,v)$ the differential is therefore
\begin{equation}\label{eq:wholeleg}
 \begin{aligned}
        &-(\Id+O(qk^C)) V_c(\Id+O(qk^C)),\\
        c&=-\Lambda'(\sigma_*)-j\ell'(\sigma_*)\\
         &=\ell(\sigma_*) T_B'(\sigma_*)-
        \frac{\ell'(\sigma_*)}{\ell(\sigma_*)}(\widehat z_i+\widehat z_f).
 \end{aligned}
\end{equation}
Indeed, the initial variation is $(\dd u,\dd v)=(-\dd s_i,-\dd z_i)$ and the final variation
is $(\dd s_f,-\dd z_f)$, accounting for the overall minus sign.
We differentiate with the integer $n$ of the given orbit fixed,
including when a sample lands exactly on a test boundary.
Even if $T_B'$ is large, the errors occur only in the factors
on either side of the shear.
To locate an actual point at high momentum we still use \eqref{eq:physicalZ}.
There, the formulas $u=x+\frac{q}{2}$ and $v=\frac{P}{q}-c_0-J(u)$ serve only as auxiliary coordinates
for the reference motion. Agreement with the actual coordinates
is required only in the lower collars at the two ends.

\subsection{Pairing the two columns}

Recalling the column translations $g_A,g_B$ and symmetric difference quotient $\ell_q$ from Section~\ref{sec:columns} (see \eqref{eq:vertical}), we now work in an angular region where $g_A=0.1,\ g_B(s)=-0.1-\ell_q(s)$ and denote by $s>0$
the absolute angular displacement from the column center.
Just before a full horizontal step, the two positions in
$\BBcol$ are $1-s,s-1$ and those in $\AAcol$ are $-s,s$, with angles taken
modulo two for now.

The horizontal step consists of $D$ followed by $\Tmap_h$.
Only then do we apply $\Bmap$.
At the beginning of a free segment we are given the output
of a strong step $D$, so we must still apply $\Tmap_h$.
Its derivative has a fixed bound on $|v|\le d$.
At the end we stop at the input of the strong step $D$.
A strong step can move the angle a long way.
We always use the angle on the side adjacent to the free segment.
In particular, we may locate its initial end by the actual
angle after $\Tmap_h$.

We pair the two horizontal steps from the input in $\BBcol$
to the next output in $\AAcol$. Between them is a constant
vertical translation by $0.1$.
At a horizontal output the angle is read at the next column,
so we can specify the pair even when we are given just one side
of a strong step.
At the input and output of the horizontal step in $\BBcol$ take $v_B=v$.
At the input and output of the step in $\AAcol$ take $v_B=v-0.1$.
Define the height of the pair by
\begin{equation}\label{eq:cellheight}
   w_0=\begin{cases}
          v_B+0.6,&\text{offset }-s,\\
          0.5-v_B,&\text{offset }s .
        \end{cases}
\end{equation}
This differs from the angular coordinate $w$ used in the frames.
The translation in $\AAcol$ within the pair preserves $w_0$.
A horizontal step outside the strong set changes the angular
offset here by at most $(2+o(1))\rho$, and its change in $v_B$ is smaller
than any fixed inverse power of $k$.
This follows from \eqref{eq:hsecond}, Proposition~\ref{prop:positivedisk} and \eqref{eq:weaksharp}, taking $\delta$
sufficiently small at weak points and using reversal at negative
momentum. Unless stated otherwise we use these estimates only
for bounded $v$ and the corresponding reference steps in
the lower collar.

The limiting open intervals of heights giving strong visits are
\begin{equation}\label{eq:twowindows}
 \begin{array}{c|cc}
  \text{offset}&\BBcol&\AAcol\\ \hline
            -s&(0.1,1.1)&(0,1)\\
             s&(0,1)&(0.1,1.1)
 \end{array}
\end{equation}
The actual endpoints move inwards by $\rho+o(\rho)$.
In the boundary strips we decide membership by \eqref{eq:strongset}.
If both points of the pair are strong, the intervening
step is the case of Section~\ref{sec:inner} with zero derivative of the
translation in $\AAcol$.
Near $0.1$ or $1$, if a point at distance $O(\rho)$ from that height
is outside the strong set, the other column of the pair must give
a strong point.
We may absorb that horizontal step and the intervening translation
by $0.1$ into the strong end.
The same applies elsewhere when the strong intervals cover only
one column and the point in the other column stays away from the edge.

In $(u,v)$ the differentials absorbed in this way are all
$H_l+o(1)$ with $l\ge0$, bounded above by a constant that may depend on $M$.
In the absence of a weak step the bound for $l$ is independent
of $M$. This follows from the nonnegative slope of the second
angle on the two transition intervals and from \eqref{eq:weaksharp}.
At a strong end the change from $u$ to $w$ also adds or
subtracts only a bounded horizontal shear.

In particular, if the middle matrix after removal of these
horizontal factors satisfies \eqref{eq:dominantentry}, a sufficiently large $A_*$
makes the four entries strictly of one sign.
Indeed, on neglecting $o(1)$ and the tilts, the parameters of the two
endpoint factors $H_{A_*}$ change by a nonnegative term and a uniformly
bounded term. After fixing $M$, the tilts and matrix errors
change the result by $o(1)\|N\|$, preserving the strict margins.
This also applies to the initial factor $\Tmap_h$ removed at the start.

\subsection{Four positions near the outer edges}

Use $|\zeta|<14$, retaining the same formulas in a slightly larger collar,
where $\zeta=\frac{s-s_*}{2\rho}$ is the rescaled double-fold coordinate of Section~\ref{sec:columns}
($s_*=(4R+200)\rho$, $\ell=W_0+O(\rho)=1.1+O(\rho)$ and $J_B=0$).
Denote the samples near $v=0.5$ and $v=-0.5$ by $U^\pm$ and $L^\pm$,
respectively, with the superscript indicating the sign of the
angular offset from the column center.
Write $b=\frac{0.5-|v|}{\rho}$ for the rescaled deficit and let it range in a prescribed bounded
interval in this subsection, allowing negative values.
At a strong point use only the side adjacent to the free segment.
The four positions and the step counts to the next position are
given below. The last column specifies the angular coordinate
at the output of the current horizontal step.
\begin{equation}\label{eq:fourtables}
\begin{array}{c|cc|c|c|c}
   &u\bmod2&v&\text{next point}&\text{steps}&y\\ \hline
 U^+ &s-1& 0.5-\rho b& L^+&3&-\zeta^{\,o}\\
 L^+ &s&-0.5+\rho b& L^-&2K-1&\zeta^{\,o}\\
 L^- &-s&-0.5+\rho b& U^-&1&-\zeta^{\,o}\\
 U^- &1-s& 0.5-\rho b& U^+&2K-1&\zeta^{\,o}
\end{array}
\end{equation}
Here $\zeta^{\,o}=\frac{s^o-s_*}{2\rho}$.
For an ordinary horizontal step put $s^o=s-2\rho\phi_k(b)$ in the first and third
rows, and $s^o=s+2\rho\phi_k(b)$ in the second and fourth.
In other words, subtract from \eqref{eq:hsecond} its constant part $\pm(1+\frac{q}{2})$.
This formula is exact on bounded intervals of $b$, since
$2\rho\phi_k(b)=\bar f_0(\rho b)$ (with $\bar f_0$ from \eqref{eq:hsecond} and $\phi_k$ from \eqref{eq:foldhorizontal}) and $A'(\rho b)=0$.
For the input angle $x_i$ use $\zeta$ with the same choice of sign
as for the output. Thus $y=x_i+\phi_k(b)$.
In each chart $\dd u\wedge\dd v=2\rho^2\dd x_i\wedge\dd b$, with the same identity at the output.

At an ordinary point with $b\le1$, Proposition~\ref{prop:positivedisk} and reversal
at the lower end give $D=\Id$.
At a weak point first apply $D$ and use the new $s,b$
in the horizontal formula above.
By \eqref{eq:weaksharp} and its negative counterpart the rescaled displacement
is $o(1)$ and the deficits before and after are both $1+o(1)$.
In the present angle and deficit coordinates its differential
is $H_{l}+o(1)$, $0\le l\le5M$, since we divide the original horizontal shear
parameter $\frac{\dd u}{\dd v}$ by two.
Since $\phi_k'(b)=1+o(1)$, the differential of the full horizontal step satisfies
\[
   H_{\phi_k'(b)}(H_l+o(1))=H_{1+l}+o(1),
\]
so the weak-step hypotheses of Proposition~\ref{prop:fold} hold with
$\ell_i=1+l\in[1,1+5M]$.

At a strong output apply only the second angle and start
the vertical leg from $y_0,b_0^+$.
For bounded deficits as above, \eqref{eq:foldgates} follows from \eqref{eq:strongset}
and the estimate on the collar of twice the width.

We first verify the two rows of the table involving three steps and one step.
Start at $U^+$ and use $b$ for the deficit after the horizontal step.
The first vertical translation is at $\AAcol$ and gives $u_A=s^o+\frac{q}{2},\,v_A=0.6-\rho b$.
The next step leads to $\BBcol$ with actual offset $s^o$ and
$v_B=0.5-\rho b-\ell_q(s^o)=-0.6+O(\rho)$. One more step leads to $L^+$ with final angular parameter
$s'=s^o+\frac{q}{2}$ and the sum of the two deficits is $\frac{W_0-\ell_q(s^o)}{\rho}$.
Both intermediate samples lie in the region of exactly constant angle.
The step that changes the sign of the momentum uses \eqref{eq:actualvertical},
valid on the whole of this narrow strip.
From $L^-$ one step suffices, again with $s'=s^o+\frac{q}{2}$ and the two deficits now sum to $\frac{W_0-\ell_q(s')}{\rho}$.
Both sums differ from $G_f(\zeta^{\,o})=\mathfrak h(y)$ by $O_{C^m}(q k^{C_m})$, since $\ell_q$ is the
symmetric average of $\ell$. The final angle in the next
input chart is $-y+O(\frac{q}{\rho})$.
These identities give \eqref{eq:foldvertical}. The error on the vertical leg
involves no differentiation of $\phi_k$.

Turning to the upper-arc passage from $U^-$, we first separate the
ordinary horizontal step from the vertical leg. Put $S_\kappa(s,b)=(s+2\rho\phi_k(b)-\kappa,b)$.
Replace the initial $\BBcol$ parameter by $\widetilde s=s^o-q$ and then use
the constant positive shift $1-\frac{q}{2}$.
This gives precisely the same actual angle.
Denote the map from $\BBcol$ to $\BBcol$ with the constant shifts
extended at both ends by $\mathcal C$.
Starting at an ordinary input gives $\mathcal C S_q$.
Use \eqref{eq:virtualenergy} and \eqref{eq:sumpressure} with $n=2K-1$.
Then $j=0$ and $\widehat z_i+\widehat z_f=\rho D_f(\frac{\sigma_*-s_*}{2\rho})$.
Apply \eqref{eq:naturalpressure} at each end and measure deficit and angular displacement
in units of $\rho$ and $2\rho$, respectively.
From the horizontal output to the final point we get
\begin{equation}\label{eq:foldDtrue}
  \zeta'=\zeta^{\,o}+O_{C^m}(qk^{C_m}),\qquad
             b+b'=D_f(\zeta^{\,o})+O_{C^m}(qk^{C_m}).
\end{equation}
We first solve for $\sigma_*,\widehat z_i$ at the initial end, then find $\widehat z_f$
using the specified integer, and finally invert the change
of variables at the other end. The resulting $b'$ stays in
a fixed bounded interval.
All error bounds hold also with one additional derivative
in $\mu_f$. For the fixed integer the sum of the deficits no longer
contains $K$ and the other coordinate changes do not involve $\mu_f$.

We check that the reference steps are valid throughout the interior.
After the first actual horizontal step the height in $\AAcol$ is $0.6+O(\rho)$.
The next height in $\BBcol$ is $0.5+\ell(\sigma_*)+O(\rho)$.
The last two heights in $\AAcol,\BBcol$ before the final point are $0.6+\ell(\sigma_*)+O(\rho),0.5+\ell(\sigma_*)+O(\rho)$,
respectively.
On the reference upper arc any intermediate sample failing
the hypothesis of \eqref{eq:safeheight} must lie in the lower collar at one of the ends.
In the initial collar, consecutive heights in $\BBcol$ increase
by the absolute value of $\ell_q$, with the intervening height in $\AAcol$
higher by $0.1$.
The same holds on reading the final collar backwards.
At each end the number of samples within $|P-P_0|\le Cq$ is bounded by a fixed
constant and their angles differ, relative to their columns,
by only $O(q)$. Thus all intermediate samples satisfy $v\ge 0.554$.
There is no earlier strong or weak step and the endpoint of
\eqref{eq:foldDtrue} is an actual sample.
This also holds for $b'<0$. The next ordinary horizontal step
still uses the actual $\phi_k$.

Finally, for the high negative-momentum passage from $L^+$ to $L^-$,
observe that $R_h$ from $U^+$ to $L^+$ changes $s$ to $s-2\rho\phi_k(b)+\frac{q}{2}$,
and from $U^-$ to $L^-$ it changes the same parameter to $s+2\rho\phi_k(b)-\frac{q}{2}$.
Reverse the leg from one ordinary input to the next by \eqref{eq:action}.
All intermediate samples lie on the constant-shift region, so this
ordinary leg map reduces to
\[
             S_{\frac{q}{2}}S_q^{-1}\mathcal C^{-1}S_{\frac{q}{2}} .
\]
The product of the two leftmost factors increases $s$ by exactly
$\frac{q}{2}$. The rightmost factor includes the current ordinary
horizontal step.
The leading term of $\mathcal C^{-1}$ in $\zeta,b$ is still $(\zeta,D_f(\zeta)-b)$,
since this map is an involution.
Thus the sum of the deficits, derivatives on the vertical leg and
integer in \eqref{eq:foldDtrue} remain valid.
We use reversal only after removing $D$ at both ends.
If a weak step occurs, restore it before the current ordinary
horizontal step.

Finally we check the copies.
Relative to the representatives in \eqref{eq:fourtables}, the additional angular
labels modulo four in the four rows are, in order,
\[
                   0,\quad 1-(2K-1),\quad -2,\quad 2K .
\]
For the first and third rows add the angular shifts computed
step by step above.
In the fourth row the column center starts at $1$ and increases
by $2K-2$, exceeding the target center $-1$ by $2K$.
The second row follows from the two shifts of $R_h$ and the
inverse of the fourth row.
The labels sum to zero, so each of the two antipodal copies closes
up after $4K+2$ actual steps.
In each phase the ordinary map, including its error, is exactly
the same on successive cycles.

In all four rows the ordinary horizontal formula for $b\ge 0.006$
extends to a slightly larger fixed positive interval.
There $\phi_k$ converges to the identity in $C^5$.
The vertical legs have the stated bounds of each fixed order
on any prescribed bounded deficit interval.
The ordinary maps therefore extend over the rectangles needed
for the generating functions at positive angles.
Near $y=0.4$, the two legs involving $D_f$ satisfy $\partial_{\mu_f}D_f=1$.
The other two leading terms are independent of this parameter.
Equation \eqref{eq:zeroarea} preserves the total area condition for the other arcs,
and varying the parameter affects only energies away from
the low energy window.
Near $y_i=0.4,\, b_i^+=0.8$, the sum of the adjacent angles remains strictly below one,
so the extended ordinary-step map used for the periodic solution coincides
there with the true return leg. Proposition~\ref{prop:fold} therefore gives the
required small adjustment $\mu_f$.
The same choice works on both antipodal copies since their
dynamics agree.

\subsection{Passage over an upper arc from the middle of the interval}

On a slightly larger interval than $|\zeta|\le14$ take
\[
    C_5>100+20\sup (|G_f|+|D_f|),
\]
including a small neighborhood of $\mu_f$ in the supremum.
First consider an angular offset $-s$ at the output of
the horizontal step in $\AAcol$.
The actual angle is now in $\BBcol$ at $1-s$. Suppose
\begin{equation}\label{eq:middlecell}
                 C_5\rho\le w_0\le W_0-C_5\rho .
\end{equation}
If the input of the horizontal step is outside the strong set,
the preceding input in $\BBcol$ of the same pair must be strong
by \eqref{eq:twowindows}. If the input itself is strong, we use only the angle
and height at the output.

Write $v_A$ for the output height, so $v_A=w_0-0.5$.
Given the actual output angle $u$, adjoin a reference sample in
$\BBcol$ with angle $u-2+q$ and height $v_A-0.1$.
From this sample, take two horizontal steps with the constant
shift and add $0.1$ to the height between them.
The second horizontal output is exactly the given point.
Thus the first actual vertical translation at $\BBcol$ is also unchanged.
We have simply extended the initial end for computing the endpoint
data. No extra application of $D$ is inserted at the auxiliary $\BBcol$
or after it.
The integer $n$ below counts both initial reference shears.
From the given horizontal output in $\AAcol$ to the last horizontal
input in $\BBcol$ there are $n-1$ actual applications of $\Bmap$
and $n-2$ intermediate full horizontal steps.

In \eqref{eq:sumpressure} the initial deficit is $z_i=W_0-w_0$.
Take $n=2K+1$, so $j=1$ and the sum of the deficits is $\ell(\sigma_*)+\rho D_f(\frac{\sigma_*-s_*}{2\rho})$.
Denote the height in the final $\BBcol$ by $w_0'$. The angular
offset is now positive.
By \eqref{eq:foldell} and \eqref{eq:naturalpressure}, the reference calculation gives
\begin{equation}\label{eq:middleheight}
        w_0'=w_0+\rho(D_f-G_f)\left(\frac{\sigma_*-s_*}{2\rho}\right)
                                      +O(q k^C).
\end{equation}
To check the intermediate samples, the heights in $\BBcol$ two steps
after the auxiliary starting point and two steps before the final
point are, respectively,
\[
             0.5+w_0-\rho G_f+O(qk^C),\qquad
                          0.5+\ell(\sigma_*)-w_0'+O(qk^C).
\]
Both exceed $0.5+10\rho$.
Proceeding into the arc, the next height in $\AAcol$ is higher by $0.1$.
The last height in $\AAcol$ before the endpoint also exceeds the
corresponding height in $\BBcol$ by $0.1$.
One full pair farther into the arc the height has increased by
another $1.1+O(\rho)$. The remaining samples lie entirely in the high
momentum region by the argument following \eqref{eq:foldDtrue}.

At these two lowest intermediate points of $\BBcol$ the bound
$v>0.5+10\rho$ alone does not ensure an exactly constant shift.
Write $O(k^{-\infty})$ for a quantity that for every fixed $m$ is $O(k^{-m})$,
including all required derivatives of fixed order.
For fixed $\sigma_0>0$ and bounded $v\ge 0.5+\sigma_0\rho$ in the lower collar,
the full horizontal step differs from the constant shift by
\begin{equation}\label{eq:superk}
          O_{C^j}(k^{C_j}e^{-c\sigma_0 k\rho}+q^{0.95})
                                 =O_{C^j}(k^{-\infty}).
\end{equation}
This follows from \eqref{eq:hsecond}, the tail bound for $\bar f_0$
and Proposition~\ref{prop:positivedisk}, since $k\rho=k^{0.04}$.
On the negative side use reversal by $F$.

Separate this initial $\BBcol$ and the following $\AAcol$ from the reference
steps. Perform these two horizontal steps and their vertical
translations with the actual formulas.
Then apply the inverse of the two reference steps to express the
result at the original position. This gives a new reference point
differing from the old one by $O_{C^j}(k^{-\infty})$.
Returning to the auxiliary start involves only a fixed number
of additional reference steps in the lower collar.
Each step and its inverse have derivative bounds polynomial in the
large parameter. At the final end first go back two steps with
the reference map, then replace them by two actual steps.
For this fixed integer the right-hand side of \eqref{eq:sumpressure} involves only
$\ell+\rho D_f$, with polynomial derivative bounds of each fixed order
throughout the required neighborhood.

More explicitly, write $\iota$ for the map adjoining the reference
sample and $R_0$ for the reference step from one horizontal input
to the next. Then $R_0^2\iota$ gives precisely the result of the first
actual vertical translation from the prescribed horizontal output.
Provided all steps apart from the two at either end are exact
reference steps, the composition from this output to the last
input in $\BBcol$ is
\begin{equation}\label{eq:correctedcap}
 \Pmap^2 R_0^{n-6}\Pmap^2 R_0^2\iota
   =(\Pmap^2 R_0^{-2})R_0^n(R_0^{-4}\Pmap^2 R_0^2)\iota .
\end{equation}
Both parenthesized factors on the right differ from the identity
by $O_{C^m}(k^{-\infty})$. For the middle factor $R_0^n$ use \eqref{eq:sumpressure} with $j=1$.
Thus we change the initial reference point, compute the final
point by \eqref{eq:sumpressure} and replace the last two steps.
In \eqref{eq:middleheight} we have only to change the error to $O_{C^j}(k^{-\infty})$.
The strict margins for the intermediate heights persist.
The other intermediate samples do indeed lie where the shift is
exactly constant or the high momentum formula applies,
so \eqref{eq:correctedcap} is the actual itinerary.
This argument requires no polynomial bound on the derivative
over the long segment to sum individual step errors.

Thus using $\frac{C_5}{2}$ in place of $C_5$, we obtain \eqref{eq:middlecell} at the final pair.
If the last $\BBcol$ is outside the strong set, the $\AAcol$ of the same
pair must be strong.
After removing the overall minus sign we have in \eqref{eq:wholeleg}
\[
               c=-\frac{1}{2}(D_f'-G_f')<-1.2 ,
\]
with a fixed bound on its modulus.
Thus \eqref{eq:dominantentry} holds on this segment.
Absorbing the nonnegative endpoint shears gives strict agreement
of signs in the strong frames.
We can equally well start with \eqref{eq:middlecell} at the final end and recover
the initial point by reversing the endpoint changes of variables
with the same $n$. The initial end then has a margin with
constant $\frac{C_5}{2}$.

For initial offset $s$ use the corresponding arc at negative
momentum. From the horizontal output at $\AAcol$ to the horizontal
input at $\BBcol$ the sequence of maps starts and ends with $\Bmap$,
with alternating factors $\Tmap,\Bmap$ in between.
Reversing by $F$ and taking the factors in reverse order gives
the positive segment just considered.
At the two cuts $F$ interchanges the $\BBcol$ input and the $\AAcol$
output and changes $w_0$ to $W_0-w_0$.
For the horizontal step itself, $\mathcal I=F\Tmap$ preserves the strong set,
so all actual strong and weak classifications agree under reversal.
In $(u,v)$ the reversed matrix is $J_2 N^{-1}J_2$.
Its lower left entry is unchanged, giving the same conclusion.

\subsection{Locating the adjacent strong visits near the double fold}

Fix
\[
                 0<\sigma_0<\min\{10^{-3},0.1\varepsilon_0 a_0\}.
\]
Then $W_0-\ell\ge10\sigma_0\rho$.
In the coordinates of \eqref{eq:cellheight} use
\begin{equation}\label{eq:cellstrip}
                        -\sigma_0\rho\le w_0\le W_0+\sigma_0\rho
\end{equation}
as the range of pairs to be tested. This only specifies where
to start checking the two actual horizontal steps.

We first check the cases of equality.
At the respective input and output cuts of the two columns,
the endpoints of \eqref{eq:cellstrip} correspond to
$|v|=0.5+\sigma_0\rho$ or $|v|=0.6+\sigma_0\rho$. At positive momentum, the first height has $z=-\sigma_0\rho>-0.38\alpha$
and the second has $v>0.554$.
By Proposition~\ref{prop:positivedisk}, \eqref{eq:Dsharp} and reversal for negative momentum,
$D$ is exactly the identity in neighborhoods of these circles.
The full horizontal map thus preserves each circle and its two sides,
and the constant vertical translation within a pair preserves
the value in \eqref{eq:cellheight} exactly.
Consequently, until we cross a strong step, all cuts of the pair
give the same test for membership in the range.

The segment from a horizontal output in $\AAcol$ to a horizontal
input in $\BBcol$ begins and ends with $\Bmap$, so at these cuts
we reverse by $F$. For instance, on the side $-s$ the output
height $v_A+0.5$ corresponds to the reversed input height $-v_A+0.6$.
The two add up to $W_0$. The same holds on the side $s$,
so reversal interchanges the two boundary values exactly.
When we keep an extra sample in two adjacent pairs, we must
still include the actual motion between the samples.

\begin{lemma}\label{lem:doublecover}
Consider a sample outside the strong set with $|v|\le20$ and $|\zeta|\le10.5$,
or one on a positive upper arc with $v>20,\ |\frac{\sigma_*-s_*}{2\rho}|\le10.5$.
The maximal string outside the strong set containing this sample
has the following properties.

If both ends are strong, all four entries in \eqref{eq:freecriterion} have the same
strict sign. If there is no strong point in either direction,
the orbit is the periodic orbit constructed above or its copy.

The same conclusions hold at high negative momentum with the
upper arc condition imposed after reversal.
\end{lemma}

\begin{proof}
Following the orbit in both time directions and stopping at each strong
point on the side adjacent to the free segment, we first show that the
itinerary reaches a pair in the test range.
If $w_0<-\sigma_0\rho$, both horizontal steps outside the strong set stay
at least $\frac{\sigma_0\rho}{2}$ beyond the outer edge, distance being measured
by the excess of the absolute height over $0.5$.
By \eqref{eq:superk}, on passing forwards to the next pair, the absolute
angular offset changes by only $O(k^{-\infty})$ and $w_0$ increases by $\ell(s)+O(k^{-\infty})$.
If $w_0>W_0+\sigma_0\rho$, go backwards instead, so that $w_0$ decreases by the
same amount.
On reaching the threshold pair backwards, apply $\Bmap^{-1}$ and stop
at the horizontal output in $\AAcol$ of the preceding pair.
First check whether this output comes from a strong point.
If we must continue backwards in the same pair, use the inverse
of the full horizontal map. An output with $|v|\ge d$ cannot come
from a strong step.
These comparisons involve only bounded $v$ because we move
towards the range to be tested. At the double fold $\ell=1.1+O(\rho)$,
so only a bounded number of steps is needed from bounded height.
The last step cannot jump over the entire interval, since $\ell\le W_0-10\sigma_0\rho$.

From a point at high positive momentum on the upper arc,
proceed towards its final end until the first $v_B\le 0.5+\sigma_0\rho$.
In the final lower collar the successive reference heights
in $\BBcol$ over a fixed number of steps decrease by $\ell_q$.
The next height in $\AAcol$ exceeds the corresponding one in
$\BBcol$ by $0.1$.
Even if $v<0.554$ occurs in $\BBcol$ before the threshold is reached,
applying \eqref{eq:superk} at each such step shows that the height still
decreases by $\ell_q+O(k^{-\infty})$ per pair.
The height of the first pair reached in the test range satisfies
\[
             -\sigma_0\rho\le w_0\le\ell(s)-\sigma_0\rho+O(k^{-\infty}).
\]
The angular parameter here is $s=\sigma_*+O(k^{-\infty})$, and no preceding sample gave
a strong visit. The preceding $\AAcol$ is still at high momentum,
so the same formula holds even if the present $\BBcol$ is already
at negative momentum.
On the negative side reverse the entire segment.
For a sample already in the lower collar, we can also apply
the preceding argument from bounded height directly.

Once inside the test range, we classify the pair and its endpoint deficits.
If the height in \eqref{eq:cellstrip} lies in
$[2C_5\rho,W_0-2C_5\rho]$, at least one column gives a strong point.
Starting at the horizontal output in $\AAcol$, or going backwards
from the input in $\BBcol$, we can use \eqref{eq:middlecell} and the corresponding
reverse calculation whenever this cut of the pair occurs.
If the given sample is itself an intermediate horizontal step
outside the strong set, the other column provides the strong
endpoint on one side. The orbit in the other direction goes
through the cut just considered.
If we arrive from the upper arc, first test the $\BBcol$ input.
If this is outside the strong set, the $\AAcol$ in the same pair
is strong. In the reverse direction use the formula for
the initial endpoint. We stop at the strong horizontal step,
using the angle only on the side of the segment under consideration.

The other pairs in the test range are close to $w_0=0$ or $W_0$,
within a distance of $2C_5\rho$.
By \eqref{eq:twowindows} and $v_A=v_B+0.1$, for offset $-s$ the two ends correspond to
$L^-$ and $U^-$, respectively. For offset $s$ they correspond
to $U^+$ and $L^+$.
The absolute height of the other column in this pair is $0.6+O(\rho)$,
so that column cannot be strong.
We have thus reached a sample of \eqref{eq:fourtables} or, if it is strong,
its side adjacent to the given segment.
The deficit has fixed upper and lower bounds.
Proceed forwards by the table and backwards by the inverses
of the vertical legs and the corresponding horizontal steps.

On reaching the previous horizontal output backwards, first undo
the second angle before testing whether this was the output of
a strong $D$.
When the initial and final heights cross $0.5$, we make no
prior assumption of a single full pair of steps.

It remains to verify that the continuing itinerary stays within the fixed
angular and deficit domain of Proposition~\ref{prop:fold}.
Initially $|\zeta|\le10.5$. In reaching the test pair from high momentum
or from outside the test range, the angular offset changes by $O(k^{-\infty})$.
If the other column in the same pair has absolute height $0.6+O(\rho)$,
its horizontal step is also exactly a constant shift.
Even if we first traverse a transition interval outside the strong
set, the angle in $\zeta$ units changes by at most $1+o(1)$.
Thus when we start using the table, the angle on the given side
has modulus at most $11.6$.

With bounded deficit at one sample we can find the next deficit
on either side, since the sum of two consecutive deficits is bounded.
If two adjacent samples are outside the strong set, the deficit
sum is strictly positive, with both deficits in $[-1-o(1),1+o(1)]$.
The intervening output angle $y$ satisfies $\mathfrak h_i(y)\le2+o(1)$.
Hence $y<1.6$ and, except on the flattened left part, $y>-1.6$.
If $y\le-1.6$ on the flattened part, the next angle on either side,
when present, exceeds $1.59$. Indeed, the leading horizontal
displacement is nonnegative and the sign of the angle is reversed
on passing to the adjacent chart.
Thus both sides reach a strong end immediately.
Each horizontal step outside the strong set changes the angular
variable by at most $1+o(1)$. Each vertical leg, apart from reversing
the sign, changes it by $o(1)$.

Consequently, unless the orbit enters the central range $|y|<1.6$,
we stop within at most two more such horizontal steps from the given side.
Once the orbit has entered this range, continuing in either direction
can add at most two horizontal steps on exit.
These estimates apply up to the first exit from $|\zeta|<14$
and preclude such an exit.
The same reasoning controls the deficit.
Use the bounds between points outside the strong set,
the initial deficit bound and the fixed upper bound on the sum
to enlarge the prescribed interval in advance so that it contains
the adjacent strong ends.

Itineraries near the outer edges thus satisfy the hypotheses
of Proposition~\ref{prop:fold} for arbitrary lengths.
Returning from the endpoint angle and deficit coordinates to $(u,v)$
requires, apart from the common scale $\rho$, only fixed diagonal
matrices, overall signs and bounded shears through the second angle.
Hence the resulting matrix still satisfies \eqref{eq:dominantentry}.
By the frame calculation in Section~\ref{sec:inner},
the four entries in \eqref{eq:freecriterion} have the same strict sign.

With no strong visit in either direction, only the periodic
orbit of four phases and its copies remain.
\end{proof}

\section{Returns in the remaining angular regions}\label{sec:outer}

On either side of the double fold a pair in \eqref{eq:cellstrip}
with no strong step must lie near an outer edge of the intervals
for strong visits.
We first show that the corresponding passage between strong visits
crosses at most one upper arc or its reversal at negative momentum.
Farther out, the vertical translation in $\AAcol$ varies with the angle
and we have to include all these translations in the differential.
Finally, near $u=\pm 0.5$ the equations for two consecutive steps at low height
have an approximate first integral. It will keep even a long segment
in the same angular region.

\subsection{Endpoint pairs and high-momentum passages}

We retain the pairing of Section~\ref{sec:events} and the notation $\sigma_0$, $s>0$ and $w_0$.
On the increasing branch from $s\ge3R\rho$ and up to the part of the decreasing
branch with $\ell\ge 0.77$ we have $J_B=0$, $g_A=0.1$ and $g_B(\pm s)=-0.1\mp\ell_q(s)$.
Recalling $\Lambda(s)=\ell(s)(K-\frac{1}{2}-T_B(s))$ from \eqref{eq:TBstart}, write
\[
       r=\frac{s}{2},\qquad G(r)=\ell(2r),\qquad L_0(r)=\Lambda(2r).
\]
Use variation coordinates $(\dd r,-\dd w_0)$.
On the two angular sides they are $\pm(\frac{\dd u}{2},\dd v)$, with the same sign
in both components.
Within each pair the differential between the two horizontal
steps is the identity.
Read the angle at the actual output of the horizontal step in $\AAcol$.
If the next input in $\BBcol$ is still in the lower collar
on the same side, then
\[
                 w_0'=w_0+\ell_q(s),\qquad r'=r .
\]
We call a passage of this form directly from one pair in the
test range to the next an ordinary leg, using \eqref{eq:cellstrip} at both ends.
Its differential is $V_{-G'(r)}+O_{C^0}(q^2 k^C)$.

At the upper and lower ends of the height interval write
$p_1=W_0-w_0$ and $p_2=w_0$, respectively.
If neither column gives a strong point, \eqref{eq:twowindows} implies that
at least one of the two satisfies $p_j\in[-\sigma_0\rho,\rho+o(\rho)]$.
If we test the pair on the opposite side of the horizontal step,
we allow a further $O(k^{-\infty})$ displacement of the endpoints.
The absolute height of the other column is $0.6+O(\rho)$.
A full passage through this pair, when $p_1$ or $p_2$ is small,
respectively, gives
\begin{equation}\label{eq:softend}
   r\longmapsto r+\rho\phi_k\left(\frac{p_1}{\rho}\right)+o(\rho),
       \qquad r\longmapsto r-\rho\phi_k\left(\frac{p_2}{\rho}\right)+o(\rho).
\end{equation}
Use each formula only at its corresponding end.
The two actual translations by $\pm1$ cancel modulo two,
so the formulas follow from \eqref{eq:hsecond}. If the step $D$ is weak,
use the deficit at its output.
The differential in \eqref{eq:softend} is $H_l+O(k^{-\infty})$, where at ordinary points $0\le l\le1$
and for $p_j\ge 0.6\rho$ we have $l\ge1-o(1)$.
When the step $D$ is weak we have $1-o(1)\le l\le1+6M$.
For the ordinary part of the second angle we may use the exact $\phi_k'$.
At weak points the remaining errors are controlled by \eqref{eq:weaksharp}.
After fixing $k$ we can decrease $\delta$ to make them smaller
than any required inverse power.
If only one of the two points in the pair is strong, absorb
the other horizontal step into the endpoint as in Section~\ref{sec:events}.

Suppose that after the horizontal output in $\AAcol$ the next
input in $\BBcol$ lies above the upper endpoint of \eqref{eq:cellstrip}.
First take offset $-s$, so the actual height at this $\BBcol$
exceeds $0.5+\sigma_0\rho$.
As in the calculation for the middle of the interval in
Section~\ref{sec:events}, adjoin an initial reference point in $\BBcol$
with angle $u-2+q$ and deficit $p_1=0.5-(v_A-0.1)$, where $u,v_A$ are the prescribed
output coordinates. The value obtained at the next $\BBcol$ is exact.
There may now be many horizontal steps for which we only have
the approximation \eqref{eq:superk} by a constant shift.
We first change the actual coordinates at the ends and then
apply \eqref{eq:sumpressure}.

Starting from this $\BBcol$ above the threshold, until $v_B\ge 0.56$, the
next $\AAcol$ already satisfies $v_A>0.6+\frac{\sigma_0\rho}{2}$.
Thus consecutive heights in $\BBcol$ increase by $\ell(s)+O(k^{-\infty})$,
and $s$ changes by $O(k^{-\infty})$.
Since $\ell\ge c_R\rho$, at most $\frac{C}{\rho}$ pairs bring us to the region of
exactly constant shift. If we already start there,
this segment is empty. The total angular change in these pairs
is still $O(k^{-\infty})$, so the lower bound for the height increment
continues to hold. Only bounded $v$ occur in this segment.

More precisely, take coordinates in $\BBcol$ given by $x=u-\frac{q}{2}$ modulo two
and $z=0.5-v_B$. Denote the reference map for one pair by $\mathcal N$
and the actual map by $\mathcal M$. For $|i|\le\frac{C}{\rho}$,
\begin{equation}\label{eq:shortiterate}
             \mathcal N^i(x,z)=
       \left(x-iq,\ z+\frac{U(x)-U(x-iq)}{q}\right).
\end{equation}
This follows by integrating \eqref{eq:baseH} directly.
The difference quotient gives polynomial bounds for each fixed
order of differentiation.
On these step pairs $\mathcal M-\mathcal N=O_{C^m}(k^{-\infty})$.
The comparison applies on the slightly larger region $v_B>0.5+\frac{\sigma_0\rho}{2}$.
Advancing $i$ pairs by the actual map and using \eqref{eq:shortiterate}
to return by the same number of pairs gives
\[
   \mathcal N^{-i}\mathcal M^i=\Id+O_{C^m}(k^{-\infty}),
   \qquad 0\le i\le\frac{C}{\rho}.
\]
Indeed, at step $j$ the factor in these coordinates is
$\mathcal N^{-j-1}\mathcal M\mathcal N^j$. By the preceding estimate and its analogue one derivative
higher, each factor is the identity plus an error of the same order.
The norm of the product of first derivatives stays bounded.
Induction in the chain rule bounds the higher derivatives,
since the inhomogeneous terms add up over at most $\frac{C}{\rho}$ steps.

We only need these estimates at the actual points and the
corresponding comparison points.
The estimates apply with half the margin at the threshold,
so stopping at the first loss of this margin rules out such a loss.
If necessary take one more pair to enter an open collar.

Including the one auxiliary pair at the initial end gives
new reference coordinates there.
For example, denote the auxiliary starting point by $\mathbf a_0$
and the first point above the threshold by $\mathbf a_1=\mathcal N\mathbf a_0$, both in $(x,z)$.
If $i$ more pairs bring us to the region of constant shift and
$l$ pairs lead from that region to the last sample $\mathbf a_f$,
the new initial and final reference points are
\[
   \widehat{\mathbf a}_0=\mathcal N^{-1}(\mathcal N^{-i}\mathcal M^i)\mathbf a_1,
   \qquad
   \widehat{\mathbf a}_f=\mathcal N^l\mathcal M^{-l}\mathbf a_f.
\]
For $i=l=1$ these are exactly the initial change
and the inverse of the final change in \eqref{eq:correctedcap}.

At the other end proceed forwards to the first $v_B\le 0.5+\sigma_0\rho$.
If $v_B<0.56$ occurs before we reach the threshold, the same argument
applies with a decrease of $\ell+O(k^{-\infty})$ per pair and intermediate
height in $\AAcol$ at least $0.6+\frac{\sigma_0\rho}{2}$.
Starting from the final point of the segment, apply $\mathcal M^{-1}$ for
the corresponding number of pairs back to the constant-shift region, and then
advance by the same number of pairs via $\mathcal N$ in \eqref{eq:shortiterate}.
By the same comparison the change in the final reference
point is also only $O_{C^m}(k^{-\infty})$.
The last $\BBcol$ may already have negative momentum, since
the vertical translation taking it there is still given exactly
by \eqref{eq:actualvertical}. We have yet to test the $\AAcol$ of that pair.
It is the test at the actual $\BBcol$ that decides whether to continue.

Between the two regions of constant shift the orbit traverses
the middle of a complete upper arc.
To check this, proceed forwards from the initial end and backwards
from the final end.
At bounded height, on the constant part, the heights in $\BBcol$
continue to increase in each pair up to $v_B>21$.
The adjacent $\AAcol$ is higher by $0.1$.
This takes at most $\frac{C}{\rho}$ more pairs, all governed by the exact
lower collar formula.
In particular, every such crossing has an actual sample with $v>20$,
so the high momentum hypothesis of Lemma~\ref{lem:doublecover} can be checked directly.

On the rest of the upper arc, \eqref{eq:safeheight} guarantees the exact high
momentum step.
Any missing lower height would have to lie in $P-P_0\le Cq$.
By the angular distance estimate at the start of Section~\ref{sec:events}
and $\dot x=-1$ it could only be among the ordered samples at the
two ends just considered.
It follows that $\sigma_*$ computed from the initial end determines
the entire upper arc. The final reference point obtained by
returning from high momentum belongs to this same energy level.
Since $\dot x=-1$, even if one pair crosses $P=P_0$ we can still compute
the signed time by extending the motion in the lower collar.
The same argument lets us start in the middle of an upper arc
and reach the test range in both directions.

Take $p_2=0.5-v_B$ at the final actual $\BBcol$, retaining the initial
deficit $p_1$.
First use the new reference points at both ends and then apply
\eqref{eq:naturalpressure} to each.
Write $r_*=\frac{\sigma_*}{2}$ and denote the corresponding deficits by $\widehat p_1,\widehat p_2$.
Equation \eqref{eq:sumpressure} gives
\begin{equation}\label{eq:capcell}
 \begin{aligned}
       \widehat p_1+\widehat p_2&=L_0(r_*)+jG(r_*),\qquad
                     j=\frac{n-(2K-1)}{2}\in\Z ,\\
           -\sigma_0\rho-O(k^{-\infty})
           \le\widehat p_i&\le G(r_*)-\sigma_0\rho+O(k^{-\infty})
                              \qquad(i=1,2).
 \end{aligned}
\end{equation}
Here $n$ includes the two auxiliary horizontal steps at the
initial end.
From the actual horizontal output in $\AAcol$ to the horizontal input
in $\BBcol$ there are $n-1$ vertical translations and $n-2$ intermediate
horizontal steps.
The final upper bound follows since the preceding $\BBcol$ height
exceeds the threshold. The initial upper bound follows since
the first translation has already crossed the upper endpoint.
At either end $r_*-r,\widehat p_i-p_i$ are $O_{C^m}(k^{-\infty})$.
We have made the exact change of reference point before taking
the difference quotient in time. This avoids dividing an angular
error of order $O(k^{-\infty})$ by $q$.

In $(\dd r,-\dd w_0)$ the actual matrix is
\begin{equation}\label{eq:capder}
   (\Id+O(k^{-\infty}))V_{c_*}(\Id+O(k^{-\infty})),
   \qquad c_*=-L_0'(r_*)-jG'(r_*).
\end{equation}
This is the calculation of \eqref{eq:wholeleg} with the simultaneous sign change
at the two ends accounted for by the coordinates $\dd r,-\dd w_0$.
For offset $s$ the reversal of Section~\ref{sec:events} at the cuts
on either side of $\Bmap$ gives the same formula with the two
outer deficits interchanged.
The relative error in \eqref{eq:capder} requires no polynomial upper bound
on $c_*$.

\subsection{Signs of the products on either side of the double fold}

\begin{lemma}\label{lem:constbranch}
Consider a maximal string of consecutive samples outside the strong set
to which Lemma~\ref{lem:doublecover} does not apply. Suppose it contains
either a sample with $|v|\le20$ whose angular distance $s$ to the nearest
column center satisfies $s>3.1R\rho$ on the increasing branch or
$\ell(s)\ge 0.775$ on the decreasing branch, or a sample at $|v|>20$ whose
upper arc, after reversal if $v<0$, has $\sigma_*$ in one of these ranges.
Then the string is finite with strong visits at both ends, and all four
entries in \eqref{eq:freecriterion} have the same strict sign.
\end{lemma}

\begin{proof}
If a sample or upper arc satisfies the double fold condition
of Lemma~\ref{lem:doublecover}, that lemma applies to the entire segment.
On all remaining itineraries we may take $\zeta\le-7$ on the increasing
branch and $\zeta\ge10$ at upper arc crossings on the decreasing branch.
Indeed, any crossing with $\left|\frac{\sigma_*-s_*}{2\rho}\right|\le10.5$ is covered by Lemma~\ref{lem:doublecover}.
For an ordinary leg use the actual angle at the vertical translation.
In $\zeta$ units each adjacent horizontal step outside the strong
set contributes at most $1+o(1)$ to the displacement, in addition
to the small error from the comparison with constant shifts
in the lower collar.
On these two sides, including the range needed for one such
displacement towards the fold, we have $G,W_0-G\ge16\rho$.
In fact, for $\zeta\ge9$ we still have $W_0-G\ge(18-2h_b)\rho$.
On the increasing branch with $\zeta\le-6$ use \eqref{eq:foldbounds} and monotonicity.
Near $3R\rho$ the lower bound for $G$ holds with an additional
fixed factor to spare.

Consider a pair in the test range with neither point strong.
If $p_2\le\rho+o(\rho)$, the next pair has height $p_2+\ell_q(s')+O(k^{-\infty})$, where $s'$
is the actual angular parameter after the horizontal step.
Thus at least one column of that pair gives a strong point.
The preceding pair must come from high momentum, since
an ordinary leg read backwards would fall below the test range.
If $p_1\le\rho+o(\rho)$, the preceding ordinary pair contains a strong point
and the next passage goes through high momentum.

These tests also work from the given side of an initial pair
in the range, stopping at the first strong step.
Hence a passage between consecutive strong visits consists
of a single ordinary leg or one crossing as in \eqref{eq:capcell},
with at most one additional full pair outside the strong set
and one ordinary leg at each end.
If just one point of a pair is outside the strong set, its
horizontal step is still treated as an endpoint factor.
This also excludes one-sided infinite itineraries avoiding
the strong set in these angular regions.

Working in a slightly wider angular collar up to the first possible exit,
we move any sample outside $\Dset$ with $|v|\le20$ that starts outside the
test range toward that range: because each pair changes the height by
$\pm\ell_q$ up to the $O(k^{-\infty})$ error of \eqref{eq:superk} and
$W_0-G\ge16\rho$, the orbit reaches the test range within at most
$\frac{C}{\rho}$ pairs without skipping over it.

The angular errors over pairs in the region of constant shift
sum to $O(k^{-\infty})$.
In each of the at most two pairs in \eqref{eq:cellstrip} with
neither point strong, one horizontal step has $|v|=0.6+O(\rho)$.
Only the other can contribute an angular displacement of $(2+o(1))\rho$.
At either end, if we reach the strong point via the other
column of the pair, we need at most one more horizontal step
outside the strong set.
When crossing an upper arc we compare only the two low values
of $s$ with $\sigma_*$ of the same arc.
The changes of variables used in \eqref{eq:capcell} give a comparison
error $O(k^{-\infty})$. Hence the cumulative change of the angular parameter
used to locate the cuts adjacent to the free segment is at most
$(8+o(1))\rho$. The same bound holds from an intermediate point to
either end. Near the small angles on the increasing branch
it is less than $0.1R\rho$. On the decreasing branch $|\ell'|\le6$ gives
a change of $o(1)$ in the value of the function.

On the increasing branch, in the coordinates of \eqref{eq:capder} an ordinary leg gives $V_{-a}$
with $a=2\ell_q'(s)\ge2$, up to an $o(1)$ error at the junction of the angular regions.
Here $L_0=B_*\rho$ and $G'\ge2$. By \eqref{eq:capcell} the only possibilities are
$j=1$ and $0$.
For $j=1$, both deficits exceed $1.6\rho$ and stay at least
$15\rho$ from the opposite outer edge.
This is a direct passage between two pairs containing strong
points, and $c_*=-G'(r_*)$.

If $j=0$, the sum of the deficits is $1.74\rho+O(k^{-\infty})$.
At least one pair contains no strong point and $c_*=0$.
This is the exact value in \eqref{eq:capder}.
If precisely one pair has no strong point, its outer deficit
is less than $0.9\rho$, so there is no weak step.
The leading intermediate matrix is $H_l V_{-a}$ or $V_{-a}H_l$, with $0\le l\le1$.
If both pairs have no strong point, both outer deficits are
at least $0.6\rho$. Denote the corresponding horizontal shear
parameters by $u,v\ge1-o(1)$ and the two ordinary vertical shear parameters
by $-a,-b$. The leading matrix and its lower left entry are
\[
      V_{-b} H_{u+v} V_{-a},\qquad
             (u+v)ab-a-b\ge 0.45(u+v)ab .
\]
Thus \eqref{eq:dominantentry} holds with a constant independent of $a,b,M$.
Here $a,b$ may grow as fast as a fixed power of $k$.
However, the errors at both ends of \eqref{eq:capder} for $j=0$ and the
errors in each horizontal factor are smaller than any fixed
inverse power.
Equivalently, divide the two vertical legs by $a,b$,
respectively, before passing to the limit in the errors
with $M$ fixed.

On the decreasing branch, ordinary legs instead carry positive vertical
shear parameters.
For $\zeta\ge10$ in the range $\ell\ge 0.77$ under consideration we have $L_0>4\rho$,
hence $j\le1$.
If $L_0'\ge6$ and $G'=-2$, then for $j=1$ we have $c_*\le-4$
and both pairs in the test range contain strong points,
since both outer deficits exceed $3\rho$.
In the other cases under these assumptions $c_*\le-6$.
If $-\ell T_B'\ge5$ and $G'=-2$, formula \eqref{eq:wholeleg} gives
\[
             c_*=2\ell T_B'+\frac{2}{G}(\widehat p_1+\widehat p_2)
                       \le -6+o(1),
\]
where $\ell,T_B'$ are evaluated at $2r_*$.
These two sets of conditions cover the interval up to $s_{\rm end}$.
The vertical shear parameters of the adjacent ordinary legs
are $2+o(1)$.
From $s_{\rm end}$ onwards, \eqref{eq:slopetime} gives
\[
        c_*=2\ell T_B'+\frac{2\gamma_{2r_*}}{G}
                           (\widehat p_1+\widehat p_2)
                 \le -196\gamma_{2r_*}+o(1).
\]
Here the adjacent ordinary legs have vertical shear parameters
in $[2,12]$ up to errors $o(1)$.

For one upper arc, excluding the horizontal factors at the ends,
we have only to consider
\[
                   V_b H_v V_{c_*} H_u V_a .
\]
If the ordinary leg on either side is absent, set both the
vertical and horizontal shear parameters on that side equal to zero.
The bounds above give $a+b\le\frac{3}{4}|c_*|$ for sufficiently large $k$.
Writing the leading matrix as $N$, we have
\[
 N_{21}=(1+bv)(1+au)
        \left(c_*+\frac{b}{1+bv}+\frac{a}{1+au}\right)
       \le-\frac{|c_*|}{4}(1+bv)(1+au).
\]
Each of $a,b$ is either zero (with the corresponding horizontal factor
absent) or bounded above and away from zero by fixed constants. Hence
\[
 \|N\|\le \|V_bH_v\|\,\|V_{c_*}\|\,\|H_uV_a\|
       \le C|c_*|(1+bv)(1+au)\le 4C|N_{21}|,
\]
with $C$ independent of $u,v,M$. Since $(1+bv)(1+au)$ is comparable
to $(1+u)(1+v)$, normalizing by $|c_*|(1+u)(1+v)$
also absorbs the relative errors in \eqref{eq:capder}.

A single ordinary leg already satisfies \eqref{eq:dominantentry} on either branch.
The change back to $(u,v)$ alters the comparison only by fixed
factors and an overall sign.
Treating the endpoint shears and tilts as in Section~\ref{sec:events},
we obtain strict agreement of signs in \eqref{eq:freecriterion} in the strong frames.
\end{proof}

\subsection{The decreasing branch when both translations vary}

\begin{lemma}\label{lem:varbranch}
Suppose a maximal string of consecutive samples outside the strong set
contains either a sample with $|v|\le20$ whose angular distance $s$ to
the nearest column center lies on the decreasing branch with
$0.063\le\ell(s)\le 0.78$, or a sample at $|v|>20$ whose upper arc, after
reversal if $v<0$, satisfies $0.063\le\ell(\sigma_*)\le 0.78$. Then the
string is finite with strong visits at both ends, and all four entries
in \eqref{eq:freecriterion} have the same strict sign.
\end{lemma}

\begin{proof}
Working on the decreasing branch with $0.063\le\ell(s)\le 0.78$ (within
the slightly larger calculation collar $0.06\le\ell\le 0.79$), we start
either from a sample outside $\Dset$ at bounded height $|v|\le20$ or from
an upper arc with $\ell(\sigma_*)$ in the prescribed range. Because every
low-height vertical translation in this region has modulus below $0.93$,
two consecutive samples outside $\Dset$ cannot have opposite signs of
momentum, so by \eqref{eq:action} it suffices to treat positive momentum.
A horizontal step outside the strong set changes the angular
offset by at most $(2+o(1))\rho$. At a pair containing a strong step
at an endpoint, use only the adjacent actual angle.
In this region the horizontal steps cross neither the ends
nor the centers of the columns.

By the translation table \eqref{eq:transtable},
on the side $1-s$ successive heights in $\BBcol$ increase by
$\ell(s)+o(1)$ per pair, and the intermediate height in $\AAcol$ exceeds
the preceding one in $\BBcol$ by $a_-(s)+o(1)$.
On the side $s-1$ the corresponding changes are a decrease by
$\ell(s)+o(1)$ and an increase by $a_+(s)+o(1)$.
These formulas cross only horizontal steps outside the strong set.
The magnitude of the height change per pair lies between
$0.054$ and $0.81$.
Moving towards the middle heights we must therefore meet a
strong point, since the height in $\BBcol$ cannot jump across
the entire interval $|v|\le 0.49$.
In the opposite direction, unless we meet a strong point,
we reach the region of exact high-momentum steps.
From $|v|\le20$ a bounded number of steps suffices in either direction.
For the bounded heights computed initially in the lower collar
one may use the preliminary bound of $\frac{22}{0.054}+4$ pairs.
The total angular drift of order $O(\rho)$ stays within the enlarged
angular region.

Suppose the itinerary passes through the high positive region.
From low height, proceed forwards on the ascending side and
backwards on the descending side.
At each end take the first sample with $v_B\ge1$ in $\BBcol$.
If starting in the interior of the arc, move towards lower
heights on each side and take the last sample still satisfying
$v_B\ge1$. The two prescriptions agree.
Both samples satisfy $v_B\le1+\ell+o(1)$.
If the adjacent lower pair is cut short by a strong step,
this upper bound also follows directly from the absolute height
below $0.5$ at the strong end and the bound for one translation,
since $|g_B|\le\ell+0.2+O(q)$.

Moving into the arc, the height in $\AAcol$ exceeds $0.7$,
and heights in the same column increase in the indicated direction.
By the lower collar estimates of Section~\ref{sec:events}, every intermediate
sample between the selected ones lies in the region of exact
high-momentum steps.
Thus \eqref{eq:virtualenergy}--\eqref{eq:wholeleg} apply directly to these two actual samples
in $\BBcol$. The angular parameter $s$ on either chart differs
from $\sigma_*$ by only $O(q)$.
Once $v_B\ge1$ on the way up, no strong visit can precede the
crossing, going forwards on the ascending side or backwards
on the descending side.
This includes orbits starting halfway through the passage.

Beyond these two samples, at most eighteen pairs towards lower
height on each side suffice to reach a strong endpoint.
Indeed, in any fixed run of eighteen pairs, the absolute change
of height within a column is always $\ell(\sigma_*)+o(1)$, and $1+\ell-18\ell<0.49$.
A strong point in $\AAcol$ encountered earlier shortens the segment.
If the orbit between strong visits does not cross the high region,
the intervening samples also have bounded absolute heights.
The same monotonicity then bounds the number of steps.

We compute the differential in $(u,v)$.
At low height a horizontal step outside the strong set
has differential $H_h+o(1)$, $h\ge0$, with the bound on $h$
possibly depending on $M$.
For $d\le |v|\le 0.554$ this follows from \eqref{eq:hsecond} and Proposition~\ref{prop:positivedisk},
since the negative part of $h'$ is $O(q)$.
At weak points use \eqref{eq:weaksharp} and at the negative end use reversal.
The vertical shear parameters are nonnegative up to $o(1)$
and sum to $\gamma_s+o(1)$ in each pair of steps.
In the absence of a high crossing, suppose there is a vertical
translation in $\BBcol$ or the derivative of a translation in $\AAcol$
is at least a fixed positive number.
Then multiplication by sufficiently large horizontal shears
at the two ends makes all four entries strictly positive.
Indeed, ignoring the errors, all factors are nonnegative
and one positive vertical shear between the endpoint shears
already gives a fixed positive lower bound on each entry.
The only remaining possibility is a single translation in $\AAcol$
with $g_A>0.07$. The single-step bound \eqref{eq:singleleg} applies.

For a high crossing, formula \eqref{eq:wholeleg} and the fact that both deficits
are less than $-0.4$ give
\[
               c\le -100\gamma_{\sigma_*}.
\]
For $s\le 0.43$ use \eqref{eq:slopetime}, and for $0.43\le s\le 0.445$ use $T_B'=-\frac{2}{q}$.
The sum of the nonnegative leading terms of all the vertical
shear parameters over the eighteen pairs and at most one partial
pair at each end is less than $50\gamma_{\sigma_*}$.
Indeed, $\gamma_s=\gamma_{\sigma_*}+o(1)$ here and the entries of \eqref{eq:transtable} have uniform
bounds for all fixed orders of differentiation.
We make this replacement only when estimating the vertical
shears on the two sides. The value of $c$ is always taken
at $\sigma_*$.

Remove the overall minus sign in \eqref{eq:wholeleg}.
Incorporate the bounded horizontal corrections at the strong
ends into $H_{L_1},H_{L_2}$, with $L_1,L_2\ge2$.
Omitting the errors and tilts, write the product as
$N=H_{L_2}W_+V_cW_-H_{L_1}$,
where $W_\pm$ consist of nonnegative horizontal and vertical shears.
Let $S<\frac{|c|}{2}$ be the sum of their vertical shear parameters.
For a nonnegative row $(a,b)$ with $b>0$, right multiplication by $V_z$
increases $\frac{a}{b}$ by $z$, while right multiplication by $H_h$ does not
increase it; the analogous statement holds for $\frac{y}{x}$ under left
multiplication of a column $(x,y)^\top$.
Consequently, for any row $(a,b)$ of $H_{L_2}W_+$ and any column
$(x,y)^\top$ of $W_-H_{L_1}$ we have $b,x\ge1$ and
$\frac{a}{b}+\frac{y}{x}\le L_2^{-1}+L_1^{-1}+S\le1+\frac{|c|}{2}$.
Since $\gamma_{\sigma_*}=-\ell'(\sigma_*)\ge1$ gives $|c|\ge100$,
the corresponding entry of $N$ satisfies
\[
 (a,b)V_c\binom{x}{y}=bx\left(c+\frac{a}{b}+\frac{y}{x}\right)
                    \le-\frac{|c|}{3}.
\]
Choose $A_*$ first to guarantee the lower bounds on the endpoint
shears, then choose $M$.
With $M$ fixed, the finite products on both sides have uniformly bounded norms,
so restoring the errors and tilts changes the matrix by
$o_M(1)(1+|c|)$, preserving strict agreement of signs.
\end{proof}

\subsection{Two consecutive steps near $u=\pm0.5$}

We now consider a neighborhood of $u=\pm 0.5$.
For positive momentum call $u=-0.5+x$ the lower column and $u=0.5+x$ the
upper column, taking angles modulo two.
Here $x$ is the signed angular displacement from the respective
point. It may change sign without changing the designation
of the column.
By \eqref{eq:positiveRoot}, both translations have derivative exactly $\frac{1}{2}$.
If a positive sample in the lower column is outside the strong
set and $|x|\le 0.085$, the adjacent upper samples in the corresponding
lower collar must have $v_H>0.63$.
For the following upper sample this is because the translation
is at least $0.20-\frac{0.095}{2}-\frac{q}{8}$, while $v\ge d-2\delta$ and the horizontal step outside
the strong set changes the height by only $o(\rho)$.
For the preceding one, first undo the negative translation
in the lower column. This gives the same lower bound on the
height, so the horizontal shift there must be constant.
We may use a slightly larger angular region for both calculations.

If an upper sample is outside the strong set with no adjacent
lower sample outside it, both neighbors are strong.
The intervening matrix contains only two positive vertical
shears and one nonnegative horizontal shear, up to $o(1)$ errors.
It already has the required property in the strong frames.
Here two consecutive low samples outside the strong set cannot
have opposite signs of momentum.

To specify the region of the high arc, put $d_E=0.5-\sigma_*$.
If $0\le d_E\le 0.07$ then $e\ge e_h$ and the entire upper arc of Section~\ref{sec:columns}
is given by \eqref{eq:baseH}. Here
\[
                P_0\le P\le P_0+\frac{d_E^2}{2}<0.01 .
\]
Thus $Z$ is given by \eqref{eq:actualmark} throughout, and we need no such
identification at higher momentum.
At points with constant shift, \eqref{eq:highstep} gives
$u'=u+1-\frac{q}{2},\,v'=v+g(u')$ at each step. The formula continues to hold near $P_0$
along the extension in the lower collar.
In the lower column $J=0.1$, so \eqref{eq:sE} is equivalent to
\begin{equation}\label{eq:otherenergy}
   d_E^2=\mathcal J(x,v)-0.8q+\frac{q^2}{4},\qquad
                       \mathcal J(x,v)=x^2-qx+2qv .
\end{equation}
This follows by evaluating $U(0.5+\xi)=U(0.5)-\frac{\xi^2}{2}$ at $\xi=x-\frac{q}{2}$.
In the upper column $J=-0.1$, so we replace $-0.8q$ by $-1.2q$.
At the tangency $d_E=0$ the upper arc has zero length, but we
still have $\dot x=-1$ in the lower collar.
We therefore use the adjacent actual samples at low height.

Starting at a positive sample in the lower column outside
the strong set, write $z=0.5-v$ and denote the next sample in
that column by $(x',v')$. Recalling $\bar f_0$ and $A$ from \eqref{eq:lowH}--\eqref{eq:hsecond}, set
\[
         R_0(z)=\bar f_0(z)+q A'(z).
\]
In the region under consideration the two steps give
\begin{equation}\label{eq:otherreal}
      x'=x-R_0(z)+e_1,\qquad v'=v+x'+e_2 .
\end{equation}
Indeed, if $D$ in the first horizontal step takes $(x,v)$ to $(\bar x,\bar v)$,
then $x'=\bar x-R_0(0.5-\bar v)$ and $e_2=\bar v-v$.
The offset in the intermediate column is exactly $x'+\frac{q}{2}$,
so the two translations add up to $x'$.
On the full high arc in the region of constant shift $R_0=q,\ e_1=e_2=0$,
and $\mathcal J$ is exactly conserved.
At bounded height outside the constant part we use \eqref{eq:actualvertical}.

We estimate the errors and their effect on the differential.
After fixing $M$ take $k$ sufficiently large.
Then choose $\delta$ so that the displacement at weak steps
and the errors in \eqref{eq:weaksharp} apart from the horizontal shear
are all $o(q)$.

Let $D_j$ be the differential in $(x,v)$ of one such pair of steps
from the lower column to itself.
\begin{enumerate}
\item If $z\ge-0.465\alpha$, then by \eqref{eq:logH}
\[
      \bar f_0(z)\ge c k^{-1}q^{0.93},\qquad \bar f_0'(z)\ge c q^{0.93}.
\]
In this range $\bar f_0=f_0$, and $A',A''$ have fixed bounds.
Proposition~\ref{prop:positivedisk} and \eqref{eq:action} give $|e_1|+|e_2|=O_M(q^{0.96})$.
In the differential, after separating the nonnegative
horizontal shear at a weak step, the remaining errors are
also $O_M(q^{0.96})$. We may use $0.5-\bar v$ as the argument of $R_0'$ since the deficit
change is at most $O_M(q^{0.96})$ and leaves the orders of the two
lower bounds unchanged.
Thus $x-x'\ge\frac{q}{2}$ and the four entries of the differential are nonnegative.
\item If $z<-0.465\alpha$ and $v<0.56$, then $A'=1$ and $D_+-\Id=O_{C^1}(q^{1.7})$.
Here we use the estimate specific to this region in
Proposition~\ref{prop:positivedisk}. By $\bar f_0\ge0$ and $\bar f_0'\ge0$ we still have $x-x'\ge\frac{q}{2}$.
The three entries other than the upper right one are positive,
and the negative part of the upper right entry is at most $Cq^{1.7}$.
\item For $v\ge 0.56$ we have the exact pair with constant shifts described
above. The angular offset decreases by $q$ and $D_j=V_1$.
\end{enumerate}
Thus in all cases
\begin{equation}\label{eq:otherstep}
  \begin{aligned}
       &\frac{q}{2}\le x-x'\le C\rho,\qquad
                    |e_1|+|e_2|\le C_M q^{0.96},\\
       &D_j=V_1H_{h_j}+O(\eta_j),\qquad 0\le h_j\le C_M,\qquad
                 0\le\eta_j\le C_M q^{0.96}\mathbf 1_{\{v\le 0.56\}} .
  \end{aligned}
\end{equation}
In the first two cases the precise horizontal differential is
$H_{R_0'(0.5-\bar v)}\dd D$. We have included the nonnegative horizontal shear of a weak
step in $h_j$.

\subsection{Confinement, exit and the upper-right entry}

Work for now in $|x|<0.07$ with $d_E<0.07$ on the high arcs.
Take any sequence of consecutive positive samples in the lower
column outside the strong set, denoted by $(x_j,v_j)$, $0\le j\le n$.
This includes samples at high momentum in the same column.
By \eqref{eq:otherreal},
\begin{equation}\label{eq:otherconcave}
       v_j\ge \left(1-\frac{j}{n}\right)v_0+\frac{j}{n}v_n
             +\frac{q}{4}j(n-j)-C_M q^{0.96}\min\{j,n-j\}
                   \qquad(n\ge1).
\end{equation}
Indeed, subtract from $v_j$ the partial sum of the errors
$e_2$ accumulated up to that time.
The successive increments are then $x_j$, so the second differences
are at most $-\frac{q}{2}$.
Subtract $\frac{q}{4}j(n-j)$ and compare with the linear interpolation.
The difference between the partial sum of errors and its
linear interpolant at the two ends can be bounded by summing
from either end at a cost of at most $2C_M q^{0.96}$ per step.

Let $J_*'=\{j:\ v_j\le 0.56\}$.
The endpoints satisfy $v_0,v_n\ge d-2\delta$.
In the right-hand side of \eqref{eq:otherconcave} use $j(n-j)\ge\min\{j,n-j\}^2$ to obtain
\begin{equation}\label{eq:othernear}
          j\in J_*'\quad\Longrightarrow\quad
                       \min\{j,n-j\}\le C_M q^{-\frac{1}{2}} .
\end{equation}
In particular, $\#J_*'\le C_M q^{-\frac{1}{2}}$, regardless of the length $n$.
We also have $\sum_{j\in J_*'}|x_j|\le C_M$.
To see this, use the monotone decrease of $x_j$ to split the
sequence into a positive and a nonpositive part.
In each part, between the first and last indices in $J_*'$,
sum $v_{i+1}-v_i=x_{i+1}+e_{2,i}$.
Both endpoint heights are bounded.
By \eqref{eq:othernear} the sum of errors is at most $C_M q^{0.96-\frac{1}{2}}$,
and the first term omitted in the sum is also bounded.
Likewise $\sum_{j\in J_*',\,j<n}|x_{j+1}|$ is bounded since $\sum_j|x_{j+1}-x_j|$ is bounded.

Direct subtraction gives
\[
     \mathcal J(x_{j+1},v_{j+1})-\mathcal J(x_j,v_j)
          =(x_{j+1}-x_j+q)(x_{j+1}+x_j)+2q e_{2,j}.
\]
For $j\notin J_*'$ the right-hand side vanishes exactly.
Consequently
\begin{equation}\label{eq:othervariation}
                 \sum_{j=0}^{n-1}|\mathcal J(x_{j+1},v_{j+1})
                                -\mathcal J(x_j,v_j)|\le C_M\rho .
\end{equation}

Now start at a sample outside the strong set with $|v|\le20$ and $|x|\le 0.065$,
or on a high arc with $d_E\le 0.065$.
If the initial sample is in the upper column and is not isolated
as above, first go to an adjacent lower sample outside the strong set.
The increase in absolute angular offset is at most $3\rho$.
If we start inside the high arc with $v>20$,
the adjacent half-step also lies in the exact high region and
the lower sample satisfies \eqref{eq:otherenergy}.
Thus some position in the lower column satisfies $|x|\le 0.066$ and $\mathcal J\le 0.066^2+O(q)$.
By \eqref{eq:othervariation} in both directions, every such position has
\[
                     \mathcal J<0.068^2,\qquad |x|<0.069 .
\]
Each high arc encountered also has $d_E<0.069$ by \eqref{eq:otherenergy}.

To justify the region of validity, stop at the first pair of
steps that might violate these bounds.
At bounded height the angular offset changes by at most $C\rho$
over the entire pair.
If the orbit continues to a high arc, use \eqref{eq:otherenergy} in the lower
region at $v>0.56$ to determine $d_E$.
Going backwards from the lower column through the upper one,
at bounded height in the lower collar we first use \eqref{eq:positiveRoot}
to obtain $v_H>0.63$.
Then undo the horizontal step outside the strong set unless
we have already reached a strong output.
At greater heights, the exact forward and backward steps
preserve the energy level.
From a point with $v>20$ one cannot cross the entire lower collar
in two steps. We may therefore work in the larger range $0.07$
through the proposed last pair, and the strict margins above
exclude any violation.
Finally, by \eqref{eq:otherstep} we have $x-x'\ge\frac{q}{2}$. Since $q$ is fixed and positive,
the orbit reaches a strong point after finitely many steps
in both directions.

\begin{lemma}\label{lem:otherzero}
Suppose a maximal string of consecutive samples outside the strong set
contains either a sample with $|v|\le20$ whose angular distance $s$ to
the nearest column center satisfies $0.5-s\le 0.065$, or a sample at
$|v|>20$ whose upper arc, after reversal if $v<0$, satisfies
$d_E=0.5-\sigma_*\le 0.065$. Then the string stays in $0.5-s<0.069$ and
$d_E<0.069$, terminates at strong visits in both directions, and all four
entries in \eqref{eq:freecriterion} have the same strict sign.
\end{lemma}

\begin{proof}
Confinement and finiteness in both directions were proved above for
positive momentum and follow at negative momentum by reversal.
We retain the endpoint horizontal shears $H_{L_1},H_{L_2}$ with $L_i\ge2$,
which absorb the bounded corrections from $\Tmap_h$ and the coordinate
change \eqref{eq:wcoord}, while temporarily omitting the $o(1)$ endpoint
tilts. Because each adjacent upper-column sample has constant horizontal
shift, only a bounded number of positive vertical shears and nonnegative
horizontal shears appear at the two ends outside the complete
lower-to-lower pairs.
From the horizontal output of the preceding strong step
to the first lower sample outside the strong set we encounter
only the neighboring vertical translations of positive derivative
and the constant shift in the upper column.
If the step from the last lower sample outside the strong set
to the next lower sample ends at a strong point,
\eqref{eq:otherreal} and \eqref{eq:otherstep} still apply to this final pair.
This adds just one more error and imposes no condition that the
final point be outside the strong set.
If there is no complete pair, at least one positive vertical shear
is present and the result follows by direct multiplication.

Replace a negative upper right entry of $D_j$ by its absolute
value to form a nonnegative matrix $\bar D_j$.
Here $e_1,e_2$ denote the standard coordinate vectors.
By the estimates in the regions preceding \eqref{eq:otherstep} and by \eqref{eq:othernear},
\begin{equation}\label{eq:otherabs}
    \bar D_j-D_j=b_j e_1e_2^\top,\qquad
   0\le b_j\le C_M q^{1.7}\mathbf 1_{\{j\in J_*'\}},\qquad
                      \sum_j\eta_j=O_M(q^{0.46}).
\end{equation}
In the product of nonnegative matrices, fix pair $j$.
Take any column $(a,b)^\top$ of the product before this pair and any row
$(c,d)$ of the product following it, including the respective endpoint shears.
Then
\[
      a,d>0,\qquad \frac{b}{a}\le C_M(1+j),\qquad
                  \frac{c}{d}\le C_M(1+n-j).
\]
Indeed, the upper left and lower left entries of $\bar D_j$ are
$1+O(\eta_j)$ and $1+O(\eta_j)$, respectively, and its determinant is $1+O(\eta_j)$.
From left to right it factors into a bounded nonnegative lower
shear, a positive diagonal matrix with entries $1+O(\eta_j)$,
and a nonnegative upper shear.
For each entry ratio under comparison, an upper shear can only
decrease the ratio.
A lower shear adds a bounded number, and \eqref{eq:otherabs} controls the product
of all diagonal multipliers.
The endpoint shears give positive initial denominators.
The bounded number of additional factors does not affect the estimates.

Replace one pair at a time, writing the difference of products
as a telescoping sum.
The absolute values of the other factors are bounded entrywise
by the corresponding nonnegative factors.
Thus for each entry, the relative cost of the replacement
at pair $j$ is at most
\[
 \frac{b_j c b}{(c,d)\bar D_j(a,b)^\top}
       \le C b_j\min\left\{\frac{b}{a},\frac{c}{d}\right\}
       \le C_M b_j(1+\min\{j,n-j\}).
\]
The first inequality uses only fixed positive lower bounds
for the two diagonal entries. If the numerator vanishes,
the cost is zero. By \eqref{eq:othernear}, the sum of the relative costs is bounded by
$C_M\sum_j b_j(1+\min\{j,n-j\})\le C_M q^{1.7}\#J_*'\bigl(1+C_M q^{-\frac{1}{2}}\bigr)=O_M(q^{0.7})=o(1)$.

The four entries of the nonnegative product are positive and
pairwise comparable, with constants allowed to depend on the
fixed $M$. Starting at the initial end, the columns are already
comparable entrywise after the first positive vertical shear.
All subsequent nonnegative products preserve this comparison.
The same holds for the rows starting from the final end.
If the first factor next to an endpoint shear is itself $\bar D_j$,
its lower left entry exceeds $0.9$, so the factorization above
gives the same comparison.
The four entries of the actual product are therefore strictly
positive and pairwise comparable.
Restoring the $o(1)$ endpoint tilts multiplies this matrix on each side
by a factor tending to the identity, preserving all four strict signs,
and frame reversal \eqref{eq:framerev} extends \eqref{eq:freecriterion}
to negative momentum.
\end{proof}

\section{Coverage of the annulus and proof of the theorem}\label{sec:conclusion}

We apply the preceding estimates to a single map $\Pmap=\Bmap\Tmap$,
with $\Tmap$ given by Proposition~\ref{prop:sharp} and $\Bmap$ by
Proposition~\ref{prop:finalB}. We need to locate each sample outside the strong
set in one of the angular regions and to check the vertical translation
between consecutive steps that are both strong. In each region we
have used only the side of each strong step adjacent to the free
segment. The estimates allow us to start at an intermediate sample
of the segment and follow it in both directions up to a strong visit
or indefinitely.

\subsection{Exhaustion of the possible orbit segments}

Consider a maximal string of successive samples outside the strong
set. It may be infinite in either or both directions. If the given
sample has negative momentum, reverse it by
$\mathcal I=F\Tmap=R_hD$ from \eqref{eq:action}. Indeed, $D$ preserves $|v|<d$, satisfies
the estimate in the strip of twice the width at a weak point, and
preserves each side of $|v|\ge d$ without crossing $v=\pm d$.
Thus reversal changes the sign of the momentum and keeps the point
outside the strong set. For $y=\Pmap x$ we have
\[
          \Pmap_{\rm f}(R_h y)=R_h D x,\qquad
                           \Pmap(\mathcal I y)=\mathcal I x .
\]
We use the first identity at the ends of a free segment and the second
for the full orbit. In the frames at strong points, reversal acts by
$N\mapsto J_2 N^{-1}J_2$ as in \eqref{eq:framerev}. This preserves
the property that all four entries have the same strict sign.
By the estimate following \eqref{eq:strongset}, the circle $v=0$ lies
in $\Dset$, so after reversal if necessary every sample outside $\Dset$
satisfies $v>0$.

Suppose first that $v>20$, after applying reversal if necessary.
By \eqref{eq:actualmark} and the smallness of $Z-\Id$ in \eqref{eq:physicalZ} in physical
coordinates, $P>P_0+q$. The energy levels of Section~\ref{sec:columns}
fill the region $P\ge P_0$. For $e\le e_l$, each vertical fiber
has $-\partial_e P>0$ from $P=1$ until $e=e_l$ or $P=P_0$.
The charts agree in an open collar of $e_l$. We then use
\eqref{eq:uppercollar} up to $e_c$. The change of variables on
the rectangle, fixed in a boundary collar, and the straight arcs
for $e\ge e_h$ fill the rest. Thus each point at high momentum
has a unique energy. Put $E=e+E_*$ as in \eqref{eq:Estar}.

For $E\le\frac{(3.35R\rho)^2}{2}$ apply Lemma~\ref{lem:lowcover}
on the actual circuits of Section~\ref{sec:phase}. Inside the window
where we change the phase, first undo $B_j$ by $B_j^{-1}$. The change
occurs only for $X<R-2$ or at lower energies and its displacement
can be arbitrarily small. We remain in $E\le0$ or $X\le3.4R$.

For larger $E$, equation~\eqref{eq:sE} has a solution with
$\sigma_*=s_E>3.3R\rho$, since $U$ is quadratic up to $4R\rho$
and $qb_{\rm lin}=o(\rho^2)$. The upper arc has finite positive travel time.
As long as the steps are at high momentum they advance according
to \eqref{eq:highstep}. Adding one to the angle preserves energy.
Outside the lower collar a step cannot jump to a different upper arc.
Indeed, after removing this angular translation, the short-time
estimate in Section~\ref{sec:columns} bounds the displacement by
$C k^C q^{\frac{3}{4}}$, smaller than the polynomial width of the
collar. Within the collar the signed time of each step is known
exactly and the change in $v$ per step is bounded by a fixed constant.
We can therefore follow the arc from an intermediate point to bounded
height at both ends. A single step cannot skip the entire lower collar.
Near $\sigma_*=0.5$ we can also use the full straight arc in
\eqref{eq:otherenergy}.

We now give the angular subdivision. For this purpose $s$ denotes
either $\sigma_*$ for an initial point in the middle of an upper arc,
or the angular distance to the nearest column center for an input at
bounded height $0<v\le20$ treated below; this value locates only the
initial sample.
In each case we use the estimates in a wider region up to the first
possible exit. The bounds on the actual coordinates exclude that
exit or allow us to apply an overlapping case. All angle comparisons
stop on the side of the strong step adjacent to the segment.
\begin{enumerate}
\item If $0.5-s\le 0.065$, apply Lemma~\ref{lem:otherzero}. From the higher column, reaching an adjacent
lower sample outside the strong set costs at most $3\rho$ in angle.
Thus we may start within $0.066$, and \eqref{eq:othervariation} keeps
the distance below $0.069$.

\item On the decreasing branch, if $0.5-s>0.065$ and $\ell(s)\le 0.775$,
then $0.065\le\ell(s)\le 0.775$, so Lemma~\ref{lem:varbranch} applies.
At the two ends use first $0.063\le\ell\le 0.78$ and then
$0.06\le\ell\le 0.79$. These margins absorb the drift over the fixed
number of steps required.

\item The remaining parts of the increasing and decreasing branches
lie in the region where one vertical translation is constant.
If a sample outside the strong set satisfies
$|v|\le20,\ |\zeta|\le10.5$, or if the upper arc condition of
Lemma~\ref{lem:doublecover} holds after reversal if necessary,
that lemma applies to the entire segment, including the crossing
in \eqref{eq:middlecell}.
Otherwise apply Lemma~\ref{lem:constbranch}. At high momentum, \eqref{eq:shortiterate}
controls the angular drift before reaching the exact plateau and
after leaving it. Summing a bound of $O(\rho)$ per step would lose
this control. The calculation by pairs in Section~\ref{sec:outer}
leaves at most two complete pairs in \eqref{eq:cellstrip} with
neither point strong and one additional horizontal step at each
end. Their total angular cost is
at most $(8+o(1))\rho$. Starting at $s>3.1R\rho$ thus leaves
$s\ge3R\rho$ on the increasing branch. On the decreasing branch,
starting with $\ell\ge 0.775$ leaves $\ell\ge 0.77$. If we enter the
region of the double fold earlier, we apply its estimates in both
directions from that sample.
\end{enumerate}

In the last case the value of $s$ for an arc crossing is $\sigma_*$
given by the actual labels. For an ordinary vertical translation it
is the actual angle after the horizontal step. At a cut we use the
corresponding value on each side. The argument by pairs also applies
when a single vertical translation takes a large positive momentum
to a large negative one, since the second column of the same pair
must still be tested. In the first two cases a vertical translation
at low momentum cannot change the sign of the momentum
between two samples outside the strong set.

Suppose next that $0<v\le20$ at a sample outside $\Dset$, and let
$s\in[0,0.5]$ be its angular distance to the nearest column center.
If $s>3.1R\rho$, the three angular cases above apply directly.
For $s\le3.1R\rho$ consider first column $\BBcol$, allowing
$s\le3.25R\rho$. We have $z\le\rho+2\delta$. When $z\ge z_l=-1.35\alpha$ read
the angle using $C_b^{-1}$ of \eqref{eq:localDb}. By \eqref{eq:energymax} and $|x|\le s+O(q)$,
\[
             \sqrt{2\max(E,0)}\le(3.25R+3)\rho<3.4R\rho .
\]
Also $E\ge E_{\rm t}$, since here $H_0\ge0$ and it differs from $H$
by $O(q k^C)$. For $z\le z_l$, formula~\eqref{eq:actualmark} directly
gives $E=U(x)+q(z-b_{\rm lin})$ with the same bounds. The coordinates agree
in the linear collar. Thus Lemma~\ref{lem:lowcover} applies to the
whole free segment.

In column $\AAcol$, undoing the vertical translation of this pair
gives the output height $v-0.1$ of the preceding $\BBcol$ horizontal
step. The next $\BBcol$ input height is $v-0.1-s'+o(\rho)$, where
$s'$ is the signed angular offset after the present horizontal step
and $|s'|\le3.1R\rho+3\rho$. Both heights exceed $0.3$. If either
neighbor is outside the strong set, its $\BBcol$ input lies in the
angular range of the preceding paragraph. The two horizontal steps
outside the strong set increase the offset in absolute value by at
most $6\rho$. If both neighbors are strong, the only intervening
sample is the one in $\AAcol$. The two successive vertical slopes
are zero and $-1$. After removal of the bounded horizontal shears at
the strong ends, the differential is $V_{-1}H_l+o(1)$ with
$0\le l\le C_M$. Choose $A_*$ large enough that both end shears
exceed three. All four entries of the resulting leading matrix
are negative. For fixed $M$ we can then take the errors and the
tilts small enough.

Finally, suppose that two consecutive samples both lie in $\Dset$, so
that the free segment reduces to a single application of $\Pmap_{\rm f}$
from the strong output of $D$.
Denote the angle of the vertical translation by $u'$, the actual
output angle plus $h(v)$. If $u'$ lies in $\AAcol$ and the vertical
slope is small in absolute value, Section~\ref{sec:columns} gives
$g_A>0.07$, $g_A'\ge-Cq$ and $\dist(u',-1+2\Z)\ge 0.5$. The single-step
bound \eqref{eq:singleleg} applies. Elsewhere in
$\AAcol$ and at the junctions, the vertical slope is bounded below
by a positive constant.

In $\BBcol$ we only need to rule out arbitrarily small $|g_B'|$.
There are fixed lower bounds on the increasing and decreasing
branches away from the turn and across the collar near $u=\pm 0.5$.
The only possible exception is the unique turn of $\ell$ near the
double fold. Here $|g_B'|<\frac{1}{4}$ implies $|\ell'|<0.26$ by
symmetric averaging and the polynomial derivative bounds.
By \eqref{eq:foldH} and \eqref{eq:foldell}, this requires
$|\zeta-h_b|\le(1+\beta_0)\varepsilon_0$. There
$G_f(\zeta)=2\varepsilon_0 B_f(\frac{h_b-\zeta}{\varepsilon_0})$
is $O(\varepsilon_0)$, since $B_f$ is less than two on $[-1.01,1.01]$.
Symmetric averaging gives $\ell_q-\ell=O(q^2k^C)$, so
$W_0-\ell_q(s)<0.5\rho$. Hence
\[
                     |g_B|\ge\ell_q(s)-0.1>1-\rho>2d .
\]
Such a translation cannot send a point of $|v|<d-\delta$
back into this strip. Thus $|g_B'|$ is bounded away from zero along
every returning passage, and $V_{g_B'}$ satisfies \eqref{eq:dominantentry}.
The frame calculation in Section~\ref{sec:inner} gives
\eqref{eq:freecriterion} after the bounded horizontal corrections
at the ends.

\subsection{Choice of parameters}

We make the following choices in order, for a single map.

\begin{enumerate}
\item Fix $R>100$, $C_0>20R$ and the required angular margins.
Fix $\beta_0,\varepsilon_0$ as in Sections~\ref{sec:columns}
and~\ref{sec:parabolic}, then choose $C_5,\sigma_0$. In
Section~\ref{sec:phase} fix the smoothing function on the test arcs,
the cutoffs, the angular width near the peak and the corresponding
small collars. The constants in \eqref{eq:Qhess}, the lower bounds
at the transverse crossings and the positive lower bound in
\eqref{eq:timeQder} are independent of $k$. The extension inside
the disk can be made after $k$ is fixed.

\item Choose $A_*$ in \eqref{eq:incline} sufficiently large.
At small amplitude we only use ratios of derivatives at the
transverse crossings and bounds on the end shears when the map
is close to the identity.
At larger amplitudes we use the fixed phase separation and the
diagonal bounds when the lower left entry after tilting tends to
zero. Near the double fold and in the remaining angular regions
we use the constant in \eqref{eq:dominantentry} and the bounded
horizontal corrections at the ends. The weak horizontal shears
have either been normalized
by their size or used only through their nonnegativity. Near $u=\pm 0.5$
the comparison constants in Lemma~\ref{lem:otherzero}
may depend on $M$, but at this stage we only need the two end
shears to exceed three. We may therefore choose the positive
integer $M$ afterwards, with $8M>2A_*+4$.

\item Take $a_{\rm ref}=1+M+\frac{1}{4}$ in Section~\ref{sec:disks}.
For the fixed common collar choose the order $m$ and the smallness
bound $\eta$ in Proposition~\ref{prop:smallmap}. Fix $m_0,M_0>m+10$ and
then choose $\epsilon_c$ by \eqref{eq:regsmall}. This determines
the choices of $\eta_c,d_1$, the number of iterations in the inversion
and $J_0$ in Proposition~\ref{prop:discretetime}. Choose
$\tau_1,D_*,N_1$ as in Section~\ref{sec:scattering}.
Working back from the required finite-order estimates, choose the
orders of the input norms for the inversions of the ray transform.
All these choices precede that of $k$. The function $R_f$ used in
the scattering construction is given by \eqref{eq:singulartarget}
and \eqref{eq:radialchange}. It uses only the time difference
$\delta T$ on the lower arc and is independent of the subsequent
phase change.

\item Choose a sufficiently large integer $k$. Define
$q,\rho,d,K,L,V,S_*$ by \eqref{eq:scales} and \eqref{eq:scales2},
and put $\lambda_1=\frac{1}{\log k},\,\gamma=\lambda_1^{\frac{3}{2}}$.
Then $a=1+M+\frac{1}{4}\frac{2K}{2K+1}$ lies in the required fixed
neighborhood. The small factors specified above absorb all the
polynomial losses. Take the conformal deformation and $k_2$ from
Proposition~\ref{prop:positivedisk} and complete the phase disk
as in Section~\ref{sec:phase}. The equations determining the
periodic solution near the double fold use only the endpoint
data and the prescribed times. Thus \eqref{eq:foldDtrue} and
Proposition~\ref{prop:fold} determine $\mu_f$ before we choose
$\varepsilon,\delta$. Indeed, on this periodic orbit $D_{\rm top}=D_\sharp=\Id$,
while above the lower collar where $\HH=\HH_b$ every high-momentum
step is given by \eqref{eq:highstep}, whose telescoping product
across $P>P_0$ depends on the rearranged interior only through
the prescribed passage time $qT_B(\sigma_*)$ in \eqref{eq:TBstart}.
In particular $\mu_f$ is independent of the
solution of \eqref{eq:volumechoice} and, by \eqref{eq:zeroarea},
does not change that equation.

\item With $k$ fixed, choose $\varepsilon>0$ sufficiently small,
determine $c$ by \eqref{eq:volumechoice} and complete the construction
of \eqref{eq:finalB}. In the physical $C^m$ norm the estimate for
$\Bmap_0-\Id$ is uniform for $0\le\varepsilon\le\varepsilon_1$.
We only need $D_{\rm top}-\Id$ to be arbitrarily small for fixed
$k$. This also allows us to meet all the discrete sampling conditions
at small amplitude. The function $f$ now has a positive lower bound
on the compact region tested at larger amplitudes. Finally choose
$\delta>0$ so that all the error bounds on finite segments and the
condition on the strip of twice the width in \eqref{eq:weaksharp}
hold, with $\frac{\delta}{\rho\varepsilon^2}$ sufficiently small.
For arbitrarily long
orbits the bounds come from \eqref{eq:saddletransfer},
\eqref{eq:actualRobin} and \eqref{eq:otherabs}. In particular,
the choice of $\delta$ is independent of the orbit length.
\end{enumerate}

This fixes a single smooth map with $q,\rho,\varepsilon,\delta>0$.

\subsection{From the annulus to the sphere}

\begin{proof}[Proof of Theorem~\ref{thm:main}]
By \eqref{eq:action} and Proposition~\ref{prop:finalB}, the map $\Pmap$
satisfies \eqref{eq:PBT} and agrees to infinite order with a
rotation at each end. The open set $\Dset$ in \eqref{eq:strongset}
is nonempty, connected and invariant under $\mathcal I$.
Lemma~\ref{lem:strongpositive} applies at every strong step.
The exhaustion in this section together with Lemmas~\ref{lem:lowcover},
\ref{lem:doublecover} and~\ref{lem:constbranch}--\ref{lem:otherzero}
gives the sign condition in \eqref{eq:freecriterion} between any two
successive strong visits.
The product of differentials includes every intermediate step in
its original order.

There are only two possibilities in the open annulus for an orbit
that avoids $\Dset$ in both time directions. It may lie on the
critical level in the phase disk or one of its iterates, including
the corresponding arcs in the local coordinates of
\eqref{eq:phaseinsert}. After removal of the center of the disk,
this level consists of finitely many regular arcs. Their lifts to
the actual phase cylinder form a countable union of smooth curves.
The other possibility is the periodic orbit of
Section~\ref{sec:events} or one of its copies. Adding the images
under reversal and the two boundary circles still gives a set of
area zero. Thus the saturation of $\Dset$ has full area.

In the frames \eqref{eq:incline}, the differential of the first
return to $\Dset$ therefore has a strictly positive first factor
followed, up to sign, by a matrix with nonnegative entries.
Proposition~\ref{prop:criterion} gives ergodicity for area and
almost everywhere hyperbolicity of $\Pmap$.

By Lemma~\ref{lem:radial} and Propositions~\ref{prop:positivedisk}
and~\ref{prop:sharp}, the positive disk has a smooth metric of
strictly positive curvature with the common collar unchanged.
By Proposition~\ref{prop:sharp} its final incoming involution
$\widehat I_c$ satisfies $k_2^{-1}\widehat I_c k_2=F\Tmap$.
Put $\widetilde{\Bmap}=k_2\Bmap Fk_2^{-1}F$. This map preserves area
and $\widetilde{\Bmap}F$ is an involution. The map
$\widetilde{\Bmap}$ agrees with the identity to infinite order at
both ends and satisfies the required finite-order smallness bound
in physical coordinates. With $\widehat{\Pmap}_c=F\widehat I_c$,
identity~\eqref{eq:finalconjugacy} gives
\[
      \widetilde{\Bmap}\widehat{\Pmap}_c=k_2\Bmap\Tmap k_2^{-1}.
\]
Proposition~\ref{prop:smallmap} now gives a smooth metric $g$ of
strictly positive curvature everywhere on the same sphere. In
area-preserving coordinates its actual first return map is
$k_2\Pmap k_2^{-1}$. Applying $k_2^{-1}$ to the section coordinates
gives precisely $\Pmap$. The flow saturation of the section misses
only two oriented closed orbits. Its flux is $|\dd p\,\dd\sigma|$
and the actual return time is bounded above and bounded away from
zero. By Lemma~\ref{lem:suspension} the geodesic flow is ergodic
for $\mu_g$ and both transverse Lyapunov exponents are nonzero
almost everywhere.

The geodesic flow is the Reeb flow of $\alpha_g$ on the compact
manifold $T^1_gS^2$. Its differential preserves the nowhere vanishing
generator and the contact planes $\ker\alpha_g$. These planes project
isomorphically onto the quotient by the flow direction. Thus almost
everywhere the only zero exponent is in the flow direction. The
flow is ergodic for the normalized contact volume $\mu_g$, so we
may take the whole space as the ergodic component. By Katok--Burns
\cite[Theorem~3.6]{KB}, the geodesic flow is Bernoulli.
\end{proof}

With $\lambda_g>0$ as in Section~\ref{sec:criterion}, the time-one map
$\varphi_g^1$ has Lyapunov exponents $\lambda_g,0,-\lambda_g$ almost
everywhere for the smooth invariant probability measure $\mu_g$, so the
entropy formula of Pesin \cite[Theorem~5.1]{Pes} and the variational
principle give
\[
         h_{\rm top}(\varphi_g^1)\ge h_{\mu_g}(\varphi_g^1)=\lambda_g>0.
\]

\subsection*{Acknowledgments}

We thank Yitwah Cheung for bringing this problem to the attention of the
second author, and Pierre Berger, Daniel Espejo and Zhijing Wendy Wang
for helpful discussions.

\subsection*{AI disclosure}

AI tools were used to assist with this work along research directions
suggested by the authors.

\end{document}